\documentclass[a4paper, 11pt, leqno]{amsart}

\usepackage{amsmath, amssymb, amsfonts, amsthm, mathrsfs}
\usepackage{graphicx} 
\usepackage{mathtools}
\usepackage[dvipsnames]{xcolor}
\usepackage{comment}
\usepackage{enumitem}

\usepackage[T1]{fontenc}
\usepackage[margin=1in]{geometry}
\usepackage[
  colorlinks,
  citecolor=Mahogany,
  linkcolor=Mahogany,
  urlcolor=Mahogany,
  filecolor=Mahogany
]{hyperref}
\usepackage{color}

\definecolor{labelkey}{rgb}{0,0,1}
\usepackage{aliascnt}
\usepackage[capitalize]{cleveref}

\usepackage{mathtools}

\makeatletter  \@addtoreset{equation}{section} \makeatother
\usepackage{graphicx,tikz,placeins}
\usetikzlibrary{arrows.meta,calc}
\numberwithin{figure}{section}
\definecolor{hsBlue}{RGB}{30,61,129}
\definecolor{hsTeal}{RGB}{0,112,108}
\definecolor{hsOchre}{RGB}{173,93,13}
\tikzset{
 hsaxis/.style={draw=black!45,line width=.35pt,-{Stealth[length=3.4pt,width=2.8pt]}},
 hsguide/.style={draw=black!35,line width=.35pt,densely dashed},
 hsblue/.style={draw=hsBlue,line width=.8pt},
 hsteal/.style={draw=hsTeal,line width=.8pt},
 hspath/.style={draw=hsOchre,line width=.85pt},
 hsleader/.style={draw=black!50,line width=.4pt},
 hsdot/.style={circle,inner sep=1.15pt,fill=black,draw=none},
 hsopen/.style={circle,inner sep=1.35pt,fill=white,draw=hsBlue,line width=.55pt}
}

\usepackage[normalem]{ulem}

\newtheorem{lem}{Lemma}[section]
\newtheorem{theo}{Theorem}[section]

\newtheorem{pro}{Proposition}[section]

\newtheorem{rem}{Remark}[section]

\newtheorem{conj}{Conjecture}[section]

\DeclareMathOperator{\Img}{Im}

\DeclareMathOperator{\N}{\mathbb{N}}
\DeclareMathOperator{\R}{\mathbb{R}}

\DeclareMathOperator{\C}{\mathbb{C}}
\DeclareMathOperator{\T}{\mathbb{T}}
\DeclareMathOperator{\D}{\mathbb{D}}

\renewcommand{\r}{\right}

\newcommand{\Rea}{\operatorname{Re}}

\allowdisplaybreaks 

\usepackage{subcaption}
\usepackage{cite}

\begin{document}

\title{Nontrivial Muskat traveling bubbles}

\author[V. Baroncini]{Vittorio Baroncini}
\address{Departamento de An\'alisis Matem\'atico, Universidad de Sevilla, C/Tarfia s/n, Campus Reina Mercedes, 41012, Sevilla, Spain. \href{mailto:vbaroncini@us.es}{vbaroncini@us.es}}

\author[C. García]{Claudia García}
\address{Departamento de Matemática Aplicada, Universidad de Granada, Facultad de Ciencias, Av Fuente Nueva s/n, 18071, Granada, Spain. \href{mailto:claudiagarcia@ugr.es}{claudiagarcia@ugr.es}}

\author[E. Garc\'ia-Ju\'arez]{Eduardo Garc\'ia-Ju\'arez}
\address{Departamento de An\'alisis Matem\'atico, Universidad de Sevilla, C/Tarfia s/n, Campus Reina Mercedes, 41012, Sevilla, Spain. \href{mailto:egarcia12@us.es}{egarcia12@us.es}}

\begin{abstract}

A bubble of fluid immersed in another fluid in a porous medium may translate at constant speed without changing its shape. Without the effect of surface tension, there exist explicit translating bubbles known as the Saffman--Taylor ellipses. Formal asymptotics and numerical computations have long predicted that surface tension selects a discrete set of  branches of non-circular bubbles, but their existence has remained open. We prove that this is indeed the case in the Muskat problem: for arbitrarily small surface tension, there exists a countably infinite family of branches of non-circular translating bubbles with analytic boundary, which converge to the circle as the surface tension vanishes.

The main difficulty lies in the singular limit of vanishing surface tension, where the highest-order term, given by the curvature, disappears.  A rescaling in Fourier variables desingularizes this limit and yields a nonlinear system that must be solved in a non-perturbative regime. Formal solutions to this system are then shown to be regular ones conditional to a scalar compatibility condition, and provide the leading-order approximation to perform a fixed-point argument. In a separate step, we identify the solvability of the compatibility condition with a Stokes constant of a nonlinear differential equation, for which we prove an asymptotic formula that leads to the infinitely many branches. 
\end{abstract}

\maketitle 
\setcounter{tocdepth}{2}
\tableofcontents

\section{Introduction}\label{sec:intro}
 
We consider the motion of a bubble of fluid in a porous medium. Specifically, let the bubble be represented by $D^{\mathrm{int}}\left(t\right)\subset \mathbb{R}^2$, a bounded and simply connected time-dependent domain, with exterior $D^{\mathrm{ext}}\left(t\right)=\mathbb{R}^2\setminus \overline{D^{\mathrm{int}}\left(t\right)}$.
The interior and exterior fluids are incompressible, immiscible, and have constant viscosities $\mu^\mathrm{int}$, $\mu^\mathrm{ext}$, and densities $\rho^\mathrm{int}$, $\rho^\mathrm{ext}$. Their dynamics are governed by Darcy's law, with the exterior fluid at rest at infinity.
We denote by $n$ the unit normal of the interface $\partial D\left(t\right)=\partial D^\mathrm{int}\left(t\right)=\partial D^\mathrm{ext}\left(t\right)$ pointing out of $D^\mathrm{int}\left(t\right)$ and by $K$ the curvature of the interface, normalized to be one for the unit circle.
Surface tension at the interface is taken into account via the Laplace--Young equation, with $\sigma>0$ the surface tension coefficient, and the interface is transported by the fluids.
The resulting free-boundary problem is the so-called Muskat problem with surface tension:
\begin{equation}\label{Muskat_twophase}
\begin{aligned}
\frac{\mu^j}{\kappa_{p}} u^j\left(t,x\right) &= -\nabla p^j\left(t,x\right)-\rho^j g e_2,
    && \quad x\in D^j\left(t\right),\\
\nabla\cdot u^j\left(t,x\right) &= 0,
    && \quad x\in D^j\left(t\right),\\
p^{\mathrm{int}}\left(t,x\right)-p^{\mathrm{ext}}\left(t,x\right) &= \sigma K\left(t,x\right),
    && \quad x\in\partial D\left(t\right),\\
V_n=u^{\mathrm{int}}\left(t,x\right)\cdot n\left(t,x\right) &= u^{\mathrm{ext}}\left(t,x\right)\cdot n\left(t,x\right),
    && \quad x\in\partial D\left(t\right),\\
u^{\mathrm{ext}}\left(t,x\right) &\to 0,
    &&\quad  \left|x\right|\to\infty,
\end{aligned}
\end{equation}
where $j\in\left\{\mathrm{int},\mathrm{ext}\right\}$. Above, $u^j:\mathbb{R}_+\times\mathbb{R}^2\to\mathbb{R}^2$ and $p^j:\mathbb{R}_+\times\mathbb{R}^2\to \mathbb{R}$ denote the velocity and pressure of the fluids, $e_2=\left(0,1\right)$, $V_n$ is the normal velocity of the interface, and $g$ and $\kappa_{p}$ are the gravitational constant and the permeability of the porous medium, respectively, which will be set equal to one in the rest of the paper, without loss of generality. As usual, the pressures are determined only up to a common additive constant.

In Section \ref{sec:formulation}, we will show that the search for traveling solutions of the system \eqref{Muskat_twophase} amounts  to solving a single equation for the interface. Specifically, we will reduce the problem to finding a function $\mathtt{f}(\xi)$, $\xi\in\mathbb{T}$, and a real number $\gamma\in\mathbb{R}$ that, for given $\varepsilon\geq0$, solve
\begin{equation}\label{intro:singulareq}
  |z_\gamma'+\varepsilon \mathtt{f}'|^3(2\operatorname{Re}\mathtt{f}+1)+|z_\gamma'+\varepsilon \mathtt{f}'|^2+\operatorname{Re}[\xi(z_\gamma''+\varepsilon \mathtt{f}'')(\overline{z_\gamma'}+\varepsilon\overline{\mathtt{f}'})]=0,
\end{equation}
where 
\begin{equation*}
z_\gamma(\xi)=\frac1\xi+\frac{\varepsilon}{2}-\varepsilon^2\gamma\,\xi.
\end{equation*}
Intuitively, here $\varepsilon$ plays the role of the surface tension coefficient, which will be arbitrarily small. When $\varepsilon=0$, the pair $\mathtt{f}=0$ and $\gamma=0$ is a trivial solution, corresponding to a circular traveling bubble, and we consider shapes given by a perturbation in the form $z_\gamma+\varepsilon\mathtt{f}$, where $z_\gamma$ is an ellipse of unknown eccentricity determined by $\gamma$.
We can already see at this point that the vanishing surface tension limit, $\varepsilon\to0$, is singular in the sense that the highest-order term, $\mathtt{f}''$, is not present at $\varepsilon=0$.

\subsection{Literature review}\label{sec:literature_review}

 The system \eqref{Muskat_twophase} was introduced by Muskat in 1934 \cite{Muskat1934} to model the encroachment of water into oil in a porous medium. Saffman and Taylor \cite{SaffmanTaylor1958} observed that it also describes the flow in a Hele--Shaw cell, that is, in the narrow gap between two parallel plates, which is used to simulate porous media in the laboratory. In this case, $u^j$ is the velocity averaged across the gap, and the permeability $\kappa_p$ is proportional to the square of its width. Since then, the problem has been widely studied from the mathematical point of view (see the survey \cite{Gancedo2017}).

Most of the literature concerns the case in which one fluid lies above the other, so that the interface $\partial D(t)$ is unbounded, being the graph of a function defined on the real line or on the torus. In this setting, when $\sigma = 0$, the problem is well-posed under the Rayleigh--Taylor condition, which for fluids of equal viscosity means that the heavier fluid lies below \cite{AbelsMatiocWalker26, Matioc2019, AlazardLazar2020, AlazardNguyen2021, AlazardNguyen23, Ambrose2004, ChenNguyenXu2022, CGS2016, CordobaCordobaGancedo2011,CordobaGancedo2007,   ConstantinGancedoShvydkoy17, NguyenPausader2020, GGNP2022, GJGSHP24, Zlatos26}, and ill-posed otherwise \cite{SiegelCaflischHowison2004, CordobaGancedo2007}. In the stable regime, global existence for initial data satisfying suitable size conditions has been proved in several functional settings \cite{CCGS2013, CCGRPS2016, Cameron2019, GGPS2019,CordobaLazar2021, AlazardNguyen2021, GancedoLazar2022}, while large solutions may turn over and develop singularities in finite time \cite{CCFGL2012, CCFG2013, CordobaGomezSerranoZlatos17, Zlatos24}. On the contrary, in the presence of surface tension, the problem is well-posed in both regimes, since the curvature controls the high frequencies, and the corresponding theory has been established, for instance, in \cite{ChenHuNguyen2026, EscherMatioc2011,  MatiocMatioc23, MatiocWalker2025, Nguyen2020}, together with
global results for large Lipschitz data \cite{Lazar2024} and for the one-phase problem \cite{DongKwon2026}, the stabilization of the Rayleigh--Taylor instability for a fluid layer \cite{GGS2020}, and the limit of vanishing surface tension in the stable regime \cite{Ambrose2014, FlynnNguyen2021}.

Moreover, for the stable setting of the one-phase Muskat problem, traveling waves given by graphs have been constructed with the addition of an external force, first for small amplitudes without surface tension \cite{NguyenTice24} and then for large amplitudes with or without surface tension \cite{BrownfieldNguyen24,Nguyen26, NguyenStevenson26}.
See also \cite{LeoniTice23} for traveling waves with similar forcing of the one-phase free-boundary Navier-Stokes equations, for which the recent paper
\cite{StevensonTice25}  eliminates the need of an external force, by instead considering an incline solid bottom. There, as in the present work, gravity supplies the needed energy to sustain the traveling solutions.

In contrast to the case of graph interfaces, 
 the Rayleigh--Taylor condition necessarily fails on a part of the interface of a bubble (where the heavier fluid lies above), so  surface tension becomes essential for a well-posed setting (see  \cite{CFM2022}, where weak solutions with a mixing zone near the unstable part of the interface are constructed). With gravity and surface tension, the result in \cite{GGPS2023} proved that bubbles which are initially close to a circle exist globally in time, become instantly analytic and converge exponentially fast to a circle translating with constant speed (see also \cite{GGPS2025} for initial data with critical regularity and \cite{GGHPS2026} for the three-dimensional case).

 As mentioned above, the limit of vanishing surface tension in \eqref{Muskat_twophase} is a singular perturbation: the problem with $\sigma = 0$ is of lower order because the highest-order derivative appearing in the problem disappears. Moreover, in the case of a closed interface, such as a bubble, the parabolic character of the equation with $\sigma>0$ is lost when $\sigma=0$, since the Rayleigh--Taylor condition cannot hold everywhere on the interface. 
 Numerically, it was suggested that for $\sigma$ small there is a discrete family of ellipses $z_\gamma$ such that there exists a nontrivial solution of \eqref{intro:singulareq}, while for $\sigma=0$ it is easy to check that any ellipse is a solution.  This selection phenomenon was first observed numerically for Saffman--Taylor fingers, where surface tension selects the width of the finger \cite{McLeanSaffman1981}, and then explained by formal asymptotics, both for fingers and bubbles \cite{CDHPP1986, HongLanger1986, Shraiman1986, Tanveer1986, Tanveer1987, CombescotDombre88, Tanveer1989a, Chapman1999, GLM2017, LGM2020}.  See also \cite{XieTanveer2003, Xie2008} for rigorous results on fingers and bubbles in a channel conditional to the existence of the selection parameter $\gamma$.

A related selection mechanism appears in many other models. A prototypical example is the fourth-order  equation
\[
  \varepsilon^2 u'''' + (1-\varepsilon^2)\,u'' - u + u^2 + 2\gamma u^3 = 0,
\]
satisfied by the traveling waves of the modified Korteweg--de Vries equation with fifth-order dispersion, where the small parameter $\varepsilon$ multiplies the highest derivative, as $\sigma$ does in \eqref{Muskat_twophase}. For $\varepsilon=0$, there exists an explicit solitary wave, that is, an orbit homoclinic to the origin. For $\varepsilon>0$ this orbit generically does not persist: the stable and unstable manifolds of the origin split by an exponentially small quantity. Only at certain values $\varepsilon_\star>0$ solitary waves persist, precisely when the exponentially small difference vanishes \cite{BaldomaGuardiaPelinovsky25, TovbisPelinovsky06}.

In our problem (see Subsection \ref{subsec:overview}), to obtain the leading order approximation to initiate a fixed point, we first rescale the Fourier coefficients of the perturbation and then take the limit $\sigma\to0$. For every value of the ellipse parameter $\gamma$, the resulting equation admits a formal solution in power series $f(\xi)=\sum_{n\geq0}f_n(\gamma)\xi^n$. We prove that this series is analytic at the origin if and only if
\begin{equation}\label{eq:M_aux}
    \mathcal{M}_\infty(\gamma)=\lim_{n\to\infty}\frac{2^nf_n(\gamma)}{(n+1)!(n-1)!}=0.
\end{equation}
For $\gamma>0$, we further identify $\mathcal{M}_\infty(\gamma)$ with a Stokes constant of an ordinary differential equation (Proposition \ref{prop:w+-}), that is, two solutions of this equation share the same asymptotic expansion and $\mathcal{M}_\infty(\gamma)$ measures the exponentially small difference between them.
This second representation of the compatibility condition allows us to prove that $\mathcal{M}_\infty$ has infinitely many simple zeros, corresponding to the branches of traveling bubbles.

A similar situation arises in  \cite{GomideGuardiaSearaZeng25}, where the authors study the existence of small breathers for nonlinear Klein-Gordon equations. There, a series representation for the Stokes constant that determines the existence of such breathers is conjectured. Using the previous identification between the Stokes constant and the coefficients of formal solutions (like \eqref{eq:M_aux}), but in reverse order than in our result, we prove such formula, proceeding as in Proposition as in \ref{prop:w+-} (see Appendix \ref{app:KG_Stokes}).

\subsection{Main result}

A distinguished class of solutions of \eqref{Muskat_twophase} is that of steadily translating bubbles, namely domains that preserve the same shape during the time evolution and move with constant speed. In this case, by adjusting  the parameters, the case of different viscosities can be reduced to the one of equal viscosities, and therefore we assume $\mu^{\mathrm{int}} = \mu^{\mathrm{ext}}$. 
Moreover, as we show in Section \ref{sec:formulation}, for such bubbles the Muskat problem \eqref{Muskat_twophase} is equivalent to the Hele--Shaw problem with an imposed far-field velocity or pressure gradient, which is the setting of most of the physical and numerical literature on this question.
The simplest example is the circular bubble for any value of the surface tension coefficient $\sigma\geq0$, which translates with speed $U_{\mathrm{circle}}$ independent of $\sigma$.  In this work, we ask whether there exist other, non-circular, steadily translating bubbles. 
Without surface tension, elliptical bubbles translating with some speed  $U \in \left(0, 2U_{\mathrm{circle}}\right)$ are known solutions. Such elliptical bubbles were first found by Taylor and Saffman \cite{TaylorSaffman1959} in an unbounded Hele--Shaw cell. On the contrary, for positive surface tension, the situation changes drastically. Indeed, in 1986, through a combination of asymptotic analysis and numerical computations,  \cite{Tanveer1986} predicted that, in a Hele--Shaw channel, steadily translating bubbles  exist around isolated values of the speed (see also \cite{CombescotDombre88}).
A few years later, by means of an asymptotic theory based on the analysis of exponentially small corrections, he derived formally the existence of countably many families of steadily translating bubbles in a channel, which converge to the circle as the surface tension vanishes \cite{Tanveer1989a}, and suggested that only the fastest of these families is linearly stable \cite{Tanveer1989b}. In the unbounded setting, analogous branches were subsequently obtained both numerically \cite{GLM2017} and formally via exponential asymptotics \cite{LGM2020}. However, to the best of our knowledge, the existence of non-circular steadily
translating bubbles with positive surface tension has never been established rigorously. The aim of the present work is to settle this long-standing open question, by the following theorem.

\begin{theo}\label{theo:intro}
  There exists a countably infinite family of branches of non-circular bubbles with analytic boundary, symmetric with respect to the vertical axis, which translate vertically with constant speed, each branch being defined for sufficiently small surface tension. As the surface tension vanishes, along each branch the bubbles converge to a circle.
\end{theo}
Theorem \ref{theo:intro} is a consequence of Theorem \ref{theo:fixed-point} and Theorem \ref{thm:positive-roots}.
The proof does not follow by a standard perturbation argument, such as a Newton scheme starting from the elliptical bubbles.
The reason is that, in any norm which does not depend on the surface tension $\sigma$,
the inverse of the linearized operator is expected to be exponentially large, of order $e^{c/\sqrt{\sigma}}$, as $\sigma \to 0$, and this cannot be compensated by the error of the approximate solution (i.e., the ellipse), which is only of order $\sigma^2$. Improving
the approximate solution does not solve the problem either, since any correction of
finite order leaves an error which is algebraically small in $\sigma$. A Nash--Moser scheme does not seem useful either: the difficulty does not come from a loss of derivatives, which is not the case for $\sigma>0$,  but from the size of the
norm of its inverse. Instead, we first need to rescale the problem, so that these
exponentially large terms become of order one, and then to perturb from a solution of
the resulting limit problem, which is no longer explicit. These difficulties are
explained in more detail below.

\begin{figure}[!ht]
\includegraphics[width=\textwidth]{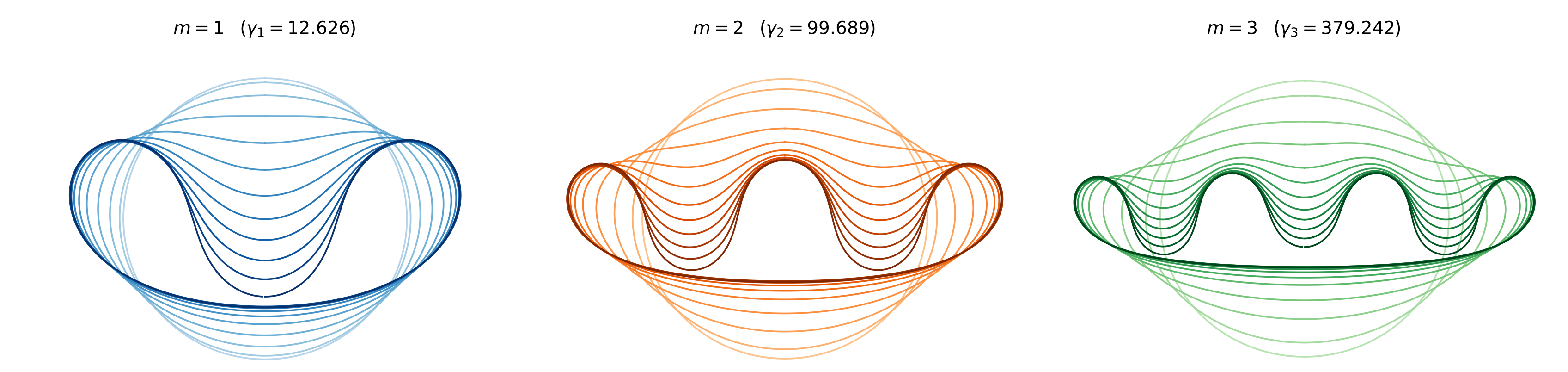}
	\caption{Numerical branches for $\gamma_1$, $\gamma_2$ and $\gamma_3$ as $\varepsilon$ increases. The value $m$ refers to the $m$-th nontrivial root of $\mathcal{M}_\infty$.}\label{fig:branches}
\end{figure}

The first difficulty comes from the structure of the equation depending on the surface tension. Indeed, the surface tension multiplies the curvature, which contains the second derivative of the interface, the highest-order derivative appearing in the problem. As a consequence, if we expand the unknown in powers of $\sigma$ and we try to determine the corrections, we find, as already observed in \cite{Tanveer1986}, that they can always be computed at every order. Nevertheless, each correction is obtained from the previous one by differentiating it twice, so that the corrections require more and more regularity and their size grows super-factorially (see Section \ref{sec:recurrence}). Therefore,  the resulting series diverges for every $\sigma > 0$, however small, and it does not correspond to an actual solution, but just to a formal one.  

\begin{figure}[!ht]
\includegraphics[width=0.7\textwidth]{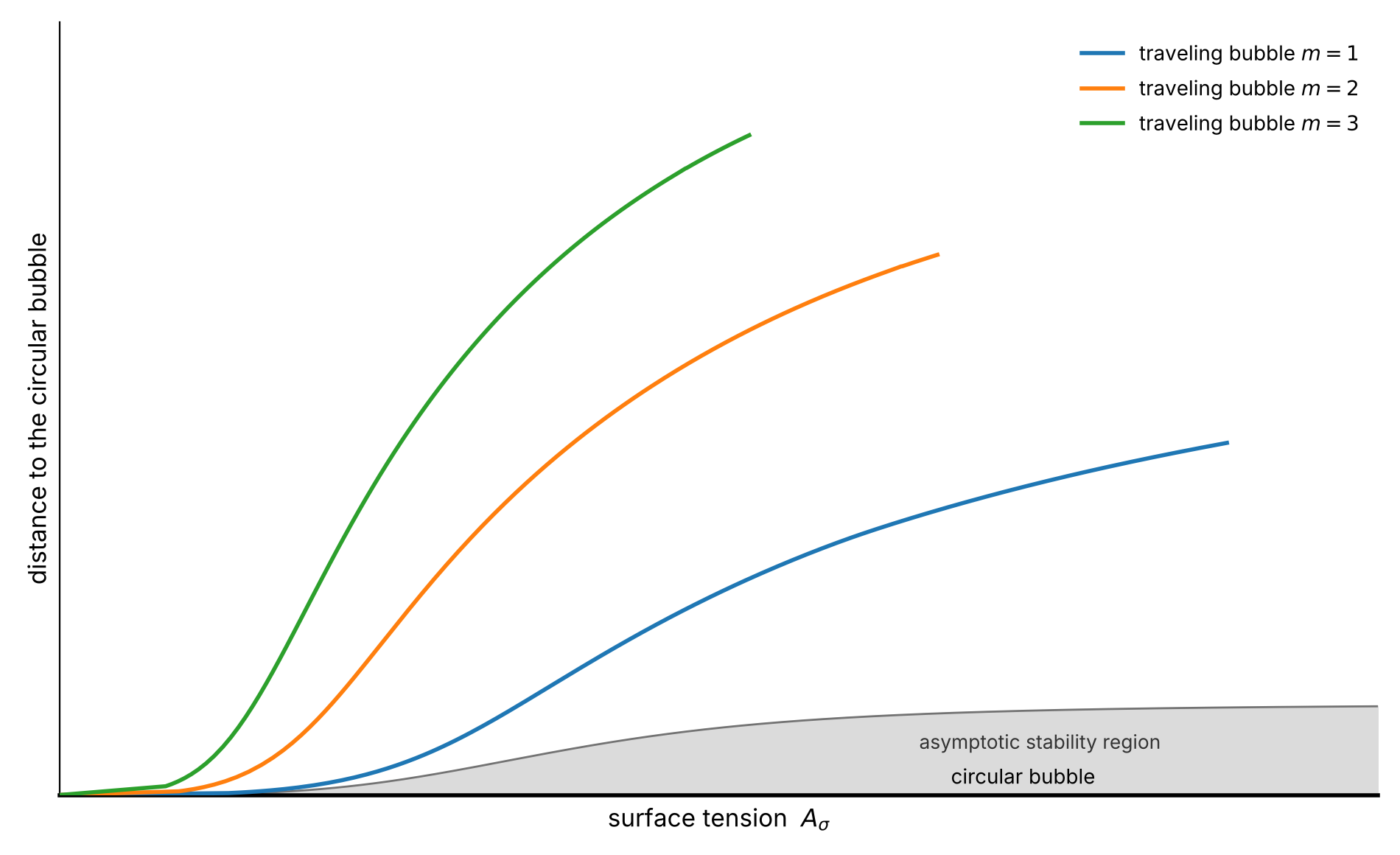}
	\caption{The gray region corresponds to the asymptotic stability region of the circular bubble. Instead, the colored branches skip the stability region and represent the nontrivial translating bubbles described in Figure \ref{fig:branches}}\label{fig:stability}
\end{figure}

The second difficulty is that there is no natural starting point for a perturbative argument. The Saffman--Taylor ellipses \cite{TaylorSaffman1959} do not solve the problem for $\sigma > 0$ (see Lemma \ref{lem:explicit_solutions}), and perturbing them produces an error which, after the natural rescaling of the problem, is of order one (see
Section \ref{sec:fixed-point}). On the other hand, the circle solves the problem for every $\sigma$ (see Lemma \ref{lem:explicit_solutions}), and its linearization is invertible so that a fixed-point argument starting from it can only give back the circle itself. Then, neither classical bifurcation techniques, such as the Crandall--Rabinowitz theorem \cite{CrandallRabinowitz1971}, can be applied. Indeed, the asymptotic stability of the circle, proved in \cite{GGPS2023, GGPS2025}, see also \cite{ConstantinPugh1993,YeTanveer2011,YeTanveer2012}, imposes a  constraint on the bubbles: for any fixed positive surface tension $\sigma$, there exists $A(\sigma) > 0$ such that, if the initial perturbation $f_0$ of the circle satisfies
\begin{equation*}
    \|f_0\|_{\mathcal{F}^{1,1}} = |\widehat{f_0}(0)| + \sum_{k \in \mathbb{Z}} |k||\widehat{f_0}(k)| < A(\sigma),
\end{equation*}
then the solution converges to a translated circle. This implies that any branch of non-circular translating bubbles must satisfy $\left\|f_0\right\|_{\mathcal{F}^{1,1}} \geq A(\sigma)$ if we aim to find nontrivial translating bubbles. The branches constructed in this paper emanate from the circle at the singular value $\sigma = 0$, where the circle is a member of the whole family of Saffman--Taylor ellipses, which remain outside the region of stability (see Figure \ref{fig:stability}).

\subsection{Overview of the proof}\label{subsec:overview}

Let us now describe the strategy of the proof. In Section \ref{sec:formulation}, we show that, for traveling bubbles, the interior fluid moves rigidly with the bubble, so that the two-phase problem reduces to an exterior one-phase problem. Describing the exterior of the bubble by a conformal map $z$ from the unit disk, we then characterize the traveling bubbles as the solutions of a single nonlinear equation for $z$ on the unit circle, in which the speed $U$ appears as an additional unknown. 
Precisely, writing 
\begin{equation}
    z(\xi) = i\Big(\frac{1}{\xi} + \sum_{n \geq 0} z_n \xi^n\Big),
\end{equation}
the  problem reads
\begin{equation}\label{eq:intro_equation}
  A_\sigma\, \frac{1 + \operatorname{Re}\Big(\frac{\xi z''(\xi)}{z'(\xi)}\Big)}{|z'(\xi)|} + A_\rho \operatorname{Im} z(\xi) - 2U\cos\vartheta = 0, \qquad \xi = e^{i\vartheta} \in \mathbb{T},
\end{equation}
where the first term is the curvature of the interface, the parameter $A_\sigma$ is proportional to the surface tension $\sigma$, and $A_\rho$ is a parameter proportional to the density jump.
The key step of our approach is a rescaling of the unknowns, which removes the singular nature of the problem. To explain it, consider $z_n \in \R$ for bubbles symmetric with respect to the vertical axis, and linearize \eqref{eq:intro_equation} at the disk. We find that the coefficients must satisfy 
\begin{equation}\label{intro:lindisc}
A_\rho z_0 = A_\sigma, \qquad A_\rho\, (1 + z_1) = 2U, \qquad A_\rho\, z_k = A_\sigma (k^2 - 1) z_{k-1}, \quad k \geq 2.
\end{equation}
By the last relation, each coefficient is obtained from the previous one through a factor of order $\varepsilon k^2$, where the small parameter $\varepsilon = 2A_\sigma/A_\rho$ takes the place of the surface tension. Since $z_0=\varepsilon/2$, we choose  $z_1$ of order $\varepsilon^2$, and the $n$-th coefficient $z_n$ is expected to be of order $\varepsilon^{n+1}$. This suggests looking for solutions of the form 
\begin{equation*}
z(\xi) = i\left(\frac{1}{\xi} + \frac{\varepsilon}{2} - \varepsilon^2\gamma\xi + \sum_{n \geq 0} \varepsilon^{n+1} f_n \xi^n\right), \qquad U = \frac{A_\rho}{2}(1 - \varepsilon^2 \gamma),
\end{equation*}
where the unknowns are the ellipse parameter $\gamma \in \R$ and the Fourier coefficients $f = (f_n)_{n \geq 0}$. 
This rescaling  makes the gravity term $A_\rho \operatorname{Im} z(\xi)$ and the curvature term of the same size on each Fourier mode.
We then rescale the equation similarly: we first divide it by $A_\sigma$, so that the curvature appears with coefficient one, then we divide the $n$-th Fourier mode  by $\varepsilon^n$.  
 As a result, the problem becomes $\mathscr{F}(\varepsilon, \gamma, f) = 0$, which can be written as
\[\mathscr{F}(\varepsilon, \gamma, f) = {\mathscr{F}}(0, \gamma, 0) + \mathcal{N}(\gamma, f) + \varepsilon^2 \mathcal{R}(\varepsilon, \gamma, f).\]
Here, the first two terms are explicit and independent of $\varepsilon$, whereas the remainder $\mathcal{R}$ is bounded in suitable spaces (see Section~\ref{sec:spaces}). The crucial point is that, in the original variables, setting the surface tension equal to zero removes the curvature, and the problem degenerates into a lower order one, which admits the whole family of Saffman-Taylor ellipses as solutions. In contrast, in the rescaled framework, sending $\varepsilon \to 0$ leads to the nonlinear zero-order equation 
\begin{equation} \label{eq:limit_intro}
    {\mathscr{F}}(0, \gamma, 0) + \mathcal{N}(\gamma, f) = 0,
\end{equation}
which still contains the curvature term, and from which the full problem differs only by the term $\varepsilon^2 \mathcal{R}$. This means that the rescaling turns the singular perturbation into a regular one, and transfers the  difficulty  to \eqref{eq:limit_intro}, which no longer depends on the surface tension.

We then solve $\mathscr{F}(\varepsilon, \gamma, f) = 0$ by a fixed-point argument. Since the first two terms of $\mathscr{F}$ do not depend on $\varepsilon$, they cannot be made small by taking $\varepsilon$ small, and therefore the base point of the fixed-point argument must annihilate them, namely it must be a solution of \eqref{eq:limit_intro}. In this rescaled formulation, it becomes clear why the ellipses are not a suitable base point.  
Therefore, we have to construct a solution $\left(\gamma_\star, f_\star\right)$ of \eqref{eq:limit_intro} with $\gamma_\star \neq 0$. This constitutes one of the main  difficulties of the paper. Indeed, \eqref{eq:limit_intro} is nonlinear and has to be solved in a non-perturbative regime. Our starting point is the observation that \eqref{eq:limit_intro} is a nonlinear lower triangular system, which determines $f_n$ in terms of $f_0, \dots, f_{n-1}$, so that, for every $\gamma \in \R$, it admits a unique formal solution $f(\gamma) = (f_n(\gamma))_{n \geq 0}$ with $f_0(\gamma) = 0$ (see Proposition \ref{prop:N1}). Nevertheless, its coefficients grow in general like $(n!)^2$. Precisely, setting
\[\mathcal{M}_n(\gamma) = \frac{2^n f_n(\gamma)}{(n+1)!(n-1)!},\]
we prove in Section \ref{sec:recurrence} that $\mathcal{M}_n(\gamma)$ converges to a limit $\mathcal{M}_\infty(\gamma)$ as $n \to \infty$, and the formal solution has at most exponential growth if and only if the compatibility condition 
\[\mathcal{M}_\infty(\gamma) = 0,\]
holds (see Proposition \ref{pro:factorial-decay}). Such solution is the appropriate approximate solution to start the fixed-point argument, and is denoted by $(\gamma_\star, f_\star)$. We have to prove that the vanishing of the limit forces $\mathcal{M}_n(\gamma_\star)$ to decay super-factorially, that is
\begin{equation*}
    |\mathcal{M}_n(\gamma_\star)| \leq C \frac{A^n}{(n+1)!(n-1)!}, \qquad n \geq 1,
\end{equation*}
for some constants $C, A  > 0$ (see Proposition \ref{pro:factorial-decay}), which in turn gives an exponential bound on $f_{\star, n}(\gamma_\star)$. This is achieved by writing, thanks to the compatibility condition, each $\mathcal{M}_n(\gamma_\star)$ as the tail of a convergent series involving $\gamma_\star$ and the sequence $\left(\mathcal{M}_k(\gamma_\star)\right)_{k \geq 1}$ itself. 
Furthermore, the linearization of \eqref{eq:limit_intro} with respect to $(\gamma, f)$ at $\left(\gamma_\star, f_\star\right)$ is invertible if and only if $\gamma_\star$ is a simple zero of $\mathcal{M}_\infty$ (Proposition \ref{prop:invertibility_lin_op}). 

Accordingly, the proof of the main theorem is divided into two parts. In the first one (Section \ref{sec:fixed-point}), we assume that $\gamma_\star$ is a simple zero of $\mathcal{M}_\infty$, and we search for solution of the full equation of the form $(\gamma_\star + \widetilde{\gamma}, f_\star + \widetilde{f})$, where $f_\star$ is the solution of \eqref{eq:limit_intro} corresponding to the nontrivial root $\gamma_\star$. Denoting by $\mathscr{L}$ the linearization of the left-hand side of \eqref{eq:limit_intro} at $\left(\gamma_\star, f_\star\right)$, which is invertible (see Proposition \ref{prop:invertibility_lin_op}), we have
\[\mathscr{F}(\varepsilon, \gamma_\star + \widetilde{\gamma}, f_\star + \widetilde{f}) = \mathscr{L}[\widetilde{\gamma}, \widetilde{f}] + \mathscr{Q}(\widetilde{\gamma}, \widetilde{f}) + \varepsilon^2 \mathcal{R}(\varepsilon, \gamma_\star + \widetilde{\gamma}, f_\star + \widetilde{f}),\]
where $\mathscr{Q}$ collects the terms that are at least quadratic in $(\widetilde{\gamma}, \widetilde{f})$. Hence the equation 
$$\mathscr{F}(\varepsilon, \gamma_\star + \widetilde{\gamma}, f_\star + \widetilde{f}) = 0,$$ is equivalent to the fixed-point problem 
\begin{align*}
    (\widetilde{\gamma}, \widetilde{f}) & = \mathscr{T}_\varepsilon(\widetilde{\gamma}, \widetilde{f}) = -\mathscr{L}^{-1}[\mathscr{Q}(\widetilde{\gamma}, \widetilde{f}) + \varepsilon^2 \mathcal{R}(\varepsilon, \gamma_\star + \widetilde{\gamma}, f_\star + \widetilde{f})].
\end{align*}
Since by construction $\left(\gamma_\star, f_\star\right)$ solves \eqref{eq:limit_intro}, the right-hand side is small, being either quadratic in the perturbation or of order $\varepsilon^2$. Combining a quadratic bound on $\mathscr{Q}$ with a Lipschitz bound on $\mathcal{R}$ (see Lemma \ref{lem:quadratic} and Lemma \ref{lem:R_lip}), we show that $\mathscr{T}_\varepsilon$ is a contraction on a small ball, which gives the conditional result in Theorem \ref{theo:fixed-point}.

\begin{figure}[!ht]
\includegraphics[width=0.7\textwidth]{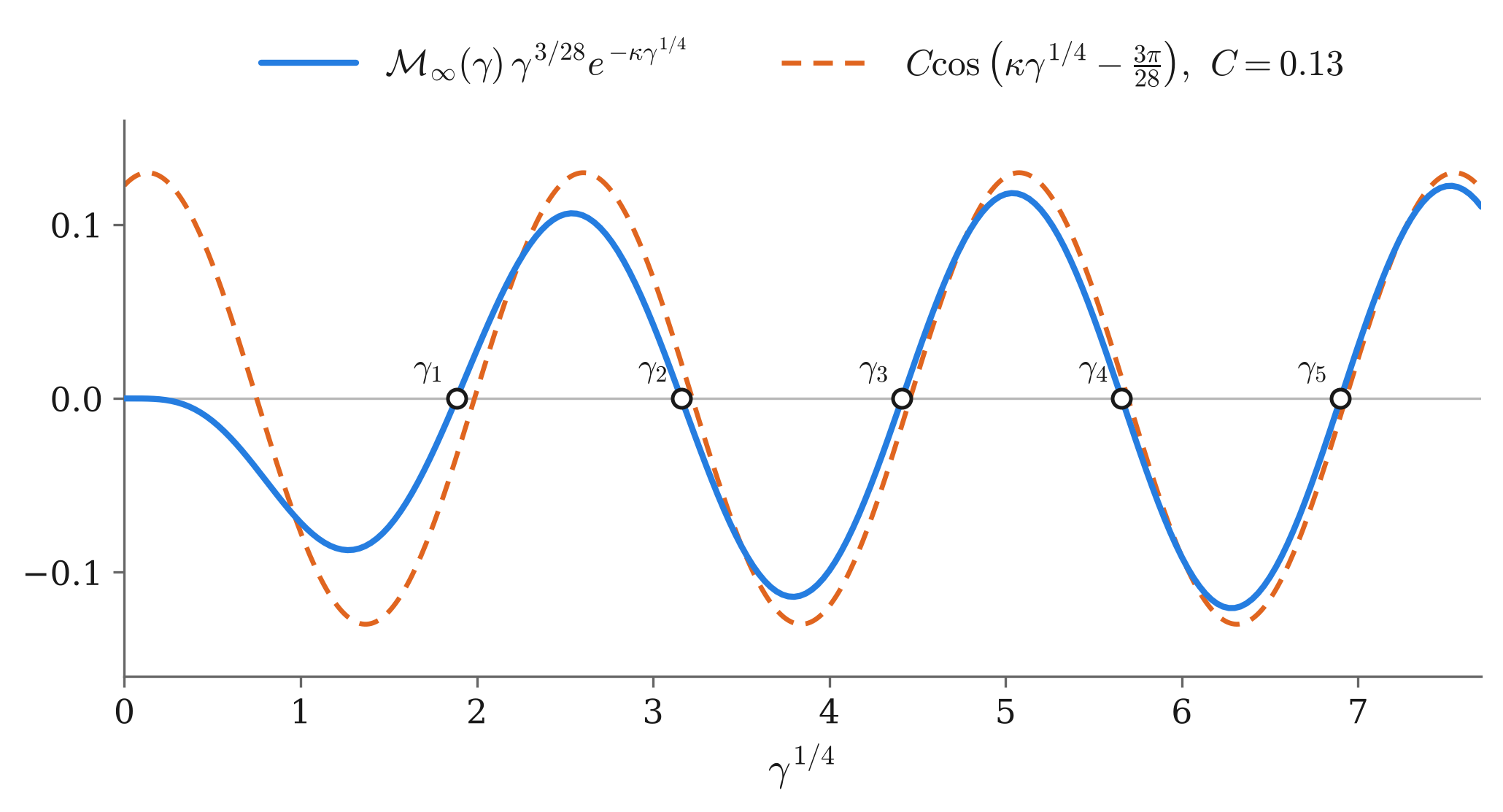}
	\caption{The function $\mathcal{M}_\infty$, normalized by its exponential growth,
as a function of $\gamma^{1/4}$ (solid), computed from the recurrence
\eqref{eq:equation_phi_n}, and the leading term of \eqref{intro:Minfty} (dashed),
with $\kappa=\frac32 B\big(\frac34,\frac34\big)$ and the numerical value $C\approx 0.13$.
The circles are the first five nontrivial zeros, $\gamma_1\approx 12.63$,
$\gamma_2\approx 99.69$, $\gamma_3\approx 379.24$, $\gamma_4\approx 1025.40$,
$\gamma_5\approx 2268.29$.}\label{fig:zeros}
\end{figure}

Finally, in Section \ref{sec:gamma_star}, we analyze the zeros of $\mathcal{M}_\infty$. Although its expression has not a closed formula (it is defined as the limit of a nonlinear recurrence) we can observe numerically the existence of infinitely many zeros, see Figure \ref{fig:zeros}. 
In fact, proving the existence of the first root is not too hard from our previous study of the associated recurrence. Moreover, computer-assisted interval arithmetic could provide the existence of finitely many roots.
However, proving  rigorously the existence of infinitely many simple roots becomes far from trivial. We carry out an asymptotic analysis for $\gamma$ large and prove the existence of infinitely many simple zeros for $\gamma$ large enough. 
Our analysis relies on the observation that the existence of $(\gamma_\star, f_\star)$ is related to the existence of analytic (at $\xi=0$) solutions to the nonlinear ordinary differential equation
\begin{equation}\label{w_ode_intro}
 \xi^3v''+2\xi^2v'=1-v^{-2}+\gamma\xi^2,
\end{equation}
(see Proposition~\ref{prop:w+-}). Note that $\xi=0$ is an irregular singular point, and thus Cauchy's theorem for analytic solutions of differential equations or Frobenius' theorem for regular singular points cannot be applied here. Indeed, there is formally a solution of the form $v(\xi) =\sum_{n \geq 0} v_n \xi^{n}$, and its coefficients $v_n$ are determined by the recurrence associated to \eqref{eq:limit_intro}. Since they grow factorially, this power series is divergent for general $\gamma$. This is to be expected, as even the linear equation contains, for general values of $\gamma$, solutions of the type $e^{\pm c/\sqrt{\xi}}$ (the previously mentioned exponentially small terms), which are not analytic at $\xi=0$.
However, this series can be resummed by means of Borel summation, following a theorem by Costin \cite{Costin1998}: its Borel transform is analytic near the origin, and an actual solution (which in general is not analytic at $\xi=0$) is obtained as the Laplace transform of this Borel transform along a half-line starting from the origin. 

In our case, for a generic value of
$\gamma$, the Borel transform has singularities on the positive real axis, which prevent the integration along $[0, \infty)$. Therefore, the integration has to be performed along two half-lines lying slightly above and slightly below the real axis, giving rise to two actual solutions of the differential equation \eqref{w_ode_intro}, which share the same asymptotic expansion and hence differ by an exponentially small term. We show that $\mathcal{M}_\infty(\gamma)$ admits a second representation as the Stokes constant of the equation, namely the coefficient of this exponentially small difference (see Proposition \ref{prop:w+-}). In particular, the compatibility condition $\mathcal{M}_\infty(\gamma) = 0$ means that the singularities of the Borel transform disappear and the two resummations coincide, that is, that the formal power series converges to a single analytic solution. Unlike its definition as the limit of a recurrence, this representation can be analyzed for large values of $\gamma$, and, building on WKB methods, a careful and rigorous asymptotic analysis yields
\begin{equation}\label{intro:Minfty}\mathcal{M}_\infty(\gamma) = C \gamma^{-\frac{3}{28}} e^{\kappa \gamma^{\frac14}} \left[\cos\left(\kappa \gamma^{\frac14} - \frac{3\pi}{28}\right) + r(\gamma)\right], \qquad r(\gamma) = O\left(\frac{1}{\log \gamma}\right),
\end{equation}
for some constants $C, \kappa > 0$. We refer to Figure \ref{fig:zeros} for the numerical plot of $\mathcal{M}_\infty$ together with the formula \eqref{intro:Minfty}. Consequently, $\mathcal{M}_\infty$ oscillates, and there exists an integer $m_0$ such that, for every $m \geq m_0$, it has a simple zero $\gamma_m$ satisfying
\[\gamma_m^{\frac14} = \frac{\pi}{\kappa}\left(m + \frac{17}{28}\right) + O\left((\log m)^{-1}\right), \qquad m \to \infty,\]
see Theorem \ref{thm:positive-roots}. Each of these zeros produces a distinct branch of non-circular traveling bubbles, which concludes the proof of the main theorem.

We emphasize that the strategy of the proof is not specific to the Muskat problem, and we expect it to apply to other singular perturbation problems. It consists of three steps. First, a suitable rescaling in Fourier variables turns the singular perturbation into a regular one, at the price of a zero-order equation that must be solved in a non-perturbative regime. Second, the solvability of this zero-order equation is reduced to a scalar compatibility condition: the vanishing of the limit of a lower triangular recurrence. Third, this limit is identified with the Stokes constant of an ordinary differential equation, which we analyze asymptotically. 

\subsection{Outline}
The rest of the paper is organized as follows.
In Section \ref{sec:formulation}, we show that, for steadily translating bubbles, the
two-phase problem \eqref{Muskat_twophase} reduces to an exterior one-phase problem
(Section \ref{sec:steady}). We then obtain the contour formulation, the rescaled equations, and introduce the appropriate function spaces.
In Section \ref{sec:expansion}, we decompose the equations into
$\mathscr{F}(\varepsilon,\gamma,f)=\mathscr{F}(0,\gamma,0)+\mathcal{N}(\gamma,f)+\varepsilon^2\mathcal{R}(\varepsilon,\gamma,f)$, and 
 we show that the zero-order equation is a lower
triangular system, which admits a unique formal solution for every $\gamma\in\mathbb{R}$.
Section \ref{sec:recurrence} is devoted to the approximate solution $(\gamma_\star,f_\star)$.
We prove that the formal solution to the zero-order equation has at most exponentially growing coefficients if and only if the compatibility condition $\mathcal{M}_\infty(\gamma_\star)=0$ holds
(Proposition \ref{pro:factorial-decay}), and that its linearization  is invertible if and only if
$\mathcal{M}_\infty'(\gamma_\star)\neq 0$ (Proposition \ref{prop:invertibility_lin_op}).
In Section \ref{sec:fixed-point}, assuming that $\gamma_\star$ is a simple zero of $\mathcal{M}_\infty$,
we solve $\mathscr{F}(\varepsilon,\gamma,f)=0$ by a contraction argument around
$(\gamma_\star,f_\star)$ (Theorem \ref{theo:fixed-point}).
In Section \ref{sec:gamma_star}, we prove that $\mathcal{M}_\infty$ has infinitely many simple zeros.
Appendix \ref{app:technical} collects the technical lemmas used in Section \ref{sec:recurrence}.

\subsection{AI Statement}

The authors used large language models (LLMs), namely ChatGPT-5.6, and 6-6.2 Astra, and Claude-Fable 5.1-5.2, to improve the language, clarity and presentation of the manuscript, including the preparation of the figures.

The mathematical ideas and proof structure of Theorem \ref{theo:fixed-point}, as well as of the intermediate lemmas and propositions (i.e., Sections \ref{sec:formulation}-\ref{sec:fixed-point}) predate the use of AI on this project. 

ChatGPT-5.6 was used to assist in generating a first version of the proof of Theorem \ref{thm:positive-roots} (i.e., the existence of infinitely many roots, Section \ref{sec:gamma_star}). After a substantial reorganization and simplification of the proof by the authors, ChatGPT-6 Astra was used for a subsequent version of the section.

 All AI-assisted content was verified by the authors, who take full responsibility for the mathematical results, arguments, and final content of this paper.

\section{Formulation of the problem} \label{sec:formulation}

In this section, we first recall the contour formulation of the problem using a conformal transformation. Then, we introduce the rescaling and the ansatz around which we will construct the translating solutions.

\subsection{Steadily translating bubbles} \label{sec:steady}
 
We look for bubbles that move through the porous medium with constant velocity $u_0 \in \R^2$ without changing their shape, that is,
\[D^{\mathrm{int}}\left(t\right) = D + u_0 t,\]
for a fixed bounded and simply connected domain $D \subset \R^2$. Then, it is convenient to work on the translating frame of reference using the coordinate $y = x - u_0 t$, in which the domain is now stationary. With an abuse of notation, we write
\[p^j\left(t, x\right) = p^j\left(x-u_0t\right), \qquad u^j\left(t, x\right) = u^j\left(x-u_0t\right), \qquad K\left(t, x\right) = K\left(x-u_0t\right),\]
so that $p^j$, $u^j$ and $K$ are now functions of $y$, and, here and in what follows, we use for the fixed domains the notation of the corresponding traveling ones, $D^{\mathrm{int}} = D$ and $D^{\mathrm{ext}} = \R^2 \setminus \overline{D}$. Note that the only unknowns are then the domain $D$, the velocity $u_0$ and the time-independent pressures $p^j\left(y\right)$, the velocities $u^j\left(y\right)$ being recovered using $p^j$ through Darcy's law:
\[u^j\left(y\right) = - \frac{1}{\mu^j}\left(\nabla p^j\left(y\right) + \rho^j e_2\right), \qquad y \in D^j.\]
In addition, since the fluids are immiscible  and the interface moves with velocity $u_0$, we must have
\[u_0 \cdot n\left(y\right) = u^{\mathrm{int}}\left(y\right) \cdot n\left(y\right) = u^{\mathrm{ext}}\left(y\right) \cdot n\left(y\right), \qquad y \in \partial D.\]
We will now see that this framework imposes rigid dynamics: the fluid inside the bubble is forced to move with velocity $u_0$. Indeed, taking the divergence in Darcy's equation, thanks to the incompressibility of $u^{\mathrm{int}}$, we have
\[\Delta p^{\mathrm{int}}\left(y\right) = 0, \qquad y \in D.\]
Moreover, from Darcy's law and the condition above, the normal derivative of the interior pressure is
\begin{equation*}
    n\left(y\right)\cdot\nabla  p^{\mathrm{int}}\left(y\right)=-\mu^{\mathrm{int}}n\left(y\right)\cdot u^{\mathrm{int}}\left(y\right)-\rho^{\mathrm{int}}e_2\cdot n\left(y\right)=-\Big(\mu^{\mathrm{int}}u_0+\rho^{\mathrm{int}}e_2\Big)\cdot n\left(y\right), \quad y \in \partial D.
\end{equation*}
Defining the interior velocity potential
\begin{equation*}
    \Phi^\mathrm{int}\left(y\right)=-\frac{1}{\mu^\mathrm{int}}\big(p^\mathrm{int}\left(y\right)+\rho^\mathrm{int}y_2\big)-u_0\cdot y, \qquad y \in D,
\end{equation*}
so that $u^\mathrm{int}\left(y\right)=u_0+\nabla\Phi^\mathrm{int}\left(y\right)$, we observe that
\begin{equation*}
\begin{aligned}
    \Delta \Phi^\mathrm{int}\left(y\right)&=0,&&y\in D,\\
    n\left(y\right)\cdot\nabla \Phi^\mathrm{int}\left(y\right)&=0,&&y\in \partial D.
\end{aligned}
\end{equation*}
Thus, by uniqueness up to constants of the interior Neumann problem, the interior velocity is actually the translating velocity,
\[u^{\mathrm{int}}\left(y\right) = u_0, \qquad y \in D,\]
and Darcy's law gives the interior pressure up to a constant, which we can take equal to zero since the pressures are determined by \eqref{Muskat_twophase} only up to a common additive constant. Hence
\begin{equation} \label{eq:interior_pressure}
    p^\mathrm{int}\left(y\right)=-\Big(\mu^\mathrm{int}u_0+\rho^\mathrm{int}e_2\Big)\cdot y, \qquad y \in D.
\end{equation}
Therefore, the interior flow is determined and the problem of finding a steadily translating bubble reduces to an exterior Muskat problem. We introduce the exterior velocity potential in the moving frame
\begin{equation*}
    \Phi^\mathrm{ext}\left(y\right)=-\frac{1}{\mu^\mathrm{ext}}\big(p^\mathrm{ext}\left(y\right)+\rho^\mathrm{ext}y_2\big)-u_0\cdot y, \qquad y \in D^{\mathrm{ext}},
\end{equation*}
whose gradient, in view of Darcy's law, is
\[\nabla\Phi^{\mathrm{ext}}\left(y\right) = u^{\mathrm{ext}}\left(y\right) - u_0, \qquad y \in D^{\mathrm{ext}}.\]
The incompressibility of $u^{\mathrm{ext}}$ immediately yields
\[\Delta \Phi^{\mathrm{ext}}\left(y\right) = 0, \qquad y \in D^{\mathrm{ext}}.\]
Moreover, by the kinematic condition,
\[n\left(y\right) \cdot \nabla \Phi^{\mathrm{ext}}\left(y\right) = n\left(y\right) \cdot \left(u^{\mathrm{ext}}\left(y\right) - u_0 \right) = 0, \qquad y \in \partial D,\]
and, since $u^{\mathrm{ext}}\left(y\right) \to 0$ as $\left|y\right| \to \infty$, it follows that $\nabla \Phi^{\mathrm{ext}}\left(y\right) \to -u_0$ as $\left|y\right| \to \infty$. It remains to write $\Phi^{\mathrm{ext}}$ on $\partial D$. By the Laplace--Young law, $p^{\mathrm{ext}} = p^{\mathrm{int}} - \sigma K$ there, and $p^{\mathrm{int}}$ is given by \eqref{eq:interior_pressure}. Hence, setting
\begin{equation*}
    A_\mu = \frac{\mu^{\mathrm{int}}}{\mu^{\mathrm{ext}}}, \qquad A_\rho=\frac{\rho^\mathrm{ext}-\rho^\mathrm{int}}{\mu^\mathrm{ext}},\qquad A_\sigma=\frac{\sigma}{\mu^\mathrm{ext}},
\end{equation*}
we obtain
\[\Phi^{\mathrm{ext}}\left(y\right) = A_\sigma K\left(y\right) - \left(\left(1-A_\mu\right) u_0 + A_\rho e_2\right) \cdot y, \qquad y \in \partial D.\]
In other words, we have just shown that  $\left(D, \Phi^{\mathrm{ext}}, u_0\right)$ solves
\begin{equation}\label{Muskat_steady_translation}
    \begin{aligned}
        \Delta \Phi^\mathrm{ext}\left(y\right)&=0,&&y\in D^\mathrm{ext},\\
        n\left(y\right)\cdot \nabla \Phi^\mathrm{ext}\left(y\right)&=0,&&y\in\partial D, \\
        \Phi^\mathrm{ext}\left(y\right)&=A_\sigma K\left(y\right)-\left(\left(1-A_\mu\right)u_0+A_\rho e_2\right)\cdot y,&&y\in\partial D,\\
        \nabla \Phi^\mathrm{ext}\left(y\right)&\to -u_0,&&\left|y\right|\to\infty.
    \end{aligned}
\end{equation}
Conversely, if $\left(D, \Phi^{\mathrm{ext}}, u_0\right)$ is a solution of \eqref{Muskat_steady_translation}, then $p^{\mathrm{int}}$ is given by \eqref{eq:interior_pressure}, $p^{\mathrm{ext}}$ is recovered from $\Phi^{\mathrm{ext}}$ and the velocities from Darcy's law. In conclusion, in the case of steadily translating bubbles, the two-phase problem \eqref{Muskat_twophase} and the exterior one-phase problem \eqref{Muskat_steady_translation} are equivalent.

\begin{rem}[Equivalence with one-phase problem]
    We notice that this equivalence between the two-phase and the exterior one-phase Muskat problem holds for the steadily translating scenario. If the shape of the bubble were allowed to change during the translation movement, the interior potential would not solve a Neumann problem with zero boundary data, and the dynamics of the two-phase and one-phase Muskat problems generally differ (see e.g. \cite{CastroCordobaFeffermanGancedo16, CCFGL2012, DongGancedoNguyen23, GancedoStrain14}).
\end{rem}

\begin{rem}[Rigidity of interior problem]
    The interior one-phase problem, that is, a fluid bubble surrounded by vacuum, becomes trivial for steadily translating interfaces. In fact, if the exterior pressure is a constant $p^\mathrm{ext}$, the Laplace--Young equation reduces to
    \begin{equation*}
        p^\mathrm{int}\left(y\right)=p^\mathrm{ext}+\sigma K\left(y\right).
    \end{equation*}
    Inserting the interior pressure \eqref{eq:interior_pressure} into this equation, we find
    \begin{equation*}
        \sigma K\left(y\right)=C-\left(\mu^\mathrm{int}u_0+\rho^\mathrm{int}e_2\right)\cdot y,
    \end{equation*}
    for some constant $C \in \R$. Integrating the equality, we have
    \begin{equation*}
    \begin{aligned}
        \sigma \int_{\partial D}K\left(y\right)n\left(y\right)\,\mathrm{d}s\left(y\right)=0&=-\int_{\partial D}\left(\mu^\mathrm{int}u_0+\rho^\mathrm{int}e_2\right)\cdot y \,n\left(y\right)\,\mathrm{d}s\left(y\right)\\
        &=-\left|D\right|\left(\mu^\mathrm{int}u_0+\rho^\mathrm{int}e_2\right).
    \end{aligned}
    \end{equation*}
   Therefore,
    \begin{equation*}
        K\left(y\right)=\frac{C}{\sigma},\qquad u_0=-\frac{\rho^\mathrm{int}}{\mu^\mathrm{int}}e_2,
    \end{equation*}
   implying that the bubble is circular.
\end{rem}

\begin{rem}[Relation with Hele--Shaw problem] \label{rem:HS}
When the two fluids have different viscosities, $\mu^\mathrm{int}\neq \mu^\mathrm{ext}$, the effect of gravity in the two-phase Muskat problem \eqref{Muskat_twophase} is equivalent to the effect produced by an imposed far-field velocity or pressure gradient. Indeed, define the far-field velocity
\begin{equation*}
    U_\infty=\frac{\rho^\mathrm{ext}-\rho^\mathrm{int}}{\mu^\mathrm{ext}-\mu^\mathrm{int}}e_2,
\end{equation*}
and perform the change of variables $x\to x-U_\infty t$. Denote the new unknowns
\begin{equation*}
\begin{aligned}
 D_{HS}\left(t\right)&=D^\mathrm{int}\left(t\right)+U_\infty t,\qquad u_{HS}^j\left(t,x\right)=u^j\left(t,x-U_\infty t\right)+U_\infty,\\
 p^j_{HS}\left(t,x\right)&=p^j\left(t,x-U_\infty t\right)+\left(\rho^je_2-\mu^jU_\infty\right)\cdot x.
\end{aligned}
\end{equation*}
Then, \eqref{Muskat_twophase} becomes
\begin{equation}\label{HeleShaw_twophase}
\begin{aligned}
\mu^j u_{HS}^j\left(t,x\right) &= -\nabla p_{HS}^j\left(t,x\right),
    && \quad x\in D_{HS}^j\left(t\right),\\
\nabla\cdot u_{HS}^j\left(t,x\right) &= 0,
    && \quad x\in D_{HS}^j\left(t\right),\\
p_{HS}^{\mathrm{int}}\left(t,x\right)-p_{HS}^{\mathrm{ext}}\left(t,x\right) &= \sigma K_{HS}\left(t,x\right),
    && \quad x\in\partial D_{HS}\left(t\right),\\
V_{n,\mathrm{HS}}=u_{HS}^{\mathrm{int}}\left(t,x\right)\cdot n_{HS}\left(t,x\right) &= u_{HS}^{\mathrm{ext}}\left(t,x\right)\cdot n_{HS}\left(t,x\right),
    && \quad x\in\partial D_{HS}\left(t\right),\\
u_{HS}^{\mathrm{ext}}\left(t,x\right) &\to U_\infty,
    &&\quad  \left|x\right|\to\infty.
\end{aligned}
\end{equation}
In the literature, problem \eqref{Muskat_twophase} is called the Muskat problem while the equations \eqref{HeleShaw_twophase} form the Hele--Shaw problem with imposed far-field velocity.
Although the terminology varies, the Hele--Shaw problem usually refers to a setting without gravity (i.e., a horizontal cell), although possibly with an imposed far-field velocity, and often to the one-phase case. In contrast, the Muskat problem refers to a two-phase interface under the action of gravity, unless the one-phase case is explicitly mentioned.
 
When the two viscosities are equal in \eqref{Muskat_twophase}, the effect of gravity is not equivalent to an imposed far-field velocity in the general time-dependent problem. Nevertheless, for our purposes, the case of steadily translating bubbles, we have seen that the four problems (one-phase and two-phase, Muskat with gravity and Hele--Shaw with imposed far-field velocity) are equivalent.
\end{rem}

\subsection{Derivation of the nonlinear equation} \label{sec:derivation}

In this subsection we finally derive the nonlinear equation we will use throughout this work. First, we reduce the exterior problem obtained in Section \ref{sec:steady} to an equation on a fixed domain by using conformal maps. Then, we write the unknown domain as a suitable perturbation of the ellipse.

We study bubbles that move vertically, that is, $u_0 = U e_2$ for some $U \in \R \setminus \left\{0\right\}$. Without loss of generality, we take $A_\mu = 1$ and $A_\rho >0$. In this way \eqref{Muskat_steady_translation} becomes: given $A_\sigma>0$ and $A_\rho\in\mathbb{R}$, find a bounded simply connected domain $D \subset \R^2$, a function $\Phi : \R^2 \setminus D \to \R$, and a constant $U \in \R \setminus \left\{0\right\}$ such that
\begin{equation}\label{Muskat_traveling}
    \begin{aligned}
        \Delta \Phi\left(y\right)&=0,&&y\in \mathbb{R}^2\setminus \overline{D},\\
        n\left(y\right)\cdot \nabla \Phi\left(y\right)&=0,&&y\in\partial D, \\
        \Phi\left(y\right)&=A_\sigma K\left(y\right)-A_\rho e_2\cdot y,&&y\in\partial D,\\
        \nabla \Phi\left(y\right)&\to -Ue_2,&&\left|y\right|\to\infty.
    \end{aligned}
\end{equation}
We  parametrize the exterior of $D$ by a conformal map to transform the problem into one posed on the unit disk $\D$. The Riemann mapping theorem provides a conformal bijection
\[z:\D\to\widehat{\C}\setminus\overline D,\qquad z\left(0\right)=\infty,\]
 unique up to a rotation of $\D$, with the following representation
\begin{equation} \label{eq:expansion_z}
    z\left(\xi\right)=\frac{z_{-1}}{\xi}+\sum_{n\ge0}z_n\xi^n,\qquad z_{-1}\neq0,\ z_n\in\C .
\end{equation}
Since \eqref{Muskat_traveling} involves the curvature of $\partial D$, it is natural to assume that $\partial D$ is of class $C^{2,\alpha}$ for some $\alpha\in\left(0,1\right)$. In this case, the Kellogg--Warschawski theorem allows us to extend $z$ to a $C^{2,\alpha}$ function on $\overline{\D}\setminus\left\{0\right\}$ that maps $\T$ bijectively onto $\partial D$, with $z'\left(\xi\right)\neq0$ for every $\xi\in\T$. 
Defining
\[W\left(\xi\right)=\Phi(z(\xi)),\qquad\xi\in\overline{\D}\setminus\left\{0\right\},
\]
one can check that the problem \eqref{Muskat_traveling} becomes the following one on the unit disk:
\begin{equation} \label{Problem_W}
\begin{aligned}
\Delta W\left(\xi\right)&=0,&&\xi\in\D\setminus\left\{0\right\},\\
\partial_rW\left(\xi\right)&=0,&&\xi\in\T,\\
W\left(\xi\right)&=-A_\sigma\,\frac{1+\operatorname{Re}\left(\frac{\xi z''\left(\xi\right)}{z'\left(\xi\right)}\right)}{\left|z'\left(\xi\right)\right|}-A_\rho\operatorname{Im}z\left(\xi\right),&&\xi\in\T,\\
W\left(\xi\right)&=-U\operatorname{Im}\frac{z_{-1}}{\xi}+O\left(1\right),&&\xi\to0 .
\end{aligned}
\end{equation}
The first, the second and the fourth line of \eqref{Problem_W} do not involve the parameter $A_\sigma$, and they determine $W$ up to an additive constant. This is the content of the following lemma.

\begin{lem} \label{lem:W0}
    Let $z$ be as in \eqref{eq:expansion_z} and let $U \in \R$. Set
    \[W_0(\xi) = - U \operatorname{Im}\Big(\frac{z_{-1}}{\xi} - \overline{z_{-1}} \xi\Big), \qquad \xi \in \overline{\D} \setminus \left\{0\right\}.\]
    Then $W_0$ is the unique solution, up to a constant, of  the first, the second and the fourth line of \eqref{Problem_W}. In particular,
    \begin{equation} \label{eq:W0_on_T}
        W_0\left(\xi\right) = -2U \operatorname{Im}(z_{-1} \overline{\xi}), \qquad \xi \in \T.
    \end{equation}
\end{lem}
\begin{proof}
    The function $W_0$ is the imaginary part of a function holomorphic in $\D \setminus \left\{0\right\}$, hence it is harmonic there. In polar coordinates $\xi = r e^{i \vartheta}$ we have
    \[
    W_0(\xi)=-U\operatorname{Im}\Big(\frac{z_{-1}e^{-i\vartheta}}{r}-\overline{z_{-1}}\,re^{i\vartheta}\Big)=-U\Big(\frac1r+r\Big)\operatorname{Im}\big(z_{-1}e^{-i\vartheta}\big),
    \]
    so that $\partial_rW_0\left(\xi\right)=-U\left(1 - \frac{1}{r^2}\right)\operatorname{Im}\big(z_{-1}e^{-i\vartheta}\big)$, which vanishes on $\T$. In addition, $W_0\left(\xi\right)=-U\operatorname{Im}(z_{-1}/\xi) + O(1)$ as $\xi \to 0$, because the second term in the definition of $W_0$ is bounded. Thus $W_0$ satisfies the first, the second and the fourth line of \eqref{Problem_W}.
 
    Let now $W$ satisfy the first, the second and the fourth line of \eqref{Problem_W}, and set $V = W - W_0$. Then $V$ is harmonic in $\D \setminus \left\{0\right\}$, and it is bounded near $0$, hence it is harmonic in the whole disk. Also it verifies $\partial_r V = 0$ on $\T$, and using the divergence theorem we can check that $\nabla V \equiv 0$ in $\D$, implying that $V$ is constant. 
\end{proof}

By the previous lemma and the translation invariance of the problem, we can fix $W=W_0$ without loss of generality, and the problem reduces to finding $U$ and $z$ satisfying the third equation in \eqref{Problem_W}, that is,
\begin{equation} \label{eq:relation_boundary}
    A_\sigma\,\frac{1+\operatorname{Re}\big(\frac{\xi z''(\xi)}{z'(\xi)}\big)}{|z'(\xi)|} + A_\rho \operatorname{Im} z\left(\xi\right) - 2 U \operatorname{Im} \left(z_{-1} \overline{\xi}\right) = 0,\qquad \xi \in \T.
\end{equation}
By dilation invariance, we can further fix $|z_{-1}|=1$ without loss of generality. The area  of $D$ is then  obtained in terms of the parametrization as
 \begin{equation} \label{eq:area}
            \left|D\right| = \pi \left(\left|z_{-1}\right|^2 - \sum_{n \geq 1} n \left|z_n\right|^2\right).
        \end{equation}

\subsection{The equation for the perturbation}

The following lemma states the previously known solutions to \eqref{eq:relation_boundary}: for $A_\sigma=0$, the so-called Saffman-Taylor ellipses \cite{TaylorSaffman1959}, with  speed determined by their semi-axes, and for any $A_\sigma\geq0$, the disk, with speed $U = A_\rho/2$. 
 
\begin{lem} \label{lem:explicit_solutions}
    The following statements hold.
    \begin{enumerate}[label=(\roman*)]
        \item (The ellipses) For $A_\sigma=0$, and every $z_1 \in \R$ with $\left|z_1\right| < 1$, the map $z(\xi) = i\big(\frac{1}{\xi} + z_1 \xi\big)$ solves \eqref{eq:relation_boundary} with
   $U = \frac{A_\rho}{2}(1 +  z_1).$
    
        \item (The circle) For every $A_\sigma > 0$, the map $z\left(\xi\right) = i\big(\frac{1}{\xi} +  \frac{A_\sigma}{A_\rho}\big)$ solves \eqref{eq:relation_boundary} with $U = \frac{A_\rho}{2}.$
    \end{enumerate}
\end{lem}
\begin{proof}
    Let $\xi = e^{i \vartheta} \in \T$.
    
    (i) We have
    \[z\left(\xi\right) = i e^{-i\vartheta} + i z_1 e^{i \vartheta} = \left(1 - z_1\right) \sin\vartheta + i \left(1 + z_1\right) \cos\vartheta,\]
    which parametrizes an ellipse centered at the origin, and $z$ is a conformal bijection from $\D$ onto its exterior because $\left|z_1\right| < 1$. Since     $\operatorname{Im} z(\xi) = (1 + z_1)\cos\vartheta$, equation \eqref{eq:relation_boundary} reduces to
    \[
    (A_\rho (1 + z_1) - 2U) \cos \vartheta = 0, 
    \]
    which is solved for $U = \frac{A_\rho}{2}\left(1 + z_1\right)$.

    (ii) We have $|z'(\xi)| = 1$, $\frac{\xi z''\left(\xi\right)}{z'\left(\xi\right)} = -2$ and $\operatorname{Im} z\left(\xi\right) = \cos \vartheta + \frac{A_\sigma}{A_\rho}$. Therefore, the left-hand side of \eqref{eq:relation_boundary} is
    \[
    -A_\sigma + A_\rho \Big(\cos\vartheta + \frac{A_\sigma}{A_\rho}\Big) - 2U \cos \vartheta = \left(A_\rho - 2U\right) \cos \vartheta, \qquad \vartheta \in [0, 2\pi),
    \]
    which vanishes for every $\vartheta$ if $U = \frac{A_\rho}{2}$.
\end{proof}

We seek nontrivial solutions of \eqref{eq:relation_boundary} as perturbations of the disk for small $A_\sigma$. 
We define the parameters $(\varepsilon,\gamma)$ such that
\begin{equation}\label{eq:epsilon_gamma} 
\varepsilon=\frac{2A_\sigma}{A_\rho}, \qquad U = \frac{A_\rho}{2}(1 - \varepsilon^2 \gamma).
\end{equation}
Here $\varepsilon$ will be a small parameter, while $\gamma$ is the unknown that replaces $U$ and identifies the  ellipse at the next order of the perturbation. The order $\varepsilon^2$ of the deviation of $U$ from $A_\rho/2$ is motivated in \eqref{intro:lindisc}. Accordingly, we write the unknown as 
\begin{equation} \label{eq:ansatz}
    z\left(\xi\right) = i \big(z_\gamma(\xi) + \varepsilon \mathtt{f}(\xi)\big),
\end{equation}
where
\[
z_\gamma(\xi)=\frac\varepsilon2 +\frac1\xi-\varepsilon^2\gamma\,\xi,\qquad \mathtt{f}\left(\xi\right)=\sum_{n\ge0}\mathtt{f}_n\xi^n,\quad\mathtt{f}_n\in\C.
\]
Let us rewrite \eqref{eq:relation_boundary} in terms of $\mathtt{f}$ and $\gamma$.  We first have that
\begin{equation*}
    \begin{aligned}
    A_\rho\operatorname{Im}z(\xi)-2U\cos\vartheta&=
    A_\rho\Big(\frac{\varepsilon}{2}+\cos\vartheta-\varepsilon^2\gamma\cos\vartheta+\varepsilon\operatorname{Re}(\mathtt{f}(\xi))\Big)-A_\rho\big(1-\varepsilon^2\gamma\big)\cos\vartheta\\
    &=A_\rho\, \varepsilon\Big(\frac{1}{2}+\operatorname{Re}(\mathtt{f}(\xi))\Big).
    \end{aligned}
\end{equation*}
Then, dividing \eqref{eq:relation_boundary} by $A_\sigma$ and recalling that $\varepsilon=2A_\sigma/A_\rho$, we get
\[
\frac{1+\operatorname{Re}\left(\frac{\xi z''\left(\xi\right)}{z'\left(\xi\right)}\right)}{|z'(\xi)|}+1+2\operatorname{Re}\mathtt{f}(\xi)=0.
\]
Multiplying now by $|z'|^3$, this becomes
\[
|z'(\xi)|^2 + \operatorname{Re}[\xi z''(\xi)\overline{z'(\xi)}] + | z'(\xi)|^3(2 \operatorname{Re} \mathtt{f}(\xi) + 1) = 0.
\]
Hence, we conclude that the problem is equivalent to $F\left(\varepsilon,\gamma,\mathtt{f}\right)=0$, where
\begin{equation} \label{eq:original}
  F\left(\varepsilon,\gamma,\mathtt{f}\right)=|z_\gamma'+\varepsilon \mathtt{f}'|^3(2\operatorname{Re}\mathtt{f}+1)+|z_\gamma'+\varepsilon \mathtt{f}'|^2+\operatorname{Re}[\xi(z_\gamma''+\varepsilon \mathtt{f}'')(\overline{z_\gamma'}+\varepsilon\overline{\mathtt{f}'})].
\end{equation}
Since the bubble travels in the direction of gravity, it is natural looking for bubbles that are symmetric with respect to the direction of motion. We thus exploit the invariance of the problem under the reflection $y_1\mapsto-y_1$, and we look for solutions that share it, that is,  $D=\{-\overline{y}:y\in D\}$. In terms of the parametrization $z$ that means that $\gamma\in\R$ and $\mathtt{f}_n\in\R$, for any $n\geq 0$.
Then, $z$, $z'$ and $z''$ have purely imaginary coefficients, so that
\[
z(\overline\xi)=-\overline{z(\xi)}, \qquad z'(\overline\xi)=-\overline{z'(\xi)}, \qquad z''(\overline\xi)=-\overline{z''(\xi)} .
\]
Hence, for $\xi = e^{i\vartheta} \in \T$, the functions $\vartheta \mapsto |z'(\xi)|$ and $\vartheta \mapsto \operatorname{Re}[\xi z''(\xi)\overline{z'(\xi)}]$ are even, and so is $\vartheta \mapsto \operatorname{Re}\mathtt{f}(\xi)$, its coefficients being real. By \eqref{eq:original}, $\vartheta \mapsto F(\varepsilon,\gamma,\mathtt{f})(\xi)$ is then even, and its Fourier expansion reduces to a cosine series,
\begin{equation} \label{eq:cosine_expansion_F}
F(\varepsilon,\gamma,\mathtt{f})(\xi)=\sum_{n\geq 0}{F}_n(\varepsilon,\gamma,\mathtt{f})\cos(n\vartheta).
\end{equation} 
Since we expect the coefficient $\mathtt{f}_n$ to be of order $\varepsilon^n$, as motivated in \eqref{intro:lindisc}, we make the ansatz
\begin{equation} \label{eq:rescaling_f}
    \mathtt{f}_n = \varepsilon^n f_n, \qquad f_n \in \R, \qquad n \geq 0.
\end{equation}
Correspondingly, we rescale the Fourier coefficients of $F$ and we define the function $\mathscr{F}(\varepsilon,\gamma,f)$ whose cosine Fourier coefficients are given by
\begin{equation} \label{eq:def_scrF}
    {\mathscr{F}}_n\left(\varepsilon,\gamma,f\right)=\varepsilon^{-n}{F}_n\left(\varepsilon,\gamma,\mathtt{f}\right), \qquad n \geq 0.
\end{equation}

\subsection{Function spaces} \label{sec:spaces}

For $\rho \geq 1$, we define the weighted Wiener algebra 
\begin{equation} \label{eq:def_W}
    \mathcal{W}_\rho = \{ u: \T \to \C: \ u(\xi) = \sum_{n \in \mathbb{Z}} u_n \xi^n,\,u_n\in\mathbb{R},\, \ \|u\|_\rho < \infty \},
\end{equation}
where the norm is
\begin{equation*}
    \|u\|_\rho = \sum_{n \in \mathbb{Z}} |u_n| \rho^{|n|}.
\end{equation*}
We note that functions in $\mathcal{W}_\rho$ are continuous and bounded, moreover 
\begin{equation*}
\|u\|_{L^\infty} \leq \|u\|_\rho,\qquad \|\overline{u}\|_\rho = \|u\|_\rho,
\end{equation*}
and if $\rho>1$ then the functions are analytic.
We further define the following Banach spaces, which are  subspaces of $\mathcal{W}_\rho$:
\begin{equation}\label{def:XY_spaces}
    \begin{aligned}
        X_\rho^k&=\{u\in\mathcal{W}_\rho:  u_n=0 \text{ for } n<0, \,\|u\|_{X_\rho^k}<\infty\},\\
        Y_\rho&=\{u\in\mathcal{W}_\rho:  u_{-n}=u_n \text{ for } n\geq1\},
    \end{aligned}
\end{equation}
and the homogeneous space
\begin{equation*}
    \begin{aligned}
        \dot{X}_\rho^k&=\{u\in X_\rho^k:  u_0=0\},
    \end{aligned}
\end{equation*}
with norms
\begin{equation*}
    \begin{aligned}
        \|u\|_{X_\rho^k}&= |u_0|+\|u\|_{\dot{X}_\rho^k},\qquad \|u\|_{\dot{X}_\rho^k}=\sum_{n\geq1} n^k|u_n| \rho^{n},\\
        \|u\|_{Y_\rho}&=\|u\|_{\rho}. 
    \end{aligned}    
\end{equation*}
Throughout the paper, due to the curvature term that involves two derivatives of $\mathtt{f}$ in $F$ \eqref{eq:original}, we will mostly use the case $k=2$, in which case we will simply denote
\begin{equation*}
    \begin{aligned}
        \|u\|_{X_\rho}=\|u\|_{X_\rho^2}&= |u_0|+\|u\|_{\dot{X}_\rho^2},\qquad \|u\|_{\dot{X}_\rho^2}=\sum_{n\geq1} n^2|u_n| \rho^{n},
    \end{aligned}    
\end{equation*}
and use without mention the embeddings $X_\rho^{k_1}\hookrightarrow X_\rho^{k_2}$ for $k_1\geq k_2$.
We note that functions in $Y_\rho$ are real valued and given by a cosine series
\begin{equation} \label{eq:Y_norm}
    u(\xi) = u_0 + 2 \sum_{n \geq 1} u_n \cos\left(n\vartheta\right), \qquad \qquad \|u\|_{Y_\rho}= \|u\|_{\rho}= |u_0| + 2 \sum_{n \geq 1} |u_n| \rho^n .
\end{equation}
From the previous subsection, the perturbation
$\mathtt{f}$ has only nonnegative Fourier modes and we will use the space $X_\rho$ to measure it. On the other hand, 
the function $F$ \eqref{eq:original} is real and even, so it is given by a cosine series, and we will use the space $Y_\rho$ to control it. 

Although we will work with the spaces $X_\rho$ and $Y_\rho$, 
the space $\mathcal{W}_\rho$ will be convenient to estimate some terms in $F$ without using its cosine structure. In particular, the equations in $F$ have terms of the form $\operatorname{Re}(u\bar{v})=(u\bar{v}+\bar{u}v)/2$ with $u,v\in X_\rho^0$, which would need to always be considered together to compute its $Y_\rho$ norm. 
We easily see that 
\begin{equation*}
    \begin{aligned}
    \operatorname{Re}(u\overline{v})
    =\sum_{j,k\geq0}u_jv_k\cos((j-k)\vartheta)
    =\sum_{n\geq0}\Big(\sum_{\substack{j,k\geq0\\|j-k|=n}}u_jv_k\Big)\cos(n\vartheta),      
    \end{aligned}
\end{equation*}
so 
\begin{equation*}
\begin{aligned}
    \|\operatorname{Re}(u\overline{v})\|_{Y_\rho}
&=\sum_{n\geq0}\rho^n
   \Big|\sum_{\substack{j,k\geq0\\|j-k|=n}}u_jv_k\Big|\leq\sum_{j,k\geq0}|u_jv_k|\rho^{|j-k|}
 \leq\|u\|_\rho\|v\|_\rho\leq \|u\|_{X_\rho^0}\|v\|_{X_\rho^0},
\end{aligned}    
\end{equation*}
where in the last line we used the trivial continuous embedding $X_\rho^0\hookrightarrow \mathcal{W}_\rho$.
However, one can also see that each term can be bounded analogously in the $\mathcal{W}_\rho$ norm:
\begin{equation*}
\begin{aligned}
\|\operatorname{Re}(u\overline{v})\|_{Y_\rho}&=\|\frac12(u\overline{v}+\overline{u}v)\|_\rho\leq\|u\overline{v}\|_\rho
=\sum_{n\in\mathbb{Z}}\rho^{|n|}
  \Big|\sum_{\substack{j,k\geq0\\j-k=n}}u_jv_k\Big|\leq\sum_{j,k\geq0}|u_jv_k|\rho^{|j-k|}\\
  &\leq\|u\|_\rho\|v\|_\rho\leq\|u\|_{X_\rho^0}\|v\|_{X_\rho^0}.
\end{aligned}    
\end{equation*}
A similar computation shows that $\mathcal{W}_\rho$ is indeed an algebra and  that, when both $u_0=v_0=0$, there is a gain of $1/\rho^2$ in the estimates the previous estimates:
\begin{lem} \label{lem:wiener}
    Let $\rho \geq 1$ and let $u, v \in \mathcal{W}_\rho$. The following statements hold.
    \begin{enumerate}[label=(\roman*)]
        \item One has $uv \in \mathcal{W}_\rho$ and
        \[\left\|uv\right\|_\rho \leq \left\|u\right\|_\rho \left\|v\right\|_\rho .\]
        
        \item If $u\in \dot{X}_\rho^k$ and $v\in \dot{X}_\rho^k$, then $uv\in \dot{X}_\rho^k$.
        \item If $u,v \in \dot{X}_\rho^0$, then
        \[
        \|u\bar{v}\|_\rho \leq \rho^{-2} \|u\|_{\dot{X}_\rho^0} \|v\|_{\dot{X}_\rho^0}.
        \]
        
    \end{enumerate}
\end{lem}

\begin{rem}\label{rem:equiv}
        Throughout the paper, we will fix a large parameter $\Lambda$ and we will take $\varepsilon>0$ small enough so that $\varepsilon^2\Lambda<1$. We will then take $\rho=1/\varepsilon\sqrt{\Lambda}>1$ to find $\mathtt{f}\in X_{1/\varepsilon\sqrt{\Lambda}}$ and $F\in Y_{1/\varepsilon\sqrt{\Lambda}}$. 
    However, we will often work with the rescaled functional $\mathscr{F}$ \eqref{eq:def_scrF} and the rescaled function $f$ \eqref{eq:rescaling_f}. We note that
    \begin{equation}
        \begin{aligned}
            \|\mathtt{f}\|_{X_{1/\varepsilon\sqrt{\Lambda}}}&=|\mathtt{f}_0|+\sum_{n\geq1}n^2\frac{|\mathtt{f}_n|}{\varepsilon^n\Lambda^{\frac{n}2}}=|f_0|+\sum_{n\geq1}n^2\frac{|f_n|}{\Lambda^{\frac{n}2}},\\
            \|F\|_{Y_{1/\varepsilon\sqrt{\Lambda}}}&=|F_0|+\sum_{n\geq1}\frac{|F_n|}{\varepsilon^n\Lambda^{\frac{n}2}}=|\mathscr{F}_0|+\sum_{n\geq1}\frac{|\mathscr{F}_n|}{\Lambda^{\frac{n}2}}.
        \end{aligned}
    \end{equation}
For convenience, we will abuse notation and denote
    \begin{equation}
        \begin{aligned}
            \|f\|_{X_{\Lambda}}=|f_0|+\sum_{n\geq1}n^2\frac{|f_n|}{\Lambda^{\frac{n}2}},\qquad\|\mathscr{F}\|_{Y_{\Lambda}}=|\mathscr{F}_0|+\sum_{n\geq1}\frac{|\mathscr{F}_n|}{\Lambda^{\frac{n}2}},
        \end{aligned}
    \end{equation}
where we can interpret $f$ (and analogously with $\mathscr{F}$) as the sequence of rescaled Fourier coefficients $f=(f_n)_{n\geq0}$ or as the function $f(\xi)=\sum_{n\geq0}f_n\xi^n$ defined on $|\xi|<\Lambda^{-1/2}$.
Along the proofs, we will often write interchangeably 
\begin{equation}
        \begin{aligned}
            \|\mathtt{f}\|_{X_{1/\varepsilon\sqrt{\Lambda}}}=\|f\|_{X_{\Lambda}},\qquad
            \|F\|_{Y_{1/\varepsilon\sqrt{\Lambda}}}=\|F\|_{1/\varepsilon\sqrt{\Lambda}}=\|\mathscr{F}\|_{Y_{\Lambda}}.
        \end{aligned}
    \end{equation}

\end{rem}

\section{Asymptotic expansion} \label{sec:expansion}

In Section \ref{sec:formulation}, we have reduced the problem of finding nontrivial traveling bubbles for the Muskat problem to looking for nontrivial solutions of the  equation $\mathscr{F}\left(\varepsilon, \gamma, f\right) = 0$ \eqref{eq:original}-\eqref{eq:def_scrF}. 

In this section, we first show that $\mathscr{F}\left(\varepsilon, \gamma, f\right)$ is well defined as an element of $Y_\Lambda$ for every $f$ in a ball of $X_\Lambda$, provided that $\Lambda$ is large and $\varepsilon$ is small. On the other hand, we compute its expansion as $\varepsilon \to 0$. Precisely, we prove that
\[\mathscr{F}\left(\varepsilon, \gamma, f\right) = {\mathscr{F}}\left(0, \gamma, 0\right) + \mathcal{N}\left(\gamma, f\right) + \varepsilon^2 \mathcal{R}\left(\varepsilon, \gamma, f\right), \qquad \varepsilon \to 0,\]
where the remainder $\mathcal{R}\left(\varepsilon, \gamma, f\right)$ is bounded in $Y_\Lambda$. 

In the rest of the paper, we use the convention that an empty product is equal to one and an empty sum is equal to zero. Moreover, whenever a quantity has an index out of its range, it is understood to be zero.

\subsection{The asymptotic expansion} \label{sec:expansion_sub}

Throughout the paper, we set
\begin{equation} \label{eq:def_ck}
    c_k = \left(-1\right)^k \binom{\frac{3}{2}}{k}, \qquad k \geq 0,
\end{equation}
so that $\left(1 - t\right)^{\frac{3}{2}} = \sum_{k \geq 0} c_k t^k$ for $\left|t\right| < 1$. Note that $c_k$ verifies
\begin{equation} \label{eq:properties_ck}
\begin{gathered}
    c_k > 0, \,\, k \geq 2, \quad |c_{k+1}| \leq |c_k| \leq \frac{3}{2}, \,\,  k \geq 1.
\end{gathered}
\end{equation}
\begin{pro}\label{prop:nonlinear-expansion}
    Let $\gamma \in \R$, let $\Lambda \geq 8|\gamma|$, let $0 < \varepsilon \leq \Lambda^{-\frac{1}{2}}$ and let $f \in X_\Lambda$ be such that $\|f\|_{X_\Lambda} \leq \sqrt{\Lambda}/8$.
    Then, the rescaled equations \eqref{eq:original}-\eqref{eq:def_scrF} decompose into
    \begin{equation} \label{eq:expansion}
        \mathscr{F}(\varepsilon, \gamma, f) = {\mathscr{F}}(0, \gamma, 0) + \mathcal{N}(\gamma, f) + \varepsilon^2 \mathcal{R}(\varepsilon, \gamma, f),
    \end{equation}
where $\mathscr{F}(\varepsilon, \gamma, f), \,{\mathscr{F}}(0, \gamma, 0),\, \mathcal{N}(\gamma, f), \,\mathcal{R}(\varepsilon, \gamma, f)\in Y_\Lambda$, with
\begin{equation} \label{eq:def_F0}
    {\mathscr{F}}_n(0, \gamma, 0)= \begin{cases} 2 c_k (-\gamma)^k, & n = 2k, \ k \geq 1, \\ 0, & \mbox{otherwise}, \end{cases}
\end{equation}
and, for $n\geq0$,
\begin{equation} \label{eq:def_cN}
\begin{aligned}
    \mathcal{N}_n(\gamma, f) &= 2 f_n - (n^2 - 1) f_{n-1}  + 2 \sum_{k = 2}^{\lfloor \frac{n}{2} \rfloor} \sum_{j = 1}^{k} c_k \binom{k}{j} (-\gamma)^{k-j} \!\!\!\!\!\!\sum_{\substack{n_1, \dots, n_j \geq 1 \\ 
    n_1 + \dots + n_j + 2k - j = n}} \prod_{\ell = 1}^{j} n_\ell f_{n_\ell} \\
    & \quad + 2 \sum_{k = 1}^{\lfloor \frac{n-1}{2} \rfloor} \sum_{j = 0}^{k} c_k \binom{k}{j} (-\gamma)^{k-j}\!\!\!\!\!\! \sum_{\substack{n_0, n_1, \dots, n_j \geq 1 \\ n_0 + n_1 + \dots + n_j + 2k - j = n}} f_{n_0} \prod_{\ell = 1}^{j} n_\ell f_{n_\ell} \\
    & \quad + 4 f_0 \sum_{k = 1}^{\lfloor \frac{n}{2} \rfloor} \sum_{j = 0}^{k} c_k \binom{k}{j} (-\gamma)^{k-j} \!\!\!\!\!\!\sum_{\substack{n_1, \dots, n_j \geq 1 \\ n_1 + \dots + n_j + 2k - j = n}} \prod_{\ell = 1}^{j} n_\ell f_{n_\ell}.
\end{aligned}
\end{equation}
Moreover, the remainder satisfies
    \begin{equation} \label{eq:bound_R}
        \|\mathcal{R}(\varepsilon, \gamma, f)\|_{Y_\Lambda} \leq C \Lambda (1 + \|f\|_{X_\Lambda}).
    \end{equation}
\end{pro}

\begin{rem}
    Notice that $\mathcal{N}_n(\gamma, f)$ is a polynomial in $\gamma, f_0, \dots, f_n$,  it vanishes for $f = 0$, and  $f_n$ appears in it only through the first term $2 f_n$. Moreover, for $n \geq 1$, the entry $f_0$ appears in $\mathcal{N}_n(\gamma, f)$ only as a multiplicative factor in the last term. 

\end{rem}

\begin{proof}

The idea of the decomposition is the following: once we write $F\left(\varepsilon, \gamma, \mathtt{f}\right)$ \eqref{eq:original} in terms of $\mathtt{f}$ \eqref{eq:ansatz} and its complex conjugate, we expand the  nonlinearities and perform the products of the series. By  Lemma \ref{lem:wiener}(iii), the terms which contain products of a power series in $\xi$ with a power series in $\overline{\xi}$ gain a factor $\varepsilon^2$ and give the remainder.

We proceed to compute each term in \eqref{eq:original}.
Recalling the expression of $z_\gamma$ \eqref{eq:ansatz}, we have $z_\gamma'(\xi) = -\xi^{-2} - \varepsilon^2 \gamma$ and $z_\gamma''\left(\xi\right) = 2 \xi^{-3}$, so
\begin{equation}\label{def:ab_aux}
\begin{aligned}
    z_\gamma' + \varepsilon \mathtt{f}' &= -\frac{1}{\xi^2} \big(1 +\xi^2(\varepsilon^2\gamma-\varepsilon\mathtt{f}')\big)=:-\frac{1}{\xi^2} \big(1 - a(\xi)\big),\\
    \xi(z_\gamma'' + \varepsilon \mathtt{f}'') &= \frac{1}{\xi^2}(2 + \varepsilon\xi^3\mathtt{f}'')=:\frac{1}{\xi^2}(2 + b(\xi)).
\end{aligned}
\end{equation}
Therefore, 
\begin{equation*}
    \begin{aligned}
        |z_\gamma'+\varepsilon\mathtt{f}'|^2&=\big(1 -a(\xi)\big)\big(1 -\overline{a(\xi)}\big),\\
        \xi(z_\gamma'' + \varepsilon \mathtt{f}'')\overline{(z_\gamma' + \varepsilon \mathtt{f}')}&=-(2 + b(\xi))\big(1 -\overline{a(\xi)}\big).
    \end{aligned}
\end{equation*}
hence
    \begin{equation*}
    \begin{aligned}
        |z_\gamma' + \varepsilon \mathtt{f}'|^2 + \operatorname{Re}[\xi (z_\gamma'' + \varepsilon \mathtt{f}'') \overline{(z_\gamma' + \varepsilon \mathtt{f}')}] & = - 1 \!+\! a(\xi) \overline{a}(\xi) - \frac{1}{2}(b(\xi) \!+\! \overline{b}(\xi)) \!+\! \frac{1}{2}(b(\xi) \overline{a}(\xi) \!+\! \overline{b}(\xi) a(\xi)) .
    \end{aligned}
    \end{equation*}
Similarly, 
    \begin{equation*}
        \begin{aligned}
         |z_\gamma' + \varepsilon \mathtt{f}'|^3 =  |(1-a(\xi))^{\frac{3}{2}}|^2 =  (1-a(\xi))^{\frac{3}{2}} \overline{(1 - a(\xi))^{\frac{3}{2}}},       
        \end{aligned}
    \end{equation*}
 hence substituting these identities in \eqref{eq:original}, we obtain
\begin{equation} \label{eq:F_algebra}
        F(\varepsilon, \gamma, \mathtt{f}) = (1-a)^{\frac{3}{2}} \overline{(1 - a)^{\frac{3}{2}}} (1 + \mathtt{f} + \overline{\mathtt{f}}) - 1 + a \overline{a} - \frac{1}{2}(b + \overline{b}) + \frac{1}{2}(b \overline{a} + \overline{b} a) .
    \end{equation}
Since $a\in X_{1/\varepsilon\sqrt{\Lambda}}^0$ and $\|a\|_{X_{1/\varepsilon\sqrt{\Lambda}}^0}<1$, we can Taylor expand and obtain $(1-a)^{\frac32}\in X_{1/\varepsilon\sqrt{\Lambda}}^0$. Since  $b$, $\mathtt{f}\in X_{1/\varepsilon\sqrt{\Lambda}}^0$ as well, by Lemma \ref{lem:wiener} we have $F\in Y_{1/\varepsilon\sqrt{\Lambda}}$, and therefore
\begin{equation*}
\mathscr{F}(\varepsilon, \gamma, f) \in Y_\Lambda,\qquad    \|\mathscr{F}(\varepsilon, \gamma, f)\|_{Y_\Lambda} = \|F\left(\varepsilon, \gamma, \mathtt{f}\right)\|_{1/\varepsilon\sqrt{\Lambda}}.  
\end{equation*}

Next, we separate the terms in \eqref{eq:F_algebra} that are small in $\varepsilon$. Let us denote 
\begin{equation}\label{def:A_aux}
    A(\xi)=(1-a(\xi))^{\frac32}-1=\sum_{k\geq1}c_k a(\xi)^k,
\end{equation}
which satisfies $A\in \dot{X}_{1/\varepsilon\sqrt{\Lambda}}^0$ with $\|A\|_{X_{1/\varepsilon\sqrt{\Lambda}}^0}\leq 1$.
We further notice that $b\in \dot{X}_{1/\varepsilon\sqrt{\Lambda}}^0$ and we separate $\mathtt{f}=f_0+(\mathtt{f}-f_0)$, so that $\mathtt{f}-f_0\in\dot{X}_{1/\varepsilon\sqrt{\Lambda}}^0$, in order to use Lemma \ref{lem:wiener}(iii) to extract the small in $\varepsilon$ coefficient. We have
\begin{equation*} 
\begin{aligned}
    F(\varepsilon, \gamma, \mathtt{f}) &= (1+A)(1+\overline{A}) (1 + \mathtt{f} + \overline{\mathtt{f}}) - 1 + a \overline{a} - \frac{1}{2}(b + \overline{b}) + \frac{1}{2}(b \overline{a} + \overline{b} a)\\
    &=(1 + A)(1 + f_0 + \mathtt{f}) + (1 + \overline{A})(1 + f_0 + \overline{\mathtt{f}}) - (1 + 2 f_0)-1-\frac12(b+\overline{b})\\
    &\quad+R(\varepsilon,\gamma, \mathtt{f}),
\end{aligned}
\end{equation*}
where
\begin{equation}\label{def:R_aux}
    \begin{aligned}
        R(\varepsilon,\gamma,\mathtt{f})&=A \overline{A} (1 + \mathtt{f} + \overline{\mathtt{f}}) + A (\overline{\mathtt{f}} - f_0) + \overline{A} (\mathtt{f} - f_0)+ a\overline{a}+\frac12(b\overline{a}+\overline{b}a).
    \end{aligned}
\end{equation}
The bound \eqref{eq:bound_R} thus follows from Lemma \ref{lem:wiener}(iii).
We denote
\begin{equation}\label{def:H_aux}
    \begin{aligned}
        H(\xi)=(1 + A(\xi))(1 + f_0 + \mathtt{f}(\xi))-\frac12b(\xi)-1,
    \end{aligned}
\end{equation}
so that, since $H_0=2f_0$, 
\begin{equation}\label{eq:F_H_R_split} 
\begin{aligned}
    F(\varepsilon, \gamma, \mathtt{f})(\xi) &= H(\xi)+\overline{H}(\xi)-H_0+R(\varepsilon,\gamma, \mathtt{f})(\xi),
\end{aligned}
\end{equation}
It remains to show that 
\begin{equation} \label{eq:G_n}
    H_0 = \mathcal{N}_0\left(\gamma, f\right), \qquad 2 H_n = \varepsilon^n \left({\mathscr{F}}_n\left(0, \gamma, 0\right) + \mathcal{N}_n\left(\gamma, f\right)\right), \quad n \geq 1,
\end{equation}
and that the remainder $\mathcal{R}_n=\varepsilon^{-n-2}R_n$ satisfies \eqref{eq:bound_R}.
The constant term is clear from \eqref{eq:original}: $F_0=2f_0+R_0$. In fact, it also follows from  \eqref{eq:F_H_R_split}, since $H_0=2f_0$. Therefore, $\mathscr{F}_0(0,\gamma,0)=0$ and $\mathcal{N}_0=2f_0$. 
\medskip

Next, we compute the coefficients of $H$ \eqref{def:H_aux}. We start computing those of $A(\xi)$ \eqref{def:A_aux}. 
 We write
\begin{equation*}
a(\xi) = -\varepsilon^2 \xi^2\gamma + \varepsilon\xi^2\mathtt{f}'(\xi)=-\varepsilon^2 \xi^2\gamma +  \sum_{n\geq1}\varepsilon^{n+1}\xi^{n+1}nf_n.
\end{equation*}
 For $k \geq 1$, the binomial theorem gives
\begin{equation*}
    \begin{aligned}
    a(\xi)^k &= \sum_{j = 0}^{k} \binom{k}{j} (-\varepsilon^2\xi^2\gamma)^{k-j} \Big(\sum_{n\geq1}\varepsilon^{n+1}\xi^{n+1}nf_n\Big)^j,\\
\Big(\sum_{n\geq1}\varepsilon^{n+1}\xi^{n+1}nf_n\Big)^j&= \sum_{n_1, \dots, n_j \geq 1} \prod_{\ell = 1}^{j} n_\ell f_{n_\ell}\, \left(\varepsilon \xi\right)^{n_1 + \dots + n_j + j},
    \end{aligned}
\end{equation*}
Thus the coefficient of index $n$ of $a^k$ is
\begin{equation*}
(a^k)_n=\varepsilon^n \sum_{j = 0}^{k} \binom{k}{j} (-\gamma)^{k-j} \!\!\!\!\!\!\sum_{\substack{n_1, \dots, n_j \geq 1 \\ n_1 + \dots + n_j + 2k - j = n}} \prod_{\ell = 1}^{j} n_\ell f_{n_\ell},
\end{equation*}
which vanishes for $n < 2k$, because $n_1 + \dots + n_j \geq j$. 
  Since the series $1 + A(\xi) = \sum_{k \geq 0} c_k a(\xi)^k$ converges in $X_{1/\varepsilon\sqrt{\Lambda}}^0$, its coefficient of index $n$ is the sum of the coefficients of index $n$ of its terms. Therefore, the coefficient of index $n\geq1$ of $1 + A$ is given by 
    \begin{equation} \label{eq:p_n}
      (1+A)_n=A_n=\varepsilon^n p_n, \qquad p_n=\sum_{k = 1}^{\left\lfloor \frac{n}{2} \right\rfloor} \sum_{j = 0}^{k} c_k \binom{k}{j} (-\gamma)^{k-j} \!\!\!\!\!\!\sum_{\substack{n_1, \dots, n_j \geq 1 \\ n_1 + \dots + n_j + 2k - j = n}} \prod_{\ell = 1}^{j} n_\ell f_{n_\ell} .
    \end{equation}
Going back to $H(\xi)$ \eqref{def:H_aux}, since $b_n=\varepsilon^n(n-1)(n-2)f_{n-1}$, we obtain
\begin{equation} \label{eq:H_n}
    H_n = \varepsilon^n \Big((1 + 2 f_0)\, p_n + f_n + \sum_{n_0 = 1}^{n-1} f_{n_0}\, p_{n - n_0} - \frac{1}{2} \left(n-1\right)\left(n-2\right) f_{n-1}\Big),\qquad n\geq1.
\end{equation}
 It remains to identify  \eqref{eq:def_F0} and \eqref{eq:def_cN} from \eqref{eq:H_n}. Multiplying \eqref{eq:H_n} by $2 \varepsilon^{-n}$ and reorganizing the terms, we get
\[
2 \varepsilon^{-n} H_n = 2 f_n - \left(n-1\right)\left(n-2\right) f_{n-1} + 2 p_n + 2 \sum_{n_0 = 1}^{n-1} f_{n_0}\, p_{n - n_0} + 4 f_0\, p_n.
\]
The only term above without explicit dependence on $f$ is $2p_n$, so it should contain $\mathscr{F}(0,\gamma,0)$. In fact,  we split the sum in $2p_n$ in \eqref{eq:p_n} according to the values of $k$ and $j$. For $j = 0$, the innermost sum is equal to $1$ if $n = 2k$ and to $0$ otherwise. Hence the terms with $j = 0$ give $2 c_k (-\gamma)^k$ if $n = 2k$ and $0$ if $n$ is odd, which is ${\mathscr{F}}_n\left(0, \gamma, 0\right)$  \eqref{eq:def_F0}.

 For $k = j = 1$, the constraint is $n_1 + 1 = n$, whence $n_1 = n - 1$, and the corresponding term is $2 c_1 \left(n-1\right) f_{n-1} = - 3 \left(n-1\right) f_{n-1}$. The remaining terms are those with $k \geq 2$ and $j \geq 1$. Therefore
    \begin{equation*}
        2 p_n  = {\mathscr{F}}_n\left(0, \gamma, 0\right) - 3 \left(n-1\right) f_{n-1}  + 2 \sum_{k = 2}^{\left\lfloor \frac{n}{2} \right\rfloor} \sum_{j = 1}^{k} c_k \binom{k}{j} (-\gamma)^{k-j}\!\!\!\!\!\! \sum_{\substack{n_1, \dots, n_j \geq 1 \\ n_1 + \dots + n_j + 2k - j = n}} \prod_{\ell = 1}^{j} n_\ell f_{n_\ell} .
    \end{equation*}
    In particular, since
    \[- 3 \left(n-1\right) f_{n-1} - \left(n-1\right)\left(n-2\right) f_{n-1} = - \left(n-1\right)\left(n+1\right) f_{n-1} = - \left(n^2 - 1\right) f_{n-1},\]
    we obtain 
    \begin{align*}
        2 f_n - \left(n-1\right)\left(n-2\right) f_{n-1} + 2 p_n & = 2f_n+{\mathscr{F}}_n\left(0, \gamma, 0\right) - \left(n^2-1\right) f_{n-1} \\
        & \quad + 2 \sum_{k = 2}^{\left\lfloor \frac{n}{2} \right\rfloor} \sum_{j = 1}^{k} c_k \binom{k}{j} (-\gamma)^{k-j} \!\!\!\!\!\!\sum_{\substack{n_1, \dots, n_j \geq 1 \\ n_1 + \dots + n_j + 2k - j = n}} \prod_{\ell = 1}^{j} n_\ell f_{n_\ell} .
    \end{align*}
    We now consider the sum over $n_0$. By \eqref{eq:p_n},
    \[f_{n_0}\, p_{n - n_0} = \sum_{k = 1}^{\left\lfloor \frac{n - n_0}{2} \right\rfloor} \sum_{j = 0}^{k} c_k \binom{k}{j} (-\gamma)^{k-j} \!\!\!\!\!\!\sum_{\substack{n_1, \dots, n_j \geq 1 \\ n_0 + n_1 + \dots + n_j + 2k - j = n}} f_{n_0} \prod_{\ell = 1}^{j} n_\ell f_{n_\ell}.\]
    We sum over $n_0$, and we exchange this sum with those over $k$ and $j$. For a given $k$, the indices $n_0$ involved are those with $2k \leq n - n_0$, that is, $1 \leq n_0 \leq n - 2k$. There is at least one of them only if $2k \leq n - 1$, so that $k$ ranges from $1$ to $\left\lfloor \frac{n-1}{2} \right\rfloor$. Moreover, the condition $n_0 \leq n - 2k$ is already contained in the constraint, because $n_1 + \dots + n_j \geq j$. Thus $n_0$ can be added to the indices of the innermost sum, with the only condition $n_0 \geq 1$, and we get
    \[2 \sum_{n_0 = 1}^{n-1} f_{n_0}\, p_{n - n_0} = 2 \sum_{k = 1}^{\left\lfloor \frac{n-1}{2} \right\rfloor} \sum_{j = 0}^{k} c_k \binom{k}{j} (-\gamma)^{k-j} \!\!\!\!\!\!\sum_{\substack{n_0, n_1, \dots, n_j \geq 1 \\ n_0 + n_1 + \dots + n_j + 2k - j = n}} f_{n_0} \prod_{\ell = 1}^{j} n_\ell f_{n_\ell} .\]
    Finally, by \eqref{eq:p_n},
    \[4 f_0\, p_n = 4 f_0 \sum_{k = 1}^{\left\lfloor \frac{n}{2} \right\rfloor} \sum_{j = 0}^{k} c_k \binom{k}{j} (-\gamma)^{k-j} \!\!\!\!\!\!\sum_{\substack{n_1, \dots, n_j \geq 1 \\ n_1 + \dots + n_j + 2k - j = n}} \prod_{\ell = 1}^{j} n_\ell f_{n_\ell} .\]
    Inserting these identities in the expression of $2 \varepsilon^{-n} H_n$ and comparing the result with \eqref{eq:def_cN}, we conclude \eqref{eq:G_n}.
\end{proof}

\subsection{The zero-order equation} \label{sec:limit_equation}

In view of Proposition \ref{prop:nonlinear-expansion}, the first step towards the solution of $\mathscr{F}\left(\varepsilon, \gamma, f\right) = 0$ is the study of the zero-order equation
\[{\mathscr{F}}\left(0, \gamma, 0\right) + \mathcal{N}\left(\gamma, f\right) = 0,\]
which will provide the approximate solution to initiate the fixed-point scheme. In this section, since we work with the rescaled quantities $\mathscr{F}$ and $f$, it will be convenient to consider them as real sequences $\mathscr{F}=(\mathscr{F}_n)_{n\geq0}$, $f=(f_n)_{n\geq0}$, as commented in Remark \ref{rem:equiv}.

We consider more generally the equation $\mathcal{N}\left(\gamma, f\right) = g$ for given  $g$. To this end, it is convenient to normalize $f$ by suitable factorial weights, which will be dictated by the linear part, as will be seen later below. Let us denote
\begin{equation} \label{eq:def_Dn}
    D_0 = 1, \qquad D_n = \left(n+1\right)!\,\left(n-1\right)!, \quad n\geq1.
\end{equation}
We will often use the following elementary properties of these weights:
\begin{equation} \label{eq:properties_Dn}
    \frac{D_{n+1}}{D_n} = n\left(n+2\right), \qquad \left(n!\right)^2 \leq D_n = \left(1 + \frac{1}{n}\right)\left(n!\right)^2 \leq 2 \left(n!\right)^2, \qquad n \geq 1.
\end{equation}
Given $f = \left(f_n\right)_{n \geq 0}$, we define its normalized counterpart $\phi = \left(\phi_n\right)_{n \geq 0}$ by
\begin{equation} \label{eq:phi_normalized}
    \phi_0 = 1, \qquad \phi_n = \frac{2^n f_n}{D_n}, \quad n \geq 1.
\end{equation}

\begin{pro}\label{prop:N1g}
Let $\gamma \in \R$ and let $g = \left(g_n\right)_{n \geq 0}$ be a real sequence. Then,  $f = \left(f_n\right)_{n \geq 0}$ solves the recurrence
\begin{equation*}
\mathcal{N}_{n}\left(\gamma,f\right)=g_n, \qquad n \geq 0,
\end{equation*}
with $\mathcal{N}_{n}\left(\gamma,f\right)$ defined in \eqref{eq:def_cN},
if and only if $f_0 = \frac{g_0}{2}$ and  $\phi = \left(\phi_n\right)_{n \geq 0}$ \eqref{eq:phi_normalized} satisfies
\begin{equation} \label{eq:equation_phi_n_g}
    \phi_n = \mathcal{P}_n\left(\gamma, g, \phi\right), \qquad n \geq 1,
\end{equation}
where
\begin{align} \label{eq:def_Pn}
\mathcal{P}_n\left(\gamma, g, \phi\right) & = \sum_{m = 1}^{n} \frac{2^{m-1} g_m}{D_m} - \sum_{m = 3}^{n}  \sum_{k = 1 }^{\left\lfloor \frac{m-1}{2}\right\rfloor} 4^k c_k (-\gamma)^k \frac{D_{m-2k}}{D_m} \phi_{m-2k} \nonumber \\
& \quad + 3 \sum_{m = 3}^{n} \frac{1}{D_m} \sum_{\substack{n_0, n_1 \geq 1 \\ n_0 + n_1 = m -1}} n_1 D_{n_0} D_{n_1} \phi_{n_0} \phi_{n_1} \nonumber \\
& \quad - \sum_{m = 3}^{n} \frac{1}{D_m} \sum_{k = 2}^{\left\lfloor \frac{m}{2} \right\rfloor} \sum_{j = 1}^k 2^{2k-j} c_k \binom{k}{j} (-\gamma)^{k-j}  \!\!\!\!\!\!\sum_{\substack{n_0\geq 0,\;n_1,\ldots,n_j\geq 1 \\ n_0 + n_1 + \dots + n_j + 2k - j = m}} D_{n_0} \phi_{n_0} \prod_{\ell = 1}^{j} n_\ell D_{n_\ell} \phi_{n_\ell} \nonumber \\
& \quad - g_0 \sum_{m = 2}^{n} \frac{1}{D_m} \sum_{k = 1}^{\left\lfloor \frac{m}{2} \right\rfloor} \sum_{j = 0}^{k} 2^{2k-j} c_k \binom{k}{j} (-\gamma)^{k-j}\!\!\!\!\!\! \sum_{\substack{n_1, \dots, n_j \geq 1 \\ n_1+ \dots+n_j+2k-j=m}} \prod_{\ell = 1}^{j} n_\ell D_{n_\ell} \phi_{n_\ell}. 
\end{align}
\end{pro}
\begin{proof}
    By definition, one has $\mathcal{N}_0\left(\gamma, f\right) = 2f_0$. Hence,
    \[\mathcal{N}_0\left(\gamma, f\right) = g_0 \iff f_0 = \frac{g_0}{2}.\]
    We now consider the equation 
    \[\mathcal{N}_n\left(\gamma, f\right) = g_n, \qquad n \geq 1.\]
    Taking into account that $f_0 = \frac{g_0}{2}$, the definition \eqref{eq:def_cN} of $\mathcal{N}_n\left(\gamma, f\right)$ yields, for every $n \geq 1$,
    \begin{align}\label{eq:fn_recur}
        f_n - \frac{\left(n-1\right)\left(n+1\right)}{2} f_{n-1} & = \frac{g_n}{2} - \sum_{k=2}^{\left\lfloor \frac n2\right\rfloor}\sum_{j=1}^k c_k\binom{k}{j}(-\gamma)^{k-j} \!\!\!\!\!\!\sum_{\substack{n_1,\ldots,n_j\ge1\\ n_1+\cdots+n_j+2k-j=n}} \prod_{\ell=1}^j n_\ell f_{n_\ell} \\
        & \quad-\sum_{k=1}^{\left\lfloor\frac{n-1}{2}\right\rfloor}\sum_{j=0}^k c_k\binom{k}{j}(-\gamma)^{k-j} \!\!\!\!\!\!\sum_{\substack{n_0,n_1,\ldots,n_j\ge1\\ n_0+n_1+\cdots+n_j+2k-j=n}} f_{n_0}\prod_{\ell=1}^j n_\ell f_{n_\ell} \\
        & \quad -g_0 \sum_{k=1}^{\left\lfloor \frac n2\right\rfloor}\sum_{j=0}^k c_k\binom{k}{j}(-\gamma)^{k-j} \!\!\!\!\!\!\sum_{\substack{n_1,\ldots,n_j\ge1\\ n_1+\cdots+n_j+2k-j=n}} \prod_{\ell=1}^j n_\ell f_{n_\ell}.
    \end{align}
    For $n = 1$, this equation reduces to $2f_1 = g_1$, whence 
    \begin{equation} \label{eq:phi_1}
        \phi_{1} = \frac{g_1}{2}.
    \end{equation}
    For $n \geq 2$, multiplying the above identity \eqref{eq:fn_recur} by $2^n/D_n$, since
    \[
    \frac{2^n}{D_n}\frac{\left(n-1\right)\left(n+1\right)}{2} f_{n-1}  = \phi_{n-1},
    \]
    we immediately obtain 
    \begin{align*}
        \phi_n - \phi_{n-1} &= \frac{2^{n-1} g_n}{D_n} - \frac{2^n}{D_n} \sum_{k=2}^{\left\lfloor \frac n2\right\rfloor}\sum_{j=1}^k c_k\binom{k}{j}(-\gamma)^{k-j} \!\!\!\!\!\!\sum_{\substack{n_1,\ldots,n_j\ge1\\ n_1+\cdots+n_j+2k-j=n}} \prod_{\ell=1}^j n_\ell f_{n_\ell} \\
        & \quad - \frac{2^n}{D_n} \sum_{k=1}^{\left\lfloor\frac{n-1}{2}\right\rfloor}\sum_{j=0}^k c_k\binom{k}{j}(-\gamma)^{k-j} \!\!\!\!\!\!\sum_{\substack{n_0,n_1,\ldots,n_j\ge1\\ n_0+n_1+\cdots+n_j+2k-j=n}} f_{n_0}\prod_{\ell=1}^j n_\ell f_{n_\ell} \\
        & \quad -g_0 \frac{2^n}{D_n} \sum_{k=1}^{\left\lfloor \frac n2\right\rfloor}\sum_{j=0}^k c_k\binom{k}{j}(-\gamma)^{k-j} \!\!\!\!\!\!\sum_{\substack{n_1,\ldots,n_j\ge1\\ n_1+\cdots+n_j+2k-j=n}} \prod_{\ell=1}^j n_\ell f_{n_\ell}.
    \end{align*}
    For the first nonlinear term, using the constraint $n_1 + \dots + n_j + 2k - j = n$ and the fact that $f_{n_\ell} = \frac{D_{n_\ell}}{2^{n_\ell}} \phi_{n_\ell}$, we get 
    \[\frac{2^n}{D_n} \prod_{\ell = 1}^{j} n_{\ell} f_{n_{\ell}} = \frac{2^{2k-j}}{D_n} \prod_{\ell = 1}^{j} n_{\ell} D_{n_\ell} \phi_{n_\ell}.\]
    Hence this term becomes
    \[- \frac{1}{D_n} \sum_{k = 2}^{\left \lfloor \frac{n}{2} \right \rfloor} \sum_{j = 1}^{k} 2^{2k-j} c_k \binom{k}{j} (-\gamma)^{k-j} \!\!\!\!\!\!\sum_{\substack{n_1,\ldots,n_j\ge1\\ n_1+\cdots+n_j+2k-j=n}} \prod_{\ell = 1}^{j} n_{\ell} D_{n_\ell} \phi_{n_\ell}.\]
    Similarly, for the second nonlinear term, under the constraint $n_0 + n_1 + \dots + n_j +2k - j = n$, we have
    \[
    \frac{2^n}{D_n} f_{n_0} \prod_{\ell = 1}^{j} n_\ell f_{n_\ell} = \frac{2^{2k-j}}{D_n} D_{n_0} \phi_{n_0} \prod_{\ell = 1}^{j} n_\ell D_{n_\ell} \phi_{n_\ell}.
    \]
    Therefore, this term agrees with
    \[
    -\frac{1}{D_n} \sum_{k = 1}^{\left\lfloor \frac{n-1}{2}\right\rfloor} \sum_{j = 0}^{k} 2^{2k-j} c_k \binom{k}{j} (-\gamma)^{k-j} \!\!\!\!\!\!\sum_{\substack{n_0,n_1,\ldots,n_j\ge1\\ n_0+n_1+\cdots+n_j+2k-j=n}} D_{n_0} \phi_{n_0} \prod_{\ell=1}^j n_\ell D_{n_\ell} \phi_{n_\ell},
    \]
    and, splitting the cases $j = 0$, $k = 1$ with $j = 1$, and $k \geq 2$ and $j \geq 1$, it can be rewritten as follows
    \begin{multline*}
        - \sum_{k = 1 }^{\left\lfloor \frac{n-1}{2}\right\rfloor} 4^k c_k (-\gamma)^k \frac{D_{n-2k}}{D_n} \phi_{n-2k} + \frac{3}{D_n} \sum_{\substack{n_0, n_1 \geq 1\\n_0 + n_1 = n -1}} n_1 D_{n_0} D_{n_1} \phi_{n_0} \phi_{n_1} \\
        - \frac{1}{D_n} \sum_{k = 2}^{\left\lfloor \frac{n-1}{2} \right\rfloor} \sum_{j = 1}^k 2^{2k-j} c_k \binom{k}{j} (-\gamma)^{k-j} \!\!\!\!\!\!\sum_{\substack{n_0, n_1, \dots, n_j \geq 1 \\ n_0 + n_1 + \dots + n_j + 2k - j = n}} D_{n_0} \phi_{n_0} \prod_{\ell = 1}^{j} n_\ell D_{n_\ell} \phi_{n_\ell}.
    \end{multline*} 
    Finally, the third nonlinear term can be treated in the exact same manner as the first, leading to
    \[- \frac{g_0}{D_n} \sum_{k = 1}^{\left \lfloor \frac{n}{2} \right \rfloor} \sum_{j = 0}^{k} 2^{2k-j} c_k \binom{k}{j} (-\gamma)^{k-j} \!\!\!\!\!\!\sum_{\substack{n_1,\ldots,n_j\ge1\\ n_1+\cdots+n_j+2k-j=n}} \prod_{\ell = 1}^{j} n_{\ell} D_{n_\ell} \phi_{n_\ell}.\]
    Combining the previous identities, we deduce that
    \begin{align*}
        \phi_n - \phi_{n-1} &= \frac{2^{n-1} g_n}{D_n} - \frac{1}{D_n} \sum_{k = 2}^{\left \lfloor \frac{n}{2} \right \rfloor} \sum_{j = 1}^{k} 2^{2k-j} c_k \binom{k}{j} (-\gamma)^{k-j} \sum_{\substack{n_1,\ldots,n_j\ge1\\ n_1+\cdots+n_j+2k-j=n}} \prod_{\ell = 1}^{j} n_{\ell} D_{n_\ell} \phi_{n_\ell} \\
        & \quad - \sum_{k = 1 }^{\left\lfloor \frac{n-1}{2}\right\rfloor} 4^k c_k (-\gamma)^k \frac{D_{n-2k}}{D_n} \phi_{n-2k} + \frac{3}{D_n} \sum_{\substack{n_0, n_1 \geq 1\\n_0 + n_1 = n -1}} n_1 D_{n_0} D_{n_1} \phi_{n_0} \phi_{n_1} \\
        & \quad - \frac{1}{D_n} \sum_{k = 2}^{\left\lfloor \frac{n-1}{2} \right\rfloor} \sum_{j = 1}^k 2^{2k-j} c_k \binom{k}{j} (-\gamma)^{k-j} \!\!\!\!\!\!\sum_{\substack{n_0, n_1, \dots, n_j \geq 1 \\ n_0 + n_1 + \dots + n_j + 2k - j = n}} D_{n_0} \phi_{n_0} \prod_{\ell = 1}^{j} n_\ell D_{n_\ell} \phi_{n_\ell} \\
        & \quad - \frac{g_0}{D_n} \sum_{k = 1}^{\left \lfloor \frac{n}{2} \right \rfloor} \sum_{j = 0}^{k} 2^{2k-j} c_k \binom{k}{j} (-\gamma)^{k-j} \!\!\!\!\!\!\sum_{\substack{n_1,\ldots,n_j\ge1\\ n_1+\cdots+n_j+2k-j=n}} \prod_{\ell = 1}^{j} n_{\ell} D_{n_\ell} \phi_{n_\ell}.
    \end{align*}
    Since $D_0 \phi_0 = 1$, the two sums above starting at $k=2$ combine into a single sum with $n_0\geq0$, where the sum on the first line corresponds now to $n_0=0$,
    \begin{align*}
        \phi_n - \phi_{n-1} &= \frac{2^{n-1} g_n}{D_n} - \sum_{k = 1 }^{\left\lfloor \frac{n-1}{2}\right\rfloor} 4^k c_k (-\gamma)^k \frac{D_{n-2k}}{D_n} \phi_{n-2k} + \frac{3}{D_n} \sum_{\substack{n_0, n_1 \geq 1\\n_0 + n_1 = n -1}} n_1 D_{n_0} D_{n_1} \phi_{n_0} \phi_{n_1} \\
        & \quad - \frac{1}{D_n} \sum_{k = 2}^{\left\lfloor \frac{n}{2} \right\rfloor} \sum_{j = 1}^k 2^{2k-j} c_k \binom{k}{j} (-\gamma)^{k-j} \!\!\!\!\!\!\sum_{\substack{n_0\geq 0,\;n_1,\ldots,n_j\geq 1 \\ n_0 + n_1 + \dots + n_j + 2k - j = n}} D_{n_0} \phi_{n_0} \prod_{\ell = 1}^{j} n_\ell D_{n_\ell} \phi_{n_\ell} \\
        & \quad - \frac{g_0}{D_n} \sum_{k = 1}^{\left \lfloor \frac{n}{2} \right \rfloor} \sum_{j = 0}^{k} 2^{2k-j} c_k \binom{k}{j} (-\gamma)^{k-j} \!\!\!\!\!\!\sum_{\substack{n_1,\ldots,n_j\ge1\\ n_1+\cdots+n_j+2k-j=n}} \prod_{\ell = 1}^{j} n_{\ell} D_{n_\ell} \phi_{n_\ell}.
    \end{align*}
    Indeed, when $n_0 = 0$ we recover the first nonlinear term, while for $n_0 \geq 1$ we recover the second-to-last one. We point out that, when $n$ is even and $k = \frac{n}{2}$, the constraint in the inner sum is $n_0 + n_1 + \dots + n_j = j$ and this cannot be satisfied for $n_0 \geq 1$. Hence, extending the upper bound from $\left\lfloor \frac{n-1}{2} \right\rfloor$ to $\left\lfloor \frac{n}{2}\right\rfloor$ does not introduce any additional terms.\\
    The next step consists in summing the above identity over $m = 2, \dots, n$:
    \begin{equation*}
        \phi_n - \phi_1 = \sum_{m = 2}^{n} \left(\phi_m - \phi_{m-1}\right),
    \end{equation*}
    thus
    \begin{align*}
        \phi_n - \phi_1
        & = \sum_{m = 2}^{n} \frac{2^{m-1} g_m}{D_m} - \sum_{m = 2}^{n}  \sum_{k = 1 }^{\left\lfloor \frac{m-1}{2}\right\rfloor} 4^k c_k (-\gamma)^k \frac{D_{m-2k}}{D_m} \phi_{m-2k} \\
        & \quad + 3 \sum_{m = 2}^{n} \frac{1}{D_m} \sum_{\substack{n_0, n_1 \geq 1 \\ n_0 + n_1 = m -1}} n_1 D_{n_0} D_{n_1} \phi_{n_0} \phi_{n_1} \\
        & \quad - \sum_{m = 2}^{n} \frac{1}{D_m} \sum_{k = 2}^{\left\lfloor \frac{m}{2} \right\rfloor} \sum_{j = 1}^k 2^{2k-j} c_k \binom{k}{j} (-\gamma)^{k-j} \!\sum_{\substack{n_0\geq 0,\;n_1,\ldots,n_j\geq 1 \\ n_0 + n_1 + \dots + n_j + 2k - j = m}} D_{n_0} \phi_{n_0} \prod_{\ell = 1}^{j} n_\ell D_{n_\ell} \phi_{n_\ell} \\
        & \quad - g_0 \sum_{m = 2}^{n} \frac{1}{D_m} \sum_{k = 1}^{\left\lfloor \frac{m}{2} \right\rfloor} \sum_{j = 0}^{k} 2^{2k-j} c_k \binom{k}{j} (-\gamma)^{k-j} \!\sum_{\substack{n_1, \dots, n_j \geq 1 \\ n_1+ \dots+n_j+2k-j=m}} \prod_{\ell = 1}^{j} n_\ell D_{n_\ell} \phi_{n_\ell}.
    \end{align*}
    For $m = 2$, the second, the third and the fourth sum in the right-hand side are empty, so that they can start from $m = 3$. Recalling \eqref{eq:phi_1}, we have shown that the system $\mathcal{N}\left(\gamma, f\right) = g$ is completely equivalent to $f_0 = \frac{g_0}{2}$ and \eqref{eq:equation_phi_n_g}, as claimed.
\end{proof}

By applying Proposition \ref{prop:N1g} with the specific choice $g_n = - {\mathscr{F}}_n\left(0, \gamma, 0\right)$, whose expression is given by \eqref{eq:def_F0}, we immediately obtain the following result.

\begin{pro}\label{prop:N1}
Let $\gamma \in \R$. Then, $f = \left(f_n\right)_{n \geq 0}$ solves the recurrence
\begin{equation}\label{eq:N1F0}
\mathcal{N}_{n}\left(\gamma,f\right)=-{\mathscr F}_n\left(0,\gamma,0\right), \qquad n \geq 0,
\end{equation}
with $\mathcal{N}_{n}\left(\gamma,f\right)$ defined in \eqref{eq:def_cN},
if and only if $f_0 = 0$ and  $\phi = \left(\phi_n\right)_{n \geq 0}$ \eqref{eq:phi_normalized} satisfies
\begin{equation} \label{eq:equation_phi_n}
    \phi_n = \mathcal{T}_n\left(\gamma, \phi\right), \qquad n \geq 1,
\end{equation}
where
\begin{align} \label{eq:def_Tn}
\mathcal{T}_n\left(\gamma, \phi\right) = & -\sum_{m=1}^{\lfloor \frac{n}{2}\rfloor} \frac{4^m c_m (-\gamma)^m}{D_{2m}} -\sum_{m=3}^{n}
\sum_{k=1}^{\left\lfloor\frac{m-1}{2}\right\rfloor}
4^k c_k(-\gamma)^k
\frac{D_{m-2k}}{D_m}\phi_{m-2k} \nonumber \\
&\quad+3\sum_{m=3}^{n}\frac1{D_m}
\sum_{\substack{n_0,n_1\ge1\\n_0+n_1=m-1}}
n_1D_{n_0}D_{n_1}\phi_{n_0}\phi_{n_1}
\nonumber \\
&\quad-\sum_{m=3}^{n}\frac1{D_m}
\sum_{k=2}^{\left\lfloor \frac{m}{2}\right\rfloor}
\sum_{j=1}^{k}
2^{2k-j}c_k\binom{k}{j}(-\gamma)^{k-j}\!\!\!\!\!\!\!\! \sum_{\substack{
n_0\ge0,\;n_1,\ldots,n_j\ge1\\
n_0+n_1+\cdots+n_j+2k-j=m}}\!\!\!\!
D_{n_0}\phi_{n_0}
\prod_{\ell=1}^{j}n_\ell D_{n_\ell}\phi_{n_\ell}.
\end{align}
\end{pro}

\begin{rem} \label{rem:increments}
As shown in the proof of Proposition \ref{prop:N1g},  the increments of $\phi$ verify, for $n\ge2$,
\begin{equation} \label{eq:increments_phi}
\phi_n-\phi_{n-1}=\frac{2^{n-1}g_n}{D_n}+\Delta_n\left(\gamma,\phi\right)+g_0\Theta_n\left(\gamma, \phi\right),
\end{equation}
where $\Delta_n\left(\gamma, \phi\right)$ can be decomposed into its linear, quadratic, and remaining terms ($k\geq2$) in $\phi$:
\begin{equation}\label{eq:delta_decomposition}
  \Delta_n\left(\gamma, \phi\right) = \mathcal{L}_n\left(\gamma, \phi\right) + \mathcal{Q}_n\left(\phi\right) + \mathcal{H}_n\left(\gamma, \phi\right), \qquad n \geq 2.
\end{equation}
The terms $\mathcal{L}_n$, $\mathcal{Q}_n$, $\mathcal{H}_n$, and $\Theta_n$ are defined respectively by
\begin{align*}
  \mathcal{L}_n\left(\gamma, \phi\right) &= -\sum_{k=1}^{\left\lfloor\frac{n-1}{2}\right\rfloor} 4^kc_k(-\gamma)^k\frac{D_{n-2k}}{D_n}\phi_{n-2k},\\
  \mathcal{Q}_n\left(\phi\right) &= \frac3{D_n} \sum_{\substack{n_0,n_1\geq1\\n_0+n_1=n-1}} n_1D_{n_0}D_{n_1}\phi_{n_0}\phi_{n_1},\\
  \mathcal{H}_n\left(\gamma, \phi\right) &= -\frac1{D_n} \sum_{k=2}^{\left\lfloor \frac{n}{2}\right\rfloor}\sum_{j=1}^k 2^{2k-j}c_k\binom kj(-\gamma)^{k-j} \!\!\!\!\!\!\sum_{\substack{n_0\geq0,\ n_1,\ldots,n_j\geq1\\ n_0+n_1+\cdots+n_j+2k-j=n}} D_{n_0}\phi_{n_0} \prod_{\ell=1}^j n_\ell D_{n_\ell}\phi_{n_\ell}, \\
  \Theta_n\left(\gamma, \phi\right) &= -\frac{1}{D_n} \sum_{k = 1}^{\left\lfloor \frac{n}{2} \right\rfloor} \sum_{j = 0}^{k} 2^{2k-j} c_k \binom{k}{j} (-\gamma)^{k-j}\!\!\!\!\!\! \sum_{\substack{n_1, \dots, n_j \geq 1 \\ n_1+\dots+n_j +2k-j =n}} \prod_{\ell = 1}^j n_\ell D_{n_\ell} \phi_{n_\ell}.
\end{align*}
Notice that $\mathcal{L}_2$, $\mathcal{Q}_2$ and $\mathcal{H}_2$ are empty sums, so that $\Delta_2\left(\gamma, \phi\right) = 0$. With this notation, \eqref{eq:def_Tn} simply reads
\begin{equation} \label{eq:Tn_decomposition}
\mathcal{T}_n\left(\gamma, \phi\right) = \mathcal{S}_n\left(\gamma\right) + \sum_{m = 3}^{n} \Delta_m\left(\gamma, \phi\right), \qquad \mathcal{S}_n\left(\gamma\right) = - \sum_{m = 1}^{\lfloor \frac{n}{2} \rfloor} \frac{4^m c_m (-\gamma)^m}{D_{2m}}.
\end{equation}
In particular, for $g = - {\mathscr{F}}\left(0, \gamma, 0\right)$, the first term in \eqref{eq:increments_phi} is the increment of $\mathcal{S}_n\left(\gamma\right)$, namely, for $n \geq 2$,
\begin{equation} \label{eq:increments_Sn}
\frac{2^{n-1} g_n}{D_n} = \mathcal{S}_n\left(\gamma\right) - \mathcal{S}_{n-1}\left(\gamma\right) = \begin{cases} - \dfrac{4^k c_k (-\gamma)^k}{D_{2k}}, & n = 2k, \ k \geq 1, \\[1.5ex] 0, & \mbox{otherwise}. \end{cases}
\end{equation}
\end{rem}

\begin{rem}[Lower triangular structure] \label{rem:lower_triangular_system}
    For every $g = \left(g_n\right)_{n \geq 0}$, the system $\mathcal{N}_n\left(\gamma, f\right) = g_n$, $n \geq 0$, is lower triangular: by \eqref{eq:def_cN}, its equation of index $n$ involves $f_n$ only through the term $2f_n$, and otherwise only $\gamma$, $g_n$ and $f_0, \dots, f_{n-1}$. The same holds for the systems \eqref{eq:equation_phi_n_g} and \eqref{eq:equation_phi_n}. More precisely, by the index constraints in Remark \ref{rem:increments}, for every $m \geq 2$ the quantity $\Delta_m\left(\gamma, \phi\right)$ is a polynomial in $\gamma$ and $\phi_0, \dots, \phi_{m-2}$, and $\Theta_m\left(\gamma, \phi\right)$ is a polynomial in $\gamma$ and $\phi_1, \dots, \phi_{m-1}$. Consequently, by \eqref{eq:Tn_decomposition}, $\mathcal{T}_n\left(\gamma, \phi\right)$ depends only on $\gamma$ and $\phi_0, \dots, \phi_{n-2}$, while $\mathcal{P}_n\left(\gamma, g, \phi\right)$ depends only on $\gamma$, $g_0, \dots, g_n$ and $\phi_0, \dots, \phi_{n-1}$.
\end{rem}

In view of Remark \ref{rem:lower_triangular_system}, for every $\gamma \in \R$, the system \eqref{eq:equation_phi_n} admits a unique solution $\phi = \left(\phi_n\right)_{n \geq 0}$ with $\phi_0 = 1$. We say that  $f = \left(f_n\right)_{n \geq 0}$ defined by
\[f_0 = 0, \qquad f_n = \frac{D_n \phi_n}{2^n}, \quad n \geq 1,\]
is a formal solution of \eqref{eq:N1F0}, since in general we do not know whether this solution belongs to some space $X_\Lambda$, in which we are studying the equation.

\section{Approximate solution} \label{sec:recurrence}

In this section we construct the appropriate approximate solution to initiate the fixed-point scheme.  We will fix $(\gamma_\star,f_\star)$ as a solution to  the zero-order equation,
\begin{equation}\label{eq:zeroorder}\mathcal N\left(\gamma,f\right)=-{\mathscr F}\left(0,\gamma,0\right),
\end{equation}
which by  Proposition \ref{prop:N1} is equivalent to finding a solution  to $\phi=\mathcal T\left(\gamma,\phi\right)$, with initial condition $\phi_0 = 1$, and then reconstructing $f$ from $\phi$ via \eqref{eq:phi_normalized}, with $f_0 = 0$. The purpose of this section is then to understand for which values of $\gamma$ the formal solution provided by Proposition \ref{prop:N1} (see also Remark \ref{rem:lower_triangular_system}) belongs to the space $X_\Lambda$ (for some fixed $\Lambda$ large enough), and to study the linearization at such a solution. 

First, in Subsection \ref{sec:boundedness}, we prove that the formal solution $\phi$ in Proposition \ref{prop:N1} is bounded by a constant depending only on $\gamma$, using solely the lower triangular structure of the system.

Then, in Subsection \ref{sec:compatibility}, we show that $(\phi_n)_{n\geq0}$ converges, and that its limit $\mathcal{M}_\infty\left(\gamma\right)$ must vanish for $f$ to belong to $X_\Lambda$, which corresponds to the original $\mathtt{f}\in X_{1/\varepsilon\sqrt{\Lambda}}$ (hence, analytic, since we will take $\varepsilon^2\Lambda<1$).  

Lastly, in Subsection \ref{sec:linear_operator}, we consider a zero $\gamma_\star$ of $\mathcal{M}_\infty$ and the corresponding solution $f_\star\in X_\Lambda$, and we study the linearization of the zero-order equation at that solution $(\gamma_\star, f_\star)$, with respect to both $\gamma$ and $f$. We show that it is invertible if and only if $\gamma_\star$ is a simple zero of $\mathcal{M}_\infty$.

\subsection{Boundedness} \label{sec:boundedness}

For $\Lambda\geq16$, define the comparison sequence $\left(\Phi_n\right)_{n \geq 1}$ and the threshold $N_\Lambda$ by
\begin{equation}\label{eq:profile-definition}
    \Phi_n=\max_{1\leq j\leq n} \frac{\Lambda^{\frac{j-1}{2}}}{D_j}, \qquad N_\Lambda=\min\operatorname*{arg\,max}_{j\geq1} \frac{\Lambda^{\frac{j-1}{2}}}{D_j},
\end{equation}
where we recall that $D_j=(j+1)!(j-1)!$ was defined in \eqref{eq:def_Dn}.
The following lemma summarizes several key properties of $\left(\Phi_n\right)_{n \geq 1}$. In particular, the one that will be crucial in proving the boundedness of the solution $\phi = \left(\phi_n\right)_{n \geq 0}$ of \eqref{eq:equation_phi_n} is the monotonicity: $(\Phi_n)_{n\geq1}$ increases up to $n = N_{\Lambda}$ and then remains constant. If we naively try to demonstrate by induction that $\phi$ is bounded, assuming that its coefficients up to the $\left(n-1\right)$-th are bounded by a constant depending only on $\gamma$, then the argument would fail, because the estimate for $\phi_n$ involves a new constant. 

\begin{lem}\label{lem:profile}
For every $\Lambda\geq16$,
\begin{equation}\label{eq:peak-index}
N_\Lambda=\left\lceil-1+\sqrt{1+\Lambda^{\frac{1}{2}}}\,\right\rceil\geq2, \qquad
N_\Lambda^2-1<\Lambda^{\frac{1}{2}}\leq N_\Lambda\left(N_\Lambda+2\right).
\end{equation}
Moreover,
\begin{equation}\label{eq:profile-formula}
    \Phi_n= \begin{cases} \displaystyle\frac{\Lambda^{\frac{n-1}{2}}}{D_n},& 1 \leq n \leq N_\Lambda,\\[1.5ex]
    \displaystyle\frac{\Lambda^{\frac{N_\Lambda-1}{2}}}{D_{N_\Lambda}}, &n\geq N_\Lambda,
\end{cases}
\end{equation}
and, for every $n \geq 1$,
\begin{equation}\label{eq:profile-peak-bound}
    \frac12=\Phi_1\leq \Phi_n\leq \Phi_{N_\Lambda} \leq \frac{e^{2\Lambda^{\frac{1}{4}}}}{\Lambda^{\frac{1}{2}}}.
\end{equation}
Finally, for every $n \geq 2$,
\begin{equation}\label{eq:shifted-profile}
    \frac{\Phi_{n-1}}{n+1} \leq\frac{\Phi_n}{\Lambda^{\frac{1}{4}}}.
\end{equation}
\end{lem}
\begin{proof}
    For simplicity, set
    \[
    a_n = \frac{\Lambda^{\frac{n-1}{2}}}{D_n}, \qquad n \geq 1,
    \]
    and notice that, by \eqref{eq:properties_Dn}, the ratio of two consecutive terms is given by
    \[\frac{a_{n+1}}{a_n} = \frac{\Lambda^{\frac{n}{2}}}{n!\,\left(n+2\right)!} \frac{\left(n-1\right)!\,\left(n+1\right)!}{\Lambda^{\frac{n-1}{2}}} = \Lambda^{\frac{1}{2}}\, \frac{\left(n-1\right)!}{n!}\, \frac{\left(n+1\right)!}{\left(n+2\right)!} = \frac{\Lambda^{\frac{1}{2}}}{n\left(n+2\right)}.\]
    Consider the polynomial $p\left(x\right) = x^2 + 2x - \Lambda^{\frac{1}{2}}$. It is strictly increasing on $[0, \infty)$ and has a unique positive root
    \[\rho = -1 + \sqrt{1 + \Lambda^{\frac{1}{2}}}.\]
    Since
    \[\frac{a_{n+1}}{a_n} \geq 1 \iff p\left(n\right) \leq 0 \iff n \leq \rho,\]
    it follows that the sequence $\left(a_n\right)_{n \geq 1}$ is increasing up to $\lceil \rho \rceil$ and strictly decreasing afterwards. If $\rho \not \in \N$, the maximum is uniquely attained at $\lceil \rho \rceil$; if $\rho \in \N$, then $a_\rho = a_{\rho + 1}$, so the set of maximizers is $\left\{\rho, \rho + 1\right\}$. Hence, in both cases, the smallest maximizing index is 
    \[N_{\Lambda} = \lceil \rho \rceil = \left\lceil-1+\sqrt{1+\Lambda^{\frac{1}{2}}}\right\rceil.\]
    In particular, $N_{\Lambda}$ is well defined. Since $\Lambda \geq 16$, we have $N_\Lambda \geq 2$. The monotonicity of $\left(a_n\right)_{n \geq 1}$ now yields
    \[\Phi_n = \begin{cases} a_n, & 1 \leq n \leq N_\Lambda, \\ a_{N_{\Lambda}}, & n \geq N_\Lambda, \end{cases}\]
    which proves \eqref{eq:peak-index} and \eqref{eq:profile-formula}.

    We next establish the bound \eqref{eq:profile-peak-bound}. Since $D_n \geq \left(n!\right)^2$ by \eqref{eq:properties_Dn}, we have, for every $n \geq 1$,
    \[a_n \leq \frac{\Lambda^{\frac{n-1}{2}}}{\left(n!\right)^2} = \frac{1}{\Lambda^{\frac{1}{2}}} \left(\frac{\Lambda^{\frac{n}{4}}}{n!}\right)^2 \leq \frac{e^{2\Lambda^{\frac{1}{4}}}}{\Lambda^{\frac{1}{2}}},\]
    where the last inequality follows from the definition of the exponential function
    \[\sum_{n \geq 0} \frac{\Lambda^{\frac{n}{4}}}{n!} = e^{\Lambda^{\frac{1}{4}}}.\]
    Since $\left(\Phi_n\right)_{n \geq 1}$ is nondecreasing and reaches its maximum at $N_\Lambda$, we get
    \[\Phi_1\leq \Phi_n\leq \Phi_{N_\Lambda} \leq \frac{e^{2\Lambda^{\frac{1}{4}}}}{\Lambda^{\frac{1}{2}}},\]
    and $\Phi_1 = \frac{1}{D_1} = \frac{1}{2}$. This proves \eqref{eq:profile-peak-bound}.

    It remains to show \eqref{eq:shifted-profile}. If $2 \leq n \leq N_\Lambda$, then $\Phi_n = a_n$ and $\Phi_{n-1} = a_{n-1}$, so 
    \[\frac{\Phi_{n-1}}{\left(n+1\right) \Phi_n} = \frac{a_{n-1}}{\left(n+1\right) a_n} = \frac{n-1}{\Lambda^{\frac{1}{2}}}.\]
    By \eqref{eq:peak-index}, $N_\Lambda^2 - 1\leq \Lambda^{\frac{1}{2}}$ and so $N_{\Lambda} \leq \sqrt{\Lambda^{\frac{1}{2}} + 1} \leq \sqrt{\Lambda^{\frac{1}{2}}} + \sqrt{1} = \Lambda^{\frac{1}{4}} + 1$ or equivalently $N_\Lambda - 1 \leq \Lambda^{\frac{1}{4}}$. Therefore, as $n \leq N_\Lambda$,
    \[\frac{\Phi_{n-1}}{\left(n+1\right) \Phi_n} \leq \frac{N_{\Lambda} - 1}{\Lambda^{\frac{1}{2}}} \leq \frac{\Lambda^{\frac{1}{4}}}{\Lambda^{\frac{1}{2}}} = \frac{1}{\Lambda^{\frac{1}{4}}}.\]
    If $n \geq N_\Lambda +1$, then $\Phi_{n-1} = \Phi_n = \Phi_{N_\Lambda}$, and hence
    \[\frac{\Phi_{n-1}}{\left(n+1\right) \Phi_n} = \frac{1}{n+1} \leq \frac{1}{N_\Lambda + 2}.\]
    Moreover, from \eqref{eq:peak-index}, $\Lambda^{\frac{1}{2}} \leq N_\Lambda \left(N_\Lambda +2\right) < \left(N_\Lambda + 1\right)^2$, so that $\Lambda^{\frac{1}{4}} < N_\Lambda + 1 < N_\Lambda + 2$. Consequently,
    \[\frac{\Phi_{n-1}}{\left(n+1\right) \Phi_n} \leq \frac{1}{\Lambda^{\frac{1}{4}}}.\]
    Thus, equation \eqref{eq:shifted-profile} holds for every $n \geq 2$.
\end{proof}

The proof of the boundedness of $\phi$ is done by induction. Indeed, it relies on $\mathcal{T}_n\left(\gamma, \phi\right)$ in \eqref{eq:def_Tn}. To this end, we have to estimate the factorial kernel
\[\mathcal{K}_{m, k} = \frac{1}{D_m} \sum_{\substack{n_1,\dots,n_k \geq 1 \\ n_1 + \dots + n_k = m -k}} \prod_{\ell = 1}^{k} n_\ell D_{n_\ell} \Phi_{n_\ell}, \qquad k \geq 1, \ m \geq 2k.\]
Following our convention on empty sums, we set $\mathcal K_{m, k} = 0$ whenever $m < 2k$.

\begin{pro}\label{prop:phi_n-bounded}
For any $\gamma\in\R$, there exist a unique  $\left(\phi_n\right)_{n \geq 0}$ satisfying \eqref{eq:equation_phi_n} with initial condition $\phi_0 = 1$. Moreover, there exists $\mathtt{c_I} > 1$ and $\Lambda_0 \geq 16$ (both depending only on $\gamma$) such that, for every $\Lambda \geq \Lambda_0$, the solution satisfies
\begin{equation} \label{eq:solution-profile}
    \left|\phi_n\right| \leq \mathtt{c_I} \Phi_n, \qquad n \geq 1.
\end{equation}
In particular,
\[\sup_{n \geq 0} \left|\phi_n\right| \leq \mathtt{c_I} \Phi_{N_\Lambda} \leq \mathtt{c_I} \frac{e^{2\Lambda^{\frac{1}{4}}}}{\Lambda^{\frac{1}{2}}}.\]
\end{pro}

\begin{proof}
As pointed out in Remark \ref{rem:lower_triangular_system}, the system
\begin{equation*}
\begin{aligned}
\phi_0 &= 1, \\
\phi_n &=\mathcal{T}_n\left(\gamma, \phi\right), && n \geq 1,
\end{aligned}
\end{equation*}
is lower triangular. Thus, given the initial condition $\phi_0 = 1$, it admits a unique solution $\left(\phi_n\right)_{n \geq 0}$, which depends on $\gamma$.

Set 
\begin{equation} \label{def:S_infty}
    S_{\mathrm{abs}}(\gamma) = \sum_{m \geq 1} \frac{2^{2m} \left|c_m\right| \left|\gamma\right|^m}{D_{2m}}.
\end{equation}
By the ratio test, it is easy to see that this series converges for every $\gamma \in \R$, so $S_{\mathrm{abs}}(\gamma) \in \R$. We may therefore define
\[
\mathtt{c_I} = 4\max\{1, \left|\gamma\right| + S_{\mathrm{abs}}(\gamma)\}
\]
and note that clearly $S_{\mathrm{abs}}(\gamma) \leq \left|\gamma\right| + S_{\mathrm{abs}}\left(\gamma\right) \leq \mathtt{c_I}/4$. Arguing by induction, the goal is to prove that $\left|\phi_n\right| \leq \mathtt{c_I} \Phi_n$ for all $n \geq 1$.\\
\textit{Base step.} For $n = 1$, from \eqref{eq:def_Tn} it follows that $\phi_1 = 0 \leq \mathtt{c_I} \Phi_1$, because the comparison sequence $\left(\Phi_n\right)_{n \geq 1}$ is positive (see \eqref{eq:profile-peak-bound}). For $n = 2$, \eqref{eq:def_Tn} implies $\phi_2 = \frac{4c_1 \gamma}{D_2} = -\gamma$. Since $\mathtt{c_I} \geq 4\left|\gamma\right|$ and, by \eqref{eq:profile-peak-bound}, $\Phi_2 \geq \Phi_1 = \frac{1}{2}$, we get $\left|\phi_2\right| = \left|\gamma\right| \leq \frac{\mathtt{c_I}}{4} \leq \mathtt{c_I} \Phi_2$.\\
\textit{Inductive step.} Fix $n \geq 3$ and assume that, for every $1 \leq j \leq n-1$,
\begin{equation} \label{eq:inductive_hy}
    \left|\phi_j\right|\leq \mathtt{c_I} \Phi_j.
\end{equation}
Equation \eqref{eq:Tn_decomposition} gives
\begin{equation} \label{eq:sum_of_terms}
    \left|\phi_n\right| \leq \left|\mathcal S_n\left(\gamma\right)\right| + \sum_{m=3}^n \left(\left| \mathcal{L}_m\left(\gamma, \phi\right) \right| + \left| \mathcal{Q}_m\left(\phi\right)\right| + \left|\mathcal{H}_m\left(\gamma, \phi\right)\right|\right).
\end{equation}
We estimate each term separately and then we combine the results.\\
\textbf{Step 1: First term.} As $\Phi_n \geq \frac{1}{2}$ by \eqref{eq:profile-peak-bound}, one has 
\begin{align} \label{eq:term_I}
    \left|\mathcal{S}_n\left(\gamma\right)\right| \leq \sum_{m = 1}^{\lfloor \frac{n}{2}\rfloor} \frac{4^m \left|c_m\right| \left|\gamma\right|^m}{D_{2m}} \leq S_{\mathrm{abs}}\left(\gamma\right) \leq \frac{\mathtt{c_I}}{4} \leq \frac{\mathtt{c_I}}{2} \Phi_n.
\end{align}
\textbf{Step 2: Second term.} Performing the change of variable $r = m - 2k$ and applying the induction hypothesis \eqref{eq:inductive_hy},
\begin{align*}
    \sum_{m = 3}^n \left| \mathcal{L}_m\left(\gamma, \phi\right) \right| & \leq \sum_{m = 3}^{n} \sum_{k = 1}^{\lfloor\frac{m-1}{2}\rfloor} 4^k \left|c_k\right| \left|\gamma\right|^k \frac{D_{m-2k}}{D_{m}} \left|\phi_{m-2k}\right| \leq \sum_{k \geq 1} 4^k \left|c_k\right| \left|\gamma\right|^k \sum_{r = 1}^{n-2k} \frac{D_r}{D_{r+2k}} \left|\phi_r\right| \\
    & \leq \mathtt{c_I} \sum_{k \geq 1} 4^k \left|c_k\right| \left|\gamma\right|^k \sum_{r = 1}^{n-2k} \frac{D_r}{D_{r+2k}} \Phi_r = \mathtt{c_I} \sum_{k \geq 1} \frac{4^k \left|c_k\right| \left|\gamma\right|^k}{D_{2k}} \sum_{r = 1}^{n-2k} \frac{D_r D_{2k}}{D_{r+2k}} \Phi_r.
\end{align*}
Observe that, for each fixed $k$, by Lemma \ref{lem:two-factor},
\[\Phi_{2k} \sum_{r = 1}^{n-2k} \frac{D_r D_{2k}}{D_{r+2k}} \Phi_r \leq \sum_{\substack{r, s \geq 1 \\ r+s \leq n}} \frac{D_r D_s}{D_{r+s}} \Phi_r \Phi_s \leq C_0 \Phi_n,\]
where the first inequality is obtained by keeping only the contribution corresponding to $s = 2k$. Hence, since $\Phi_{2k} = \max_{1 \leq j \leq 2k} \frac{\Lambda^{\frac{j-1}{2}}}{D_j} \geq \frac{\Lambda^{\frac{2k-1}{2}}}{D_{2k}}$ and, by \eqref{eq:properties_ck}, $\left|c_k\right| \leq \frac{3}{2}$ for every $k \geq 1$, we get
\begin{align*}
    \sum_{m = 3}^n \left|\mathcal{L}_m\left(\gamma, \phi\right)\right| \leq \mathtt{c_I} C_0 \Phi_n \sum_{k \geq 1} \frac{4^k \left|c_k\right| \left|\gamma\right|^k}{D_{2k} \Phi_{2k}} \leq \frac{3}{2} \Lambda^{\frac{1}{2}} \mathtt{c_I} C_0 \Phi_n \sum_{k \geq 1} \left(\frac{4\left|\gamma\right|}{\Lambda}\right)^k.
\end{align*}
Under the assumption that $\Lambda \geq8 \left|\gamma\right|$, the geometric series converges and is bounded by twice its first term:
\begin{equation} \label{eq:term_II}
\sum_{m = 3}^{n} \left|\mathcal{L}_m\left(\gamma, \phi\right)\right| \leq \frac{3}{2} \Lambda^{\frac{1}{2}} \mathtt{c_I} C_0 \Phi_n \frac{8\left|\gamma\right|}{\Lambda} = \frac{12 \mathtt{c_I} C_0 \left|\gamma\right|}{\Lambda^{\frac{1}{2}}} \Phi_n.
\end{equation}
\textbf{Step 3: Third term.} The inductive assumption \eqref{eq:inductive_hy} guarantees that 
\begin{align*}
    \left|\mathcal{Q}_m\left(\phi\right)\right| \leq \frac{3 \mathtt{c_I}^2}{D_m} \sum_{\substack{n_0, n_1 \geq 1 \\ n_0 + n_1 = m - 1}} n_1 D_{n_0} D_{n_1} \Phi_{n_0} \Phi_{n_1}.
\end{align*}
But, in view of \eqref{eq:properties_Dn} and \eqref{eq:shifted-profile},
\[n_1 D_{n_1} \Phi_{n_1} = \frac{D_{n_1+1}\Phi_{n_1}}{n_1 + 2} \leq \frac{D_{n_1+1} \Phi_{n_1 + 1}}{\Lambda^{\frac{1}{4}}}.\]
Thus, setting $r = n_0$ and $s = n_1 + 1$ (so $r \geq 1$, $s \geq 2$ and $r+s = m$),
\begin{align*}
    \left|\mathcal{Q}_m\left(\phi\right)\right| & \leq \frac{3 \mathtt{c_I}^2}{\Lambda^{\frac{1}{4}} D_m} \sum_{\substack{r \geq 1, \ s\geq 2 \\ r+s = m}} D_r D_s \Phi_r \Phi_s,
\end{align*}
and so, thanks to Lemma \ref{lem:two-factor}, we establish the following bound for the third term:
\begin{equation} \label{eq:term_III}
    \sum_{m = 3}^{n} \left| \mathcal{Q}_m\left(\phi\right)\right| \leq \frac{3 \mathtt{c_I}^2}{\Lambda^{\frac{1}{4}}} \sum_{\substack{r, s \geq 1 \\ r+s \leq n}} \frac{D_r D_s}{D_{r+s}} \Phi_r \Phi_s \leq \frac{3 C_0 \mathtt{c_I}^2}{\Lambda^{\frac{1}{4}}} \Phi_n.
\end{equation}
\textbf{Step 4: Fourth term.} We split the inner sum according to whether $n_0 = 0$ or $n_0 \geq 1$. Since $D_{0} \phi_0 = 1$, the application of the inductive hypothesis \eqref{eq:inductive_hy} gives
\begin{equation*}
    \sum_{m = 4}^{n} \left|\mathcal{H}_m\left(\gamma, \phi\right)\right| \leq P_1 + P_2,
\end{equation*}
with
\begin{equation*}
\begin{aligned}
P_1 &= \sum_{m = 4}^{n}\frac{1}{D_m} \sum_{k = 2}^{\left\lfloor \frac{m}{2}\right\rfloor} \sum_{j = 1}^{k} 2^{2k-j} \left|c_k\right| \binom{k}{j} \left|\gamma\right|^{k-j} \mathtt{c_I}^{j} \sum_{\substack{n_1, \dots, n_j \geq 1 \\ n_1+\dots+n_j+2k-j=m}} \prod_{\ell = 1}^{j} n_\ell D_{n_\ell} \Phi_{n_\ell},\\
P_2 &= \sum_{m = 4}^{n}\frac{1}{D_m} \sum_{k = 2}^{\left\lfloor \frac{m}{2}\right\rfloor} \sum_{j = 1}^{k} 2^{2k-j} \left|c_k\right| \binom{k}{j} \left|\gamma\right|^{k-j} \mathtt{c_I}^{j+1} \sum_{\substack{n_0, n_1, \dots, n_j \geq 1 \\ n_0 +n_1+\dots+n_j+2k-j=m}} D_{n_0} \Phi_{n_0} \prod_{\ell = 1}^{j} n_\ell D_{n_\ell} \Phi_{n_\ell}.
\end{aligned}
\end{equation*}
We further split $P_1$ distinguishing the cases $j = k $ and $j < k$:
\[P_1 = P_{1, 1} + P_{1, 2},\]
where
\begin{equation*}
\begin{aligned}
    P_{1, 1} &= \sum_{m = 4}^{n} \frac{1}{D_m} \sum_{k = 2}^{\left\lfloor \frac{m}{2} \right\rfloor} 2^k \left|c_k\right| \mathtt{c_I}^{k} \sum_{\substack{n_1, \dots, n_k \geq 1 \\ n_1+\dots+n_k = m-k}} \prod_{\ell = 1}^{k} n_\ell D_{n_\ell} \Phi_{n_\ell}, \\
    P_{1, 2} & = \sum_{m = 4}^n \frac{1}{D_m} \sum_{k = 2}^{\left\lfloor \frac{m}{2} \right\rfloor} \sum_{j = 1}^{k-1} 2^{2k-j} \left|c_k\right| \binom{k}{j} \left|\gamma\right|^{k-j} \mathtt{c_I}^{j} \sum_{\substack{n_1, \dots, n_j \geq 1 \\ n_1+\dots+n_j+2k-j=m}} \prod_{\ell = 1}^{j} n_\ell D_{n_\ell} \Phi_{n_\ell}.
\end{aligned}
\end{equation*}
On one side, due to \eqref{eq:weighted-higher-order}, we deduce that 
\begin{align*}
    P_{1, 1} & = \sum_{m = 4}^n \sum_{k = 2}^{\left \lfloor \frac{m}{2} \right\rfloor} \left|c_k\right| \left(2 \mathtt{c_I}\right)^k \mathcal{K}_{m, k} \leq \frac{3 C_0 \mathtt{c_I}^2}{\Lambda^{\frac{1}{2}}} \Phi_n.
\end{align*}
On the other side, setting $s = m-2\left(k-j\right)$ and using \eqref{eq:higher-order} for $j \geq 2$ and \eqref{eq:one-factor} for $j = 1$, which give $\mathcal{K}_{s, j} \leq C_0^{j-1} \Lambda^{-\frac{j}{4}} \Phi_s$ by the positivity of the factorial kernel, 
\begin{align*}
    P_{1, 2} & = \sum_{m = 4}^{n} \frac{1}{D_m} \sum_{k = 2}^{\left \lfloor \frac{m}{2} \right \rfloor} \sum_{j = 1}^{k-1} 2^{2k-j} \left|c_k\right| \binom{k}{j} \left|\gamma\right|^{k-j} \mathtt{c_I}^j D_{m-2\left(k-j\right)} \mathcal{K}_{m-2\left(k-j\right), j} \\
    & = \sum_{k = 2}^{\left\lfloor \frac{n}{2} \right\rfloor} \sum_{j = 1}^{k-1} 2^{2k-j} \left|c_k\right| \binom{k}{j} \left|\gamma\right|^{k-j} \mathtt{c_I}^{j} \sum_{s = 2j}^{n-2\left(k-j\right)} \frac{D_s}{D_{s+2\left(k-j\right)}} \mathcal{K}_{s, j} \\
    & \leq \sum_{k = 2}^{\left\lfloor \frac{n}{2} \right\rfloor} \sum_{j = 1}^{k-1} 2^{2k-j} \left|c_k\right| \binom{k}{j} \left|\gamma\right|^{k-j} \frac{\mathtt{c_I}^j C_0^{j-1}}{\Lambda^{\frac{j}{4}}} \sum_{s = 2j}^{n-2\left(k-j\right)} \frac{D_s}{D_{s+2\left(k-j\right)}} \Phi_s.
\end{align*}
Now, we multiply and divide by $D_{2\left(k-j\right)} \Phi_{2\left(k-j\right)}$, we notice that, by definition of the comparison sequence, $D_{2\left(k-j\right)} \Phi_{2\left(k-j\right)} \geq \Lambda^{k-j-\frac{1}{2}}$ and we apply Lemma \ref{lem:two-factor}, obtaining
\[P_{1, 2} \leq \Phi_n \sum_{k = 2}^{\left\lfloor \frac{n}{2} \right\rfloor} \sum_{j = 1}^{k-1} 2^{2k-j} \left|c_k\right| \binom{k}{j} \left|\gamma\right|^{k-j} \left(\frac{C_0 \mathtt{c_I}}{\Lambda^{\frac{1}{4}}}\right)^j \Lambda^{\frac{1}{2} - \left(k-j\right)}.\]
Since $\left|c_k\right| \leq \frac{3}{2}$ for all $k \geq 1$, by \eqref{eq:properties_ck}, and $2^{2k-j} \binom{k}{j} \leq 2^{2k-j} 2^k = 8^{k-j} 4^j$, 
\begin{align*}
    P_{1, 2} & \leq \frac{3}{2} \Lambda^{\frac{1}{2}} \Phi_n \sum_{k \geq 2} \sum_{j = 1}^{k-1} \left(\frac{8\left|\gamma\right|}{\Lambda}\right)^{k-j} \left(\frac{4C_0\mathtt{c_I}}{\Lambda^{\frac{1}{4}}}\right)^j = \frac{3}{2} \Lambda^{\frac{1}{2}} \Phi_n \sum_{t \geq 1} \left(\frac{8\left|\gamma\right|}{\Lambda}\right)^t \sum_{j \geq 1} \left(\frac{4C_0 \mathtt{c_I}}{\Lambda^{\frac{1}{4}}}\right)^j,
\end{align*}
where we have performed the change of index $t = k - j$. Therefore, whenever $\Lambda \geq 16\left|\gamma\right|$ and $\Lambda^{\frac{1}{4}} \geq 8 C_0 \mathtt{c_I}$, the series converge and can be bounded by twice their respective first terms:
\[P_{1, 2} \leq \frac{3}{2} \Lambda^{\frac{1}{2}} \Phi_n \frac{16 \left|\gamma\right|}{\Lambda} \frac{8 C_0 \mathtt{c_I}}{\Lambda^{\frac{1}{4}}} = \frac{192 C_0 \mathtt{c_I} \left|\gamma\right|}{\Lambda^{\frac{3}{4}}}\Phi_n.\]
Concerning $P_2$, we define $s=m-2\left(k-j\right)-n_0$. Then, $s \geq 2j$, because $n_\ell \geq 1$, the index constraint reads $n_1+\dots+n_j =s-j$ while the expression of $P_2$ becomes
\[P_2 =\sum_{m = 4}^{n} \frac{1}{D_m} \sum_{k = 2}^{\left\lfloor \frac{m}{2} \right\rfloor} \sum_{j = 1}^{k} 2^{2k-j} \left|c_k\right| \binom{k}{j} \left|\gamma\right|^{k-j} \mathtt{c_I}^{j+1} \sum_{\substack{n_0 \geq 1, \ s \geq 2j \\ n_0 + s = m-2\left(k-j\right)} } D_{n_0} \Phi_{n_0}D_s\mathcal{K}_{s, j}.\]
Equation \eqref{eq:higher-order}, together with \eqref{eq:one-factor} for $j = 1$, then yields
\[P_2 \leq \sum_{m = 4}^{n} \frac{1}{D_m} \sum_{k = 2}^{\left\lfloor \frac{m}{2} \right\rfloor} \sum_{j = 1}^{k} 2^{2k-j} \left|c_k\right| \binom{k}{j} \left|\gamma\right|^{k-j} \frac{C_0^{j-1}\mathtt{c_I}^{j+1}}{\Lambda^{\frac{j}{4}}} \sum_{\substack{n_0 \geq 1, \  s \geq 2j \\ n_0 + s = m-2\left(k-j\right)} } D_{n_0} \Phi_{n_0}D_s\Phi_s.\]
We now exchange the order of summation and set $t = m -2\left(k-j\right)$. Hence, 
\begin{align*}
    P_2 & \leq \sum_{k = 2}^{\left\lfloor \frac{n}{2} \right\rfloor} \sum_{j = 1}^{k} 2^{2k-j} \left|c_k\right| \binom{k}{j} \left|\gamma\right|^{k-j} \frac{C_0^{j-1}\mathtt{c_I}^{j+1}}{\Lambda^{\frac{j}{4}}}  \sum_{t = 2j+1}^{n-2\left(k-j\right)} \frac{1}{D_{t+2\left(k-j\right)}} \sum_{\substack{n_0 \geq 1, \ s \geq 2j \\ n_0 + s = t} } D_{n_0} \Phi_{n_0}D_s\Phi_s \\
    & \leq \sum_{k = 2}^{\left\lfloor \frac{n}{2} \right\rfloor} \sum_{j = 1}^{k} 2^{2k-j} \left|c_k\right| \binom{k}{j} \left|\gamma\right|^{k-j} \frac{2C_0^{j-1}\mathtt{c_I}^{j+1}}{\Lambda^{\frac{j}{4}} D_{2\left(k-j\right)+1}}  \sum_{t = 2j+1}^{n-2\left(k-j\right)} \sum_{\substack{n_0 \geq 1, \ s \geq 2j \\ n_0 + s = t} } \frac{D_{n_0}D_s}{D_{n_0+s} }\Phi_{n_0}\Phi_s \\
    & = \sum_{k = 2}^{\left\lfloor \frac{n}{2} \right\rfloor} \sum_{j = 1}^{k} 2^{2k-j} \left|c_k\right| \binom{k}{j} \left|\gamma\right|^{k-j} \frac{2C_0^{j-1}\mathtt{c_I}^{j+1}}{\Lambda^{\frac{j}{4}} D_{2\left(k-j\right)+1}} \sum_{\substack{n_0 \geq 1, \ s \geq 2j \\ n_0 + s \leq n-2\left(k-j\right)} } \frac{D_{n_0}D_s}{D_{n_0+s} }\Phi_{n_0}\Phi_s \\
    & \leq \sum_{k = 2}^{\left\lfloor \frac{n}{2} \right\rfloor} \sum_{j = 1}^{k} 2^{2k-j} \left|c_k\right| \binom{k}{j} \left|\gamma\right|^{k-j} \frac{2C_0^{j-1}\mathtt{c_I}^{j+1}}{\Lambda^{\frac{j}{4}} D_{2\left(k-j\right)+1}} \sum_{\substack{n_0, s \geq 1 \\ n_0 + s \leq n} } \frac{D_{n_0}D_s}{D_{n_0+s} }\Phi_{n_0}\Phi_s.
\end{align*}
Indeed, as $t \geq 1$, by \eqref{eq:properties_Dn},
\begin{align*}
    \frac{D_{t+2\left(k-j\right)}}{D_t} & = \prod_{q = 0}^{2\left(k-j\right)-1} \left(t+q\right)\left(t+q+2\right) \geq \prod_{q = 0}^{2\left(k-j\right)-1} \left(q+1\right)\left(q+3\right) \\
    & = \frac{\left(2\left(k-j\right)\right)!\left(2\left(k-j\right)+2\right)!}{2} = \frac{D_{2\left(k-j\right)+1}}{2}.
\end{align*}
Applying Lemma \ref{lem:two-factor} and using $\left|c_k\right| \leq \frac{3}{2}$ (see \eqref{eq:properties_ck}) together with $2^{2k-j} \binom{k}{j} \leq 8^{k-j} 4^j$, we have
\begin{align*}
    P_2 & \leq \Phi_n \sum_{k \geq 2} \sum_{j = 1}^k 2^{2k-j} \left|c_k\right| \binom{k}{j} \left|\gamma\right|^{k-j} \frac{2 C_0^j \mathtt{c_I}^{j+1}}{\Lambda^{\frac{j}{4}}   D_{2\left(k-j\right)+1}} \\
    & \leq 3 \mathtt{c_I} \Phi_n \sum_{k \geq 2} \sum_{j = 1}^k \frac{\left(8\left|\gamma\right|\right)^{k-j}}{D_{2\left(k-j\right)+1}} \left(\frac{4C_0\mathtt{c_I}}{\Lambda^{\frac{1}{4}}}\right)^j \\
    & \leq 3 \mathtt{c_I} \Phi_n \sum_{r \geq 0} \frac{\left(8\left|\gamma\right|\right)^r}{D_{2r+1}} \sum_{j \geq 1} \left(\frac{4C_0 \mathtt{c_I}}{\Lambda^{\frac{1}{4}}}\right)^j.
\end{align*}
Since $D_{2r+1}=\left(2r+2\right)!\,\left(2r\right)!\geq2\,r!$, we have
\[ \sum_{r\geq0}\frac{\left(8\left|\gamma\right|\right)^r}{D_{2r+1}}\leq\frac12\sum_{r\geq0}\frac{\left(8\left|\gamma\right|\right)^r}{r!}=\frac{e^{8\left|\gamma\right|}}{2},
\]
and thus 
\[P_2\leq3\mathtt{c_I}\Phi_n\frac{e^{8\left|\gamma\right|}}{2}\frac{8C_0\mathtt{c_I}}{\Lambda^{\frac14}}=\frac{12C_0e^{8\left|\gamma\right|}\mathtt{c_I}^2}{\Lambda^{\frac14}}\Phi_n,
\]
where, as before, we bounded the geometric series by twice its first term, under the assumption $\Lambda^{\frac{1}{4}} \geq 8 C_0 \mathtt{c_I}$. We just point out that the factorial growth of $D_{2r+1}$ is essential here: it allows us to sum over $k$ without any restriction on $\gamma$. \\
Finally, collecting the three estimates above we conclude that
\begin{equation} \label{eq:term_IV}
    \sum_{m = 4}^n \left| \mathcal{H}_m\left(\gamma, \phi\right)\right| \leq \left(\frac{3C_0 \mathtt{c_I}^2}{\Lambda^{\frac{1}{2}}} + \frac{192 C_0 \mathtt{c_I} \left|\gamma\right|}{\Lambda^{\frac{3}{4}}}  + \frac{12C_0e^{8\left|\gamma\right|}\mathtt{c_I}^2}{\Lambda^{\frac14}}\right) \Phi_n.
\end{equation}
\textbf{Step 5: Conclusion.} Define
\[\Lambda_0 = \left(4 C_0 \mathtt{c_I} \left(18 + 12 e^{8\left|\gamma\right|}\right)\right)^4.\]
Since $C_0 \geq 1$ and $\mathtt{c_I} \geq 4$, we have $\Lambda_0^{\frac{1}{4}} \geq 480$, so $\Lambda_0 \geq 16$; moreover $\Lambda_0^{\frac{1}{4}} \geq 8 C_0 \mathtt{c_I}$ and, by definition of $\mathtt{c_I}$, we have $\Lambda_0 \geq \Lambda_0^{\frac{1}{4}} \geq 72 \mathtt{c_I} \geq 16 \left|\gamma\right|$, so all the conditions needed above ($\Lambda \geq 8 \left|\gamma\right|$ in the second step, $\Lambda^{\frac{1}{4}} \geq 8 C_0 \mathtt{c_I}$ and  $\Lambda \geq 16 \left|\gamma\right|$ in the fourth step) hold for every $\Lambda \geq \Lambda_0$. In particular, for any $\Lambda \geq \Lambda_0$, plugging \eqref{eq:term_I}, \eqref{eq:term_II}, \eqref{eq:term_III} and \eqref{eq:term_IV} into \eqref{eq:sum_of_terms}, we get
\begin{align*}
    \left|\phi_n\right| & \leq \frac{\mathtt{c_I}}{2} \Phi_n + \frac{C_0 \mathtt{c_I}}{\Lambda^{\frac{1}{4}}}\left(6\left|\gamma\right| + 3 \mathtt{c_I} + \frac{3}{2} \mathtt{c_I} + 48 \left|\gamma\right| + 12 e^{8\left|\gamma\right|} \mathtt{c_I}\right) \Phi_n \\
    & \leq \frac{\mathtt{c_I}}{2} \Phi_n + \frac{C_0 \mathtt{c_I}^2\left(18 + 12 e^{8 \left|\gamma\right|} \right)}{\Lambda^{\frac{1}{4}}} \Phi_n.
\end{align*}
Here we first used that $\Lambda \geq 16$, which implies $\Lambda^{-\frac{1}{2}} \leq \frac{1}{2} \Lambda^{-\frac{1}{4}}$ and $\Lambda^{-\frac{3}{4}} \leq \frac{1}{4} \Lambda^{-\frac{1}{4}}$, and second that $\left|\gamma\right| \leq \frac{\mathtt{c_I}}{4}$, which follows from the definition of $\mathtt{c_I}$. Since, for $\Lambda \geq \Lambda_0$,
\[\frac{C_0 \mathtt{c_I}\left(18+12e^{8\left|\gamma\right|}\right)}{\Lambda^{\frac{1}{4}}} \leq \frac{1}{4},\]
we conclude that 
\[\left|\phi_n\right| \leq \frac{\mathtt{c_I}}{2} \Phi_n + \frac{\mathtt{c_I}}{4} \Phi_n = \frac{3\mathtt{c_I}}{4} \Phi_n \leq \mathtt{c_I}\Phi_n,\]
which completes the induction.
\end{proof}

\begin{rem} \label{rem:convergence_series}
    The proof of Proposition \ref{prop:phi_n-bounded} shows, in particular, that for every $\gamma \in \R$, if $\phi = \phi\left(\gamma\right)$ denotes the unique solution of \eqref{eq:equation_phi_n} with initial condition $\phi_0 = 1$, then the series
    \[\mathcal{S}_\infty\left(\gamma\right) = \lim_{n \to \infty} \mathcal{S}_n\left(\gamma\right) = - \sum_{m \geq 1} \frac{2^{2m} c_m (-\gamma)^m}{D_{2m}}, \qquad \sum_{m \geq 3} \Delta_m\left(\gamma, \phi\right),\]
    are absolutely convergent.
\end{rem}

\subsection{Compatibility condition and decay} \label{sec:compatibility}

In Proposition \ref{prop:phi_n-bounded} we proved that, for every $\gamma \in \R$, the solution $\phi = \phi\left(\gamma\right)$ of the recurrence \eqref{eq:equation_phi_n} is bounded.  However, the corresponding $f$ does not, in general, belong to any space $X_\Lambda$, whose elements are required to be sequences with at most exponential growth. In this subsection we show that, since $\gamma$ is a free parameter, we may choose it so that the entries $\phi_n$ exhibit super-factorial decay, thereby guaranteeing that $f$ belongs to $X_\Lambda$ (for some $\Lambda$ large).

Let us define
\begin{equation*}
    \mathcal{M}_\infty(\gamma) = \lim_{n \to \infty} \phi_n,
\end{equation*}
whose existence follows from \eqref{eq:Tn_decomposition} and Remark \ref{rem:convergence_series}, and we can write
 \[
 \mathcal{M}_\infty(\gamma) = \mathcal{S}_\infty\left(\gamma\right) + \sum_{m \geq 3} \Delta_m\left(\gamma, \phi\right).
 \]
Moreover, when the associated $f = \left(f_n\right)_{n \geq 0} \in X_\Lambda$ then we automatically get
  \[\left|\phi_n\right| = \frac{2^{n} \left|f_n\right|}{D_n} = \frac{2^{n} \Lambda^{\frac{n}{2}}}{D_n\left(n+1\right)^2} \frac{\left(n+1\right)^2\left|f_n\right|}{\Lambda^{\frac{n}{2}}} \to 0, \qquad n \to \infty.
  \]
Therefore, $\mathcal{M}_\infty(\gamma) = 0$ is a necessary condition for $f$ to be in $X_\Lambda$. We hence have a compatibility condition,
    \begin{equation} \label{eq:compatibility_condition}
        \mathcal{M}_\infty(\gamma)= 0.
    \end{equation}

\begin{rem} \label{rem:M_vs_compatibility}
    By the lower triangular structure of the system \eqref{eq:equation_phi_n} with initial condition $\phi_0=1$ (see Remark \ref{rem:lower_triangular_system}), each entry $\phi_n$ is recursively determined by $\gamma$ and the preceding entries $\phi_0, \dots, \phi_{n-2}$, thus $\phi_n$ is determined by $\gamma$. We will denote $\phi_n=\mathcal{M}_n(\gamma)$ to emphasize this fact.

    Then, whenever the compatibility condition holds, each entry $\phi_n$ can be written as:
    \begin{equation} \label{eq:tail_formula}
    \phi_n=-\sum_{m\geq n+1}\left(\mathcal{S}_m\left(\gamma\right) - \mathcal{S}_{m-1}\left(\gamma\right)+\Delta_m\left(\gamma,\phi\right)\right),\qquad n\geq1,
    \end{equation}
    which converges absolutely by Remark \ref{rem:convergence_series}.

    Furthermore, it is worth noticing that, by induction, the map $\mathcal{M}_n : \R \to \R$ is continuously differentiable and, by the chain rule, it holds
    \begin{equation} \label{eq:Mn'}
        \begin{aligned}
            \mathcal{M}_0'\left(\gamma\right) &= 0,\\
            \mathcal{M}_n'\left(\gamma\right) &= \partial_\gamma \mathcal{T}_n\left(\gamma, \mathcal{M}\left(\gamma\right)\right) + \partial_\phi \mathcal{T}_n\left(\gamma, \mathcal{M}\left(\gamma\right)\right)\left[\mathcal{M}'\left(\gamma\right)\right], && n \geq 1.
        \end{aligned}
    \end{equation}
    Moreover, it is not hard to prove that the sequence $(\mathcal{M}_n'(\gamma))_{n \geq 0}$ converges, and the convergence is uniform on compact subsets of $\R$, hence $\mathcal{M}_\infty(\gamma)$ is continuously differentiable and
    $\lim_{n \to \infty} \mathcal{M}_n'(\gamma) = \mathcal{M}_\infty'(\gamma)$.
\end{rem}

We next show that for every $\gamma$ satisfying the compatibility condition, the corresponding solution $f = f(\gamma)=(f_n(\gamma))_{n\geq1}$ of the system \eqref{eq:equation_phi_n} has at most exponential growth.

\begin{pro} \label{pro:factorial-decay}
    Let $\gamma \in \R$ and let $\left(\phi_n\right)_{n \geq 0}$ be the unique solution of \eqref{eq:equation_phi_n} with initial condition $\phi_0 = 1$. If $\mathcal{M}_\infty\left(\gamma\right) = 0$, then there exist constants $C, A > 0$ (depending only on $\gamma$) such that
    \begin{equation} \label{eq:factorial-decay}
        \left|\phi_n\right|\leq C \frac{A^n}{D_n}, \qquad n \geq 1.
    \end{equation}
As a conclusion, $f$ belongs to $X_\Lambda$ for some $\Lambda > 0$ if and only if $\mathcal{M}_\infty\left(\gamma\right) = 0$. 
\end{pro}

\begin{proof}

By Proposition \ref{prop:phi_n-bounded}, we have that $(\phi_n)_{n\geq1}$ is bounded. Let us define
\begin{equation*}
    M=\max\{1,|\gamma|,\sup_{n\geq0}|\phi_n|\}.
\end{equation*}
Thanks to the compatibility condition on $\gamma$, formula \eqref{eq:tail_formula} can be used to define a map for $\phi_{\geq N}=(\phi_n)_{n\geq N}$ with the first $N$ coefficients fixed. 
Indeed, let $N\geq3$, let $u=(u_n)_{n\geq N}$ and define
\begin{equation*}
    \phi_n^u=
    \begin{cases}
        \phi_n, &0\leq n<N,\\
        u_n, &n\geq N.
    \end{cases}
\end{equation*}
From \eqref{eq:tail_formula}, we define
\begin{equation}\label{eq:S_fixed}
    (\mathcal{A}(u))_n=-\sum_{m\geq n+1}\left(\mathcal{S}_m\left(\gamma\right) - \mathcal{S}_{m-1}\left(\gamma\right)+\Delta_m\left(\gamma,\phi^u\right)\right),\qquad n\geq N,
\end{equation}
so that, by \eqref{eq:tail_formula}, $\phi_{\geq N}$ is a fixed point of $\mathcal{A}$. Moreover, we next show that it is unique in the closed ball $\|u\|_{\infty}=\sup_{n\geq N}|u_n|\leq M$. In fact, for $\|u\|_{\infty}$, $\|v\|_{\infty}\leq M$, we can apply Lemma \ref{lem:uniform-tail-majorant} to $\phi^u$, $\phi^v$, which by definition coincide for $n<N$, to obtain that there exists a nonnegative summable $(L_m)_{m>N}$ such that
\begin{equation*}
\begin{aligned}
    \|\mathcal{A}(u)\|_{\infty}&\leq \sum_{m>N}(|\mathcal{S}_m(\gamma)-\mathcal{S}_{m-1}(\gamma)|+L_m\big),\\
    \|\mathcal{A}(u)-\mathcal{A}(v)\|_\infty&\leq \Big(\sum_{m>N}L_m\Big)\|u-v\|_\infty.
\end{aligned}
\end{equation*}
The increments of $\mathcal S_m$ are also absolutely summable by \eqref{eq:increments_Sn}.  Therefore, for sufficiently large $N$, we have that $\mathcal{A}$ maps the closed ball $\|u\|_{\infty}\leq M$ into itself and with Lipschitz constant at most $1/2$, so $\phi_{\geq N}$ is the unique fixed-point in that ball.

Next, we show that it must have the desired decay. Define the norm
\begin{equation*}
    \begin{aligned}
        \|u\|_{N}=\sum_{n\geq N}nD_n|u_n|r_N^n, \qquad r_N=\frac{2}{N^2},
    \end{aligned}
\end{equation*}
which encodes the decay, and the set
\begin{equation*}
    \begin{aligned}
        K_N=\{u:\|u\|_\infty\leq M,\,\|u\|_N\leq 1\}.
    \end{aligned}
\end{equation*}
We will now show that $\mathcal{A}$ maps $K_N$ into itself and that it is a contraction in the supremum norm, which implies that it has a fixed point in $K_N$. By uniqueness in the ball, this fixed point must be $\phi_{\geq N}$, which would conclude the proof.

We denote
\begin{equation}\label{eq:def_frak_ab}
    \mathfrak a_r(v)=\sum_{n\geq1}D_n|v_n|r^n,\qquad
    \mathfrak b_r(v)=\sum_{n\geq1}nD_n|v_n|r^{n+1}.
\end{equation}
Let $v_0=1$ and  suppose for the moment that $4|\gamma|r^2+2\mathfrak b_r(v)\leq1/2$.
We recall from Remark \ref{rem:increments} the decomposition $\Delta_m=\mathcal L_m+\mathcal Q_m+\mathcal H_m$ and in the following we write for clarity $\mathcal{S}_m=\mathcal{S}_m(\gamma)$.
By \eqref{eq:increments_Sn}, 
$\mathcal{S}_m-\mathcal{S}_{m-1}$ contributes only for $m=2k$, and we have
\begin{equation*}
\begin{aligned}
    \sum_{m\geq2} D_m r^m
    \big|\mathcal{S}_m-\mathcal{S}_{m-1}\big|
    &= \sum_{k\geq1} D_{2k} r^{2k}
       \frac{4^k |c_k|\,|\gamma|^k}{D_{2k}} \\
    &= \sum_{k\geq1} |c_k| \big(4|\gamma|r^2\big)^k.
\end{aligned}
\end{equation*}
In the linear
term $m=2k+n_0$ with $n_0\geq1$, so summing over $n_0$ gives the
additional factor $\mathfrak{a}_r(v)$,
\begin{equation*}
    \begin{aligned}
      \sum_{m\geq2}D_m r^m
    \big(|\mathcal{S}_m-\mathcal{S}_{m-1}|
          +|\mathcal{L}_m(\gamma,v)|\big)
    \leq \big(1+\mathfrak{a}_r(v)\big)
         \sum_{k\geq1}|c_k|(4|\gamma|r^2)^k.    
    \end{aligned}
\end{equation*}
For the quadratic term, the constraint $m=n_0+n_1+1$ gives
\begin{equation*}
\begin{aligned}
    \sum_{m\geq2}D_m r^m|\mathcal{Q}_m(v)|
    &\leq 3\sum_{n_0,n_1\geq1}
       D_{n_0}|v_{n_0}|r^{n_0}\,
       n_1D_{n_1}|v_{n_1}|r^{n_1+1}\\
    &=3\mathfrak{a}_r(v)\mathfrak{b}_r(v).
\end{aligned}
\end{equation*}
For $\mathcal{H}_m$, fix $k\geq2$ and $1\leq j\leq k$. Since
$m=n_0+n_1+\cdots+n_j+2k-j$, we have
\begin{equation}\label{eq:index_constraint_power}
    r^m=r^{n_0}\prod_{\ell=1}^{j}r^{n_\ell+1}\,(r^2)^{k-j}.
\end{equation}
After summing in $m$, each tuple $n_0\geq0$, $n_1,\ldots,n_j\geq1$
occurs once. The sum over $n_0$ gives $1+\mathfrak{a}_r(v)$, since
$D_0v_0=1$, and the sum over each $n_\ell$ gives $\mathfrak{b}_r(v)$.
Using $2^{2k-j}=4^{k-j}2^j$, we obtain
\begin{equation*}
    \sum_{m\geq2}D_m r^m|\mathcal{H}_m(\gamma,v)|
    \leq \big(1+\mathfrak{a}_r(v)\big)
         \sum_{k\geq2}|c_k|\sum_{j=1}^{k}\binom{k}{j}
         (4|\gamma|r^2)^{k-j}\big(2\mathfrak{b}_r(v)\big)^j.
\end{equation*}
The inner sum starts at $j=1$, so the binomial theorem gives
\begin{equation*}
    \sum_{j=1}^{k}\binom{k}{j}
    (4|\gamma|r^2)^{k-j}\big(2\mathfrak{b}_r(v)\big)^j
    =\big(4|\gamma|r^2+2\mathfrak{b}_r(v)\big)^k
     -(4|\gamma|r^2)^k.
\end{equation*}
Combining the three estimates yields
\begin{equation}\label{eq:weighted-increments}
\begin{aligned}
    \sum_{m\geq2}D_m r^m
       \big(|\mathcal{S}_m-\mathcal{S}_{m-1}|
             +|\Delta_m(\gamma,v)|\big)&\leq
       \big(1+\mathfrak{a}_r(v)\big)
       \sum_{k\geq1}|c_k|(4|\gamma|r^2)^k
       +3\mathfrak{a}_r(v)\mathfrak{b}_r(v)\\
    &\quad+\big(1+\mathfrak{a}_r(v)\big)\sum_{k\geq2}|c_k|\left[\bigl(4|\gamma|r^2+2\mathfrak{b}_r(v)\bigr)^k-(4|\gamma|r^2)^k\right].
\end{aligned}
\end{equation}
By \eqref{eq:properties_ck}, the first series on the right is bounded
by $C|\gamma|r^2$. For the last series,
Lemma~\ref{lem:binomial-increment} and the same bound on $|c_k|$ give
\begin{equation*}
\begin{aligned}
    \sum_{k\geq2}|c_k|[\big(4|\gamma|r^2+2\mathfrak{b}_r(v)\big)^k-(4|\gamma|r^2)^k]&\leq 2\mathfrak{b}_r(v)
       \sum_{k\geq2}k|c_k|
       \big(4|\gamma|r^2+2\mathfrak{b}_r(v)\big)^{k-1}\\
    &\quad\leq C\mathfrak{b}_r(v)
       \big(4|\gamma|r^2+2\mathfrak{b}_r(v)\big).
\end{aligned}
\end{equation*}
Now let $u\in K_N$ and take $v=\phi^u$, $r=r_N$. For the indices
below $N$, Lemma~\ref{lem:initial_segment} gives
\[
    \sum_{n=1}^{N-1}(n+1)D_n|\phi_n|r_N^n\leq CMr_N.
\]
For $n\geq N$, we have $\phi_n^u=u_n$, and therefore
\[
    \sum_{n\geq N}D_n|u_n|r_N^n\leq\frac{\|u\|_N}{N},
    \qquad
    \sum_{n\geq N}nD_n|u_n|r_N^{n+1}=r_N\|u\|_N.
\]
Since $\|u\|_N\leq1$, it follows that
\[
    \mathfrak{a}_{r_N}(\phi^u)
    \leq CMr_N+\frac1N\leq\frac{C}{N},\qquad
    \mathfrak{b}_{r_N}(\phi^u)
    \leq r_N(CMr_N+1)\leq\frac{C}{N^2},
\]
where $C$ depends only on $\gamma$. Moreover,
$4|\gamma|r_N^2=16|\gamma|/N^4$, so
\[
    4|\gamma|r_N^2+2\mathfrak{b}_{r_N}(\phi^u)\leq\frac12
\]
for $N$ sufficiently large. The three terms on the right of
\eqref{eq:weighted-increments} are then bounded by $C/N^4$, $C/N^3$
and $C/N^4$, respectively. Since $r_NN^2=2$, the first estimate in
Lemma~\ref{lem:weighted-tail} applies to the tail in \eqref{eq:S_fixed}
and yields, for sufficiently large $N$,
\[
    \|\mathcal{A}(u)\|_N
    \leq N\sum_{m>N}D_m r_N^m
       \big(|\mathcal{S}_m-\mathcal{S}_{m-1}|
             +|\Delta_m(\gamma,\phi^u)|\big)
    \leq\frac{C}{N^2}<1.
    \]
\end{proof}

\subsection{Study of the linear operator} \label{sec:linear_operator}

In the previous subsection we have seen that the solutions of \eqref{eq:N1F0} belonging to some $X_\Lambda$ are in one-to-one correspondence with the real zeros of $\mathcal{M}_\infty(\gamma)$. In this section we study the linearization around such an approximate solution $(\gamma_\star, f_\star)$, where $\mathcal{M}_\infty\left(\gamma_\star\right)=0$, and $f_\star = \left(f_{\star, n}\right)_{n \geq 0}$ is the unique solution of \eqref{eq:N1F0} with $f_{\star,0} = 0$ associated to this value of $\gamma_\star$. 
In Section \ref{sec:fixed-point}, we will look for solutions to the equation $\mathscr{F}\left(\varepsilon, \gamma, f\right) = 0$ as small perturbations $(\gamma_\star + \widetilde{\gamma}, f_\star + \widetilde{f})$ by means of a fixed-point argument, for which we need the invertibility of the linearization of the leading part ${\mathscr{F}}\left(0, \gamma, 0\right) + \mathcal{N}\left(\gamma, f\right)$ of $\mathscr{F}$ at $\left(\gamma_\star, f_\star\right)$, that is, of the linear operator $\mathscr{L}:\R \times X_\Lambda\to Y_\Lambda$ defined by
\begin{equation}\label{def:L}
    \mathscr{L}[\widetilde{\gamma},\widetilde{f}]=(\partial_\gamma+\partial_f)\{{\mathscr{F}}\left(0,\gamma_\star,0\right)+\mathcal{N}(\gamma_\star,f_\star)\}[\widetilde{\gamma},\widetilde{f}].
\end{equation}

Proceeding  similarly as in Proposition \ref{prop:nonlinear-expansion}, we can prove the following lemma.

\begin{lem} \label{lem:L_bounded}
    There exists a constant $C > 0$ such that, for sufficiently large $\Lambda$ and every $(\widetilde{\gamma}, \widetilde{f}) \in \R \times X_\Lambda$, $\mathscr{L}[\widetilde{\gamma}, \widetilde{f}]$ belongs to $Y_\Lambda$ and
    \begin{equation} \label{eq:L_bounded}
        \|\mathscr{L}[\widetilde{\gamma}, \widetilde{f}]\|_{Y_\Lambda} \leq C (|\widetilde{\gamma}| + \|\widetilde{f}\|_{X_\Lambda}) .
    \end{equation}
\end{lem}

To characterize the invertibility of $\mathscr{L}$, we will see that, for a fixed $\widetilde{\gamma}$ the equation $\mathscr{L}[\widetilde{\gamma}, \widetilde{f}]=g$ admits a unique formal solution $\widetilde{f}$, by the lower triangular structure of the system, but this solution belongs to $X_\Lambda$ only if a scalar condition is satisfied (which is the linear counterpart of the compatibility condition \eqref{eq:compatibility_condition}).  The role of $\widetilde{\gamma}$ is precisely to fulfill this condition, and it will turn out that this is possible if and only if $\gamma_\star$ is actually a simple zero of $\mathcal{M}_\infty$, that is, $\mathcal{M}_\infty'(\gamma_\star)\neq 0.$ 

\begin{pro} \label{prop:invertibility_lin_op}
For $\Lambda$ sufficiently large, the linear operator $\mathscr{L}:\R \times X_\Lambda\to Y_\Lambda$ defined by \eqref{def:L}
is invertible, with bounded inverse, if and only if
\begin{equation}\label{condition:invert}
   \mathcal{M}_\infty'\left(\gamma_\star\right)\neq 0.
\end{equation}
\end{pro}
Before proceeding with the proof of this proposition, we state several auxiliary lemmas for its proof. Since their proofs follow mostly as in previous results, we only indicate the needed adaptations and leave the details for the reader for convenience in exposition.

\begin{rem} \label{rem:der}
In this remark, we provide all the derivatives needed in the expression of $\mathscr{L}$.   From \eqref{eq:Tn_decomposition} and \eqref{eq:delta_decomposition}, we get
    \[\partial_\gamma\mathcal{T}_n\left(\gamma, \phi\right) = \mathcal{S}_n'\left(\gamma\right) + \sum_{m = 3}^{n} \left(\partial_\gamma \mathcal{L}_m\left(\gamma, \phi\right) + \partial_\gamma \mathcal{H}_m\left(\gamma, \phi\right)\right),\]
    where
    \begin{align*}
        \mathcal{S}_n'\left(\gamma\right)& = \sum_{m = 1}^{\left\lfloor \frac{n}{2} \right\rfloor} \frac{4^m c_m m (-\gamma)^{m-1}}{D_{2m}},\\
        \partial_\gamma \mathcal{L}_m\left(\gamma, \phi\right) & = \sum_{k = 1}^{\left\lfloor \frac{m-1}{2} \right\rfloor} 4^k c_k k (-\gamma)^{k-1} \frac{D_{m-2k}}{D_m} \phi_{m-2k}, \\
        \partial_\gamma \mathcal{H}_m\left(\gamma, \phi\right) &= \frac{1}{D_m} \sum_{k = 2}^{\left\lfloor\frac{m}{2}\right\rfloor} \sum_{j = 1}^{k} 2^{2k-j} c_k \binom{k}{j} \left(k-j\right) (-\gamma)^{k-j-1}  \!\!\!\!\!\!\!\!\!\!\!\!\sum_{\substack{n_0\geq0, \ n_1, \dots, n_j \geq 1 \\ n_0 + n_1 + \dots + n_j + 2k-j = m}}\!\!\!\!\!\!\!\! D_{n_0} \phi_{n_0} \prod_{\ell = 1}^{j} n_\ell D_{n_\ell} \phi_{n_\ell},
    \end{align*}
    whereas
    \[\partial_\phi \mathcal{T}_n\left(\gamma, \phi\right)\left[\psi\right] = \sum_{m = 3}^{n} \left(\partial_\phi \mathcal{L}_m\left(\gamma, \phi\right)\left[\psi\right] + \partial_\phi \mathcal{Q}_m\left(\phi\right)\left[\psi\right] + \partial_\phi \mathcal{H}_m\left(\gamma, \phi\right)\left[\psi\right]\right),\]
    where
    \begin{align*}
        \partial_\phi \mathcal{L}_m\left(\gamma, \phi\right)\left[\psi\right] &= - \sum_{k = 1}^{\left\lfloor \frac{m-1}{2} \right\rfloor} 4^k c_k (-\gamma)^k \frac{D_{m-2k}}{D_m} \psi_{m-2k}, \\
        \partial_\phi \mathcal{Q}_m\left(\phi\right)\left[\psi\right] &= \frac{3}{D_m} \sum_{\substack{n_0, n_1 \geq 1 \\ n_0 + n_1 = m -1}} n_1 D_{n_0} D_{n_1} \left(\psi_{n_0} \phi_{n_1} +  \phi_{n_0} \psi_{n_1}\right), 
        \end{align*}
        and
        \begin{equation*}
            \begin{aligned}
        \partial_\phi&\mathcal{H}_m\left(\gamma, \phi\right)\left[\psi\right] = - \frac{1}{D_m} \sum_{k = 2}^{\left\lfloor \frac{m}{2} \right\rfloor} \sum_{j = 1}^k 2^{2k-j} c_k \binom{k}{j} (-\gamma)^{k-j} \\
        & \quad \times\!\!\!\!\! \sum_{\substack{n_0 \geq 0, \ n_1, \dots, n_j \geq 1 \\ n_0 + n_1 + \dots + n_j +2k-j = m}} \Big(D_{n_0} \psi_{n_0} \prod_{\ell = 1}^j n_\ell D_{n_\ell} \phi_{n_\ell} + D_{n_0} \phi_{n_0} \sum_{\ell = 1}^{j} n_\ell D_{n_\ell} \psi_{n_\ell} \prod_{p \not = \ell} n_p D_{n_p} \phi_{n_p}\Big).     
            \end{aligned}
        \end{equation*}
    In particular, the increments of the derivatives of $\mathcal{T}_n$ are given, for $n \geq 2$, by
    \begin{equation} \label{eq:increments_der}
    \begin{aligned}
        \partial_\gamma \mathcal{T}_n\left(\gamma, \phi\right) - \partial_\gamma \mathcal{T}_{n-1}\left(\gamma,\phi\right) &= \upsilon_n\left(\gamma, \phi\right)= \mathcal{S}_n'\left(\gamma\right) - \mathcal{S}_{n-1}'\left(\gamma\right) + \partial_\gamma \Delta_n\left(\gamma, \phi\right),\\
        \partial_\phi \mathcal{T}_n\left(\gamma, \phi\right)\left[\psi\right] - \partial_\phi \mathcal{T}_{n-1}\left(\gamma, \phi\right)\left[\psi\right] &= \partial_\phi \Delta_n\left(\gamma, \phi\right)\left[\psi\right],
    \end{aligned}
    \end{equation}
    where we recall that $\Delta_2\left(\gamma, \phi\right) = 0$. In addition, note that, since, by \eqref{eq:increments_Sn},
    \begin{equation} \label{eq:increments_S}
    \mathcal{S}_n'\left(\gamma\right) - \mathcal{S}_{n-1}'\left(\gamma\right) = \begin{cases}
        \dfrac{4^k c_kk (-\gamma)^{k-1}}{D_{2k}}, & n = 2k,\ k \ge 1, \\[1.5ex]
        0, & \mbox{otherwise},
    \end{cases}
    \end{equation}
    the series
    \begin{equation*} 
        \sum_{n \geq 2}\left|\mathcal{S}_n'\left(\gamma\right) - \mathcal{S}_{n-1}'\left(\gamma\right)\right|  = \sum_{k \geq 1} \frac{4^k \left|c_k\right| k \left|\gamma\right|^{k-1} }{D_{2k}},
    \end{equation*}
    converges by the ratio test.
\end{rem}

\begin{lem}\label{lem:uniform-tail-majorant-tilde}
    Let $\gamma \in \R$ and let $\phi = \left(\phi_n\right)_{n \geq 0}$ be the unique solution of \eqref{eq:equation_phi_n} with initial condition $\phi_0 = 1$. There exists a nonnegative summable sequence $(\widetilde{L}_m)_{m \geq 3}$ such that, for every real sequence $\psi = \left(\psi_j\right)_{j \geq 0}$ satisfying $\psi_0 = 0$, one has, for any $m \geq 3$,
    \begin{align}
        \left|\partial_\gamma \Delta_m\left(\gamma, \phi\right)\right| & \leq \widetilde{L}_m, \label{eq:tail-majorant-tilde} \\
        \left|\partial_\phi \Delta_m\left(\gamma, \phi\right)\left[\psi\right]\right| & \leq \widetilde{L}_m \sup_{1 \leq j \leq m-2} \left|\psi_j\right|. \label{eq:tail-lipschitz-tilde}
    \end{align}
    Moreover, if $R > 0$ is such that $|\gamma| \leq R$, then the sequence $(\widetilde{L}_m)_{m \geq 3}$ can be chosen depending only on $R$.
\end{lem}

This first lemma provides summable majorants for $\partial_\gamma \Delta_m$ and $\partial_\phi \Delta_m$, in the spirit of Lemma \ref{lem:uniform-tail-majorant}. Actually, no new computation is needed: the bound on $\partial_\phi \Delta_m$ follows from the Lipschitz estimate \eqref{eq:tail-lipschitz} by taking a difference quotient, while the bound on $\partial_\gamma \Delta_m$ follows from \eqref{eq:tail-majorant} and Cauchy's estimate, because $\Delta_m$ is a polynomial in $\gamma$.

We next consider lower triangular systems of the form 
\[
\psi_n - \psi_{n-1} = \rho_n + \partial_\phi \Delta_n\left(\gamma, \phi\right)\left[\psi\right], \qquad n \geq 2,
\]
where $(\rho_n)_{n \geq 2}$ is a given summable sequence. In fact, both the derivative $\mathcal{M}'(\gamma)$ and the solution of the linearized equation $\mathscr{L}[\widetilde{\gamma}, \widetilde{f}] = g$ satisfy a system of this type, the only difference lying in the data $\left(\rho_n\right)_{n \geq 2}$. The following lemma plays for these systems the role that Proposition \ref{prop:phi_n-bounded} played for the nonlinear system \eqref{eq:equation_phi_n}: it provides a bound on the solution, its convergence and its representation as a tail of a series, as in Remark \ref{rem:M_vs_compatibility}. The argument is however much simpler, since we only need the summability of the sequence $(\widetilde{L}_m)_{m \geq 3}$ given by Lemma \ref{lem:uniform-tail-majorant-tilde}, and not the comparison sequence $\left(\Phi_n\right)_{n \geq 1}$.

\begin{lem} \label{lem:convergence_psin}
    Let $\gamma \in \R$, let $\phi = \left(\phi_n\right)_{n \geq 0}$ be the unique solution of \eqref{eq:equation_phi_n} with initial condition $\phi_0 = 1$, let $\left(\rho_n\right)_{n \geq 2}$ be a real summable sequence, and let $\psi = \left(\psi_n\right)_{n \geq0}$ be a real sequence satisfying
    \[\psi_0 = 0, \qquad \psi_{n} - \psi_{n-1} = \rho_n + \partial_\phi \Delta_n\left(\gamma, \phi\right)\left[\psi\right], \quad n \geq 2.\]
    Then there exists $C \geq 1$ (depending only on $\gamma$) such that
    \begin{equation} \label{eq:bound_psin}
        \sup_{n \geq 0}|\psi_n| \leq C \big(|\psi_1| + \sum_{n \geq 2} |\rho_n|\big).
    \end{equation}
    Moreover, the sequence $\left(\psi_n\right)_{n \geq 0}$ converges and, for every $n \geq 1$,
    \begin{equation} \label{eq:formula_limit}
        \psi_n = \lim_{j \to \infty} \psi_j - \sum_{m \geq n+1} \left(\rho_m + \partial_\phi \Delta_m\left(\gamma,\phi\right)\left[\psi\right]\right).
    \end{equation}
\end{lem}

\begin{lem} \label{lem:summability_series_upsilon_Theta}
    Let $\gamma \in \R$ be such that $\mathcal{M}_\infty\left(\gamma\right) = 0$ and let $\phi = \left(\phi_n\right)_{n \geq 0}$ be the unique solution of \eqref{eq:equation_phi_n} with initial condition $\phi_0 = 1$. There exist $r_0 \in (0, 1]$ and $C > 0$ (depending only on $\gamma$) such that, for every $0 < r \leq r_0$, one has
    \begin{align}
        \sum_{m \geq 2} D_m \left|\upsilon_m\left(\gamma, \phi\right) \right| r^m &\leq C r^2, \label{eq:bound_upsilonm}\\
        \sum_{m \geq 2} D_m \left|\Theta_m\left(\gamma, \phi\right) \right| r^m & \leq C r^2. \label{eq:bound_Thetam}
    \end{align}
    Moreover, for every $0 < r \leq r_0$ and every real sequence $\psi = \left(\psi_n\right)_{n \geq 0}$ satisfying
    \[\psi_0 = 0, \qquad \sum_{n \geq 1} \left(n+1\right)^2 D_n\left|\psi_n\right|r^n < \infty,\]
    one has
    \[\sum_{m \geq 3} D_m \left|\partial_\phi\Delta_m\left(\gamma, \phi\right)\left[\psi\right]\right| r^m \leq C r^2 \sum_{n \geq 1} \left(n+1\right)^2 D_n \left|\psi_n\right| r^n.\]
    In particular, the series
    \[\sum_{m \geq 2} \left|\upsilon_m\left(\gamma, \phi\right)\right|, \qquad \sum_{m \geq 2} \left|\Theta_m\left(\gamma, \phi\right)\right|\]
    converge.
\end{lem}
\begin{proof} 
Since $\mathcal{M}_\infty(\gamma)=0$, the factorial decay
\eqref{eq:factorial-decay} and the definitions \eqref{eq:def_frak_ab}
give $\mathfrak{a}_r(\phi)=O(r)$ and $\mathfrak{b}_r(\phi)=O(r^2)$
as $r\to0$. We can choose $r_0\in(0,1]$ sufficiently small so that
\begin{equation*}
    s=4|\gamma|r^2+2\mathfrak{b}_r(\phi)\leq \frac14,
    \qquad 0<r\leq r_0.
\end{equation*}
Applying the factorization \eqref{eq:index_constraint_power} to the
coefficients in Remarks~\ref{rem:increments} and~\ref{rem:der}, we obtain
\begin{equation*}
\begin{aligned}
    \sum_{m\geq2} D_m |\Theta_m(\gamma,\phi)| r^m
    &\leq \sum_{k\geq1} |c_k|s^k
    \leq Cr^2,\\
    \sum_{m\geq2} D_m |\upsilon_m(\gamma,\phi)| r^m
    &\leq 4r^2\big(1+\mathfrak{a}_r(\phi)\big)
           \sum_{k\geq1} k|c_k|s^{k-1}
    \leq Cr^2.
\end{aligned}
\end{equation*}
Indeed, in the second estimate, differentiation in $\gamma$ with $\phi$
fixed replaces one factor $4|\gamma|r^2$ in the binomial majorant by
$4r^2$, with at most $k$ choices. Taking $r=r_0$ also gives the two
 summability assertions, since $D_m r_0^m\to\infty$ as
$m\to\infty$.

For the remaining estimate, we sum the terms in
$\partial_\phi\Delta_m(\gamma,\phi)[\psi]$ from Remark~\ref{rem:der}
as in the proof of \eqref{eq:weighted-increments}. By the product
rule, each term has one factor $\phi_{n_\ell}$ replaced by
$\psi_{n_\ell}$. When $\ell=0$, the sum over $n_0$ gives
$\mathfrak{a}_r(\psi)$, since $\psi_0=0$. When $1\leq\ell\leq j$,
one of the $j$ factors $2\mathfrak{b}_r(\phi)$ is replaced by
$2\mathfrak{b}_r(\psi)$. Thus, using the binomial theorem and
$2|c_1|=3$, we obtain
\begin{equation*}
\begin{aligned}
    \sum_{m\geq3} D_m
    |\partial_\phi\Delta_m(\gamma,\phi)[\psi]| r^m
    &\leq \mathfrak{a}_r(\psi)\sum_{k\geq1}|c_k|s^k
          +3\mathfrak{a}_r(\phi)\mathfrak{b}_r(\psi) +2\big(1+\mathfrak{a}_r(\phi)\big)\mathfrak{b}_r(\psi)
            \sum_{k\geq2}k|c_k|s^{k-1}.
\end{aligned}
\end{equation*}
By \eqref{eq:properties_ck} and Lemma~\ref{lem:binomial-increment},
both series on the right are bounded by $Cs$. Since $s=O(r^2)$ and
$\mathfrak{a}_r(\phi)=O(r)$, it follows that
\begin{equation*}
\begin{aligned}
    \sum_{m\geq3} D_m
    |\partial_\phi\Delta_m(\gamma,\phi)[\psi]| r^m
    &\leq C\big(r^2\mathfrak{a}_r(\psi)
                 +r\mathfrak{b}_r(\psi)\big)\leq Cr^2\sum_{n\geq1}(n+1)^2D_n|\psi_n|r^n,
\end{aligned}
\end{equation*}
where the last inequality follows from \eqref{eq:def_frak_ab}.
\end{proof}

We are now in a position to prove the main result of this subsection.

\begin{proof}[Proof of Proposition \ref{prop:invertibility_lin_op}]
Throughout the proof, $\upsilon_n$, $\Theta_n$ and $\partial_\phi\Delta_n$
are evaluated at $(\gamma_\star,\phi_\star)$, with $\phi_\star=\mathcal{M}(\gamma_\star)$ the corresponding normalized version of $f_\star$. Let
$r=(2\sqrt{\Lambda})^{-1}$ and take $\Lambda$ large enough that
$r\leq r_0$, where $r_0$ is given by Lemma
\ref{lem:summability_series_upsilon_Theta}.

Given $g\in Y_\Lambda$ and $\widetilde{\gamma}\in\R$, set
$\widetilde{\phi}_0=0$ and
$\widetilde{\phi}_n=2^n\widetilde{f}_n/D_n$ for $n\geq1$.
Since $2r=\Lambda^{-1/2}$, the norms in Remark \ref{rem:equiv} take the form
\begin{equation}\label{eq:norm_with_phi}
    \|\widetilde{f}\|_{X_\Lambda}
    =|\widetilde{f}_0|
     +\sum_{n\geq1}n^2D_n|\widetilde{\phi}_n|r^n,
    \qquad
    \|g\|_{Y_\Lambda}
    =\sum_{n\geq0}|g_n|(2r)^n.
\end{equation}
By Proposition \ref{prop:N1g} and \eqref{eq:increments_der},
the equation $\mathscr{L}[\widetilde{\gamma},\widetilde{f}]=g$
is equivalent to
$\widetilde{f}_0=g_0/2$, $\widetilde{\phi}_1=g_1/2$, and
\begin{equation}\label{eq:lin_system_new}
    \widetilde{\phi}_n-\widetilde{\phi}_{n-1}
    =\rho_n(g)+\widetilde{\gamma}\,\upsilon_n
      +\partial_\phi\Delta_n[\widetilde{\phi}],
    \qquad n\geq2,
\end{equation}
where $\rho_n(g)=2^{n-1}g_n/D_n+g_0\Theta_n$. This lower triangular
system determines $\widetilde{\phi}$ uniquely. Moreover,
\eqref{eq:norm_with_phi} and Lemma \ref{lem:summability_series_upsilon_Theta}
give
\[
    \sum_{m\geq2}D_m r^m
    |\rho_m(g)+\widetilde{\gamma}\,\upsilon_m|
    \leq \frac12\|g\|_{Y_\Lambda}
         +Cr^2\bigl(|g_0|+|\widetilde{\gamma}|\bigr).
\]
Since $D_m r^m\to\infty$, the forcing in \eqref{eq:lin_system_new}
is summable. Hence $\widetilde{\phi}$ converges by Lemma
\ref{lem:convergence_psin}.

Denote by $\widetilde{\phi}_{1,n}(g)$ the solution of
\eqref{eq:lin_system_new} with $\widetilde{\gamma}=0$, and by
$\widetilde{\phi}_{1,\infty}(g)$ its limit. By \eqref{eq:Mn'},
the solution with $g=0$ and $\widetilde{\gamma}=1$ is
$\mathcal{M}_n'(\gamma_\star)$. Thus, by linearity and
Remark \ref{rem:M_vs_compatibility},
\begin{equation}\label{eq:limit_compatibility_condition}
    \widetilde{\phi}_\infty
    =\widetilde{\phi}_{1,\infty}(g)
     +\widetilde{\gamma}\,\mathcal{M}_\infty'(\gamma_\star).
\end{equation}
By \eqref{eq:norm_with_phi}, $\widetilde{f}\in X_\Lambda$ implies
$\widetilde{\phi}_\infty=0$. We prove the converse using the tail
argument of Proposition \ref{pro:factorial-decay}.

Suppose that $\widetilde{\phi}_\infty=0$. Set
$N=\lceil 2\Lambda^{1/4}\rceil$, so that $rN^2\geq2$. For a tail
sequence $v=(v_n)_{n\geq N}$, let $\widetilde{\phi}^{\,v}$ agree
with $\widetilde{\phi}$ for $n<N$ and with $v$ for $n\geq N$. By the tail formula \eqref{eq:formula_limit},
$(\widetilde{\phi}_n)_{n\geq N}$ is a fixed point of the affine map
\[
    (\mathcal{S}v)_n
    =-\sum_{m\geq n+1}
       \big(\rho_m(g)+\widetilde{\gamma}\,\upsilon_m
             +\partial_\phi\Delta_m[\widetilde{\phi}^{\,v}]\big),
    \qquad n\geq N.
\]
We use the  norm corresponding to \eqref{eq:norm_with_phi},
\[
    \|v\|_N=\sum_{n\geq N}(n+1)^2D_n|v_n|r^n.
\]
Since $\widetilde{\phi}^{\,0}$ has finite support, the  bound on the forcing above, Lemma \ref{lem:summability_series_upsilon_Theta}
and \eqref{eq:weighted-tail-n2} give $\|\mathcal{S}0\|_N<\infty$.
For differences, \eqref{eq:tail-lipschitz-tilde} gives the first
estimate below, while \eqref{eq:weighted-tail-n2} and Lemma
\ref{lem:summability_series_upsilon_Theta} give the second:
\[
\begin{aligned}
    \|\mathcal{S}v-\mathcal{S}w\|_\infty
    &\leq \Bigl(\sum_{m>N}\widetilde{L}_m\Bigr)\|v-w\|_\infty,\\
    \|\mathcal{S}v-\mathcal{S}w\|_N
    &\leq \frac{3}{r}\,Cr^2\|v-w\|_N
     =3Cr\|v-w\|_N.
\end{aligned}
\]
As $\Lambda\to\infty$, $N\to\infty$ and $r\to0$. We may therefore
choose $\Lambda_{\mathscr{L}^{-1}}$ large enough that Lemma
\ref{lem:L_bounded} applies and both contraction constants are less
than one for every $\Lambda\geq\Lambda_{\mathscr{L}^{-1}}$.
The fixed point in the weighted space is bounded since
$D_n r^n\to\infty$. By uniqueness among bounded fixed points, it
coincides with $(\widetilde{\phi}_n)_{n\geq N}$. Hence
$\widetilde{f}\in X_\Lambda$ by \eqref{eq:norm_with_phi}.

It follows from \eqref{eq:limit_compatibility_condition} that, if
$\mathcal{M}_\infty'(\gamma_\star)\neq0$, the unique choice
\[
    \widetilde{\gamma}
    =-\frac{\widetilde{\phi}_{1,\infty}(g)}
            {\mathcal{M}_\infty'(\gamma_\star)}
\]
gives $\widetilde{f}\in X_\Lambda$. Since the recurrence determines
$\widetilde{f}$ uniquely, $\mathscr{L}$ is bijective, and its inverse
is bounded by Lemma \ref{lem:L_bounded} and the bounded inverse
theorem. If $\mathcal{M}_\infty'(\gamma_\star)=0$, taking $g=0$ and
$\widetilde{\gamma}=1$ gives $\widetilde{\phi}_\infty=0$ and hence
$\widetilde{f}\in X_\Lambda$. Thus $(1,\widetilde{f})$ is a nonzero
element of $\ker\mathscr{L}$, which proves the converse.
\end{proof}

\section{Fixed-point equation} \label{sec:fixed-point}

In Section \ref{sec:recurrence} we have studied the zero-order equation \eqref{eq:N1F0}, namely
\[{\mathscr{F}}\left(0, \gamma, 0\right) + \mathcal{N}\left(\gamma, f\right) = 0 .\]
We have seen that its solutions belonging to some $X_\Lambda$, which give approximate solutions $(\gamma_\star, f_\star)$  of the nonlinear equation, correspond to the real zeros of $\mathcal{M}_\infty$ (Proposition \ref{pro:factorial-decay}), and that the linearization  at such a solution is invertible if and only if the zero is simple (Proposition \ref{prop:invertibility_lin_op}). In this section we use these facts to solve the full equation $\mathscr{F}\left(\varepsilon, \gamma, f\right) = 0$ for $\varepsilon$ small.

Throughout the section, $\gamma_\star \in \R$ is such that
\begin{equation} \label{eq:simple_zero}
    \mathcal{M}_\infty\left(\gamma_\star\right) = 0, \qquad \mathcal{M}_\infty'\left(\gamma_\star\right) \neq 0,
\end{equation}
and $f_\star = \left(f_{\star,n}\right)_{n \geq 0}$ is the corresponding solution of \eqref{eq:N1F0} with $f_{\star,0} = 0$.

We look for solutions of the full equation $\mathscr{F}(\varepsilon,\gamma,f)=0$ of the form
$(\gamma_\star + \widetilde{\gamma}, f_\star + \widetilde{f})$.
 On $\R \times X_\Lambda$ we consider the norm
\begin{equation} \label{eq:norm_product}
    |(\widetilde{\gamma}, \widetilde{f})|_\Lambda = |\widetilde{\gamma}| + \|\widetilde{f}\|_{X_\Lambda},
\end{equation}
and for $r > 0$ we denote 
\[
B_r = \{(\widetilde{\gamma}, \widetilde{f}) \in \R \times X_\Lambda \ : \ |(\widetilde{\gamma}, \widetilde{f})|_\Lambda \leq r\}.
\]
By Proposition \ref{pro:factorial-decay}, $f_\star \in X_{\Lambda}$ for all sufficiently large $\Lambda$. We will fix $\Lambda_\star$ sufficiently large, depending only on $\gamma_\star$, and we will take $\Lambda\geq\Lambda_\star$.

We now derive the fixed-point equation. For $(\widetilde{\gamma}, \widetilde{f}) \in B_1$, we set
\begin{equation} \label{eq:def_Q}
    \mathscr{Q}(\widetilde{\gamma}, \widetilde{f}) = {\mathscr{F}}(0, \gamma_\star + \widetilde{\gamma}, 0) + \mathcal{N}(\gamma_\star + \widetilde{\gamma}, f_\star + \widetilde{f}) - \mathscr{L}[\widetilde{\gamma}, \widetilde{f}] .
\end{equation}
Since $(\gamma_\star, f_\star)$ solves \eqref{eq:N1F0} and $\mathscr{L}$ is the linearization of ${\mathscr{F}}(0, \gamma, 0) + \mathcal{N}(\gamma, f)$ at $(\gamma_\star, f_\star)$, the sequence $\mathscr{Q}(\widetilde{\gamma}, \widetilde{f})$ collects the terms of the limit which are at least quadratic in $(\widetilde{\gamma}, \widetilde{f})$.
 By \eqref{eq:expansion}, for every $0 < \varepsilon \leq \Lambda^{-\frac{1}{2}}$,
\begin{equation} \label{eq:decomposition}
    \mathscr{F}(\varepsilon, \gamma_\star + \widetilde{\gamma}, f_\star + \widetilde{f}) = \mathscr{L}[\widetilde{\gamma}, \widetilde{f}] + \mathscr{Q}(\widetilde{\gamma}, \widetilde{f}) + \varepsilon^2 \mathcal{R}(\varepsilon, \gamma_\star + \widetilde{\gamma}, f_\star + \widetilde{f}).
\end{equation}
By Proposition \ref{prop:invertibility_lin_op}, the operator $\mathscr{L} : \R \times X_\Lambda \to Y_\Lambda$ is invertible, so  applying $\mathscr{L}^{-1}$, we conclude that $(\gamma_\star + \widetilde{\gamma}, f_\star + \widetilde{f})$ solves $\mathscr{F}(\varepsilon, \gamma_\star + \widetilde{\gamma}, f_\star + \widetilde{f}) = 0$ if and only if  $(\widetilde{\gamma}, \widetilde{f})$ is a fixed point of the operator
\begin{equation} \label{eq:fixed_point}
    \mathscr{T}_\varepsilon(\widetilde{\gamma}, \widetilde{f}) = - \mathscr{L}^{-1}[\mathscr{Q}(\widetilde{\gamma}, \widetilde{f}) + \varepsilon^2 \mathcal{R}(\varepsilon, \gamma_\star + \widetilde{\gamma}, f_\star + \widetilde{f})].
\end{equation}

\begin{lem} \label{lem:quadratic}
    There exists a constant $C > 0$ such that for every  $(\widetilde{\gamma}_1, \widetilde{f}_1), (\widetilde{\gamma}_2, \widetilde{f}_2) \in B_1$,  
    \begin{equation} \label{eq:Q_lip}
    \begin{aligned}
         \|\mathscr{Q}(\widetilde{\gamma}_1, \widetilde{f}_1) - \mathscr{Q}(\widetilde{\gamma}_2, \widetilde{f}_2)\|_{Y_\Lambda}
         \leq C \big(|(\widetilde{\gamma}_1, \widetilde{f}_1)|_\Lambda + |(\widetilde{\gamma}_2, \widetilde{f}_2)|_\Lambda\big) |(\widetilde{\gamma}_1 - \widetilde{\gamma}_2, \widetilde{f}_1 - \widetilde{f}_2)|_\Lambda .
    \end{aligned}
    \end{equation}
    In particular, 
    \begin{equation} \label{eq:Q_quad}
        \|\mathscr{Q}(\widetilde{\gamma}, \widetilde{f})\|_{Y_\Lambda} \leq C |(\widetilde{\gamma}, \widetilde{f})|_\Lambda^2 .
    \end{equation}
\end{lem}
\begin{proof}
Let $0<\varepsilon\leq \Lambda^{-1/2}$ and let us define
\begin{equation*}
    \mathscr{H}(\gamma,f)=\mathscr{F}(0,\gamma,0)+\mathcal{N}(\gamma,f),
\end{equation*}
so that \eqref{eq:def_Q} rewrites as
\begin{equation*}
    \mathscr{Q}(\widetilde{\gamma},\widetilde{f})=\mathscr{H}(\gamma_\star+\widetilde{\gamma},f_\star+\widetilde{f})-\mathscr{L}[\widetilde{\gamma},\widetilde{f}].
\end{equation*}
By \eqref{eq:G_n}, $\mathscr{H}$ is the rescaled version of $H+\overline{H}-H_0$, so $\mathscr{H}_0=H_0$ and $\mathscr{H}_n=2\varepsilon^{-n}H_n$ for $n\geq1$. Therefore,
\begin{equation*}
    \begin{aligned}
        \|\mathscr{H}(\gamma,f)\|_{Y_\Lambda}\leq2\|H\|_{1/\varepsilon\sqrt{\Lambda}}.
    \end{aligned}
\end{equation*}
Now, we recall from \eqref{def:H_aux} and \eqref{def:A_aux} that
\begin{equation*}
    H(\xi)=(1-a(\xi))^{\frac32}(1+f_0+\mathtt{f}(\xi))-\frac12b(\xi)-1,
\end{equation*}
with $a(\xi)$, $b(\xi)$ defined in \eqref{def:ab_aux}.
Since $a(\xi)$ is linear, we directly obtain from its expression that
\begin{equation*}
    \begin{aligned}
        \|a\|_{1/\varepsilon\sqrt{\Lambda}}&\leq \frac{|\gamma|}{\Lambda}+\frac{1}{\sqrt{\Lambda}}\sum_{n\geq1}\frac{n|f_n|}{\Lambda^{n/2}}\leq\frac{|\gamma|}{\Lambda}+\frac{\|f\|_{X_\Lambda}}{\sqrt{\Lambda}}\leq \frac12,\\
        \|D_{\gamma,f}a[\widetilde{\gamma},\widetilde{f}]\|_{1/\varepsilon\sqrt{\Lambda}}&\leq \frac{|\widetilde{\gamma}|}{\Lambda}+\frac{\|\widetilde{f}\|_{X_\Lambda}}{\sqrt{\Lambda}}\leq \frac{|(\widetilde{\gamma},\widetilde{f})|_{\Lambda}}{\sqrt{\Lambda}},
    \end{aligned}
\end{equation*}
where we use the notation 
\[
D_{\gamma,f}G(\gamma,f)[\widetilde{\gamma},\widetilde{f}]\equiv(\partial_\gamma+\partial_f)G(\gamma,f)[\widetilde{\gamma},\widetilde{f}]=\widetilde{\gamma}\partial_\gamma G(\gamma,f)+\partial_f G(\gamma,f)[\widetilde{f}],
\]
and the fact that $\Lambda\geq\Lambda_\star$ is sufficiently large.
Then, the term $(1-a(\xi))^{3/2}$ and its first two derivatives are also bounded on $\mathcal{W}_{1/\varepsilon\sqrt{\Lambda}}$. Since $b(\xi)$ is also linear, a direct application of Lemma \ref{lem:wiener}(i) gives
\begin{equation*}
\begin{aligned}
    \|D^2_{\gamma,f}\mathscr{H}(\gamma,f)[(\widetilde{\gamma}_1,\widetilde{f}_1),(\widetilde{\gamma}_2,\widetilde{f}_2)]\|_{Y_\Lambda}&\leq 2\|D^2_{\gamma,f}H(\gamma,f)[(\widetilde{\gamma}_1,\widetilde{f}_1),(\widetilde{\gamma}_2,\widetilde{f}_2)]\|_{1/\varepsilon\sqrt{\Lambda}}\\
    &\leq C\Big(\frac{1+\|f\|_{X_\Lambda}}{\Lambda}+\frac{1}{\sqrt{\Lambda}}\Big)|(\widetilde{\gamma}_1,\widetilde{f}_1)|_\Lambda|(\widetilde{\gamma}_2,\widetilde{f}_2)|_\Lambda\\
    &\leq C|(\widetilde{\gamma}_1,\widetilde{f}_1)|_\Lambda|(\widetilde{\gamma}_2,\widetilde{f}_2)|_\Lambda. 
\end{aligned}
\end{equation*}
Finally, since $D_{\gamma,f}\mathscr{H}(\gamma_\star,f_\star)=\mathscr
{L}$ \eqref{def:L}, we have $D_{\gamma,f}\mathscr{Q}(0,0)=0$, hence the mean-value theorem gives the result.
\end{proof}

\begin{lem} \label{lem:R_lip}
    There exists a constant $C > 0$ such that, for every $0 < \varepsilon \leq \Lambda^{-\frac{1}{2}}$ and every $(\widetilde{\gamma}_1, \widetilde{f}_1), (\widetilde{\gamma}_2, \widetilde{f}_2) \in B_1$,
    \begin{equation} \label{eq:R_lip}
        \|\mathcal{R}(\varepsilon, \gamma_\star + \widetilde{\gamma}_1, f_\star + \widetilde{f}_1) - \mathcal{R}(\varepsilon, \gamma_\star + \widetilde{\gamma}_2, f_\star + \widetilde{f}_2)\|_{Y_\Lambda} \leq C \Lambda |(\widetilde{\gamma}_1 - \widetilde{\gamma}_2, \widetilde{f}_1 - \widetilde{f}_2)|_\Lambda .
    \end{equation}
\end{lem}
\begin{proof}
For $\Lambda_\star$ sufficiently large, the proof of Proposition \ref{prop:nonlinear-expansion} gives the expression of $\mathcal{R}_n=\varepsilon^{-n-2}R_n$ with $R$ in \eqref{def:R_aux},
\begin{equation*}
    R(\xi)=A(\xi)\overline{A}(\xi)(1+\mathtt{f}(\xi)+\overline{\mathtt{f}(\xi)})+2\operatorname{Re}\big(A(\xi)(\overline{\mathtt{f}(\xi)-f_0})\big)+a(\xi)\overline{a}(\xi)+\operatorname{Re}(b(\xi)\overline{a}(\xi)).
\end{equation*}
Since $\|\widetilde{\mathtt{f}}\|_{1/\varepsilon\sqrt{\Lambda}}\leq \|\widetilde{f}\|_{X_\Lambda}$ , we have that, as in the proof of Lemma \ref{lem:quadratic}, for $w(\xi)=a(\xi),b(\xi),$ and $A(\xi)$,
\begin{equation*}
    \begin{aligned}
        \|D_{\gamma,f}w[\widetilde{\gamma},\widetilde{f}]\|_{1/\varepsilon\sqrt{\Lambda}}\leq \frac{C}{\sqrt{\Lambda}}|(\widetilde{\gamma},\widetilde{f})|_\Lambda.
    \end{aligned}
\end{equation*}
Moreover, since $a,b, A, \mathtt{f}-f_0\in \dot{X}_{1/\varepsilon\sqrt{\Lambda}}^0$, each term in the derivative $D_{\gamma,f}R[\widetilde{\gamma},\widetilde{f}]$ is given by products of the type $u\overline{v}$ with $u,v\in \dot{X}_{1/\varepsilon\sqrt{\Lambda}}^0$. Hence, by Lemma \ref{lem:wiener}(i) and (iii),
\begin{equation*}
    \begin{aligned}
        \|D_{\gamma,f}\mathcal{R}(\varepsilon,\gamma,f)[\widetilde{\gamma},\widetilde{f}]\|_{Y_\Lambda}&=\varepsilon^{-2}\|D_{\gamma,f}R[\widetilde{\gamma},\widetilde{f}]\|_{1/\varepsilon\sqrt{\Lambda}}\leq C\Lambda\Big(1+\frac{1+\|f\|_{X_\Lambda}}{\sqrt{\Lambda}}\Big)|(\widetilde{\gamma},\widetilde{f})|_\Lambda\\
        &\leq C\Lambda|(\widetilde{\gamma},\widetilde{f})|_\Lambda,
    \end{aligned}
\end{equation*}
which, by the mean-value theorem, gives the desired estimate.
\end{proof}

We are now in a position to find a fixed point of the operator $\mathscr{T}_\varepsilon$ defined in \eqref{eq:fixed_point}.

\begin{theo} \label{theo:fixed-point}
    Let $\gamma_\star \in \R$ be a simple zero of $\mathcal{M}_\infty$  \eqref{eq:simple_zero} and let $f_\star$ be the corresponding solution of the zero-order equation \eqref{eq:N1F0} with $f_{\star,0} = 0$.  Let $\Lambda\geq\Lambda_\star$, with $\Lambda_\star$ sufficiently large depending only on $\gamma_\star$. Then, there exist $\varepsilon_0 \in (0, \Lambda^{-\frac{1}{2}}]$, $r \in (0, 1]$ and $C > 0$, depending only on $\gamma_\star$ and $\Lambda$, such that, for every $\varepsilon \in (0, \varepsilon_0)$, there exists a unique $(\widetilde{\gamma}_\varepsilon, \widetilde{f}_\varepsilon) \in B_r$ satisfying
    \[
    \mathscr{F}(\varepsilon, \gamma_\star + \widetilde{\gamma}_\varepsilon, f_\star + \widetilde{f}_\varepsilon) = 0.
    \]
    Moreover,
    \begin{equation} \label{eq:bound_fixed_point}
        |(\widetilde{\gamma}_\varepsilon,\widetilde{f}_\varepsilon)|_{\Lambda}=|\widetilde{\gamma}_\varepsilon| + \|\widetilde{f}_\varepsilon\|_{X_\Lambda} \leq C \varepsilon^2 .
    \end{equation}
\end{theo}
\begin{proof}
By Proposition \ref{prop:invertibility_lin_op}, the operator $\mathscr{L} : \R \times X_\Lambda \to Y_\Lambda$ has a bounded inverse.  Recalling that $\mathscr{Q}(0,0)=0$, we have from \eqref{eq:fixed_point} that
\begin{equation*}
    |\mathscr{T}_\varepsilon(0,0)|_{\Lambda}\leq C\varepsilon^2\|\mathcal{R}(\varepsilon,\gamma_\star,f_\star)\|_{Y_\Lambda},
\end{equation*}
and substituting from Proposition \ref{prop:nonlinear-expansion} the bound for the remainder \eqref{eq:bound_R},
\begin{equation*}
    |\mathscr{T}_\varepsilon(0,0)|_{\Lambda}\leq C\varepsilon^2.
\end{equation*}
Then, for $(\widetilde{\gamma}_1,\widetilde{f}_1), (\widetilde{\gamma}_2,\widetilde{f}_2)\in B_r$, with $0<r\leq1$, the previous Lemmas \ref{lem:quadratic} and \ref{lem:R_lip} provide the Lipschitz estimate on $\mathscr{T}_\varepsilon$ \eqref{eq:fixed_point},
\begin{equation*}
    |\mathscr{T}_\varepsilon(\widetilde{\gamma}_1,\widetilde{f}_1)-\mathscr{T}_\varepsilon(\widetilde{\gamma}_2,\widetilde{f}_2)|_{\Lambda}\leq C(r+\Lambda\varepsilon^2)|(\widetilde{\gamma}_1,\widetilde{f}_1)-(\widetilde{\gamma}_2,\widetilde{f}_2)|_{\Lambda}.
\end{equation*}
Choosing $r>0$ and $0<\varepsilon<\varepsilon_0<\Lambda^{-1/2}$ sufficiently small, we get 
\begin{equation*}
\begin{aligned}
    |\mathscr{T}_\varepsilon(\widetilde{\gamma}_1,\widetilde{f}_1)-\mathscr{T}_\varepsilon(\widetilde{\gamma}_2,\widetilde{f}_2)|_{\Lambda}&\leq \frac12|(\widetilde{\gamma}_1,\widetilde{f}_1)-(\widetilde{\gamma}_2,\widetilde{f}_2)|_{\Lambda},\\
    |\mathscr{T}_\varepsilon(\widetilde{\gamma},\widetilde{f})|_{\Lambda}&\leq |\mathscr{T}_\varepsilon(0,0)|_\Lambda+\frac12|(\widetilde{\gamma},\widetilde{f})|_\Lambda\leq r.
\end{aligned}
\end{equation*}
Hence $\mathscr{T}_\varepsilon$ is a contraction of the closed ball $B_r$ into itself, so by the Banach fixed-point theorem, it has a unique fixed-point $(\widetilde{\gamma}_\varepsilon,\widetilde{f}_\varepsilon)\in B_r$.
Finally, the estimate \eqref{eq:bound_fixed_point} follows from the previous ones:
\begin{equation*}
\begin{aligned}
|(\widetilde{\gamma}_\varepsilon,\widetilde{f}_\varepsilon)|_{\Lambda}=|\mathscr{T}_\varepsilon(\widetilde{\gamma}_\varepsilon,\widetilde{f}_\varepsilon)|_{\Lambda}&\leq |\mathscr{T}_\varepsilon(\widetilde{\gamma}_\varepsilon,\widetilde{f}_\varepsilon)-\mathscr{T}_\varepsilon(0,0)|_\Lambda+|\mathscr{T}_\varepsilon(0,0)|_\Lambda\leq \frac12|(\widetilde{\gamma}_\varepsilon,\widetilde{f}_\varepsilon))|_\Lambda+C\varepsilon^2.
\end{aligned}
\end{equation*}    
\end{proof}

\section{Existence of $\gamma_\star$} \label{sec:gamma_star}
In Section \ref{sec:recurrence}, we studied the existence of an appropriate approximate solution to later perform a fixed-point argument in Theorem \ref{theo:fixed-point}, which gives nontrivial translating bubbles. However, the existence of such a solution is conditioned to the existence of values $\gamma=\gamma_\star$ such that
\begin{equation}\label{eq:condition-gamma}
 \mathcal{M}_\infty(\gamma_\star)=0,\qquad  \mathcal{M}_\infty'(\gamma_\star)\ne0.
\end{equation}
The first condition is equivalent to the analyticity of the formal solution of the zero-order equation, and the second one makes the linearized operator invertible. The purpose of this section is to prove that such values exist.

Such type of conditions appear in more general contexts, when one tries to find analytic solutions to a differential equation with a singular point. Indeed, the zero-order equation studied in Section \ref{sec:recurrence} can be identified to find analytic solutions to the following equation:
$$
 \xi^3v''+2\xi^2v'=1-v^{-2}+\gamma\xi^2.
$$
Since the point $\xi=0$ is a singular point, Cauchy's theorem cannot be applied, and analytic solutions are not guaranteed. Furthermore, Frobenius' method is neither useful since the singular point is indeed irregular. Formally, there is a unique solution in power series as we have done in Section \ref{sec:recurrence}. The problem here is that such series do not converge for a generic value of $\gamma$, although, however, they can be used as an asymptotic expansion of the solution by truncating them appropriately.

This divergence has the following interpretation. The linearization of the equation
at $v=1$ has solutions which behave like $\xi^{-1/4}e^{\pm2\sqrt2/\sqrt\xi}$ and are
invisible in a power series expansion. Consequently a solution is not really determined by its asymptotic expansion. There
are two distinguished solutions $v_+$ and $v_-$, with the same formal series. Where both are defined they differ by an exponentially small term,
\[
 v_-(\xi)-v_+(\xi)\approx S(\gamma)\,\xi^{-1/4}\,e^{-2\sqrt2/\sqrt\xi}.
\]
The coefficient $S(\gamma)$ is known as a Stokes constant. If the formal series
converges, its sum would be a solution, hence
equal to both $v_+$ and $v_-$, which forces $S(\gamma)=0$.  Here we have obtained $S(\gamma)$ in a different way and it actually coincides with $\mathcal{M}_\infty$.

The Stokes constant can be numerically plotted using our definition of $\mathcal{M}_\infty$ and one can observe that it  oscillates and there are infinitely many roots of $\mathcal{M}_\infty$ with $\gamma\geq 0$. To find such roots analytically becomes a hard task and we could consider different options to tackle it. First, one could work with the associated recurrence of the zero-order equation studied in Section \ref{sec:recurrence} and look for change of signs, which in fact yields, for example, the existence of the first nontrivial roots. However, the computations are highly involved and it becomes complicated to continue the procedure to find infinitely many roots. A second option could be to use a computer-assisted proof to guarantee the existence of a big, but finite, number of roots. The third option, which is developed in this section, is to use tools of differential equations with an irregular singular point and study directly such differential equation. In that way, we can write the Stokes constant, or $\mathcal{M}_\infty$, as a limit of two different solutions of the differential equation. Once we have identified $\mathcal{M}_\infty$ in that way, we will do an asymptotic analysis of the two solutions for large values of $\gamma$. Finally, in Theorem \ref{thm:positive-roots} we find out that the Stokes constant oscillates and indeed we can write it as:
\[\mathcal{M}_\infty(\gamma) = C \gamma^{-\frac{3}{28}} e^{\kappa \gamma^{\frac14}} \left[\cos\left(\kappa \gamma^{\frac14} - \frac{3\pi}{28}\right) + r(\gamma)\right], \qquad r(\gamma) = O\left(\frac{1}{\log \gamma}\right),\]
implying the existence of infinitely many roots for $\gamma$ large. See Figure \ref{fig:zeros} for a numerical plot of $\mathcal{M}_\infty$ together with the previous asymptotic expansion for $\gamma$ large.

Then, in the following proposition, we identify $ \mathcal{M}_\infty$ with two solutions, which are not necessarily analytic, of the associated differential equation of $f$.

\begin{pro}\label{prop:w+-}
For $\gamma>0$ one has
\begin{equation}\label{eq:M-infty-jump}
  \mathcal{M}_\infty(\gamma)=\frac{i}{\pi\sqrt{2\pi}}
 \lim_{s\to+\infty}
 \frac{w_+(s;\gamma)-w_-(s;\gamma)}{s^{1/2}e^{-s}}.
\end{equation}
Here $w_\pm$ are solutions of
\begin{equation}\label{w_ode}
 w''-\frac{w'}s-w
 =-1+\frac{32\gamma}{s^4}
 -\frac{(w-1)^2(1+2w)}{2w^2},
\end{equation}
with asymptotic expansion
$w(s)=1+\sum_{n\ge1}w_ns^{-n}$, and are defined initially near infinity by
\begin{equation}\label{eq:w-laplace}
 w_\pm(s)=1+\int_{\mathcal C_\mp}e^{-st}B_1[w](t)\,dt,
 \qquad
 B_1[w](t)=\sum_{n\ge1}\frac{w_n}{\Gamma(n)}t^{n-1}.
\end{equation}
The contours $\mathcal C_+$ and $\mathcal C_-$ are straight paths starting
at zero with small positive and negative arguments, respectively. The
integrands are continued from zero along these contours. They may be deformed within
the corresponding open half-plane. For real $s$ sufficiently large,
$w_-(s)=\overline{w_+(s)}$.
\end{pro}
\begin{proof}
Let $f(\xi)=\sum_{n\ge0}f_n\xi^n$ be the formal solution of the recurrence,
with $f_0=f_1=0$. Its coefficient equation is
\begin{equation}\label{eq:diffeq}
 \xi^3f''-2(f+1)(1+\gamma\xi^2-\xi^2f')^{3/2}+2=0.
\end{equation}
Let us do the change of variable:
$v=(1+\gamma\xi^2-\xi^2f')^{-1/2}$. By definition one has
\[
 \xi^2f'=1+\gamma\xi^2-v^{-2},\qquad
 2\xi f'+\xi^2f''=2\gamma\xi+2v^{-3}v'.
\]
Multiplication of the second identity by $\xi/2$ and use of
\eqref{eq:diffeq} yield $f+1=v+\xi v'$. Differentiating and returning to
the first identity give
\begin{equation}\label{eq:v-ODE}
 \xi^3v''+2\xi^2v'=1-v^{-2}+\gamma\xi^2,
 \qquad v(0)=1,\quad v'(0)=0,
\end{equation}
which has the irregular singular point $\xi=0$. By the change of variables $w(s)=v(8s^{-2})$, we arrive to the equation for $w$ given in
\eqref{w_ode}. Now, the irregular singular point happens at $s=\infty$. Since $f_n=(n+1)v_n$, the definition of $ \mathcal{M}_n$ gives
\begin{equation}\label{eq:w-coefficients}
 v_n=\frac{n!(n-1)!}{2^n} \mathcal{M}_n(\gamma),\qquad
 w_{2n}=4^nn!(n-1)! \mathcal{M}_n(\gamma),\qquad w_{2n+1}=0.
\end{equation}
A priori, the function $w$ given as a power series with coefficients $w_n$ do not converge due to the singular point. Then, it is convenient to work with its Borel transform, which is indeed the inverse of the Laplace transform.  The bounds for $ \mathcal{M}_n$ therefore imply convergence of $B_1[w]$ on
$|t|<1$. Moreover, this function is odd and has real coefficients. We next justify continuation of $B_1[w]$ using
\cite[Theorems~1 and~3]{Costin1998}. To verify the hypothesis of such theorem, set $u=w-1$ and use the invertible change
\[
 \binom{u}{u'}=
 \begin{pmatrix}
 1&1\\-1+(2s)^{-1}&1+(2s)^{-1}
 \end{pmatrix}\binom{y_1}{y_2}.
\]
The matrix has determinant $2$. Differentiation and substitution in
\eqref{w_ode} give
\begin{align*}
 \binom{y_1'}{y_2'}={}&
 \left[
 \begin{pmatrix}-1&0\\0&1\end{pmatrix}
 +\frac{1}{2s}I
 +\frac{3}{8s^2}\begin{pmatrix}-1&-1\\1&1\end{pmatrix}
 \right]\binom{y_1}{y_2}\\
 &+\left[-16\gamma s^{-4}
 +\frac{(y_1+y_2)^2[3+2(y_1+y_2)]}
 {4[1+y_1+y_2]^2}\right]\binom{1}{-1}.
\end{align*}
This system is analytic in $(s^{-1},y_1,y_2)$ near zero, its forcing is
$O(s^{-4})$, and its nonlinear terms are $O((|y_1|+|y_2|)^2)$.
The eigenvalues in the notation of the cited theorem are $1,-1$,
and both diagonal exponents are $-1/2$.
The following change of variables $(y_1,y_2)\mapsto (z_1,z_2)$
\[
 \binom{y_1}{y_2}
 =\begin{pmatrix}
 1+3/(8s)&-3/(16s^2)\\
 -3/(16s^2)&1-3/(8s)
 \end{pmatrix}\binom{z_1}{z_2},
\]
removes the coefficient of $s^{-2}$ in the original system. Indeed, the derivative of its
$s^{-1}$ diagonal term cancels the diagonal entries at order $s^{-2}$,
and the commutator of its $s^{-2}$ off-diagonal term with
$\operatorname{diag}(-1,1)$ cancels the off-diagonal entries at that
order. The transformed linear part is therefore
$\operatorname{diag}(-1,1)+(2s)^{-1}I+O(s^{-3})$.
The forcing remains $O(s^{-4})$. Then, we can  take $M=2$ to apply \cite[Theorems~1 and~3]{Costin1998}. 

Then, such theorem gives analytic continuation along the contours in
\eqref{eq:w-laplace}. Moreover, it also gives the following representation close to $t=1$:
\begin{equation}\label{eq:borel-local-positive}
 B_1[w](t)=A_+(1-t)^{-3/2}
 +(1-t)^{-1/2}a_1(t)+a_2(t),
\end{equation}
where $a_1,a_2$ are holomorphic near $1$. The previous changes of variables above do not alter the leading singular coefficient:
terms containing $s^{-1}$ or $s^{-2}$ give, after Borel transformation,
one or two primitives, respectively, and hence weaker singularities.
We choose $(1-t)^{1/2}>0$ for real $t<1$. Since $\mathcal{M}_\infty$ is real, it implies  $A_+\in\R$,
and oddness gives  $A_-=-A_+$, where $A_-$ corresponds to the coefficient of the representation at $t=-1$.

Now, define the primitive
\[
 q(t)=\int_0^tB_1[w](r)\,dr
 =\sum_{n\ge1}\frac{w_{2n}}{(2n)!}t^{2n},
\]
which has the following expansion close to $t=1$:
\begin{equation}\label{eq:q-borel-local}
 q(t)=2A_+(1-t)^{-1/2}+q_0(t)+(1-t)^{1/2}q_1(t),
\end{equation}
with $q_0,q_1$ holomorphic near $1$. To identify $A_+$, put
$d_n=4^{-n}\binom{2n}{n}$. Hence, \eqref{eq:w-coefficients} gives
\[
 q_{2n}=\frac{ \mathcal{M}_n(\gamma)}{n d_n},\qquad
 \frac{q_{2n}}{d_n}=\frac{ \mathcal{M}_n(\gamma)}{d_n^2}
 \longrightarrow\pi  \mathcal{M}_\infty(\gamma),
\]
where $n d_n^2\to1/\pi$. Since
$\sum_{n\ge0}d_nr^{2n}=(1-r^2)^{-1/2}$, it follows that
\[
 \lim_{r\to 1}(1-r^2)^{1/2}q(r)=\pi  \mathcal{M}_\infty(\gamma).
\]
Indeed, subtract the limiting multiple of
$\sum d_nr^{2n}$, choose an index beyond which the ratios
$q_{2n}/d_n$ differ from their limit by less than $\varepsilon$,
and split the series at that index. The normalized finite sum tends to
zero, and the normalized tail has modulus at most $\varepsilon$.
On the other hand, \eqref{eq:q-borel-local} gives that limit as
$2\sqrt2 A_+$. Thus
\begin{equation}\label{eq:A-M}
 A_+=\frac{\pi}{2\sqrt2} \mathcal{M}_\infty(\gamma).
\end{equation}

Integration by parts in \eqref{eq:w-laplace} is legitimate on each
nonsingular contour, and yields
\[
 w_\pm(s)-1=s\int_{\mathcal C_\mp}e^{-st}q(t)\,dt.
\]
The endpoint terms vanish because $q(0)=0$ and the Borel continuations
have the exponential bounds by \cite[Theorems~1 and~3]{Costin1998}. For $x>0$ small, the upper and
lower determinations of $(1-t)^{-1/2}$ at $t=1+x$ are $ix^{-1/2}$ and
$-ix^{-1/2}$, respectively. Consequently,
\[
 q(1+x+i0)-q(1+x-i0)=4iA_+x^{-1/2}+O(x^{1/2}).
\]
Choose $d>0$ such that this holds for $0<x<d$. Deform the two Laplace
contours onto $[1,1+d]$ and then into the respective open
half-planes, with the remaining contours having real part at least
$1+d$. The small circle around $1$ contributes $O(\varepsilon^{1/2})$
and tends to zero. The exponential bounds make the remaining contour
integrals $O(s^Ne^{-(1+d)s})$ for some fixed $N$, possible more distant
singularities do not need to be crossed. Therefore
\begin{align*}
 w_-(s)-w_+(s)
 &=4iA_+s e^{-s}\int_0^d e^{-sx}x^{-1/2}\,dx
       +O(s^{-1/2}e^{-s})\\
 &=4i\sqrt\pi A_+s^{1/2}e^{-s}+O(s^{-1/2}e^{-s}).
\end{align*}
Combining it with \eqref{eq:A-M} proves \eqref{eq:M-infty-jump}.
Finally, conjugation of the coefficients and contours in
\eqref{eq:w-laplace} proves the asserted relation between $w_+$ and
$w_-$. All estimates in this last contour calculation also hold
uniformly on a sufficiently small closed sector about the positive
$s$-axis.
\end{proof}

Next, we use the change of variables $s\mapsto \nu$ defined by
\[
 s=\gamma^{\frac14}\nu,\qquad W(\nu)=w(\gamma^{\frac14}\nu).
\]
The equation for $W$ is
\begin{equation}\label{eq:W-scaled}
 \gamma^{-1/2}(W''-\nu^{-1}W')
 =\frac12(1+64\nu^{-4}-W^{-2}).
\end{equation}
Now that we have identified the Stokes constant with the two solutions $w_+$ and $w_-$, we need to study them asymptotically for $\gamma$ large. That leads to study \eqref{eq:W-scaled} in a singular perturbation regime, which fits with a WKB problem. 

\begin{figure}[!htbp]
\centering
\resizebox{.6\linewidth}{!}{%

\begin{tikzpicture}[font=\small,line cap=round,line join=round]
\begin{scope}[x=1.45cm,y=1.45cm]
 \path[fill=hsBlue!8] (0,0)--(2.05,2.05)--(2.6,2.05)--(2.6,-2.05)--(2.05,-2.05)--cycle;
 \draw[hsaxis] (-.28,0)--(2.75,0) node[above left=3pt] {$\operatorname{Re}\nu$};
 \draw[hsaxis] (0,-2.17)--(0,2.23) node[above] {$\operatorname{Im}\nu$};
 \draw[hspath] (0,0)--(1,1);
 \draw[hspath] (0,0)--(1,-1);
 \draw[hsblue,-{Stealth[length=4pt]}] (1,1)--(2.05,2.05);
 \draw[hsblue,-{Stealth[length=4pt]}] (1,-1)--(2.05,-2.05);
 \node[hsdot] at (1,1) {};
 \node[hsdot] at (1,-1) {};
 \node[above left=3pt] at (1,1) {$2+2i$};
 \node[below left=3pt] at (1,-1) {$2-2i$};
 \node[hsopen,draw=black!65] at (0,0) {};
 \node[below left=2pt] at (0,0) {$0$};
 \node at (1.65,.55) {$D_1$};
 \draw[draw=hsTeal,-{Stealth[length=3.5pt]},line width=.6pt] (.35,-.2)--(.75,-.2);
 \draw[draw=hsTeal,-{Stealth[length=3.5pt]},line width=.6pt] (1.5,-.22)--(2.12,-.22);

\end{scope}
\draw[-{Stealth[length=5pt]},line width=.7pt] (4.35,0)--(5.6,0) node[midway,above=3pt] {$F_1$};
\begin{scope}[shift={(8.2,0)},x=1.45cm,y=1.45cm]
 \path[fill=hsBlue!8] (-1.5,-2.05) rectangle (2.45,2.05);
 \path[fill=black!9] (1,1)--(1,2.05)--(2.05,2.05)--cycle;
 \path[fill=black!9] (1,-1)--(1,-2.05)--(2.05,-2.05)--cycle;
 \draw[hsaxis] (-1.57,0)--(2.65,0) node[below left=2pt] {$x$};
 \draw[hsaxis] (0,-2.17)--(0,2.23) node[above] {$y$};
 \draw[hspath,-{Stealth[length=4pt]}] (1,1)--(1,2.05);
 \draw[hspath,-{Stealth[length=4pt]}] (1,-1)--(1,-2.05);
 \draw[hsblue,-{Stealth[length=4pt]}] (1,1)--(2.05,2.05);
 \draw[hsblue,-{Stealth[length=4pt]}] (1,-1)--(2.05,-2.05);
 \node[hsdot] at (1,1) {};
 \node[hsdot] at (1,-1) {};
 \node[left=3pt] at (1,1) {$b$};
 \node[left=3pt] at (1,-1) {$\bar b$};
 \draw[black!50,line width=.35pt] (1,-.035)--(1,.035);
 \node[above=3pt] at (1,0) {$\kappa$};
 \node at (-.78,.65) {$\widetilde D_1$};
 \draw[draw=hsTeal,-{Stealth[length=3.5pt]},line width=.6pt] (-.45,-.22)--(-1.2,-.22);
 \draw[draw=hsTeal,-{Stealth[length=3.5pt]},line width=.6pt] (1.25,-.22)--(2.14,-.22);
 \node[below] at (-.85,-.25) {$\nu\to0$};
 \node[below] at (1.75,-.25) {$\nu\to\infty$};
\end{scope}
\node[below=8pt] at (1.9,-3.15) {$D_1=\{\nu:\ |\arg\nu|<\pi/4\}$};
\node[below=8pt] at (8.8,-3.15) {$\zeta=x+iy=F_1(\nu)$};
\end{tikzpicture}
}
\caption{The map $F_1:D_1\to\widetilde D_1$. The segments from $0$ to $2\pm2i$ correspond to the vertical paths from $b,\bar b$; the remaining boundary paths correspond to the diagonal paths. The real axis in the image has ends $\nu\to0$ and $\nu\to\infty$.}
\label{fig:F1}
\end{figure}
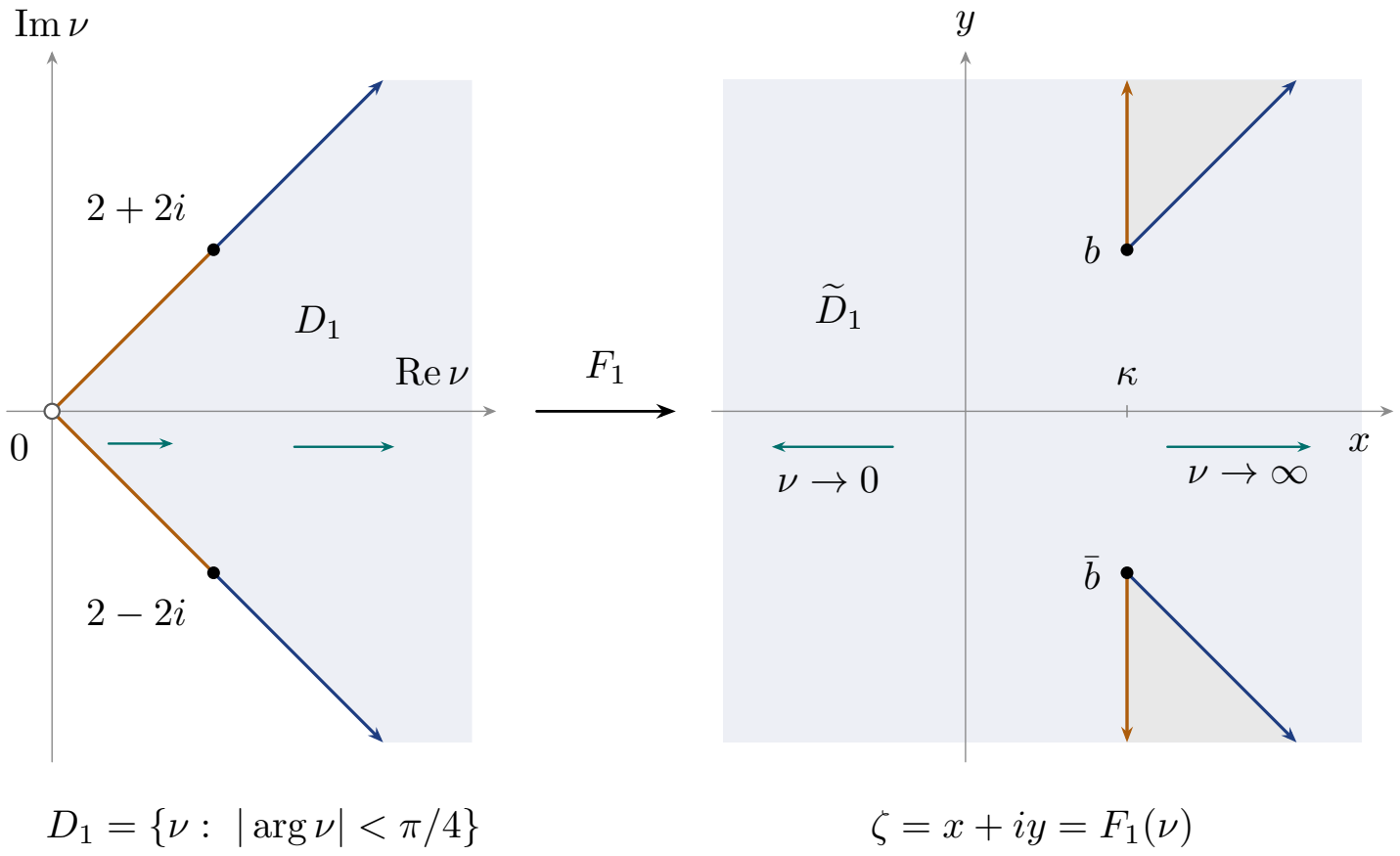

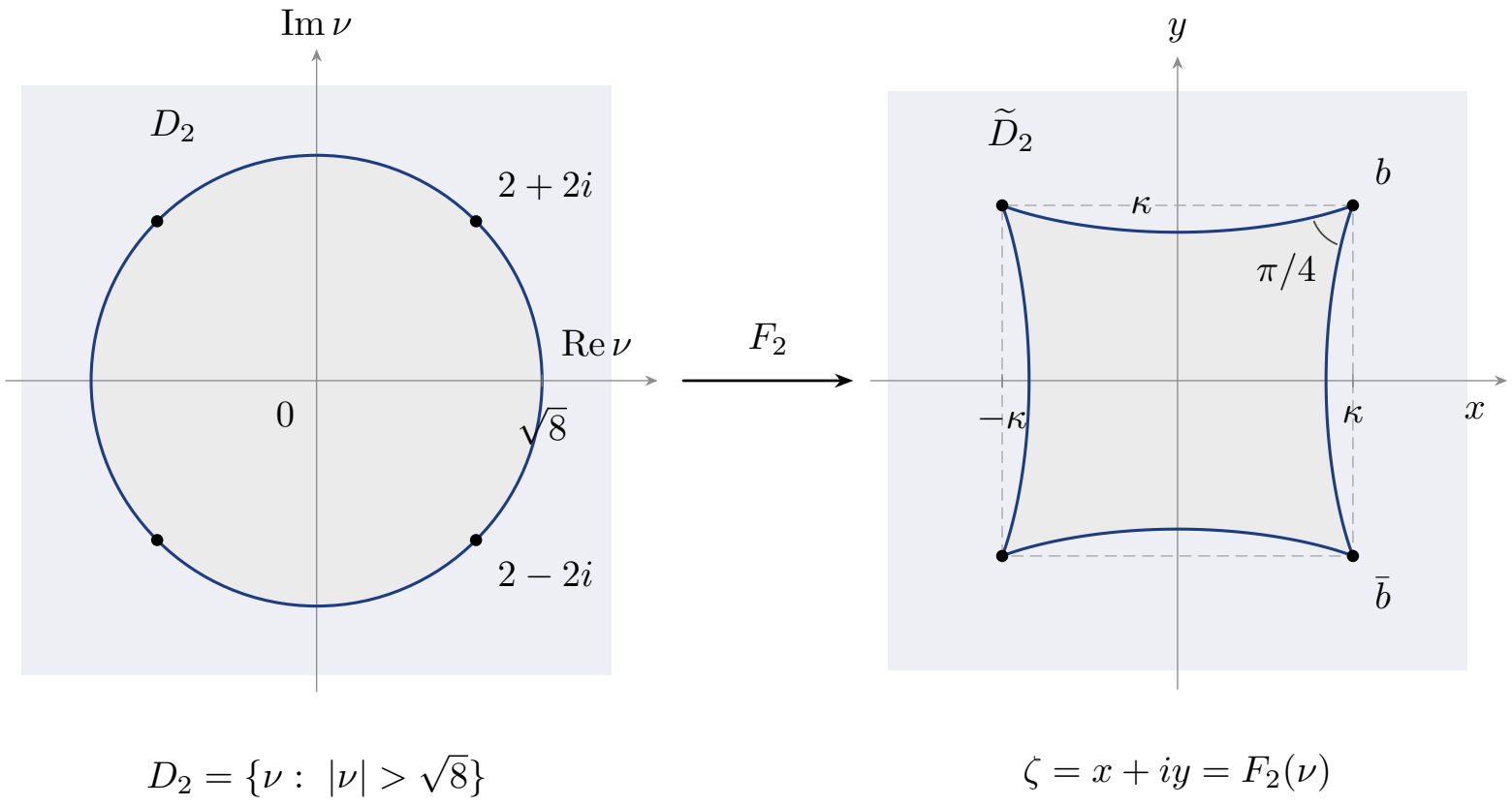
\begin{figure}[!htbp]
\centering
\resizebox{.65\linewidth}{!}{%

\begin{tikzpicture}[font=\small,line cap=round,line join=round]
\begin{scope}[x=1.5cm,y=1.5cm]
 \path[fill=hsBlue!8] (-1.85,-1.85) rectangle (1.85,1.85);
 \path[fill=black!8] (0,0) circle[radius=1.41421356];
 \draw[hsaxis] (-1.95,0)--(2.14,0) node[above left=3pt] {$\operatorname{Re}\nu$};
 \draw[hsaxis] (0,-1.95)--(0,2.08) node[above] {$\operatorname{Im}\nu$};
 \draw[hsblue] (0,0) circle[radius=1.41421356];
 \foreach \x/\y in {1/1,1/-1,-1/1,-1/-1}{\node[hsdot] at (\x,\y) {};}
 \node[above right=2pt] at (1,1) {$2+2i$};
 \node[below right=2pt] at (1,-1) {$2-2i$};
 \draw[black!50,line width=.35pt] (1.4142,-.035)--(1.4142,.035);
 \node[below=3pt] at (1.4142,0) {$\sqrt8$};
 \node[below left=2pt] at (0,0) {$0$};
 \node at (-.9,1.6) {$D_2$};
\end{scope}
\draw[-{Stealth[length=5pt]},line width=.7pt] (3.45,0)--(5.05,0) node[midway,above=3pt] {$F_2$};
\begin{scope}[shift={(8.1,0)},x=1.65cm,y=1.65cm]
 \path[fill=hsBlue!8] (-1.65,-1.65) rectangle (1.65,1.65);
 \path[fill=black!8] (1.0000000,-1.0000000) --
(0.9993019,-0.9982843) --
(0.9976885,-0.9942163) --
(0.9953762,-0.9882175) --
(0.9924772,-0.9804723) --
(0.9890727,-0.9710989) --
(0.9852292,-0.9601846) --
(0.9810036,-0.9477992) --
(0.9764468,-0.9340020) --
(0.9716054,-0.9188452) --
(0.9665223,-0.9023763) --
(0.9612380,-0.8846397) --
(0.9557905,-0.8656775) --
(0.9502160,-0.8455303) --
(0.9445489,-0.8242379) --
(0.9388222,-0.8018391) --
(0.9330674,-0.7783728) --
(0.9273144,-0.7538777) --
(0.9215923,-0.7283922) --
(0.9159285,-0.7019554) --
(0.9103494,-0.6746063) --
(0.9048803,-0.6463844) --
(0.8995451,-0.6173297) --
(0.8943667,-0.5874823) --
(0.8893667,-0.5568830) --
(0.8845657,-0.5255731) --
(0.8799829,-0.4935943) --
(0.8756365,-0.4609887) --
(0.8715434,-0.4277990) --
(0.8677193,-0.3940681) --
(0.8641787,-0.3598397) --
(0.8609349,-0.3251575) --
(0.8580001,-0.2900659) --
(0.8553849,-0.2546094) --
(0.8530990,-0.2188329) --
(0.8511507,-0.1827817) --
(0.8495469,-0.1465011) --
(0.8482936,-0.1100368) --
(0.8473952,-0.0734346) --
(0.8468548,-0.0367403) --
(0.8466745,-0.0000000) --
(0.8468548,0.0367403) --
(0.8473952,0.0734346) --
(0.8482936,0.1100368) --
(0.8495469,0.1465011) --
(0.8511507,0.1827817) --
(0.8530990,0.2188329) --
(0.8553849,0.2546094) --
(0.8580001,0.2900659) --
(0.8609349,0.3251575) --
(0.8641787,0.3598397) --
(0.8677193,0.3940681) --
(0.8715434,0.4277990) --
(0.8756365,0.4609887) --
(0.8799829,0.4935943) --
(0.8845657,0.5255731) --
(0.8893667,0.5568830) --
(0.8943667,0.5874823) --
(0.8995451,0.6173297) --
(0.9048803,0.6463844) --
(0.9103494,0.6746063) --
(0.9159285,0.7019554) --
(0.9215923,0.7283922) --
(0.9273144,0.7538777) --
(0.9330674,0.7783728) --
(0.9388222,0.8018391) --
(0.9445489,0.8242379) --
(0.9502160,0.8455303) --
(0.9557905,0.8656775) --
(0.9612380,0.8846397) --
(0.9665223,0.9023763) --
(0.9716054,0.9188452) --
(0.9764468,0.9340020) --
(0.9810036,0.9477992) --
(0.9852292,0.9601846) --
(0.9890727,0.9710989) --
(0.9924772,0.9804723) --
(0.9953762,0.9882175) --
(0.9976885,0.9942163) --
(0.9993019,0.9982843) --
(1.0000000,1.0000000) --
(0.9982843,0.9993019) --
(0.9942163,0.9976885) --
(0.9882175,0.9953762) --
(0.9804723,0.9924772) --
(0.9710989,0.9890727) --
(0.9601846,0.9852292) --
(0.9477992,0.9810036) --
(0.9340020,0.9764468) --
(0.9188452,0.9716054) --
(0.9023763,0.9665223) --
(0.8846397,0.9612380) --
(0.8656775,0.9557905) --
(0.8455303,0.9502160) --
(0.8242379,0.9445489) --
(0.8018391,0.9388222) --
(0.7783728,0.9330674) --
(0.7538777,0.9273144) --
(0.7283922,0.9215923) --
(0.7019554,0.9159285) --
(0.6746063,0.9103494) --
(0.6463844,0.9048803) --
(0.6173297,0.8995451) --
(0.5874823,0.8943667) --
(0.5568830,0.8893667) --
(0.5255731,0.8845657) --
(0.4935943,0.8799829) --
(0.4609887,0.8756365) --
(0.4277990,0.8715434) --
(0.3940681,0.8677193) --
(0.3598397,0.8641787) --
(0.3251575,0.8609349) --
(0.2900659,0.8580001) --
(0.2546094,0.8553849) --
(0.2188329,0.8530990) --
(0.1827817,0.8511507) --
(0.1465011,0.8495469) --
(0.1100368,0.8482936) --
(0.0734346,0.8473952) --
(0.0367403,0.8468548) --
(0.0000000,0.8466745) --
(-0.0367403,0.8468548) --
(-0.0734346,0.8473952) --
(-0.1100368,0.8482936) --
(-0.1465011,0.8495469) --
(-0.1827817,0.8511507) --
(-0.2188329,0.8530990) --
(-0.2546094,0.8553849) --
(-0.2900659,0.8580001) --
(-0.3251575,0.8609349) --
(-0.3598397,0.8641787) --
(-0.3940681,0.8677193) --
(-0.4277990,0.8715434) --
(-0.4609887,0.8756365) --
(-0.4935943,0.8799829) --
(-0.5255731,0.8845657) --
(-0.5568830,0.8893667) --
(-0.5874823,0.8943667) --
(-0.6173297,0.8995451) --
(-0.6463844,0.9048803) --
(-0.6746063,0.9103494) --
(-0.7019554,0.9159285) --
(-0.7283922,0.9215923) --
(-0.7538777,0.9273144) --
(-0.7783728,0.9330674) --
(-0.8018391,0.9388222) --
(-0.8242379,0.9445489) --
(-0.8455303,0.9502160) --
(-0.8656775,0.9557905) --
(-0.8846397,0.9612380) --
(-0.9023763,0.9665223) --
(-0.9188452,0.9716054) --
(-0.9340020,0.9764468) --
(-0.9477992,0.9810036) --
(-0.9601846,0.9852292) --
(-0.9710989,0.9890727) --
(-0.9804723,0.9924772) --
(-0.9882175,0.9953762) --
(-0.9942163,0.9976885) --
(-0.9982843,0.9993019) --
(-1.0000000,1.0000000) --
(-0.9993019,0.9982843) --
(-0.9976885,0.9942163) --
(-0.9953762,0.9882175) --
(-0.9924772,0.9804723) --
(-0.9890727,0.9710989) --
(-0.9852292,0.9601846) --
(-0.9810036,0.9477992) --
(-0.9764468,0.9340020) --
(-0.9716054,0.9188452) --
(-0.9665223,0.9023763) --
(-0.9612380,0.8846397) --
(-0.9557905,0.8656775) --
(-0.9502160,0.8455303) --
(-0.9445489,0.8242379) --
(-0.9388222,0.8018391) --
(-0.9330674,0.7783728) --
(-0.9273144,0.7538777) --
(-0.9215923,0.7283922) --
(-0.9159285,0.7019554) --
(-0.9103494,0.6746063) --
(-0.9048803,0.6463844) --
(-0.8995451,0.6173297) --
(-0.8943667,0.5874823) --
(-0.8893667,0.5568830) --
(-0.8845657,0.5255731) --
(-0.8799829,0.4935943) --
(-0.8756365,0.4609887) --
(-0.8715434,0.4277990) --
(-0.8677193,0.3940681) --
(-0.8641787,0.3598397) --
(-0.8609349,0.3251575) --
(-0.8580001,0.2900659) --
(-0.8553849,0.2546094) --
(-0.8530990,0.2188329) --
(-0.8511507,0.1827817) --
(-0.8495469,0.1465011) --
(-0.8482936,0.1100368) --
(-0.8473952,0.0734346) --
(-0.8468548,0.0367403) --
(-0.8466745,0.0000000) --
(-0.8468548,-0.0367403) --
(-0.8473952,-0.0734346) --
(-0.8482936,-0.1100368) --
(-0.8495469,-0.1465011) --
(-0.8511507,-0.1827817) --
(-0.8530990,-0.2188329) --
(-0.8553849,-0.2546094) --
(-0.8580001,-0.2900659) --
(-0.8609349,-0.3251575) --
(-0.8641787,-0.3598397) --
(-0.8677193,-0.3940681) --
(-0.8715434,-0.4277990) --
(-0.8756365,-0.4609887) --
(-0.8799829,-0.4935943) --
(-0.8845657,-0.5255731) --
(-0.8893667,-0.5568830) --
(-0.8943667,-0.5874823) --
(-0.8995451,-0.6173297) --
(-0.9048803,-0.6463844) --
(-0.9103494,-0.6746063) --
(-0.9159285,-0.7019554) --
(-0.9215923,-0.7283922) --
(-0.9273144,-0.7538777) --
(-0.9330674,-0.7783728) --
(-0.9388222,-0.8018391) --
(-0.9445489,-0.8242379) --
(-0.9502160,-0.8455303) --
(-0.9557905,-0.8656775) --
(-0.9612380,-0.8846397) --
(-0.9665223,-0.9023763) --
(-0.9716054,-0.9188452) --
(-0.9764468,-0.9340020) --
(-0.9810036,-0.9477992) --
(-0.9852292,-0.9601846) --
(-0.9890727,-0.9710989) --
(-0.9924772,-0.9804723) --
(-0.9953762,-0.9882175) --
(-0.9976885,-0.9942163) --
(-0.9993019,-0.9982843) --
(-1.0000000,-1.0000000) --
(-0.9982843,-0.9993019) --
(-0.9942163,-0.9976885) --
(-0.9882175,-0.9953762) --
(-0.9804723,-0.9924772) --
(-0.9710989,-0.9890727) --
(-0.9601846,-0.9852292) --
(-0.9477992,-0.9810036) --
(-0.9340020,-0.9764468) --
(-0.9188452,-0.9716054) --
(-0.9023763,-0.9665223) --
(-0.8846397,-0.9612380) --
(-0.8656775,-0.9557905) --
(-0.8455303,-0.9502160) --
(-0.8242379,-0.9445489) --
(-0.8018391,-0.9388222) --
(-0.7783728,-0.9330674) --
(-0.7538777,-0.9273144) --
(-0.7283922,-0.9215923) --
(-0.7019554,-0.9159285) --
(-0.6746063,-0.9103494) --
(-0.6463844,-0.9048803) --
(-0.6173297,-0.8995451) --
(-0.5874823,-0.8943667) --
(-0.5568830,-0.8893667) --
(-0.5255731,-0.8845657) --
(-0.4935943,-0.8799829) --
(-0.4609887,-0.8756365) --
(-0.4277990,-0.8715434) --
(-0.3940681,-0.8677193) --
(-0.3598397,-0.8641787) --
(-0.3251575,-0.8609349) --
(-0.2900659,-0.8580001) --
(-0.2546094,-0.8553849) --
(-0.2188329,-0.8530990) --
(-0.1827817,-0.8511507) --
(-0.1465011,-0.8495469) --
(-0.1100368,-0.8482936) --
(-0.0734346,-0.8473952) --
(-0.0367403,-0.8468548) --
(-0.0000000,-0.8466745) --
(0.0367403,-0.8468548) --
(0.0734346,-0.8473952) --
(0.1100368,-0.8482936) --
(0.1465011,-0.8495469) --
(0.1827817,-0.8511507) --
(0.2188329,-0.8530990) --
(0.2546094,-0.8553849) --
(0.2900659,-0.8580001) --
(0.3251575,-0.8609349) --
(0.3598397,-0.8641787) --
(0.3940681,-0.8677193) --
(0.4277990,-0.8715434) --
(0.4609887,-0.8756365) --
(0.4935943,-0.8799829) --
(0.5255731,-0.8845657) --
(0.5568830,-0.8893667) --
(0.5874823,-0.8943667) --
(0.6173297,-0.8995451) --
(0.6463844,-0.9048803) --
(0.6746063,-0.9103494) --
(0.7019554,-0.9159285) --
(0.7283922,-0.9215923) --
(0.7538777,-0.9273144) --
(0.7783728,-0.9330674) --
(0.8018391,-0.9388222) --
(0.8242379,-0.9445489) --
(0.8455303,-0.9502160) --
(0.8656775,-0.9557905) --
(0.8846397,-0.9612380) --
(0.9023763,-0.9665223) --
(0.9188452,-0.9716054) --
(0.9340020,-0.9764468) --
(0.9477992,-0.9810036) --
(0.9601846,-0.9852292) --
(0.9710989,-0.9890727) --
(0.9804723,-0.9924772) --
(0.9882175,-0.9953762) --
(0.9942163,-0.9976885) --
(0.9982843,-0.9993019) --
(1.0000000,-1.0000000) --cycle;
 \draw[hsaxis] (-1.75,0)--(1.88,0) node[below left=2pt] {$x$};
 \draw[hsaxis] (0,-1.76)--(0,1.85) node[above] {$y$};
 \draw[hsguide] (-1,-1) rectangle (1,1);
 \draw[hsblue] (1.0000000,-1.0000000) --
(0.9993019,-0.9982843) --
(0.9976885,-0.9942163) --
(0.9953762,-0.9882175) --
(0.9924772,-0.9804723) --
(0.9890727,-0.9710989) --
(0.9852292,-0.9601846) --
(0.9810036,-0.9477992) --
(0.9764468,-0.9340020) --
(0.9716054,-0.9188452) --
(0.9665223,-0.9023763) --
(0.9612380,-0.8846397) --
(0.9557905,-0.8656775) --
(0.9502160,-0.8455303) --
(0.9445489,-0.8242379) --
(0.9388222,-0.8018391) --
(0.9330674,-0.7783728) --
(0.9273144,-0.7538777) --
(0.9215923,-0.7283922) --
(0.9159285,-0.7019554) --
(0.9103494,-0.6746063) --
(0.9048803,-0.6463844) --
(0.8995451,-0.6173297) --
(0.8943667,-0.5874823) --
(0.8893667,-0.5568830) --
(0.8845657,-0.5255731) --
(0.8799829,-0.4935943) --
(0.8756365,-0.4609887) --
(0.8715434,-0.4277990) --
(0.8677193,-0.3940681) --
(0.8641787,-0.3598397) --
(0.8609349,-0.3251575) --
(0.8580001,-0.2900659) --
(0.8553849,-0.2546094) --
(0.8530990,-0.2188329) --
(0.8511507,-0.1827817) --
(0.8495469,-0.1465011) --
(0.8482936,-0.1100368) --
(0.8473952,-0.0734346) --
(0.8468548,-0.0367403) --
(0.8466745,-0.0000000) --
(0.8468548,0.0367403) --
(0.8473952,0.0734346) --
(0.8482936,0.1100368) --
(0.8495469,0.1465011) --
(0.8511507,0.1827817) --
(0.8530990,0.2188329) --
(0.8553849,0.2546094) --
(0.8580001,0.2900659) --
(0.8609349,0.3251575) --
(0.8641787,0.3598397) --
(0.8677193,0.3940681) --
(0.8715434,0.4277990) --
(0.8756365,0.4609887) --
(0.8799829,0.4935943) --
(0.8845657,0.5255731) --
(0.8893667,0.5568830) --
(0.8943667,0.5874823) --
(0.8995451,0.6173297) --
(0.9048803,0.6463844) --
(0.9103494,0.6746063) --
(0.9159285,0.7019554) --
(0.9215923,0.7283922) --
(0.9273144,0.7538777) --
(0.9330674,0.7783728) --
(0.9388222,0.8018391) --
(0.9445489,0.8242379) --
(0.9502160,0.8455303) --
(0.9557905,0.8656775) --
(0.9612380,0.8846397) --
(0.9665223,0.9023763) --
(0.9716054,0.9188452) --
(0.9764468,0.9340020) --
(0.9810036,0.9477992) --
(0.9852292,0.9601846) --
(0.9890727,0.9710989) --
(0.9924772,0.9804723) --
(0.9953762,0.9882175) --
(0.9976885,0.9942163) --
(0.9993019,0.9982843) --
(1.0000000,1.0000000) --
(0.9982843,0.9993019) --
(0.9942163,0.9976885) --
(0.9882175,0.9953762) --
(0.9804723,0.9924772) --
(0.9710989,0.9890727) --
(0.9601846,0.9852292) --
(0.9477992,0.9810036) --
(0.9340020,0.9764468) --
(0.9188452,0.9716054) --
(0.9023763,0.9665223) --
(0.8846397,0.9612380) --
(0.8656775,0.9557905) --
(0.8455303,0.9502160) --
(0.8242379,0.9445489) --
(0.8018391,0.9388222) --
(0.7783728,0.9330674) --
(0.7538777,0.9273144) --
(0.7283922,0.9215923) --
(0.7019554,0.9159285) --
(0.6746063,0.9103494) --
(0.6463844,0.9048803) --
(0.6173297,0.8995451) --
(0.5874823,0.8943667) --
(0.5568830,0.8893667) --
(0.5255731,0.8845657) --
(0.4935943,0.8799829) --
(0.4609887,0.8756365) --
(0.4277990,0.8715434) --
(0.3940681,0.8677193) --
(0.3598397,0.8641787) --
(0.3251575,0.8609349) --
(0.2900659,0.8580001) --
(0.2546094,0.8553849) --
(0.2188329,0.8530990) --
(0.1827817,0.8511507) --
(0.1465011,0.8495469) --
(0.1100368,0.8482936) --
(0.0734346,0.8473952) --
(0.0367403,0.8468548) --
(0.0000000,0.8466745) --
(-0.0367403,0.8468548) --
(-0.0734346,0.8473952) --
(-0.1100368,0.8482936) --
(-0.1465011,0.8495469) --
(-0.1827817,0.8511507) --
(-0.2188329,0.8530990) --
(-0.2546094,0.8553849) --
(-0.2900659,0.8580001) --
(-0.3251575,0.8609349) --
(-0.3598397,0.8641787) --
(-0.3940681,0.8677193) --
(-0.4277990,0.8715434) --
(-0.4609887,0.8756365) --
(-0.4935943,0.8799829) --
(-0.5255731,0.8845657) --
(-0.5568830,0.8893667) --
(-0.5874823,0.8943667) --
(-0.6173297,0.8995451) --
(-0.6463844,0.9048803) --
(-0.6746063,0.9103494) --
(-0.7019554,0.9159285) --
(-0.7283922,0.9215923) --
(-0.7538777,0.9273144) --
(-0.7783728,0.9330674) --
(-0.8018391,0.9388222) --
(-0.8242379,0.9445489) --
(-0.8455303,0.9502160) --
(-0.8656775,0.9557905) --
(-0.8846397,0.9612380) --
(-0.9023763,0.9665223) --
(-0.9188452,0.9716054) --
(-0.9340020,0.9764468) --
(-0.9477992,0.9810036) --
(-0.9601846,0.9852292) --
(-0.9710989,0.9890727) --
(-0.9804723,0.9924772) --
(-0.9882175,0.9953762) --
(-0.9942163,0.9976885) --
(-0.9982843,0.9993019) --
(-1.0000000,1.0000000) --
(-0.9993019,0.9982843) --
(-0.9976885,0.9942163) --
(-0.9953762,0.9882175) --
(-0.9924772,0.9804723) --
(-0.9890727,0.9710989) --
(-0.9852292,0.9601846) --
(-0.9810036,0.9477992) --
(-0.9764468,0.9340020) --
(-0.9716054,0.9188452) --
(-0.9665223,0.9023763) --
(-0.9612380,0.8846397) --
(-0.9557905,0.8656775) --
(-0.9502160,0.8455303) --
(-0.9445489,0.8242379) --
(-0.9388222,0.8018391) --
(-0.9330674,0.7783728) --
(-0.9273144,0.7538777) --
(-0.9215923,0.7283922) --
(-0.9159285,0.7019554) --
(-0.9103494,0.6746063) --
(-0.9048803,0.6463844) --
(-0.8995451,0.6173297) --
(-0.8943667,0.5874823) --
(-0.8893667,0.5568830) --
(-0.8845657,0.5255731) --
(-0.8799829,0.4935943) --
(-0.8756365,0.4609887) --
(-0.8715434,0.4277990) --
(-0.8677193,0.3940681) --
(-0.8641787,0.3598397) --
(-0.8609349,0.3251575) --
(-0.8580001,0.2900659) --
(-0.8553849,0.2546094) --
(-0.8530990,0.2188329) --
(-0.8511507,0.1827817) --
(-0.8495469,0.1465011) --
(-0.8482936,0.1100368) --
(-0.8473952,0.0734346) --
(-0.8468548,0.0367403) --
(-0.8466745,0.0000000) --
(-0.8468548,-0.0367403) --
(-0.8473952,-0.0734346) --
(-0.8482936,-0.1100368) --
(-0.8495469,-0.1465011) --
(-0.8511507,-0.1827817) --
(-0.8530990,-0.2188329) --
(-0.8553849,-0.2546094) --
(-0.8580001,-0.2900659) --
(-0.8609349,-0.3251575) --
(-0.8641787,-0.3598397) --
(-0.8677193,-0.3940681) --
(-0.8715434,-0.4277990) --
(-0.8756365,-0.4609887) --
(-0.8799829,-0.4935943) --
(-0.8845657,-0.5255731) --
(-0.8893667,-0.5568830) --
(-0.8943667,-0.5874823) --
(-0.8995451,-0.6173297) --
(-0.9048803,-0.6463844) --
(-0.9103494,-0.6746063) --
(-0.9159285,-0.7019554) --
(-0.9215923,-0.7283922) --
(-0.9273144,-0.7538777) --
(-0.9330674,-0.7783728) --
(-0.9388222,-0.8018391) --
(-0.9445489,-0.8242379) --
(-0.9502160,-0.8455303) --
(-0.9557905,-0.8656775) --
(-0.9612380,-0.8846397) --
(-0.9665223,-0.9023763) --
(-0.9716054,-0.9188452) --
(-0.9764468,-0.9340020) --
(-0.9810036,-0.9477992) --
(-0.9852292,-0.9601846) --
(-0.9890727,-0.9710989) --
(-0.9924772,-0.9804723) --
(-0.9953762,-0.9882175) --
(-0.9976885,-0.9942163) --
(-0.9993019,-0.9982843) --
(-1.0000000,-1.0000000) --
(-0.9982843,-0.9993019) --
(-0.9942163,-0.9976885) --
(-0.9882175,-0.9953762) --
(-0.9804723,-0.9924772) --
(-0.9710989,-0.9890727) --
(-0.9601846,-0.9852292) --
(-0.9477992,-0.9810036) --
(-0.9340020,-0.9764468) --
(-0.9188452,-0.9716054) --
(-0.9023763,-0.9665223) --
(-0.8846397,-0.9612380) --
(-0.8656775,-0.9557905) --
(-0.8455303,-0.9502160) --
(-0.8242379,-0.9445489) --
(-0.8018391,-0.9388222) --
(-0.7783728,-0.9330674) --
(-0.7538777,-0.9273144) --
(-0.7283922,-0.9215923) --
(-0.7019554,-0.9159285) --
(-0.6746063,-0.9103494) --
(-0.6463844,-0.9048803) --
(-0.6173297,-0.8995451) --
(-0.5874823,-0.8943667) --
(-0.5568830,-0.8893667) --
(-0.5255731,-0.8845657) --
(-0.4935943,-0.8799829) --
(-0.4609887,-0.8756365) --
(-0.4277990,-0.8715434) --
(-0.3940681,-0.8677193) --
(-0.3598397,-0.8641787) --
(-0.3251575,-0.8609349) --
(-0.2900659,-0.8580001) --
(-0.2546094,-0.8553849) --
(-0.2188329,-0.8530990) --
(-0.1827817,-0.8511507) --
(-0.1465011,-0.8495469) --
(-0.1100368,-0.8482936) --
(-0.0734346,-0.8473952) --
(-0.0367403,-0.8468548) --
(-0.0000000,-0.8466745) --
(0.0367403,-0.8468548) --
(0.0734346,-0.8473952) --
(0.1100368,-0.8482936) --
(0.1465011,-0.8495469) --
(0.1827817,-0.8511507) --
(0.2188329,-0.8530990) --
(0.2546094,-0.8553849) --
(0.2900659,-0.8580001) --
(0.3251575,-0.8609349) --
(0.3598397,-0.8641787) --
(0.3940681,-0.8677193) --
(0.4277990,-0.8715434) --
(0.4609887,-0.8756365) --
(0.4935943,-0.8799829) --
(0.5255731,-0.8845657) --
(0.5568830,-0.8893667) --
(0.5874823,-0.8943667) --
(0.6173297,-0.8995451) --
(0.6463844,-0.9048803) --
(0.6746063,-0.9103494) --
(0.7019554,-0.9159285) --
(0.7283922,-0.9215923) --
(0.7538777,-0.9273144) --
(0.7783728,-0.9330674) --
(0.8018391,-0.9388222) --
(0.8242379,-0.9445489) --
(0.8455303,-0.9502160) --
(0.8656775,-0.9557905) --
(0.8846397,-0.9612380) --
(0.9023763,-0.9665223) --
(0.9188452,-0.9716054) --
(0.9340020,-0.9764468) --
(0.9477992,-0.9810036) --
(0.9601846,-0.9852292) --
(0.9710989,-0.9890727) --
(0.9804723,-0.9924772) --
(0.9882175,-0.9953762) --
(0.9942163,-0.9976885) --
(0.9982843,-0.9993019) --
(1.0000000,-1.0000000) --cycle;
 \foreach \x/\y in {1/1,1/-1,-1/1,-1/-1}{\node[hsdot] at (\x,\y) {};}
 \node[above right=2pt] at (1,1) {$b$};
 \node[below right=2pt] at (1,-1) {$\bar b$};
 \draw[black!50,line width=.35pt] (1,-.035)--(1,.035);
 \draw[black!50,line width=.35pt] (-1,-.035)--(-1,.035);
 \node[below=3pt] at (1,0) {$\kappa$};
 \node[below=3pt] at (-1,0) {$-\kappa$};
 \node[left=3pt] at (0,1) {$\kappa$};
 \node at (-.95,1.43) {$\widetilde D_2$};
 \draw[black!75,line width=.45pt] (0.778269,0.908156) arc[start angle=202.5,end angle=247.5,radius=.24];
 \node at (.62,.62) {$\pi/4$};
\end{scope}
\node[below=7pt] at (0,-3.13) {$D_2=\{\nu:\ |\nu|>\sqrt8\}$};
\node[below=7pt] at (8.1,-3.13) {$\zeta=x+iy=F_2(\nu)$};
\end{tikzpicture}
}
\caption{The map $F_2:D_2\to\widetilde D_2$. The image of $|\nu|=\sqrt8$ is contained in the dashed square. The angle marked at $b$ belongs to the bounded complementary domain; the angle of $\widetilde D_2$ is $7\pi/4$.}
\label{fig:F2}
\end{figure}

For $\gamma\to +\infty$ one has the explicit solution $W_0$ defined as
$$
W_0=(1+64\nu^{-4})^{-1/2}.
$$
The problem is that we do not see here any difference between $w_+$ and $w_-$ at this stage. Then, we do a perturbation around such $W_0$. For that, define
\[
 W=W_0(1+\widetilde W),\qquad
 q=W_0^{-3/2}=(1+64\nu^{-4})^{3/4}.
\]
All powers are fixed by their positive values on the positive real axis.
We define $F_i'=q$, normalized by $F_i(\nu)-\nu\to0$ at infinity,
on the two open domains (see Figures \ref{fig:F1}-\ref{fig:F2})
\[
 D_1=\{\nu\ne0:|\arg\nu|<\pi/4\},\qquad
 D_2=\{\nu:|\nu|>\sqrt8\}.
\]
Equivalently,
\[
 F_i(\nu)=\nu+\int_\infty^\nu(q(u)-1)\,du.
\]
The integral is independent of path on $D_1$, which is simply connected.
In $D_2$ the same conclusion follows from the Laurent series: $q-1$
contains only powers $\nu^{-4j}$, $j\ge1$, so its integral in every
closed path vanishes. Also notice that the two functions agree on $D_1\cap D_2$.

In the following two propositions, we  study the validity of the change of variables in each domain.
\begin{pro}\label{prop:F1}
The map $F_1$ is a conformal bijection from $D_1$ onto
\[
 \widetilde D_1=\C\setminus
 \bigl(\{x+iy:x\ge\kappa,\ y\ge x\}
       \cup\{x+iy:x\ge\kappa,\ y\le-x\}\bigr),
 \qquad \kappa=\frac32B(3/4,3/4).
\]
It also satisfies
$F_1(2+2i)=b=\kappa(1+i)$ and $F_1(2-2i)=\bar b$.
Moreover,
\begin{align*}
 F_1(\nu)&=\nu-16\nu^{-3}+O(\nu^{-7}),\quad \nu\to\infty,\\
 F_1(\nu)&=\kappa-8\sqrt2\nu^{-2}+O(\nu^2), \quad \nu\to0.
\end{align*}
The positive real axis is mapped increasingly onto the real axis. We refer to Figure~\ref{fig:F1} for an illustration of the domains.
\end{pro}
\begin{proof}
First we prove injectivity. Write $\nu=e^u$, with
$|\operatorname{Im}u|<\pi/4$. If $\theta=\operatorname{Im}u>0$, then
\[
 -4\theta<\arg(1+64e^{-4u})<0,
 \qquad -2\theta<\arg(e^uq(e^u))<\theta.
\]
For $\theta<0$ the conjugate inequalities hold. Therefore
$\operatorname{Re}(e^uq(e^u))>0$ on this convex strip. For distinct
$u_1,u_2$ in the strip, the fundamental theorem of calculus gives
\[
 \frac{F_1(e^{u_2})-F_1(e^{u_1})}{u_2-u_1}
 =\int_0^1 e^{u_1+t(u_2-u_1)}q(e^{u_1+t(u_2-u_1)})\,dt.
\]
Its real part is positive, so the quotient is nonzero. Thus $F_1$ is
injective. Also, its derivative $q$ is nonzero in $D_1$.

On the upper boundary path $\nu=re^{i\pi/4}$, $r>\sqrt8$, the
boundary value of $q$ is positive. At $r=\sqrt8$ the normalized
primitive has the value
\begin{align*}
 F_1(2+2i)
 &=e^{i\pi/4}\left\{\sqrt8+
   \int_{\sqrt8}^{\infty}[1-(1-64r^{-4})^{3/4}]\,dr\right\}\\
 &=e^{i\pi/4}\,192\int_{\sqrt8}^{\infty}
            r^{-4}(1-64r^{-4})^{-\frac14}\,dr\\
 &=\frac34(2+2i)B(3/4,3/4)=b.
\end{align*}
The second equality is integration by parts; the third uses $v=64r^{-4}$.
For $r>\sqrt8$ the upper boundary therefore maps onto the diagonal
path $b+t(1+i)$, $t>0$. For $0<r<\sqrt8$, the boundary value taken
from within $D_1$ has $\arg q=-3\pi/4$. Hence
$e^{i\pi/4}q(re^{i\pi/4})$ is negative imaginary, and the boundary
image is a vertical path starting at $b$. Conjugation gives the two
lower boundary paths starting at $\bar b$.

At infinity,
$q=1+48\nu^{-4}+O(\nu^{-8})$, giving the stated expansion
for $F_1$. At zero,
$q=16\sqrt2\nu^{-3}(1+O(\nu^4))$, so
\[
 F_1(\nu)=C-8\sqrt2\nu^{-2}+O(\nu^2).
\]
The constant is real since $F_1$ is real on the positive axis.
On the upper boundary the leading singular term is imaginary, whereas
$\operatorname{Re}F_1=\kappa$; consequently $C=\kappa$. This proves
that the vertical boundary path extends to infinity. It also proves
that the image of the positive axis is all of $\R$, because $q>0$
there and the two endpoint limits are $-\infty$ and $+\infty$.

It remains to identify the image. No interior image point can also be
a finite boundary limit: local invertibility and injectivity would force
a boundary-approaching preimage sequence to converge to its interior
preimage. Thus $F_1(D_1)$ avoids the four boundary paths just computed.
It is connected and contains $\R$, so it is contained in
$\widetilde D_1$. It is relatively open there. It is also relatively
closed: for a sequence of image points converging inside
$\widetilde D_1$, the two endpoint expansions prevent preimages from
escaping to zero or infinity, and the boundary formulas prevent escape
to a finite boundary point. A subsequence of the preimages therefore
converges inside $D_1$. Since $\widetilde D_1$ is connected, the image
is all of $\widetilde D_1$.
\end{proof}

\begin{pro}\label{prop:F2}
The map $F_2$ is a conformal bijection from $D_2$ onto the exterior
$\widetilde D_2$ of a simple closed curve contained in
$[-\kappa,\kappa]^2$. The curve is invariant under conjugation and
rotation by $\pi/2$, and passes through $\kappa(\pm1\pm i)$.
At each of those points the bounded complementary domain has angle
$\pi/4$, and $\widetilde D_2$ has angle $7\pi/4$.
The expansion of $F_1$ at infinity also holds for $F_2$. We refer to Figure~\ref{fig:F2} for an illustration of the domains.
\end{pro}
\begin{proof}
The Laurent expansion gives
$F_2(i\nu)=iF_2(\nu)$ and
$F_2(\bar\nu)=\overline{F_2(\nu)}$.
Using $(1+u)^{3/4}-1\le3u/4$ for $u\ge0$ yields
\[
 F_2(\sqrt8)=\sqrt8-
 \int_{\sqrt8}^{\infty}[(1+64r^{-4})^{3/4}-1]dr
 \ge\frac34\sqrt8>0.
\]
For $\nu=\sqrt8e^{i\theta}$ and $0<\theta<\pi/4$,
\[
 \frac{d}{d\theta}F_2(\sqrt8e^{i\theta})
 =i\sqrt8(2\cos2\theta)^{3/4}e^{-i\theta/2}.
\]
Both coordinates are strictly increasing, the imaginary coordinate
faster than the real one. The arc ends at $b$ and lies in
$0<\operatorname{Im}\zeta<\operatorname{Re}\zeta\le\kappa$.
Conjugation and rotation by $\pi/2$ therefore give a simple closed
curve in the stated square. At $b$, the directions of the two arcs
leaving the corner are $9\pi/8$ and $11\pi/8$, proving the angle
statements.

For a point off the curve, apply the argument principle to
$F_2(\nu)-\zeta$ on
$\sqrt8+\epsilon<|\nu|<R$. As $\epsilon\downarrow0$ and
$R\uparrow\infty$, the winding number on the large circle is one. On the circle approaching
$|\nu|=\sqrt8$ it is one for points inside the image curve and zero outside.
It follows that every exterior point has precisely one preimage and
no interior point has a preimage. Every preimage is simple because
$q\ne0$ in $D_2$. Finally, a point on the boundary curve cannot be
attained inside $D_2$, since local openness would then give an interior
image point. The expansion at infinity follows directly by integration
of the Laurent series for $q$.
\end{proof}

Write now $\omega(\zeta)=\widetilde W(F_i^{-1}(\zeta))$. The chain rule gives
\begin{align*}
 W''-\nu^{-1}W'
 &=W_0q^2\omega''
 +(2W_0'q+W_0q'-\nu^{-1}W_0q)\omega' +(W_0''-\nu^{-1}W_0')(1+\omega).
\end{align*}
Dividing the equation by $W_0q^2=W_0^{-2}$ gives
\begin{equation}\label{eq:omega}
 \gamma^{-1/2}\omega''-\omega
 =-\gamma^{-1/2}A(\zeta)\omega'
  -\gamma^{-1/2}B(\zeta)(1+\omega)+N(\omega),
\end{equation}
where, with $\nu=F_i^{-1}(\zeta)$,
\begin{align*}
 A(\zeta)&=\frac1q\left(\frac{W_0'}{2W_0}-\frac1\nu\right)
       =-\frac{\nu^6}{(\nu^4+64)^{7/4}},\\
 B(\zeta)&=(W_0''-\nu^{-1}W_0')W_0^2
       =-\frac{768\nu^8}{(\nu^4+64)^{7/2}},\\
 N(u)&=\frac12[1-(1+u)^{-2}]-u
      =-\frac{u^2(3+2u)}{2(1+u)^2}.
\end{align*}

At infinity on the $F_2$ branch, and at the $\nu\to\infty$ end on
the $F_1$ branch,
\[
 A=O(\zeta^{-1}),\qquad B=O(\zeta^{-6}).
\]
At the $\nu\to0$ end on the $F_1$ branch the estimates are
$A=O(\zeta^{-3})$, $B=O(\zeta^{-4})$.

Fix $c>0$ sufficiently small for the local convergent expansions below,
with $c<\kappa/4$, and then choose $0<\delta<c/16$. Define the domains
\begin{align*}
 \widetilde\Omega_2&=\{x+iy:y>\kappa+\delta-\tfrac12(x-\kappa)_+\},\\
 \widetilde\Omega_1&=\{x+iy:|y|<\kappa-\delta+\tfrac12(x-\kappa)_+\}.
\end{align*}
They are contained in $\widetilde D_2$ and $\widetilde D_1$, respectively.
Their relevant distances from $b,\bar b$ are bounded below by positive
multiples of $\delta$. Consequently $A$ is bounded there and
$(1+|\zeta|)^2B$ is bounded there.
For complex parameters in what follows, all powers of $\gamma$ are
continued from positive real $\gamma$, with $|\arg\gamma|<1/10$.

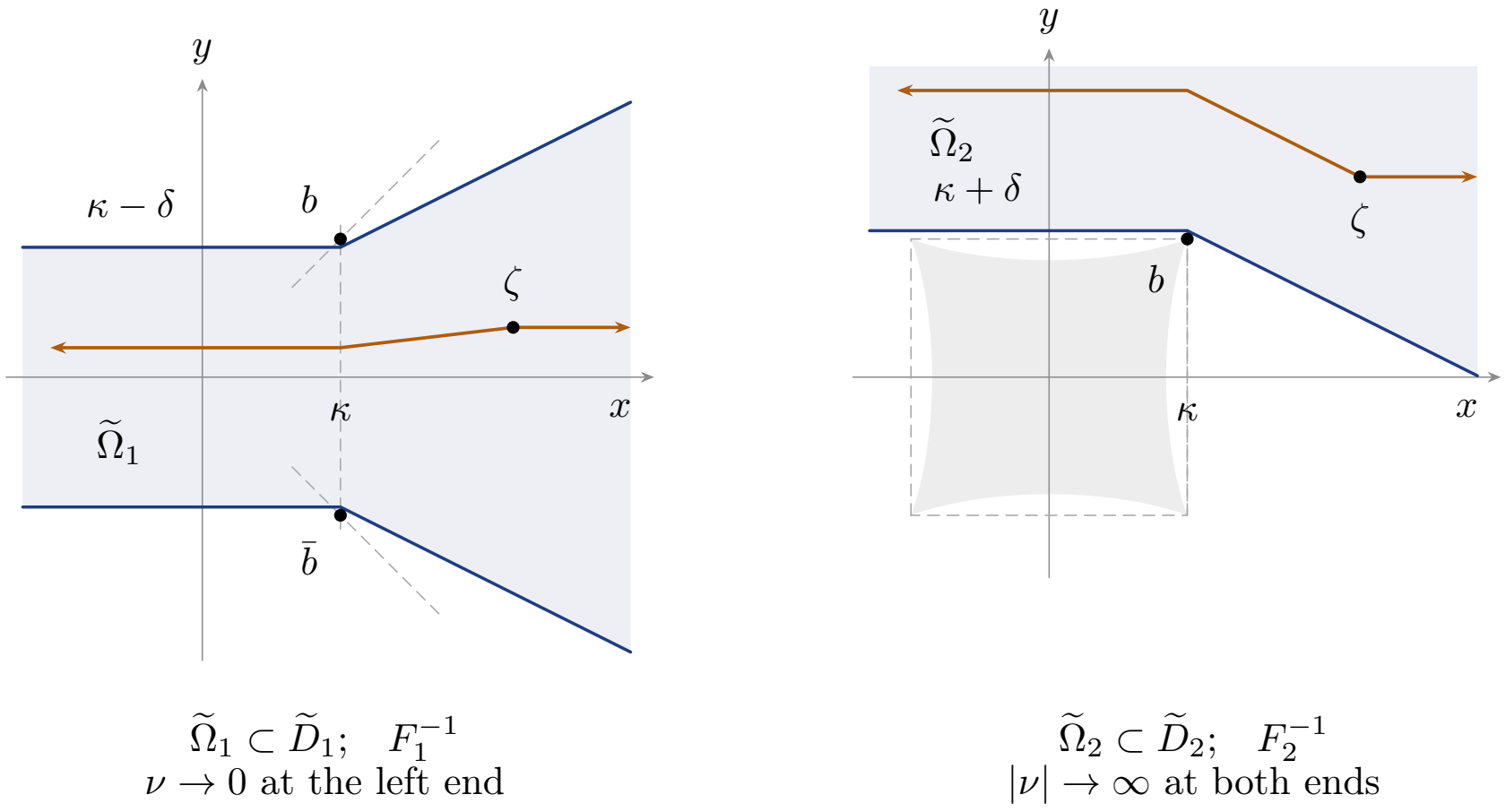
\begin{figure}[!htbp]
\centering
\resizebox{.7\linewidth}{!}{%

\begin{tikzpicture}[font=\small,line cap=round,line join=round]
\begin{scope}[x=1.24cm,y=1.24cm]
 \path[fill=hsBlue!8] (-1.3,-.94)--(1,-.94)--(3.1,-1.99)--(3.1,1.99)--(1,.94)--(-1.3,.94)--cycle;
 \draw[hsaxis] (-1.42,0)--(3.27,0) node[below left=2pt] {$x$};
 \draw[hsaxis] (0,-2.05)--(0,2.16) node[above] {$y$};
 \draw[hsguide] (1,-1.1)--(1,1.1);
 \draw[hsguide] (.65,.65)--(1.75,1.75);
 \draw[hsguide] (.65,-.65)--(1.75,-1.75);
 \draw[hsblue] (-1.3,.94)--(1,.94)--(3.1,1.99);
 \draw[hsblue] (-1.3,-.94)--(1,-.94)--(3.1,-1.99);
 \node[hsdot] at (1,1) {};
 \node[hsdot] at (1,-1) {};
 \node[above left=2pt] at (1,1.03) {$b$};
 \node[below left=2pt] at (1,-1.03) {$\bar b$};
 \node[above left=3pt] at (0,.94) {$\kappa-\delta$};
 \node[below=3pt] at (1,0) {$\kappa$};
 \node at (-.6,-.47) {$\widetilde\Omega_1$};
 \draw[hspath,-{Stealth[length=4pt]}] (2.25,.36)--(1,.213)--(-1.1,.213);
 \draw[hspath,-{Stealth[length=4pt]}] (2.25,.36)--(3.1,.36);
 \node[hsdot] at (2.25,.36) {};
 \node[above=3pt] at (2.25,.36) {$\zeta$};
\end{scope}
\begin{scope}[shift={(7.6,0)},x=1.24cm,y=1.24cm]
 \path[fill=black!7] (1.0000000,-1.0000000) --
(0.9993019,-0.9982843) --
(0.9976885,-0.9942163) --
(0.9953762,-0.9882175) --
(0.9924772,-0.9804723) --
(0.9890727,-0.9710989) --
(0.9852292,-0.9601846) --
(0.9810036,-0.9477992) --
(0.9764468,-0.9340020) --
(0.9716054,-0.9188452) --
(0.9665223,-0.9023763) --
(0.9612380,-0.8846397) --
(0.9557905,-0.8656775) --
(0.9502160,-0.8455303) --
(0.9445489,-0.8242379) --
(0.9388222,-0.8018391) --
(0.9330674,-0.7783728) --
(0.9273144,-0.7538777) --
(0.9215923,-0.7283922) --
(0.9159285,-0.7019554) --
(0.9103494,-0.6746063) --
(0.9048803,-0.6463844) --
(0.8995451,-0.6173297) --
(0.8943667,-0.5874823) --
(0.8893667,-0.5568830) --
(0.8845657,-0.5255731) --
(0.8799829,-0.4935943) --
(0.8756365,-0.4609887) --
(0.8715434,-0.4277990) --
(0.8677193,-0.3940681) --
(0.8641787,-0.3598397) --
(0.8609349,-0.3251575) --
(0.8580001,-0.2900659) --
(0.8553849,-0.2546094) --
(0.8530990,-0.2188329) --
(0.8511507,-0.1827817) --
(0.8495469,-0.1465011) --
(0.8482936,-0.1100368) --
(0.8473952,-0.0734346) --
(0.8468548,-0.0367403) --
(0.8466745,-0.0000000) --
(0.8468548,0.0367403) --
(0.8473952,0.0734346) --
(0.8482936,0.1100368) --
(0.8495469,0.1465011) --
(0.8511507,0.1827817) --
(0.8530990,0.2188329) --
(0.8553849,0.2546094) --
(0.8580001,0.2900659) --
(0.8609349,0.3251575) --
(0.8641787,0.3598397) --
(0.8677193,0.3940681) --
(0.8715434,0.4277990) --
(0.8756365,0.4609887) --
(0.8799829,0.4935943) --
(0.8845657,0.5255731) --
(0.8893667,0.5568830) --
(0.8943667,0.5874823) --
(0.8995451,0.6173297) --
(0.9048803,0.6463844) --
(0.9103494,0.6746063) --
(0.9159285,0.7019554) --
(0.9215923,0.7283922) --
(0.9273144,0.7538777) --
(0.9330674,0.7783728) --
(0.9388222,0.8018391) --
(0.9445489,0.8242379) --
(0.9502160,0.8455303) --
(0.9557905,0.8656775) --
(0.9612380,0.8846397) --
(0.9665223,0.9023763) --
(0.9716054,0.9188452) --
(0.9764468,0.9340020) --
(0.9810036,0.9477992) --
(0.9852292,0.9601846) --
(0.9890727,0.9710989) --
(0.9924772,0.9804723) --
(0.9953762,0.9882175) --
(0.9976885,0.9942163) --
(0.9993019,0.9982843) --
(1.0000000,1.0000000) --
(0.9982843,0.9993019) --
(0.9942163,0.9976885) --
(0.9882175,0.9953762) --
(0.9804723,0.9924772) --
(0.9710989,0.9890727) --
(0.9601846,0.9852292) --
(0.9477992,0.9810036) --
(0.9340020,0.9764468) --
(0.9188452,0.9716054) --
(0.9023763,0.9665223) --
(0.8846397,0.9612380) --
(0.8656775,0.9557905) --
(0.8455303,0.9502160) --
(0.8242379,0.9445489) --
(0.8018391,0.9388222) --
(0.7783728,0.9330674) --
(0.7538777,0.9273144) --
(0.7283922,0.9215923) --
(0.7019554,0.9159285) --
(0.6746063,0.9103494) --
(0.6463844,0.9048803) --
(0.6173297,0.8995451) --
(0.5874823,0.8943667) --
(0.5568830,0.8893667) --
(0.5255731,0.8845657) --
(0.4935943,0.8799829) --
(0.4609887,0.8756365) --
(0.4277990,0.8715434) --
(0.3940681,0.8677193) --
(0.3598397,0.8641787) --
(0.3251575,0.8609349) --
(0.2900659,0.8580001) --
(0.2546094,0.8553849) --
(0.2188329,0.8530990) --
(0.1827817,0.8511507) --
(0.1465011,0.8495469) --
(0.1100368,0.8482936) --
(0.0734346,0.8473952) --
(0.0367403,0.8468548) --
(0.0000000,0.8466745) --
(-0.0367403,0.8468548) --
(-0.0734346,0.8473952) --
(-0.1100368,0.8482936) --
(-0.1465011,0.8495469) --
(-0.1827817,0.8511507) --
(-0.2188329,0.8530990) --
(-0.2546094,0.8553849) --
(-0.2900659,0.8580001) --
(-0.3251575,0.8609349) --
(-0.3598397,0.8641787) --
(-0.3940681,0.8677193) --
(-0.4277990,0.8715434) --
(-0.4609887,0.8756365) --
(-0.4935943,0.8799829) --
(-0.5255731,0.8845657) --
(-0.5568830,0.8893667) --
(-0.5874823,0.8943667) --
(-0.6173297,0.8995451) --
(-0.6463844,0.9048803) --
(-0.6746063,0.9103494) --
(-0.7019554,0.9159285) --
(-0.7283922,0.9215923) --
(-0.7538777,0.9273144) --
(-0.7783728,0.9330674) --
(-0.8018391,0.9388222) --
(-0.8242379,0.9445489) --
(-0.8455303,0.9502160) --
(-0.8656775,0.9557905) --
(-0.8846397,0.9612380) --
(-0.9023763,0.9665223) --
(-0.9188452,0.9716054) --
(-0.9340020,0.9764468) --
(-0.9477992,0.9810036) --
(-0.9601846,0.9852292) --
(-0.9710989,0.9890727) --
(-0.9804723,0.9924772) --
(-0.9882175,0.9953762) --
(-0.9942163,0.9976885) --
(-0.9982843,0.9993019) --
(-1.0000000,1.0000000) --
(-0.9993019,0.9982843) --
(-0.9976885,0.9942163) --
(-0.9953762,0.9882175) --
(-0.9924772,0.9804723) --
(-0.9890727,0.9710989) --
(-0.9852292,0.9601846) --
(-0.9810036,0.9477992) --
(-0.9764468,0.9340020) --
(-0.9716054,0.9188452) --
(-0.9665223,0.9023763) --
(-0.9612380,0.8846397) --
(-0.9557905,0.8656775) --
(-0.9502160,0.8455303) --
(-0.9445489,0.8242379) --
(-0.9388222,0.8018391) --
(-0.9330674,0.7783728) --
(-0.9273144,0.7538777) --
(-0.9215923,0.7283922) --
(-0.9159285,0.7019554) --
(-0.9103494,0.6746063) --
(-0.9048803,0.6463844) --
(-0.8995451,0.6173297) --
(-0.8943667,0.5874823) --
(-0.8893667,0.5568830) --
(-0.8845657,0.5255731) --
(-0.8799829,0.4935943) --
(-0.8756365,0.4609887) --
(-0.8715434,0.4277990) --
(-0.8677193,0.3940681) --
(-0.8641787,0.3598397) --
(-0.8609349,0.3251575) --
(-0.8580001,0.2900659) --
(-0.8553849,0.2546094) --
(-0.8530990,0.2188329) --
(-0.8511507,0.1827817) --
(-0.8495469,0.1465011) --
(-0.8482936,0.1100368) --
(-0.8473952,0.0734346) --
(-0.8468548,0.0367403) --
(-0.8466745,0.0000000) --
(-0.8468548,-0.0367403) --
(-0.8473952,-0.0734346) --
(-0.8482936,-0.1100368) --
(-0.8495469,-0.1465011) --
(-0.8511507,-0.1827817) --
(-0.8530990,-0.2188329) --
(-0.8553849,-0.2546094) --
(-0.8580001,-0.2900659) --
(-0.8609349,-0.3251575) --
(-0.8641787,-0.3598397) --
(-0.8677193,-0.3940681) --
(-0.8715434,-0.4277990) --
(-0.8756365,-0.4609887) --
(-0.8799829,-0.4935943) --
(-0.8845657,-0.5255731) --
(-0.8893667,-0.5568830) --
(-0.8943667,-0.5874823) --
(-0.8995451,-0.6173297) --
(-0.9048803,-0.6463844) --
(-0.9103494,-0.6746063) --
(-0.9159285,-0.7019554) --
(-0.9215923,-0.7283922) --
(-0.9273144,-0.7538777) --
(-0.9330674,-0.7783728) --
(-0.9388222,-0.8018391) --
(-0.9445489,-0.8242379) --
(-0.9502160,-0.8455303) --
(-0.9557905,-0.8656775) --
(-0.9612380,-0.8846397) --
(-0.9665223,-0.9023763) --
(-0.9716054,-0.9188452) --
(-0.9764468,-0.9340020) --
(-0.9810036,-0.9477992) --
(-0.9852292,-0.9601846) --
(-0.9890727,-0.9710989) --
(-0.9924772,-0.9804723) --
(-0.9953762,-0.9882175) --
(-0.9976885,-0.9942163) --
(-0.9993019,-0.9982843) --
(-1.0000000,-1.0000000) --
(-0.9982843,-0.9993019) --
(-0.9942163,-0.9976885) --
(-0.9882175,-0.9953762) --
(-0.9804723,-0.9924772) --
(-0.9710989,-0.9890727) --
(-0.9601846,-0.9852292) --
(-0.9477992,-0.9810036) --
(-0.9340020,-0.9764468) --
(-0.9188452,-0.9716054) --
(-0.9023763,-0.9665223) --
(-0.8846397,-0.9612380) --
(-0.8656775,-0.9557905) --
(-0.8455303,-0.9502160) --
(-0.8242379,-0.9445489) --
(-0.8018391,-0.9388222) --
(-0.7783728,-0.9330674) --
(-0.7538777,-0.9273144) --
(-0.7283922,-0.9215923) --
(-0.7019554,-0.9159285) --
(-0.6746063,-0.9103494) --
(-0.6463844,-0.9048803) --
(-0.6173297,-0.8995451) --
(-0.5874823,-0.8943667) --
(-0.5568830,-0.8893667) --
(-0.5255731,-0.8845657) --
(-0.4935943,-0.8799829) --
(-0.4609887,-0.8756365) --
(-0.4277990,-0.8715434) --
(-0.3940681,-0.8677193) --
(-0.3598397,-0.8641787) --
(-0.3251575,-0.8609349) --
(-0.2900659,-0.8580001) --
(-0.2546094,-0.8553849) --
(-0.2188329,-0.8530990) --
(-0.1827817,-0.8511507) --
(-0.1465011,-0.8495469) --
(-0.1100368,-0.8482936) --
(-0.0734346,-0.8473952) --
(-0.0367403,-0.8468548) --
(-0.0000000,-0.8466745) --
(0.0367403,-0.8468548) --
(0.0734346,-0.8473952) --
(0.1100368,-0.8482936) --
(0.1465011,-0.8495469) --
(0.1827817,-0.8511507) --
(0.2188329,-0.8530990) --
(0.2546094,-0.8553849) --
(0.2900659,-0.8580001) --
(0.3251575,-0.8609349) --
(0.3598397,-0.8641787) --
(0.3940681,-0.8677193) --
(0.4277990,-0.8715434) --
(0.4609887,-0.8756365) --
(0.4935943,-0.8799829) --
(0.5255731,-0.8845657) --
(0.5568830,-0.8893667) --
(0.5874823,-0.8943667) --
(0.6173297,-0.8995451) --
(0.6463844,-0.9048803) --
(0.6746063,-0.9103494) --
(0.7019554,-0.9159285) --
(0.7283922,-0.9215923) --
(0.7538777,-0.9273144) --
(0.7783728,-0.9330674) --
(0.8018391,-0.9388222) --
(0.8242379,-0.9445489) --
(0.8455303,-0.9502160) --
(0.8656775,-0.9557905) --
(0.8846397,-0.9612380) --
(0.9023763,-0.9665223) --
(0.9188452,-0.9716054) --
(0.9340020,-0.9764468) --
(0.9477992,-0.9810036) --
(0.9601846,-0.9852292) --
(0.9710989,-0.9890727) --
(0.9804723,-0.9924772) --
(0.9882175,-0.9953762) --
(0.9942163,-0.9976885) --
(0.9982843,-0.9993019) --
(1.0000000,-1.0000000) --cycle;
 \path[fill=hsBlue!8] (-1.3,1.06)--(1,1.06)--(3.1,.01)--(3.1,2.25)--(-1.3,2.25)--cycle;
 \draw[hsaxis] (-1.42,0)--(3.27,0) node[below left=2pt] {$x$};
 \draw[hsaxis] (0,-1.45)--(0,2.38) node[above] {$y$};
 \draw[hsguide] (1,-1)--(1,1.1);
 \draw[hsguide] (-1,-1) rectangle (1,1);
 \draw[hsblue] (-1.3,1.06)--(1,1.06)--(3.1,.01);
 \node[hsdot] at (1,1) {};
 \node[below left=2pt] at (1,.98) {$b$};
 \node[above left=3pt] at (0,1.06) {$\kappa+\delta$};
 \node[below=3pt] at (1,0) {$\kappa$};
 \node at (-.7,1.72) {$\widetilde\Omega_2$};
 \draw[hspath,-{Stealth[length=4pt]}] (2.25,1.45)--(1,2.075)--(-1.1,2.075);
 \draw[hspath,-{Stealth[length=4pt]}] (2.25,1.45)--(3.1,1.45);
 \node[hsdot] at (2.25,1.45) {};
 \node[below=3pt] at (2.25,1.45) {$\zeta$};
\end{scope}
\node[below=5pt,align=center] at (1.1,-2.7) {$\widetilde\Omega_1\subset\widetilde D_1$;\quad $F_1^{-1}$\\[-1pt] $\nu\to0$ at the left end};
\node[below=5pt,align=center] at (8.9,-2.7) {$\widetilde\Omega_2\subset\widetilde D_2$;\quad $F_2^{-1}$\\[-1pt] $|\nu|\to\infty$ at both ends};
\end{tikzpicture}
}
\caption{The domains $\widetilde\Omega_i$ and paths used to invert $\gamma^{-1/2}\partial_\zeta^2-1$. The paths have monotone real parts and slopes of modulus at most $1/2$. The corner separations are enlarged for clarity.}
\label{fig:omega-domains}
\end{figure}

The domains and the integration paths are illustrated in
Figure~\ref{fig:omega-domains}.

\begin{figure}[!htbp]
\centering
\resizebox{.4\linewidth}{!}{%

\begin{tikzpicture}[font=\small,line cap=round,line join=round,x=1.45cm,y=1.45cm]
 \path[fill=hsBlue!8] (1,0)--(4.4,1.7)--(4.4,-1.7)--cycle;
 \draw[hsaxis] (-.75,0)--(4.7,0) node[below left=2pt] {$x-\kappa$};
 \draw[hsaxis] (0,-1.9)--(0,1.98) node[above] {$y-\kappa$};
 \draw[hsblue] (-.62,-.5)--(0,-.5)--(4.4,1.7);
 \draw[hsblue] (-.62,.5)--(0,.5)--(4.4,-1.7);
 \node[hsopen] at (1,0) {};
 \node[below=4pt] at (1,0) {$2\delta$};
 \node[above left=3pt] at (0,.5) {$\delta$};
 \node[below left=3pt] at (0,-.5) {$-\delta$};
 \node[above left=3pt] at (0,0) {$b$};
 \node[above=3pt,text=hsBlue] at (3.7,1.35) {$\partial\widetilde\Omega_1$};
 \node[below=3pt,text=hsBlue] at (3.7,-1.35) {$\partial\widetilde\Omega_2$};
 \node at (3.05,-.46) {$\widetilde\Omega_1\cap\widetilde\Omega_2$};
 \draw[hsblue,-{Stealth[length=4pt]}] (2.2,.3)--(3.8,.3);
 \node[above=2pt] at (3.05,.3) {$x\to+\infty$};
\end{tikzpicture}
}
\caption{The common domain $\mathcal V=\widetilde\Omega_1\cap\widetilde\Omega_2$ in the coordinates $x-\kappa,y-\kappa$. Its vertex is $b+2\delta$ and is excluded. Each horizontal path to the right stays in $\mathcal V$.}
\label{fig:overlap}
\end{figure}
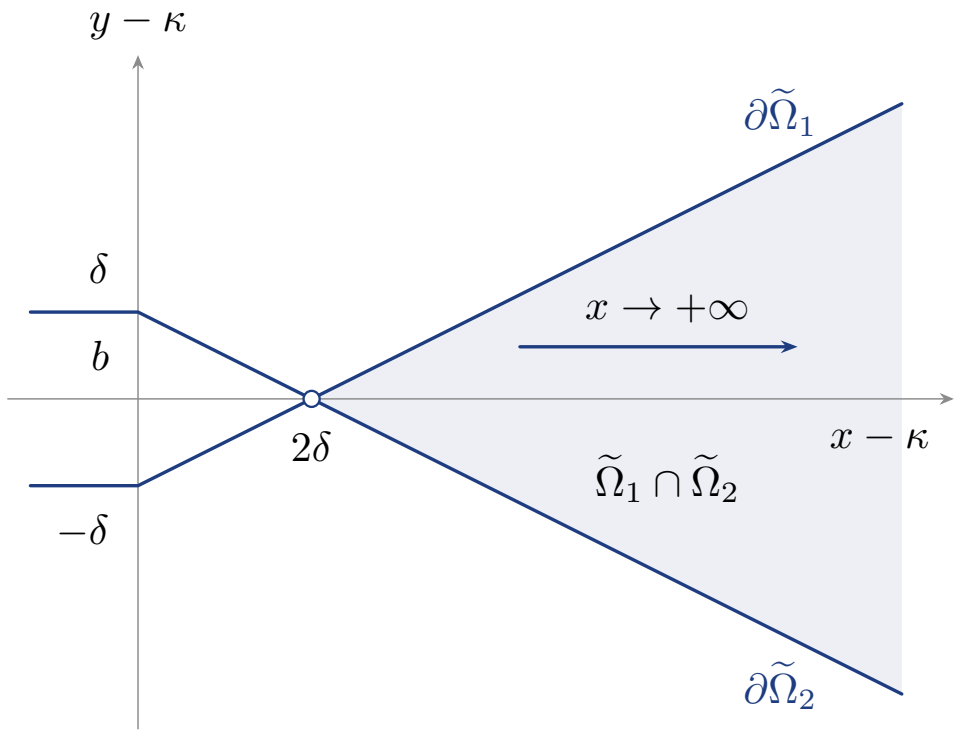

In the following proposition, we solve \eqref{eq:omega} via a fixed-point argument using that $\gamma$ is a large parameter.
\begin{pro}\label{prop:omega}
For sufficiently large $|\gamma|$, uniformly for $|\arg\gamma|<1/10$,
\eqref{eq:omega} has a unique holomorphic solution $\omega_i$
in a ball of the form
\[
 \sup_{\widetilde\Omega_i}(1+|\zeta|)^2
 (|\omega_i|+|\gamma|^{-\frac14}|\omega_i'|)
 \le C|\gamma|^{-1/2},\qquad i=1,2.
\]
The solutions are jointly holomorphic in $\zeta,\gamma$. For positive
real $\gamma$,
$\omega_1(\bar\zeta)=\overline{\omega_1(\zeta)}$.
Constructions on nested domains agree on their common smaller domain,
for sufficiently large $|\gamma|$.
\end{pro}
\begin{proof}
Fix $i$ and write $\Omega=\widetilde\Omega_i$ (see Figure \ref{fig:omega-domains}). For this proof we use the norms
\[
 \|u\|=\sup_\Omega(1+|\zeta|)^2
       (|u|+|\gamma|^{-\frac14}|u'|),\qquad
 \|r\|_* =\sup_\Omega(1+|\zeta|)^2|r|.
\]
There is a horizontal path from any $\zeta$ to the right infinity in
$\Omega$. We specify paths to the left infinity. For $i=2$, if
$\operatorname{Re}\zeta>\kappa$, first move left with slope $-1/2$
until the real part is $\kappa$, then continue horizontally. For $i=1$,
write $a(x)=\kappa-\delta+(x-\kappa)_+/2$. Starting at $x+iy$ with
$x>\kappa$, follow
\[
 x'\longmapsto x'+iy\frac{a(x')}{a(x)},\qquad \kappa\le x'\le x,
\]
and then continue horizontally. If $x\le\kappa$, take the horizontal
left path. All paths remain in $\Omega$, their real parts are monotone,
and their slopes have modulus at most $1/2$.

Define
\[
 (Gr)(\zeta)=-\frac{\gamma^{\frac14}}2
 \left[\int_{-\infty}^\zeta e^{-\gamma^{\frac14}(\zeta-z)}r(z)\,dz
       +\int_\zeta^{+\infty}e^{-\gamma^{\frac14}(z-\zeta)}r(z)\,dz\right].
\]
The first integral uses the reversed left path and the second the right
path. Since $|\arg\gamma^{\frac14}|<1/40$, there is a constant $c>0$,
independent of $\gamma$ in the stated sector, such that the kernel
modulus on either path is at most
$e^{-c|\gamma|^{\frac14}\rho}$, where $\rho$ is the real displacement
from $\zeta$. The arclength is at most $\sqrt5/2$ times this displacement.
The domains are simply connected. Cauchy's theorem, with vanishing
joining integrals at the infinite ends, proves path independence and
holomorphy of $Gr$.

If the two integrals in brackets are $I_-,I_+$, direct differentiation
gives
\[
 I_-'=r-\gamma^{\frac14}I_-,\qquad
 I_+'=-r+\gamma^{\frac14}I_+,
 \qquad
 (Gr)'=\frac{\gamma^{1/2}}2(I_--I_+).
\]
Thus $(\gamma^{-1/2}\partial_\zeta^2-1)Gr=r$.
Furthermore, $(1+|\zeta|)/(1+|z|)\le1+(\sqrt5/2)\rho$, and
\[
 |\gamma|^{\frac14}\int_0^\infty
 e^{-c|\gamma|^{\frac14}\rho}(1+(\sqrt5/2)\rho)^2\,d\rho\le C.
\]
Estimating the derivative by the displayed formula therefore gives
$\|Gr\|\le C\|r\|_*$.

Apply this inverse to the right side of~\eqref{eq:omega}. For
$|u|\le1/2$, the explicit formula for $N$ gives
\[
 |N(u)|\le C|u|^2,\qquad
 |N(u)-N(v)|\le C(|u|+|v|)|u-v|.
\]
Since $A$ and $(1+|\zeta|)^2B$ are bounded on $\Omega$, the resulting
map on the ball $\|u\|\le C_0|\gamma|^{-1/2}$ has forcing norm at most
$C|\gamma|^{-1/2}$ and Lipschitz constant at most
\[
 C|\gamma|^{-\frac14}+C(1+C_0)|\gamma|^{-1/2}.
\]
Choose $C_0>2C$ and then $|\gamma|$ sufficiently large. The ball is
invariant and the Lipschitz constant is less than $1/2$. Banach's theorem
gives the asserted fixed-point and bound.

Every solution in this ball equals its integral
representation. Indeed their difference solves
$(\gamma^{-1/2}\partial_\zeta^2-1)y=0$ and so is a linear combination
of $e^{\gamma^{\frac14}\zeta}$ and $e^{-\gamma^{\frac14}\zeta}$. Decay along
the chosen right and left paths forces both coefficients to vanish.
This proves uniqueness. The same argument on a common smaller domain,
with a ball large enough to contain both restrictions, proves equality
of constructions on nested domains.

Finally, start the fixed-point iteration at zero. The kernels and
coefficients are holomorphic in $\gamma$. On compact parameter subsets, all integrals and parameter
derivatives are dominated by an integrable exponential times a polynomial.
Thus every iterate is jointly holomorphic, and locally uniform convergence
proves the same for the solution. For positive real $\gamma$ the first
domain, equation and decay conditions are invariant under conjugation,
so uniqueness gives the stated symmetry of $\omega_1$.
\end{proof}
Set
\begin{equation}\label{eq:solutions}
 \widetilde W_i=\omega_i\circ F_i,\qquad
 W_i=W_0(1+\widetilde W_i),\qquad
 w_i(s)=W_i(\gamma^{-\frac14}s),\qquad i=1,2.
\end{equation}
The inverse functions agree on the component of
$\widetilde D_1\cap\widetilde D_2$ containing the large positive reals,
by the identity theorem. The overlap used below is
\begin{equation}\label{eq:overlap}
 \mathcal V=\widetilde\Omega_1\cap\widetilde\Omega_2
 =\{x+iy:x>\kappa+2\delta,\quad
             |y-\kappa|<(x-\kappa)/2-\delta\}.
\end{equation}
It lies in that component, so both solutions satisfy the same equation
on $\mathcal V$. Figure~\ref{fig:overlap} shows this overlap in coordinates centered at $b$.

For positive real $\gamma$, we identify $w_2=w_+$.
Both functions are holomorphic on a
sufficiently high cone $\operatorname{Im}s>Y+|\operatorname{Re}s|$.
The Borel sum satisfies $w_+-1=O(s^{-4})$ there, uniformly on a slightly
larger closed cone, and Proposition~\ref{prop:omega} gives
$w_2-1=O_\gamma(s^{-2})$. Cauchy's formula on disks of radius comparable
to $|s|$ gives the corresponding derivative estimates. Subtraction of
\eqref{w_ode}, with $d=w_2-w_+$, gives
\[
 d''-d=\frac{d'}s+Q(s)d,\qquad
 Q(s)=\frac{w_2+w_+}{2w_2^2w_+^2}-1=O_\gamma(s^{-2}).
\]
On the cone the straight paths in directions $1+i$ and $-1+i$ remain in the cone
and go to opposite real infinities. The inverse of $\partial_s^2-1$
obtained by integration along these paths satisfies the same weight-two
estimate as the inverse in Proposition~\ref{prop:omega}. Integrating
the two first-order equations for $(d+d')/2$ and $(d-d')/2$ from their
respective infinite endpoints gives the integral representation; the
endpoint terms vanish by algebraic decay and the signs of the real
parts of the directions of these paths. Consequently
\[
 \sup(1+|s|)^2(|d|+|d'|)
 \le \left(\frac C Y+\frac{C_\gamma}{Y^2}\right)
            \sup(1+|s|)^2(|d|+|d'|).
\]
The supremum is finite. Taking $Y$ sufficiently large proves $d=0$.
The identity theorem gives the identification on the connected common
domain, and then along the continuations constructed below.
Conjugation gives
$w_-(s)=\overline{w_2(\bar s)}$. In addition $w_1$ is real on its
positive real interval, by the symmetry of $\omega_1$. Thus
\begin{equation}\label{eq:difference-symmetry}
 w_+-w_-=(w_2-w_1)-\overline{(w_2-w_1)(\bar s)}.
\end{equation}

We next study the two solutions near $b$. Put
$\rho=\nu-(2+2i)$ and $\chi=F(\nu)-b$. Taylor expansion gives
\[
 1+64\nu^{-4}=\frac4{2+2i}\rho(1+O(\rho)),\qquad
 \chi=\frac47\left(\frac4{2+2i}\right)^{3/4}
                  \rho^{7/4}(1+O(\rho)).
\]
The inverse function theorem applied to $\chi^{4/7}$ gives a convergent
inverse expansion
\[
 \rho=\left(\frac74\right)^{4/7}
       \left(\frac4{2+2i}\right)^{-3/7}
       \chi^{4/7}(1+O(\chi^{4/7})).
\]
For $\chi>0$ the limiting argument of $\rho$ is $3\pi/28$; this direction
enters both $D_1$ and $D_2$ from $2+2i$ and fixes the common inverse
branch. The formulas for $A,B$ then yield
\begin{align*}
 A(b+\chi)&=-\frac14\left(\frac4{2+2i}\right)^{-3/4}
                 \rho^{-7/4}(1+O(\rho)),\\
 B(b+\chi)&=\frac34\left(\frac4{2+2i}\right)^{-3/2}
                 \rho^{-7/2}(1+O(\rho)).
\end{align*}
In particular, defining
\begin{equation}\label{eq:AB-tilde}
 \widetilde A(\chi)=\chi A(b+\chi),\qquad
 \widetilde B(\chi)=\chi^2 B(b+\chi),
\end{equation}
we obtain convergent expansions in $\chi^{4/7}$,
\begin{equation}\label{eq:AB-local}
 \widetilde A(\chi)=-\frac17+O(\chi^{4/7}),\qquad
 \widetilde B(\chi)=\frac{12}{49}+O(\chi^{4/7}).
\end{equation}
All estimates hold uniformly for $|\chi|<2c$ on the closed angular
ranges used below, after decreasing $c$ if necessary. They also give
\begin{equation}\label{eq:local-amplitude}
 \nu^{-1/2}(1+64\nu^{-4})^{-1/8}
 =7^{-1/14}(2+2i)^{-3/7}\chi^{-1/14}
                  (1+O(\chi^{4/7})).
\end{equation}
Indeed,
\[
 \rho^{-1/8}=(7\chi/4)^{-1/14}
       (4/(2+2i))^{3/56}(1+O(\chi^{4/7})).
\]
Multiplication by $(2+2i)^{-1/2}(4/(2+2i))^{-1/8}$ proves the
constant in \eqref{eq:local-amplitude}.

Set now
\[
 \tau=\gamma^{\frac14}(\zeta-b),\qquad
 \varpi(\tau)=\omega(b+\gamma^{-\frac14}\tau).
\]
Equation~\eqref{eq:omega} becomes
\begin{equation}\label{eq:varpi}
 \varpi''+\frac{\widetilde A(\gamma^{-\frac14}\tau)}\tau\varpi'
 +\frac{\widetilde B(\gamma^{-\frac14}\tau)}{\tau^2}(1+\varpi)
 =\frac12[1-(1+\varpi)^{-2}].
\end{equation}

Fix $c_0=1/4$, and choose $c>0$ sufficiently small that the convergent
expansions of $\widetilde A$ and $\widetilde B$ hold for $|t|<2c$.
For real $\gamma>0$ let $L=c\gamma^{\frac14}\ge16R$;
for complex $\gamma$ with $|\arg\gamma|<1/10$ let
$L=c|\gamma|^{\frac14}\ge16R$. Define $T_2$ to be the triangle with vertices
\[
 R(1+i),\qquad \tau_{2,+}=L(1-i/4),\qquad
 \tau_{2,-}=L(-1/4+i),
\]
and let $T_1=\{\overline{\tau}_\tau\in T_2\}$, with corresponding vertices
$R(1-i)$, $\tau_{1,+}=L(1+i/4)$ and $\tau_{1,-}=L(-1/4-i)$.
The intersection of the two triangles with the real axis is
\begin{equation}\label{eq:triangle-real-interval}
 T_1\cap T_2\cap\mathbb R
 =\left[\frac{5RL}{L+4R},\frac{3L}{4}\right]
 \supset [6R,L/2].
\end{equation}
The first endpoint is obtained by intersecting the side from $R(1+i)$
to $L(1-i/4)$ with the real axis. The second follows from the equation
$x+y=3L/4$ of the side joining $\tau_{2,+}$ and $\tau_{2,-}$.

\begin{figure}[!htbp]
\centering
\resizebox{.75\linewidth}{!}{%

\begin{tikzpicture}[font=\small,line cap=round,line join=round]
\begin{scope}[x=2.5cm,y=2.5cm]
 \path[fill=hsBlue!7] (-.35,.04)--(0,.04)--(1.2,-.56)--(1.2,1.13)--(-.35,1.13)--cycle;
 \path[fill=hsTeal!7] (-.35,-1.13)--(1.2,-1.13)--(1.2,.56)--(0,-.04)--(-.35,-.04)--cycle;
 \draw[hsaxis] (-.42,0)--(1.32,0) node[right=3pt] {$x-\kappa$};
 \draw[hsaxis] (0,-1.2)--(0,1.23) node[above] {$y-\kappa$};
 \draw[hsblue,densely dashed,line width=.45pt] (-.35,.04)--(0,.04)--(1.2,-.56);
 \draw[hsteal,densely dashed,line width=.45pt] (-.35,-.04)--(0,-.04)--(1.2,.56);
 \draw[hsblue,line width=1.15pt] (-.25,1)--(1,-.25);
 \draw[hsteal,line width=1.15pt] (-.25,-1)--(1,.25);
 \foreach \x/\y in {-.25/1,1/-.25,-.25/-1,1/.25}{\node[hsdot] at (\x,\y) {};}
 \node[above right=2pt] at (-.25,1) {$(-c/4,c)$};
 \node[below right=2pt] at (-.25,-1) {$(-c/4,-c)$};
 \node[right=3pt] at (1,-.25) {$(c,-c/4)$};
 \node[right=3pt] at (1,.25) {$(c,c/4)$};
 \node[text=hsBlue] at (.62,.86) {data from $\omega_2$};
 \node[text=hsTeal] at (.62,-.86) {data from $\omega_1$};
 \node[below left=2pt] at (0,0) {$0$};
 \draw[hsleader] (.75,0)--(.55,-.34);
 \node[below] at (.55,-.34) {$3c/4$};
\end{scope}
\draw[-{Stealth[length=4.5pt]},line width=.65pt] (4.75,0)--(5.95,0);
\node[above=2pt,align=center] at (5.35,1.12) {$\tau=\gamma^{\frac14}(\zeta-b)$};
\begin{scope}[shift={(8.2,0)},x=2.5cm,y=2.5cm]
 \path[fill=hsBlue!11] (.0625,.0625)--(-.25,1)--(1,-.25)--cycle;
 \path[fill=hsTeal!11] (.0625,-.0625)--(-.25,-1)--(1,.25)--cycle;
 \draw[hsaxis] (-.42,0)--(1.32,0) node[right=3pt] {$\operatorname{Re}\tau$};
 \draw[hsaxis] (0,-1.2)--(0,1.23) node[above] {$\operatorname{Im}\tau$};
 \draw[hsblue,line width=.5pt] (.0625,.0625)--(-.25,1)--(1,-.25)--cycle;
 \draw[hsteal,line width=.5pt] (.0625,-.0625)--(-.25,-1)--(1,.25)--cycle;
 \draw[hsblue,line width=1.15pt] (-.25,1)--(1,-.25);
 \draw[hsteal,line width=1.15pt] (-.25,-1)--(1,.25);
 \draw[black!70,line width=1.4pt] (.25,0)--(.75,0);
 \foreach \x/\y in {.0625/.0625,.0625/-.0625,-.25/1,1/-.25,-.25/-1,1/.25}{\node[hsdot] at (\x,\y) {};}
 \node[above left=2pt] at (-.25,1) {$\tau_{2,-}$};
 \node[right=3pt] at (1,-.25) {$\tau_{2,+}$};
 \node[below left=2pt] at (-.25,-1) {$\tau_{1,-}$};
 \node[right=3pt] at (1,.25) {$\tau_{1,+}$};
 \node[text=hsBlue] at (.2,.34) {$T_2$};
 \node[text=hsTeal] at (.2,-.34) {$T_1$};
 \draw[hsleader] (.0625,.0625)--(-.08,.25)--(-.44,.25);
 \node[left=2pt] at (-.44,.25) {$R(1+i)$};
 \draw[hsleader] (.0625,-.0625)--(-.08,-.25)--(-.44,-.25);
 \node[left=2pt] at (-.44,-.25) {$R(1-i)$};
 \draw[hsleader] (.5,0)--(.58,.26)--(.88,.55);
 \node[above=2pt,align=center] at (.88,.55) {$T_1\cap T_2\cap\R$};
 \node[below left=2pt] at (0,0) {$0$};
\end{scope}
\end{tikzpicture}
}
\caption{For $\gamma>0$, the change $\tau=\gamma^{\frac14}(\zeta-b)$ maps the two indicated segments to the sides joining $\tau_{i,-}$ and $\tau_{i,+}$ of $T_i$, with $L=c\gamma^{\frac14}$. The thick real segment in the right panel is $T_1\cap T_2\cap\R$. The diagram is schematic.}
\label{fig:triangles}
\end{figure}
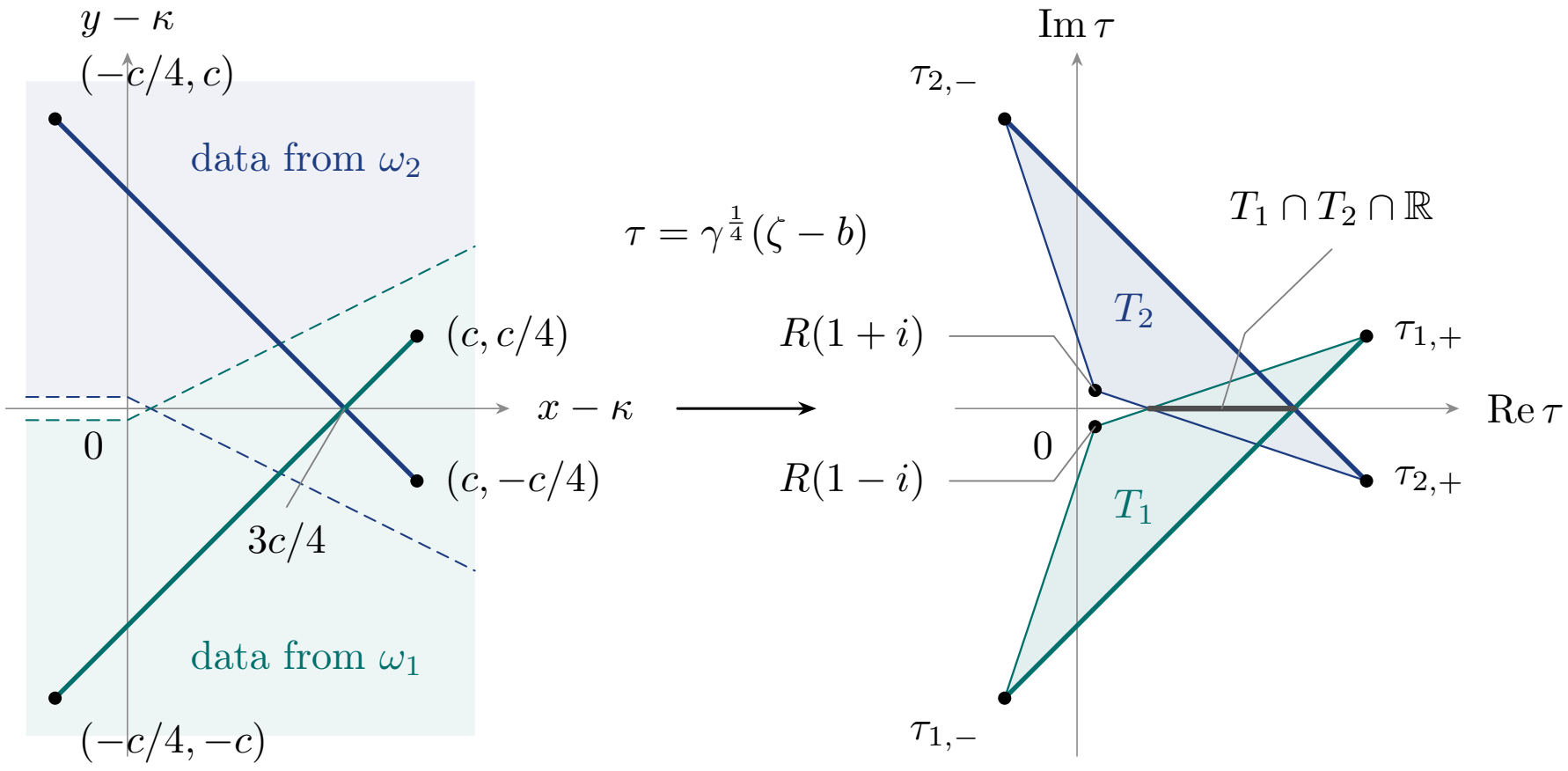

For completeness, the images of the far sides lie strictly within the
domains of $\omega_i$, uniformly for the stated complex parameters.
For $\gamma>0$, the side for $i=2$ has translated equation
$Y=3c/4-X$, $-c/4\le X\le c$, in $\zeta-b=X+iY$.
For $X\le0$ it lies above $Y=\delta$; for $X\ge0$ its margin above
$Y=\delta-X/2$ is at least $c/4-\delta>3c/16$.
The side for $i=1$ has equation $Y=X-3c/4$ and the same margin below
$Y=-\delta+X_+/2$, and stays above the other boundary since $c<\kappa/4$.
The Euclidean margins exceed $c/6$. For complex $\gamma$ these segments
rotate about $b$ through $-\arg\gamma/4$, whose modulus is less than
$1/40$. Every point moves by less than
$\sqrt{17}c/160<c/30$. Hence the rotated segments have fixed open
neighborhoods compactly contained in the respective domains.
The estimate for $\omega_i$ and Cauchy's formula on disks of a fixed
radius within these neighborhoods give
\begin{equation}\label{eq:segment-bound}
 |\omega_i|+|\omega_i'|\le C|\gamma|^{-1/2}
\end{equation}
there. The powers in the local inverse are continued from the
corresponding segment. On the common real interval of the triangles,
they coincide with the inverse fixed above by $\chi>0$. The two segments and the resulting triangles for positive real $\gamma$
are shown in Figure~\ref{fig:triangles}.

In the following proposition, we find a unique solution to \eqref{eq:varpi}, which will coincide with the one studied in Proposition \ref{prop:omega}. That means that $\omega$ verifying \eqref{eq:omega} can be continued until the singular point.
\begin{pro}\label{prop:varpi0}
For $R$ sufficiently large and $|\gamma|$ sufficiently large, uniformly
for $|\arg\gamma|<1/10$, each pair
$\alpha_i,\beta_i$ satisfying
$|\alpha_i|+|\beta_i|\le C_1L^{-2}$ determines a unique solution
$\varpi_i$ of \eqref{eq:varpi} in a fixed ball of the norm
\[
 \sup_{T_i}|\tau|^2\bigl(|\varpi_i|+|\varpi_i'|\bigr),
\]
with boundary conditions
\[
 \frac{\varpi_i+\varpi_i'}2(\tau_{i,+})=\alpha_i,
 \qquad
 \frac{\varpi_i-\varpi_i'}2(\tau_{i,-})=\beta_i.
\]
There are solutions $\varpi_i^0$, independent of $\gamma$, of
\begin{equation}\label{eq:varpi-limit}
 (\varpi_i^0)''-\frac{(\varpi_i^0)'}{7\tau}
 +\frac{12}{49\tau^2}(1+\varpi_i^0)
 =\frac12\bigl[1-(1+\varpi_i^0)^{-2}\bigr]
\end{equation}
such that
\begin{equation}\label{eq:varpi-comparison}
 \sup_{T_i}|\tau|^{10/7}
 \bigl(|\varpi_i-\varpi_i^0|+|\varpi_i'-(\varpi_i^0)'|\bigr)
 \le C|\gamma|^{-1/7}.
\end{equation}
When $\alpha_i,\beta_i$ are prescribed by the two displayed linear
combinations for $\omega_i(b+\gamma^{-\frac14}\tau)$, the solution
agrees with this function wherever both are defined.
\end{pro}
\begin{proof}
For a function $u$ holomorphic in the interior of $T_i$, with $u,u'$
continuous on its closure, set
\[
 \|u\|_p=\sup_{T_i}|\tau|^p(|u|+|u'|),\qquad
 |f|_p=\sup_{T_i}|\tau|^p|f|.
\]
We first prove the estimate for the linear equation which will be used
in both constructions. The solution of $u''-u=f$ with the prescribed
boundary conditions is
\begin{align}\label{eq:triangle-inverse}
 u(\tau)={}&\alpha_i e^{\tau-\tau_{i,+}}
       +\beta_i e^{\tau_{i,-}-\tau}\nonumber\\
 &+\frac12\int_{\tau_{i,+}}^\tau e^{\tau-s}f(s)\,ds
       -\frac12\int_{\tau_{i,-}}^\tau e^{s-\tau}f(s)\,ds.
\end{align}
Indeed, $(u+u')/2$ and $(u-u')/2$ satisfy first-order equations with
coefficients $1$ and $-1$, respectively. Integrating these equations
from their respective endpoints gives the formula and uniqueness.
Take straight segments in both integrals. The real parts are monotone
in the directions of exponential decay. Since $L/R\ge16$, the slopes
of all segments from a point of $T_i$ to either endpoint are bounded
by an absolute constant. Thus, with $d=|\Rea(s-\tau)|$,
$|ds|\le C\,dd$. On $T_2$ one has $x+y\ge2R$, and on $T_1$ one has
$x-y\ge2R$, so $|s|\ge\sqrt2R$. Consequently
\[
 \frac{|\tau|^p}{|s|^p}\le(1+Cd/R)^p,
 \qquad |e^{\pm(\tau-s)}|=e^{-d},
\]
with the corresponding sign in each integral. Since $R\ge1$,
integration gives, for each fixed $p>0$,
\begin{equation}\label{eq:triangle-inverse-bound}
 \|u\|_p\le C_p\left(|f|_p+
 |\tau_{i,+}|^p|\alpha_i|+|\tau_{i,-}|^p|\beta_i|\right).
\end{equation}
Uniform limits in the norm preserve holomorphy in the interior and
the derivative relation on the closure, so these normed spaces are complete.
The endpoint terms satisfy the same estimate. In the derivative of
\eqref{eq:triangle-inverse}, the two local endpoint terms
cancel, giving the identical bound for $u'$. The constants are
independent of $L$ and $R$.

The limiting solutions are constructed on
\[
 \mathcal W_2=\{x+iy:y+x/3>2R/3,\quad x+y/3>2R/3\},
 \qquad \mathcal W_1=\{\overline{\tau}:\tau\in\mathcal{W}_2\}.
\]
Substitution of the vertices shows that $T_i\subset\mathcal W_i$. Figure~\ref{fig:upper-triangle}
shows this inclusion for $i=2$.

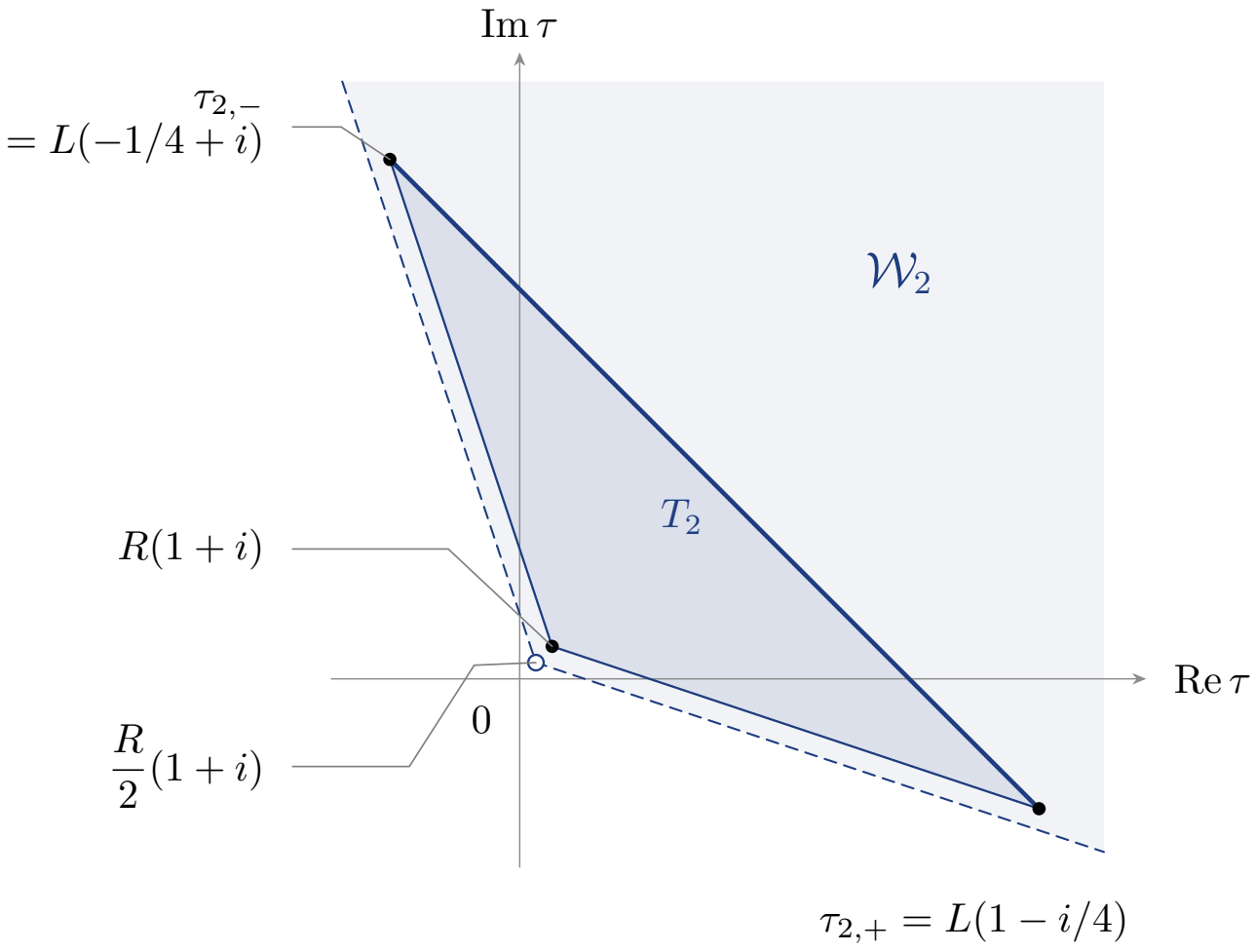
\begin{figure}[!htbp]
\centering
\resizebox{.55\linewidth}{!}{%

\begin{tikzpicture}[font=\small,line cap=round,line join=round,x=.28cm,y=.28cm]
 \path[fill=hsBlue!6] (.5,.5)--(18,-5.333333)--(18,18.4)--(-5.466667,18.4)--cycle;
 \path[fill=hsBlue!16] (1,1)--(-4,16)--(16,-4)--cycle;
 \draw[hsaxis] (-5.8,0)--(19.3,0) node[right=3pt] {$\operatorname{Re}\tau$};
 \draw[hsaxis] (0,-5.8)--(0,19.3) node[above] {$\operatorname{Im}\tau$};
 \draw[hsblue,densely dashed,line width=.5pt] (-5.466667,18.4)--(.5,.5)--(18,-5.333333);
 \draw[hsblue,line width=.55pt] (1,1)--(-4,16)--(16,-4)--cycle;
 \draw[hsblue,line width=1.1pt] (-4,16)--(16,-4);
 \node[hsdot] at (1,1) {};
 \node[hsdot] at (-4,16) {};
 \node[hsdot] at (16,-4) {};
 \node[hsopen] at (.5,.5) {};
 \node[below left=3pt] at (0,0) {$0$};
 \node[text=hsBlue,font=\large] at (11.7,12.5) {$\mathcal W_2$};
 \node[text=hsBlue] at (5,5) {$T_2$};
 \draw[hsleader] (1,1)--(-2.2,4)--(-7,4);
 \node[left=3pt] at (-7,4) {$R(1+i)$};
 \draw[hsleader] (.5,.5)--(-1.4,.42)--(-3.4,-2.7)--(-7,-2.7);
 \node[left=3pt] at (-7,-2.7) {$\dfrac R2(1+i)$};
 \draw[hsleader] (-4,16)--(-5.5,17)--(-7,17);
 \node[left=3pt,align=right] at (-7,17) {$\tau_{2,-}$\\[-1pt] $=L(-1/4+i)$};
 \node[below=2pt] at (14,-6.1) {$\tau_{2,+}=L(1-i/4)$};
\end{tikzpicture}
}
\caption{The containment $T_2\subset\mathcal W_2$. The dashed boundary paths of $\mathcal W_2$ meet at $\frac R2(1+i)$; the triangular domain has vertex $R(1+i)$. The reflected picture gives $T_1\subset\mathcal W_1$.}
\label{fig:upper-triangle}
\end{figure}

The straight paths from any $\tau\in\mathcal W_2$ in directions $1-i/3$ and
$-1/3+i$ stay in this domain and tend to opposite real infinities.
For zero endpoint terms at infinity the inverse is
\[
 \mathcal G f(\tau)=\frac12\int_{\infty(1-i/3)}^\tau
 e^{\tau-s}f(s)\,ds
 -\frac12\int_{\infty(-1/3+i)}^\tau e^{s-\tau}f(s)\,ds.
\]
Each integral is taken along the corresponding straight contour, oriented
towards $\tau$. Its value is holomorphic in $\tau$, by deformation inside the
convex domain. Here $|s|>R/\sqrt2$ and
$|ds|\le\sqrt{10}|d\Rea s|$, so the proof of
\eqref{eq:triangle-inverse-bound} applies without change.
The reflected formula applies to $\mathcal W_1$.

Using the function $N$ already defined, the limiting equation is
\[
 u=\mathcal G\left[\frac{u'}{7\tau}
             -\frac{12}{49\tau^2}(1+u)+N(u)\right].
\]
The norm is now taken on $\mathcal W_i$. On its ball $\|u\|_2\le M$,
$|u|\le2M/R^2$. The Taylor estimates
\[
 |N(u)|\le C|u|^2,\qquad
 |N(u)-N(v)|\le C(|u|+|v|)|u-v|
\]
therefore show that the Lipschitz constant of this map is at most
$C/R+C(1+M)/R^2$. Its value at zero has bounded weight-two norm.
Choose $M$ to exceed twice that bound, and then choose $R$ so large
that the map preserves the ball and has Lipschitz constant less than
$1/2$. This gives $\varpi_i^0$ and
\begin{equation}\label{eq:limiting-decay}
 |\varpi_i^0|+|(\varpi_i^0)'|\le C|\tau|^{-2}.
\end{equation}
Conjugation and uniqueness give
$\varpi_1^0(\tau)=\overline{\varpi_2^0(\bar\tau)}$.

For the equation with parameter, the local convergent expansions give
\begin{align*}
 |\widetilde A(\gamma^{-\frac14}\tau)+1/7|
 +|\widetilde B(\gamma^{-\frac14}\tau)-12/49|
 \le C|\gamma|^{-1/7}|\tau|^{4/7},\qquad \tau\in T_i.
\end{align*}
Indeed $|\gamma^{-\frac14}\tau|<2c$ on the triangles, and their arguments
stay in a closed angular interval disjoint from the negative real axis.
Insert
\[
 -\frac{\widetilde A(\gamma^{-\frac14}\tau)}\tau u'
 -\frac{\widetilde B(\gamma^{-\frac14}\tau)}{\tau^2}(1+u)+N(u)
\]
for $f$ in \eqref{eq:triangle-inverse}. The endpoint terms
have weight-two norm bounded by $CC_1$. The forcing at zero again
has bounded weight-two norm, and on a fixed weight-two ball the
Lipschitz constant is at most $C/R+C(1+M)/R^2$. Enlarging $M$ to
include the endpoint bound, then increasing $R$, gives the claimed
unique solution. In particular $|u|<1/2$ throughout each triangle.

To compare with $\varpi_i^0$, subtract the two integral equations and
measure their difference in the norm with $p=10/7$. The endpoint
differences are $O(L^{-2})$, and hence contribute at most
$CL^{-4/7}=Cc^{-4/7}|\gamma|^{-1/7}$. The part containing the difference
of the two unknown functions and their derivatives has norm at most
one half the norm of that difference. For the nonlinear term this
uses the weight-two bounds already established, not an assumption
that the weaker weight alone is small. Finally the discrepancy of
the coefficients, evaluated at $\varpi_i^0$, is at most
\[
 C|\gamma|^{-1/7}\bigl(|\tau|^{-17/7}+|\tau|^{-10/7}\bigr).
\]
Its weight-$10/7$ norm is bounded by $C|\gamma|^{-1/7}$. Applying
\eqref{eq:triangle-inverse-bound} and absorbing the difference
term proves \eqref{eq:varpi-comparison}.

For the last assertion, the segment joining the two prescribed endpoints
maps under $\zeta=b+\gamma^{-\frac14}\tau$ to a segment on which $\omega_i$
and its $\zeta$-derivative are $O(|\gamma|^{-1/2})$. Thus the inherited
boundary values are $O(L^{-2})$. The functions
$\varpi_i$ and $\omega_i(b+\gamma^{-\frac14}\tau)$ both satisfy
\eqref{eq:triangle-inverse} on this segment with the same
boundary values. The difference has contraction constant
$O(L^{-1})+O(L^{-2})$, because $|\tau|\asymp L$ there and both
functions and their derivatives are $O(L^{-2})$. Therefore their
values and derivatives agree on the segment. At each interior point
of the segment the analytic initial-value problem is uniquely solvable,
since $\tau\ne0$ and $1+\varpi_i\ne0$. It follows that equality holds
on an open neighborhood on the respective sides, and the identity
theorem gives the required continuation.
\end{proof}

Once we have studied the existence of solutions to \eqref{eq:omega}, we come back to $W_1$ and $W_2$ using \eqref{eq:solutions}. In the following result, we focus on $W_1-W_2$ evaluated close to the singular point $b$ for large $\gamma$.

\begin{lem}\label{lem:Wd}
There is a constant $S_0\in i\R$, with $iS_0>0$, such that, for sufficiently
large positive $\gamma$, the points
\[
 \tau_0=\frac1{14}\log\gamma,\qquad
 \zeta_0=b+\gamma^{-\frac14}\tau_0,\qquad
 \nu_0=F^{-1}(\zeta_0)
\]
satisfy
\[
 (W_2-W_1)(\nu_0)
 =S_0W_0(\nu_0)\tau_0^{1/14}e^{-\tau_0}
       \left(1+O((\log\gamma)^{-1})\right).
\]
The same estimate holds uniformly for complex parameters satisfying
$\Rea(\gamma^{\frac14})>\gamma_0^{\frac14}$ and $|\Img(\gamma^{\frac14})|<1$, with
$\tau_0=(1/14)\log|\gamma|$ and the powers continued from the positive
axis.
\end{lem}
\begin{proof}
Write $Y=1+\varpi^0$ in the limiting equation. Its formal solution has
only even powers,
\[
 Y(\tau)=\sum_{n\ge0}a_n\tau^{-2n},\qquad a_0=1,
\]
and satisfies
\[
 Y=(1-2\mathcal LY)^{-1/2},\qquad
 \mathcal LY=Y''-\frac{Y'}{7\tau}+\frac{12Y}{49\tau^2}.
\]
Since
\[
 \mathcal L(\tau^{-2j})
 =(2j+2/7)(2j+6/7)\tau^{-2j-2},
\]
and all Taylor coefficients of $(1-x)^{-1/2}$ are positive, induction
gives $a_n>0$ and
\[
 a_n\ge(2n-12/7)(2n-8/7)a_{n-1},\qquad n\ge1.
\]
Multiplying these inequalities yields
\begin{equation}\label{eq:positive-lower}
 a_n\ge\frac{4^n\Gamma(n+1/7)\Gamma(n+3/7)}
 {\Gamma(1/7)\Gamma(3/7)}
 \sim\frac{2^{13/14}\sqrt\pi}{\Gamma(1/7)\Gamma(3/7)}
             \Gamma(2n+1/14).
\end{equation}

We apply the Borel continuation theorem used in the proof of Proposition~\ref{prop:w+-}.
To verify its hypotheses, write
$\varpi^0=12/(49\tau^2)+v$. The forcing of order $\tau^{-2}$ cancels,
and the new forcing is $O(\tau^{-4})$. The change
\[
 \binom v{v'}=
 \begin{pmatrix}1&1\\-1+(14\tau)^{-1}&1+(14\tau)^{-1}\end{pmatrix}
 \binom{y_1}{y_2}
\]
has determinant two. Its constant linear part is
$\operatorname{diag}(-1,1)$, and its coefficient of $\tau^{-1}$ is
$I/14$. The remaining linear terms start at order $\tau^{-2}$.
For clarity, if $(e_{ij})$ denotes their coefficient at that order,
the substitution
\[
 \binom{y_1}{y_2}=
 \left[I-\frac1\tau\begin{pmatrix}e_{11}&0\\0&e_{22}\end{pmatrix}
       +\frac1{2\tau^2}\begin{pmatrix}0&e_{12}\\-e_{21}&0\end{pmatrix}
 \right]\binom{z_1}{z_2}
\]
removes that coefficient. The derivative of the diagonal term cancels
its diagonal part, and the commutator with $\operatorname{diag}(-1,1)$
cancels its off-diagonal part. The remaining linear terms are
$O(\tau^{-3})$, the forcing is still $O(\tau^{-4})$, and the nonlinear
terms are analytic and at least quadratic. The diagonal exponents in
the cited theorem are both $-1/14$, so its preparation condition holds
with $M=2>1+1/14$. The same nonresonance verification as in
Proposition~\ref{prop:w+-} applies.
The theorem therefore gives convergence on $|t|<1$ and continuation of
\[
 B_1[Y](t)=\sum_{n\ge1}\frac{a_n}{\Gamma(2n)}t^{2n-1},
\]
and, near $t=1$,
\begin{equation}\label{eq:limit-borel-local}
 B_1[Y](t)=A_0(1-t)^{-15/14}
 +(1-t)^{-1/14}\phi(t)+\psi(t),
\end{equation}
where $\phi,\psi$ are holomorphic and the branch is positive on $t<1$.
In particular $A_0\in\mathbb R$. By
\eqref{eq:positive-lower}, $a_n/\Gamma(2n)\ge cn^{1/14}$
for all sufficiently large $n$. Summing over the integers
$(1-t)^{-1}\le n\le2(1-t)^{-1}$ proves
\[
 B_1[Y](t)\ge c(1-t)^{-15/14},\qquad t\uparrow1.
\]
On this range $t^{2n-1}$ is bounded below by a fixed positive number.
The other two terms in \eqref{eq:limit-borel-local} are
$O((1-t)^{-1/14})$ and $O(1)$, respectively. It follows that $A_0>0$.

The sum obtained from a contour below the positive Borel axis is
holomorphic in a sector containing $\mathcal W_2$ and has
$\varpi^0=O(\tau^{-2})$, $(\varpi^0)'=O(\tau^{-3})$ there.
The two combinations $(\varpi^0+(\varpi^0)')/2$ and
$(\varpi^0-(\varpi^0)')/2$ obey the first-order equations used in
\eqref{eq:triangle-inverse}. Integration from infinity along
$1-i/3$ and $-1/3+i$ makes the endpoint terms vanish, because these
directions have positive and negative real parts, respectively.
Thus the sum satisfies exactly the integral equation defining
$\varpi_2^0$, and contraction uniqueness identifies the two functions.
The sum above the Borel axis is similarly $\varpi_1^0$.

The discontinuity of the primitive of
$A_0(1-t)^{-15/14}$ across $t>1$, followed by the Laplace integral,
gives
\[
 \varpi_2^0(\tau)-\varpi_1^0(\tau)
 =-\frac{2\pi iA_0}{\Gamma(15/14)}
          \tau^{1/14}e^{-\tau}(1+O(\tau^{-1})).
\]
Indeed the primitive is $14A_0(1-t)^{-1/14}$; its upper minus lower
value is $28iA_0\sin(\pi/14)(t-1)^{-1/14}$. Its Laplace integral is
$28iA_0\sin(\pi/14)\Gamma(13/14)\tau^{1/14}e^{-\tau}$.
The reflection identity for the gamma function gives the displayed
coefficient, with the sign reversed because $\varpi_2^0$ uses the lower
Borel contour. The remaining singular term contributes a relative
$O(\tau^{-1})$, and the rest of the deformed contour is exponentially
smaller. Thus $S_0=-2\pi iA_0/\Gamma(15/14)\ne0$.

We now compare the two solutions at the indicated point.

For large $|\gamma|$ the real number $\tau_0$ belongs to both triangles,
since $\tau_0\to\infty$ and $\tau_0=o(|\gamma|^{\frac14})$.
The preceding comparison estimate gives
\[
 \varpi_2(\tau_0)-\varpi_1(\tau_0)
 =\varpi_2^0(\tau_0)-\varpi_1^0(\tau_0)
       +O(|\gamma|^{-1/7}\tau_0^{-10/7}).
\]
The quotient of the last error by the nonzero leading term
$S_0\tau_0^{1/14}e^{-\tau_0}$ is bounded in modulus by
\[
 C|\gamma|^{-1/7}e^{\tau_0}\tau_0^{-3/2}
 =C|\gamma|^{-1/14}\tau_0^{-3/2}
 =o(\tau_0^{-1}).
\]
The difference of the limiting solutions has relative error
$O(\tau_0^{-1})$. Multiplication by $W_0(\nu_0)$ proves the assertion.
The argument uses the real number $\tau_0$ only to estimate the solutions;
it does not assert that this choice of point is holomorphic in $\gamma$.
\end{proof}

Next, we study the difference $w_2-w_1$ to later come back to Proposition \ref{prop:w+-} and find a better expression for $ \mathcal{M}_\infty$.

\begin{pro}\label{prop:transport}
For sufficiently large real $\gamma$,
\[
 \lim_{s\to+\infty}\frac{(w_2-w_1)(s;\gamma)}{s^{1/2}e^{-s}}
 =S_0\,7^{-1/14}(2+2i)^{-3/7}\gamma^{-3/28}
  e^{b\gamma^{\frac14}}\left(1+O((\log\gamma)^{-1})\right).
\]
This limit extends to a holomorphic function of $\gamma$ on
\[
 \{\gamma:\Rea(\gamma^{\frac14})>\gamma_0^{\frac14},
                 \ |\Img(\gamma^{\frac14})|<1\},
\]
and its displayed relative error is holomorphic and uniformly
$O((\log|\gamma|)^{-1})$ there.
\end{pro}
\begin{proof}
Write $W_d=W_2-W_1$. Subtraction of the equations for $W_1,W_2$ gives
\[
 W_d''-\nu^{-1}W_d'
 =\gamma^{1/2}\frac{W_1+W_2}{2W_1^2W_2^2}W_d.
\]
Put
\[
 \psi(\nu)=\nu^{1/2}q(\nu)^{-1/2},\qquad
 W_d(\nu)=\psi(\nu)Z(F(\nu)),
\]
with all powers continued from the positive axis. Direct differentiation
and the identity
$2\psi'/\psi+q'/q-\nu^{-1}=0$ yield
\begin{equation}\label{eq:transport}
 Z''-\gamma^{1/2}Z=\mathcal R Z,
\end{equation}
where
\[
 \mathcal R(F(\nu))
 =\gamma^{1/2}
  \left(\frac{W_1+W_2}{2q^2W_1^2W_2^2}-1\right)
 -\frac{\psi''-\nu^{-1}\psi'}{\psi q^2}.
\]
Since $W_i=W_0(1+\omega_i)$ and $q^2=W_0^{-3}$,
\[
 \frac{W_1+W_2}{2q^2W_1^2W_2^2}
 =\frac{2+\omega_1+\omega_2}
 {2(1+\omega_1)^2(1+\omega_2)^2},
\]
where the corrections are evaluated at $F(\nu)$. Its difference from
one has modulus at most $C(|\omega_1|+|\omega_2|)$. Also,
\[
 \frac{\psi'}\psi=\frac2\nu-
     \frac{3\nu^3}{2(\nu^4+64)},\qquad
 \frac{\psi''-\nu^{-1}\psi'}{\psi q^2}
 =\frac{\nu^4+768}{1024}\,B(F(\nu)).
\]
It follows from Proposition~\ref{prop:omega} that
\begin{equation}\label{eq:R-fixed-domain}
 |\mathcal R(\zeta)|\le C(1+|\zeta|)^{-2},\qquad \zeta\in\mathcal V,
\end{equation}
uniformly for the complex parameters under consideration. In fact the
factor $|\gamma|^{1/2}$ is cancelled by the bound for $\omega_i$;
the second displayed formula is bounded on the fixed domain away from
the corner and is $O(\zeta^{-2})$ at infinity.

Consider the path
$\zeta=b+\gamma^{-\frac14}\tau$, $\tau\ge\tau_0$,
where $\tau_0=(1/14)\log|\gamma|$. If
$|\gamma|^{-1/4}\tau\le c/4$, the point $\tau$ lies in both triangles
for all sufficiently large $|\gamma|$. The estimate
$|\varpi_i(\tau)|\le C\tau^{-2}$ gives
$|\omega_i(\zeta)|\le C|\gamma|^{-1/2}|\zeta-b|^{-2}$.
The local expansions of $q,F$ and the preceding formula for the term
involving $\psi$ then imply
\[
 |\mathcal R(\zeta)|\le C|\zeta-b|^{-2}.
\]
If $|\gamma|^{-1/4}\tau>3\delta$, the path lies in $\mathcal V$.
Indeed, for $\vartheta=\arg(\gamma^{-1/4})$, $|\vartheta|<1/40$,
\[
 \tfrac12\cos\vartheta-|\sin\vartheta|>\tfrac13,
\]
which is exactly the strict inequality needed in \eqref{eq:overlap}.
The two ranges overlap, since $3\delta<c/4$.
The continuation statement in Proposition~\ref{prop:varpi0} identifies
the solutions on this overlap. Consequently the whole path is covered
by one pair of solutions, and
\begin{equation}\label{eq:R-integral}
 |\gamma|^{-1/4}\int_{\zeta_0}^{\infty}|\mathcal R(S)|\,|dS|
 \le C|\gamma|^{-1/4}
     \int_{|\gamma|^{-1/4}\tau_0}^{c/4}r^{-2}\,dr
       +C|\gamma|^{-1/4}
 \le \frac C{\tau_0}.
\end{equation}
The integral is taken along this contour towards infinity.
The  equation
\begin{equation}\label{eq:eta}
 \eta(\zeta)=\frac{\gamma^{-\frac14}}2\int_\zeta^\infty
 \bigl(1-e^{2\gamma^{\frac14}(\zeta-S)}\bigr)
 \mathcal R(S)(1+\eta(S))\,dS
\end{equation}
is consequently a contraction on the ball
$\|\eta\|_\infty\le C/\tau_0$. Indeed, for
$S=\zeta+\gamma^{-\frac14}T$, $T\ge0$, its exponential factor is $e^{-2T}$.
Its solution satisfies
\[
 Z_-(\zeta)=e^{-\gamma^{\frac14}\zeta}(1+\eta(\zeta)),\qquad
 \eta(\zeta_0)=O(\tau_0^{-1}),
\]
and $Z_-$ solves \eqref{eq:transport} along the path. The coefficients
are holomorphic on neighborhoods of every finite portion of the path.
The analytic initial-value theorem for the linear equation therefore
extends this solution holomorphically to such neighborhoods. At infinity,
$\eta(\zeta)=O_\gamma(|\zeta|^{-1})$ and differentiation of
\eqref{eq:eta} gives
$\eta'(\zeta)=O_\gamma(|\zeta|^{-2})$.
More explicitly, reduction of order gives
\[
 Z_+(\zeta)=2\gamma^{\frac14}Z_-(\zeta)
       \int_{\zeta_1}^\zeta Z_-(S)^{-2}\,dS,
\]
with Wronskian $2\gamma^{\frac14}$. Since
$Z_-^{-2}=e^{2\gamma^{\frac14}\zeta}(1+\eta)^{-2}$ and
$\partial_\zeta(1+\eta)^{-2}=O_\gamma(|\zeta|^{-2})$,
integration by parts yields
$Z_+(\zeta)=e^{\gamma^{\frac14}\zeta}(1+O_\gamma(|\zeta|^{-1}))$.
Thus it is a second solution asymptotic to
$e^{\gamma^{\frac14}\zeta}$. The quotient $W_d/\psi$ decays algebraically
on the far end of the path, so its coefficient along this second solution
vanishes. Thus $W_d/\psi$ is a constant multiple of $Z_-$.

We verify parameter holomorphy at a fixed point. On the fixed domain
$\mathcal V$, the paths $S=\zeta+\gamma^{-\frac14}T$, $T\ge0$, remain
in $\mathcal V$, because their slope has modulus less than $1/2$.
The bound \eqref{eq:R-fixed-domain} and
\[
 \operatorname{Re}(\zeta+\gamma^{-\frac14}T)
 \ge\operatorname{Re}\zeta+|\gamma|^{-1/4}\cos(1/40)T
\]
show that the  operator in \eqref{eq:eta} on bounded functions on $\mathcal V$
has norm $O(|\gamma|^{-1/4})$. It therefore gives a unique solution
with $\sup_{\mathcal V}|\eta|\le C|\gamma|^{-1/4}$.
After parametrization its integrand, including its prefactor, is
\[
 \frac{\gamma^{-1/2}}2(1-e^{-2T})
 \mathcal R(\zeta+\gamma^{-\frac14}T)
       (1+\eta(\zeta+\gamma^{-\frac14}T)).
\]
On compact parameter sets it is bounded by an integrable multiple of
$(1+T)^{-2}$. Successive approximations are jointly holomorphic and
converge locally uniformly, so their limit is jointly holomorphic.
Uniqueness of the bounded  solution to \eqref{eq:eta} identifies it with the
solution already constructed on the original path.

Choose the parameter-independent point $\zeta_*=b+c/2\in\mathcal V$ and set
$\nu_*=F^{-1}(\zeta_*)$. Since
$|\eta(\zeta_*)|<1/2$, the function
\[
 \mathcal A(\gamma)=\gamma^{-1/8}
 \frac{W_d(\nu_*;\gamma)}
 {\psi(\nu_*)e^{-\gamma^{\frac14}\zeta_*}
                 (1+\eta(\zeta_*;\gamma))}
\]
is holomorphic. The proportionality just proved holds throughout the
connected common domain. For real $\gamma$ we may thus evaluate it on
the positive real axis. As $s\to+\infty$, with $\gamma$ fixed and
$\nu=\gamma^{-\frac14}s$,
\[
 \frac{\psi(\nu)e^{-\gamma^{\frac14}F(\nu)}}
       {s^{1/2}e^{-s}}
 =\gamma^{-1/8}q(\nu)^{-1/2}
 e^{-\gamma^{\frac14}(F(\nu)-\nu)}\longrightarrow\gamma^{-1/8}.
\]
Also $\eta\to0$ there. It follows that $\mathcal A(\gamma)$ equals the
spatial limit in the statement.

Evaluate the same proportionality at $\zeta_0$ and apply
Lemma~\ref{lem:Wd}. The local expansion gives
\[
 \frac{W_0}{\psi}(\nu_0)
 =7^{-1/14}(2+2i)^{-3/7}
  (\zeta_0-b)^{-1/14}
  \bigl(1+O(|\zeta_0-b|^{4/7})\bigr).
\]
Using $\zeta_0-b=\gamma^{-\frac14}\tau_0$ and
$\gamma^{\frac14}\zeta_0=\gamma^{\frac14}b+\tau_0$, we obtain
\begin{equation}\label{eq:mathcalA}
 \mathcal A(\gamma)
 =S_0\,7^{-1/14}(2+2i)^{-3/7}\gamma^{-3/28}e^{b\gamma^{\frac14}}
 \left(1+O\left(\tau_0^{-1}
   +|\gamma|^{-1/7}\tau_0^{4/7}
   +|\gamma|^{-1/14}\tau_0^{-3/2}\right)\right).
\end{equation}
The error is $O((\log|\gamma|)^{-1})$. Defining it as the quotient of
the holomorphic function $\mathcal A$ by its nonzero leading factor,
minus one, proves its holomorphic as well as the uniform bound.
\end{proof}

Finally, we give the main result of this section.
\begin{theo}\label{thm:positive-roots}
There is an integer $m_0$ such that, for every integer $m\ge m_0$,
$ \mathcal{M}_\infty$ has exactly one zero $\gamma_m$ in the interval
\[
 \left(
 \left(\frac{m\pi+3\pi/28}{\kappa}\right)^4,
 \left(\frac{(m+1)\pi+3\pi/28}{\kappa}\right)^4
 \right).
\]
Every such zero is simple, these are all the sufficiently large positive
real zeros, and
\[
 \gamma_m^{\frac14}=\frac\pi\kappa\left(m+\frac{17}{28}\right)
                    +O((\log m)^{-1}).
\]
Moreover, with
\[
 C=\frac{2iS_0}{\pi\sqrt{2\pi}}\,
       7^{-1/14}|2+2i|^{-3/7}>0,
\]
one has
\[
  \mathcal{M}_\infty'(\gamma_m)
 =(-1)^{m+1}\frac{C\kappa}{4}\gamma_m^{-6/7}
 e^{\kappa\gamma_m^{\frac14}}
       \left(1+O((\log\gamma_m)^{-1})\right).
\]
\end{theo}
\begin{proof}
For $\gamma\in\R$, and by Proposition \ref{prop:w+-} and Proposition \ref{prop:transport} we find
\[
  \mathcal{M}_\infty(\gamma)
 =\frac{\overline{\mathcal A(\gamma)}-\mathcal A(\gamma)}
        {i\pi\sqrt{2\pi}},
\]
where $\mathcal{A}$ is defined in \eqref{eq:mathcalA}.
The function $\overline{\mathcal A(\overline\gamma)}$ is holomorphic
on the conjugation-invariant complex parameter domain, as is seen by
conjugating the coefficients of each local power series. It follows that
the preceding identity defines a holomorphic continuation of the real
function $ \mathcal{M}_\infty$ to that domain. Since
$iS_0>0$ and
$(2+2i)^{-3/7}=|2+2i|^{-3/7}e^{-3\pi i/28}$, the preceding proposition
yields
\begin{equation}\label{eq:cosine-positive}
  \mathcal{M}_\infty(\gamma)=C\gamma^{-3/28}e^{\kappa\gamma^{\frac14}}
 \left[\cos\left(\kappa\gamma^{\frac14}-\frac{3\pi}{28}\right)
                +r(\gamma)\right].
\end{equation}
The remainder is real for real $\gamma$, holomorphic on the displayed
complex domain, and uniformly bounded by $C_1/\log|\gamma|$ there.
Indeed, it is one half the sum of the two relative errors multiplied
by $e^{i(\kappa\gamma^{\frac14}-3\pi/28)}$ and
$e^{-i(\kappa\gamma^{\frac14}-3\pi/28)}$, respectively. Their moduli are
uniformly bounded on the parameter domain.

For sufficiently large real $\gamma$, the disk
$|z-\gamma|\le\gamma^{3/4}$ lies in the same domain. To see this, expand
$z^{\frac14}$ at $\gamma$; uniformly on this disk,
\[
 z^{\frac14}=\gamma^{\frac14}+
       \frac{z-\gamma}{4\gamma^{3/4}}+O(\gamma^{-\frac14}).
\]
Its imaginary part therefore has modulus less than $1/2$ and its real
part tends to infinity. Also $\log|z|\ge\tfrac12\log\gamma$ there.
Cauchy's derivative formula consequently gives
\begin{equation}\label{eq:direct-gamma-derivative}
 |r'(\gamma)|\le C_2\gamma^{-3/4}(\log\gamma)^{-1}.
\end{equation}
Increase the lower parameter bound until
$|r(\gamma)|<1/2$ and
$|r'(\gamma)|<(\kappa/16)\gamma^{-3/4}$.

At the two endpoints of the $m$th interval in the statement the cosine
in \eqref{eq:cosine-positive} has signs $(-1)^m$ and $(-1)^{m+1}$.
The bound $|r|<1/2$ preserves these signs, and the other factor is
positive. The intermediate value theorem provides a zero in that
interval. Any zero in the interval must satisfy
\[
 m\pi+\frac\pi3
 <\kappa\gamma^{\frac14}-\frac{3\pi}{28}
 <m\pi+\frac{2\pi}3.
\]
On this smaller interval the sine has sign $(-1)^m$ and modulus at least
$\sqrt3/2$. Hence
\begin{align*}
 (-1)^{m+1}\frac d{d\gamma}
 \left[\cos\left(\kappa\gamma^{\frac14}-\frac{3\pi}{28}\right)
              +r(\gamma)\right]
 &\ge\left(\frac{\sqrt3\kappa}{8}-\frac\kappa{16}\right)
                         \gamma^{-3/4}>\frac\kappa8\gamma^{-3/4}.
\end{align*}
The bracket is strictly monotone there, so the zero is unique and simple.
The strict endpoint signs exclude zeros at the interval boundaries,
which proves the assertion about all sufficiently large positive zeros.

At the unique zero write
$\kappa\gamma_m^{\frac14}-3\pi/28=(m+1/2)\pi+d_m$.
The localization above gives $|d_m|<\pi/6$, while
$|\sin d_m|=|r(\gamma_m)|=O((\log\gamma_m)^{-1})$.
Thus $d_m=O((\log m)^{-1})$, proving the stated location formula.
Finally
\[
 \sin\left(\kappa\gamma_m^{\frac14}-\frac{3\pi}{28}\right)
 =(-1)^m\left(1+O((\log\gamma_m)^{-2})\right).
\]
Differentiate \eqref{eq:cosine-positive} at the zero. The derivative of
its nonzero prefactor multiplies a vanishing bracket, and
\eqref{eq:direct-gamma-derivative} therefore gives precisely the stated
asymptotic formula for $ \mathcal{M}_\infty'(\gamma_m)$.
\end{proof}

\section*{Acknowledgments}

V.B. has been  supported by the FPI grant from the Spanish Government {PREP2022-000038}, and partially  by the AEI project {PID2022-140494NA-I00} (Spain).

C.G. has been supported by RYC2022-035967-I (MCIU/AEI/10.13039/501100011033 and
SE+), and partially by Grants {PID2022-140494NA-I00} and {PID2022-137228OB-I00} funded
by {MCIN/AEI/10.13039/501100011033/FEDER, UE,} and by Grant {C-EXP-265-UGR23} funded by
Consejer\'ia de Universidad, Investigaci\'on e Innovaci\'on \& ERDF/EU Andalusia Program. Proyecto realizado con la Beca Leonardo a
Investigadores y Creadores Culturales 2024 de la Fundaci\'on BBVA.

E.G.J. has been partially supported by the grant {RYC2021-032877} research grant, the {RED2022 -134784-T}, the AEI projects {PID2022-140494NA-I00} and {PID2025-172153NB-I00}, and the IMUS-Maria de Maeztu grant {CEX2024-001517-M}, funded by {MICIU/AEI/ 10.13039/501100011033}.

\appendix 

\section{Technical lemmas}\label{app:technical}
In this appendix, we collect some technical lemmas used in Section \ref{sec:recurrence}  for the study of the approximate solution.
\begin{lem}\label{lem:binomial-bound}
Let $t, N \in \N$ be such that \(t\geq 2N\). Then, for every $N\leq r\leq t-N$, one has 
\[\binom{t}{r} \geq \binom{t}{N}.\]
\end{lem}

\begin{proof}
To establish the inequality, we analyze the ratio of consecutive binomial coefficients. For any $k \geq 1$, we compute:
\begin{equation*}
\frac{\binom{t}{k}}{\binom{t}{k-1}} = \frac{t-k+1}{k}.
\end{equation*}
Hence
\begin{equation*}
\frac{\binom{t}{k}}{\binom{t}{k-1}} \geq 1 \iff \frac{t-k+1}{k} \geq 1 \iff t - k + 1 \geq k \iff 2k \leq t + 1 \iff  k \leq \frac{t+1}{2}.
\end{equation*}
This demonstrates that the sequence of binomial coefficients $\binom{t}{k}$ is strictly increasing for $k \leq \frac{t+1}{2}$ and decreasing for $k \geq \frac{t+1}{2}$.

Now, consider any $r$ in the range $N \leq r \leq t - N$. If $N \leq r \leq \frac{t}{2}$, then the monotonicity of the sequence directly yields 
\[\binom{t}{r} \geq \binom{t}{N}.\]
If $\frac{t}{2} < r \leq t - N$, then $N \leq t - r \leq t - \frac{t}{2} = \frac{t}{2}$ and so, due to the symmetry of the binomial coefficients and the monotonicity of the sequence,
\[\binom{t}{r} = \binom{t}{t-r} \geq \binom{t}{N}.\]
\end{proof}

\begin{lem} \label{lem:binomial-increment}
    Let $q, y \geq 0$ and let $k \in \N^*$. Then,
    \[\left(q+y\right)^k - q^k \leq k y \left(q+y\right)^{k-1}.\]
    Moreover, if $q + y \leq \frac{1}{2}$, then there exists an absolute constant $C > 0$ such that 
    \[\sum_{k \geq 2} k \left(q+y\right)^{k-1} \leq C\left(q+y\right).\]
\end{lem}
\begin{proof}
For the first inequality, by the fundamental theorem of calculus,
\[\left(q+y\right)^k-q^k=\int_0^y k\left(q+s\right)^{k-1}\,ds \leq ky\left(q+y\right)^{k-1}.\]

For the second inequality, set $z=q+y$. Since $0\leq z\leq \frac12$,
\[\sum_{k\geq2}k\left(q+y\right)^{k-1}=\sum_{k\geq2}kz^{k-1}=\frac{1}{\left(1-z\right)^2}-1=\frac{z\left(2-z\right)}{\left(1-z\right)^2}.\]
Since $2-z\leq2$ and $1-z\geq\frac12$, we immediately obtain
\[\frac{z\left(2-z\right)}{\left(1-z\right)^2}
\leq 8z =8\left(q+y\right),\]
and the desired claim follows.
\end{proof}

Recall the definition of $\Phi_n$ in \eqref{eq:profile-definition}. The following lemmas deal with some bounds related to $\Phi_n$ used in Section \ref{sec:boundedness}.

\begin{lem}\label{lem:two-factor}
There exists a constant $C_0\geq1$ such that, for every $\Lambda\geq16$ and every $n\geq1$,
\begin{equation}\label{eq:two-factor}
    \sum_{\substack{r,s\geq1\\r+s\leq n}} \frac{D_rD_s}{D_{r+s}}\Phi_r\Phi_s\leq C_0\Phi_n.
\end{equation}
\end{lem}
\begin{proof}
We split the proof into three steps, according to whether $r$ and $s$ lie below or above the threshold $N_\Lambda$, and in each of these cases we establish the desired conclusion.

\smallskip
\noindent\textbf{Step 1.} Assume $1 \leq r, s \leq N_\Lambda$. In this range, thanks to the monotonicity property of the comparison sequence $\left(\Phi_n\right)_{n \geq 1}$ (see Lemma \ref{lem:profile}), one has
\[\frac{D_rD_s}{D_{r+s}}\Phi_r\Phi_s = \frac{D_r D_s}{D_{r+s}} \frac{\Lambda^{\frac{r-1}{2}}}{D_r} \frac{\Lambda^{\frac{s-1}{2}}}{D_s}
 =\frac1{\Lambda^{\frac{1}{2}}}
   \frac{\Lambda^{\frac{r+s-1}{2}}}{D_{r+s}}.\]
Therefore,
\begin{align*}
    \sum_{\substack{1 \leq r,s\leq N_\Lambda\\r+s\leq n}} \frac{D_rD_s}{D_{r+s}}\Phi_r\Phi_s = \frac{1}{\Lambda^{\frac{1}{2}}} \sum_{t = 2}^{\min\left\{n, 2N_\Lambda\right\}} W\left(t\right) \frac{\Lambda^{\frac{t-1}{2}}}{D_t},
\end{align*}
where $W\left(t\right)$ denotes the number of pairs $\left(r, s\right)$ such that $r + s = t$ and $1 \leq r, s \leq N_\Lambda$. Clearly $W\left(t\right)$ is bounded from above by $t-1$, which is the number of solutions of the equation $r + s = t$ with $r, s \geq 1$. Hence, since by Lemma \ref{lem:profile}
\[\frac{\Lambda^\frac{t-1}{2}}{D_t} \leq \Phi_t \leq \Phi_n, \qquad t \leq n,\]
we obtain
\begin{align*}
    \sum_{\substack{1 \leq r,s\leq N_\Lambda\\r+s\leq n}} \frac{D_rD_s}{D_{r+s}}\Phi_r\Phi_s & \leq \frac{1}{\Lambda^{\frac{1}{2}}} \sum_{t = 2}^{\min\left\{n, 2N_\Lambda\right\}} \left(t-1\right) \frac{\Lambda^{\frac{t-1}{2}}}{D_t} \leq \frac{\Phi_n}{\Lambda^{\frac{1}{2}}} \sum_{t = 2}^{2 N_\Lambda} \left(t-1\right) \\
    & = \frac{N_\Lambda\left(2N_\Lambda - 1\right)}{\Lambda^{\frac{1}{2}}} \Phi_n \leq 2 \Phi_n.
\end{align*}
The last inequality follows from $\Lambda^{\frac{1}{2}}>N_\Lambda^2-1$ and $N_\Lambda \geq2$, which hold by \eqref{eq:peak-index}.

\smallskip
\noindent\textbf{Step 2.} Let us deal with the case in which only one index is smaller than or equal to $N_\Lambda$. By symmetry, the sum over this range is twice the sum over the pairs with $r \geq N_\Lambda + 1$ and $1 \leq s \leq N_\Lambda$, and for these pairs, by \eqref{eq:profile-formula},
\[\Phi_r = \Phi_{N_\Lambda} \qquad \Phi_s = \frac{\Lambda^{\frac{s-1}{2}}}{D_s} .\]
Just notice that in this range
\begin{equation} \label{eq:range_comparison}
    n \geq r + s \geq N_\Lambda + 1 + 1 = N_\Lambda + 2 > N_\Lambda.
\end{equation}
Since, by \eqref{eq:properties_Dn},
\[\frac{D_r}{D_{r+s}} =\prod_{h=0}^{s-1}\frac1{\left(r+h\right)\left(r+h+2\right)} \leq \prod_{h = 0}^{s-1} \frac{1}{r^2} = r^{-2s},\]
we have
\[\frac{D_rD_s}{D_{r+s}}\Phi_r\Phi_s \leq\frac{\Phi_{N_\Lambda}}{r^2} \left(\frac{\Lambda^{\frac{1}{2}}}{r^2}\right)^{s-1} \leq\frac{\Phi_{N_\Lambda}}{r^2}.\]
Here we used \eqref{eq:peak-index}, that ensures $\Lambda^{\frac{1}{2}}\leq N_\Lambda\left(N_\Lambda+2\right)<\left(N_\Lambda+1\right)^2\leq r^2$.
It follows that
\[\sum_{\substack{r \geq N_\Lambda + 1,\ 1 \leq s \leq N_\Lambda \\ r + s \leq n}} \frac{D_r D_s}{D_{r+s}} \Phi_r \Phi_s \leq \sum_{r=N_\Lambda+1}^{\infty}\sum_{s=1}^{N_\Lambda} \frac{D_rD_s}{D_{r+s}}\Phi_r\Phi_s \leq N_\Lambda \Phi_{N_\Lambda} \sum_{r=N_\Lambda+1}^{\infty}\frac1{r^2} \leq \Phi_{N_\Lambda} = \Phi_n,\]
the last equality being a consequence of \eqref{eq:range_comparison} and \eqref{eq:profile-formula}. Therefore, the contribution of the pairs in which exactly one index is smaller than or equal to $N_\Lambda$ is at most $2 \Phi_n$.

\smallskip
\noindent\textbf{Step 3.} Let $r, s \geq N_\Lambda + 1$. This yields
\[n \geq r + s \geq N_\Lambda + 1 + N_\Lambda + 1 = 2\left(N_\Lambda + 1\right) > N_\Lambda,\]
whence, by \eqref{eq:profile-formula}, \eqref{eq:profile-peak-bound} and \eqref{eq:peak-index},
\begin{equation} \label{eq:last_case}
    \Phi_{n} = \Phi_{N_\Lambda}, \qquad \Phi_r \Phi_s = \Phi_{N_\Lambda} \Phi_{N_\Lambda} \leq \Phi_{N_\Lambda} \frac{e^{2 \Lambda^{\frac{1}{4}}}}{\Lambda^{\frac{1}{2}}} \leq \Phi_{N_\Lambda} \frac{e^{2\left[N_\Lambda\left(N_\Lambda + 2\right)\right]^{\frac{1}{2}}}}{N_\Lambda^2 - 1} < \Phi_{N_\Lambda} \frac{e^{2\left(N_\Lambda +1\right)}}{N_\Lambda^2 - 1}.
\end{equation}
In addition, we have
\[\frac{D_rD_s}{D_{r+s}} =\frac{\left(r+1\right)\left(s+1\right)\left(r+s\right)}{rs\left(r+s+1\right)} \binom{r+s}{r}^{-2}\leq4\binom{r+s}{r}^{-2}.\]
Thus,
\begin{align*}
    \sum_{\substack{r, s \geq N_\Lambda + 1 \\ r + s \leq n}} \frac{D_r D_s}{D_{r+s}} \Phi_r \Phi_s \leq 4 \Phi_{N_\Lambda} \frac{e^{2\left(N_\Lambda + 1\right)}}{N_\Lambda^2 - 1} \sum_{r, s \geq N_\Lambda} \binom{r+s}{r}^{-2} = 4 \Phi_{N_\Lambda} \frac{e^{2\left(N_\Lambda + 1\right)}}{N_\Lambda^2 - 1} \sum_{t = 2N_\Lambda}^{\infty} \sum_{r = N_{\Lambda}}^{t- N_\Lambda} \binom{t}{r}^{-2}.
\end{align*}
For $t\geq2N_\Lambda$ and $N_\Lambda\leq r\leq t-N_\Lambda$, one has
$\binom tr\geq\binom{t}{N_\Lambda}$ (see Lemma \ref{lem:binomial-bound}), and
\[\frac{\binom{t}{N_\Lambda}}{\binom{2N_\Lambda}{N_\Lambda}}=\prod_{h=0}^{N_\Lambda-1}\frac{t-h}{2N_\Lambda-h}\geq\left(\frac{t}{2N_\Lambda}\right)^{N_\Lambda}.\]
Consequently, 
\begin{align*}
    \sum_{t = 2N_\Lambda}^{\infty} \sum_{r = N_\Lambda}^{t-N_\Lambda} \binom{t}{r}^{-2} & \leq \binom{2N_\Lambda}{N_\Lambda}^{-2} \left(2N_\Lambda\right)^{2 N_\Lambda} \sum_{t = 2N_\Lambda}^{\infty} \left(t-2N_\Lambda + 1\right) t^{-2N_\Lambda} \\
    & \leq \binom{2N_\Lambda}{N_\Lambda}^{-2} \left(2N_\Lambda\right)^{2 N_\Lambda} \sum_{t = 2N_\Lambda}^{\infty} t^{1-2N_\Lambda}.
\end{align*}
Since $x \mapsto x^{1-2N_\Lambda}$ is positive and decreasing, the integral comparison gives
\begin{align*}
    \sum_{t = 2N_\Lambda}^{\infty} t^{1-2N_\Lambda} \leq \left(2N_\Lambda\right)^{1-2N_\Lambda} + \int_{2 N_\Lambda}^\infty x^{1-2N_\Lambda} \, dx = \left(2N_\Lambda\right)^{1-2N_\Lambda} + \frac{\left(2 N_\Lambda\right)^{2-2N_\Lambda}}{2N_\Lambda - 2}.
\end{align*}
Therefore,
\begin{align*}
    \sum_{t = 2N_\Lambda}^{\infty} \sum_{r = N_\Lambda}^{t-N_\Lambda} \binom{t}{r}^{-2} & \leq \binom{2 N_\Lambda}{N_\Lambda}^{-2} \left(2N_\Lambda + \frac{\left(2N_\Lambda\right)^2}{2N_\Lambda - 2} \right) \\
    & = \binom{2 N_\Lambda}{N_\Lambda}^{-2} 2 N_\Lambda \left(1 + \frac{2N_\Lambda}{2N_\Lambda - 2} \right) \\
    & \leq 6 N_\Lambda \left(2 N_\Lambda + 1\right)^2 16^{-N_\Lambda},
\end{align*}
using the fact that $N_\Lambda \geq 2$ (see \eqref{eq:peak-index}) and the elementary bound
\[\binom{2N_\Lambda}{N_\Lambda} \geq \frac{4^{N_\Lambda}}{\left(2N_\Lambda +1\right)}.\]
It follows that, using \eqref{eq:last_case},
\[\sum_{\substack{r, s \geq N_\Lambda + 1 \\ r + s \leq n}} \frac{D_r D_s}{D_{r+s}} \Phi_r \Phi_s \leq \frac{24 e^2 N_\Lambda\left(2N_\Lambda + 1\right)^2}{N_\Lambda^2 - 1}\left(\frac{e^2}{16}\right)^{N_\Lambda} \Phi_n \leq C \Phi_n,\]
for some constant $C > 0$ independent of $\Lambda$. Indeed, the function 
\[\frac{24 e^2 x \left(2x + 1\right)^2}{x^2 - 1}\left(\frac{e^2}{16}\right)^x \longrightarrow 0, \qquad \mbox{as } x \to \infty,\]
and so it is uniformly bounded on $[2, \infty)$. Collecting the three steps, we obtain \eqref{eq:two-factor}.
\end{proof}

\begin{lem}\label{lem:higher-order}
Let $C_0\geq 1$ be the constant given by Lemma \ref{lem:two-factor}. Then, for every $\Lambda\geq16$, $k\geq2$, and $n\geq1$,
\begin{equation}\label{eq:higher-order}
    \sum_{m=2k}^n\mathcal K_{m,k} \leq\frac{C_0^{k-1}}{\Lambda^{\frac{k}{4}}}\Phi_n.
\end{equation}
Moreover, let $c>0$. If $\Lambda^{\frac{1}{4}}\geq4C_0c$, then
\begin{equation}\label{eq:weighted-higher-order}
    \sum_{m=4}^n\sum_{k=2}^{\left\lfloor \frac{m}{2} \right\rfloor} \left|c_k\right|\left(2c\right)^k\mathcal K_{m,k} \leq\frac{3C_0c^2}{\Lambda^{\frac{1}{2}}}\Phi_n.
\end{equation}
\end{lem}
\begin{proof}
First of all, for every $m\geq2$, by \eqref{eq:properties_Dn} the kernel $\mathcal K_{m, 1}$ satisfies
\begin{equation}\label{eq:one-factor}
    \mathcal K_{m,1}=\frac{\left(m-1\right)D_{m-1}}{D_m}\Phi_{m-1}=\frac{\Phi_{m-1}}{m+1} \leq\frac1{\Lambda^{\frac{1}{4}}}\Phi_m,
\end{equation}
because of \eqref{eq:shifted-profile}. In addition, for $k \geq 2$ and $m \geq 2k$, we have the identity
\begin{equation}\label{eq:kernel-reduction}
    \mathcal K_{m,k} =\sum_{\substack{r\geq2,\ s\geq2\left(k-1\right)\\r+s=m}} \frac{D_rD_s}{D_m} \frac{\Phi_{r-1}}{r+1}\mathcal K_{s,k-1}.
\end{equation}
To see that \eqref{eq:kernel-reduction} holds, start writing $r = n_1 + 1$ to get
\[\mathcal{K}_{m, k} = \frac{1}{D_m} \sum_{r = 2}^{m-2\left(k-1\right)} \left(r-1\right) D_{r-1} \Phi_{r-1} \sum_{\substack{n_2,\ldots,n_k\geq1\\n_2+\cdots+n_k=m-k-r+1}}
\prod_{\ell=2}^k n_\ell D_{n_\ell}\Phi_{n_\ell}.\]
Then, set $s =m-r$. Since $r \geq 2$, we have $s \leq m-2$. On the other hand,
\[s = n_2 + \dots + n_k + k -1 \geq k - 1 + k -1 = 2\left(k-1\right).\]
Hence,
\begin{align*}
    \mathcal{K}_{m,k} &= \frac{1}{D_m} \sum_{r = 2}^{m-2\left(k-1\right)} \left(r-1\right)D_{r-1}\Phi_{r-1} \sum_{\substack{2(k-1)\leq s\leq m-2\\ s=m-r}} \sum_{\substack{n_2,\ldots,n_k\geq1\\n_2+\cdots+n_k=s-\left(k-1\right)}} \prod_{\ell=2}^k n_\ell D_{n_\ell}\Phi_{n_\ell} \\
    & = \frac{1}{D_m} \sum_{\substack{r\geq2,\ s\geq2\left(k-1\right)\\r+s=m}} \left(r-1\right)D_{r-1} \Phi_{r-1} D_s \mathcal{K}_{s, k-1}.
\end{align*}
Since, by \eqref{eq:properties_Dn},
\[\left(r-1\right)D_{r-1} = \frac{\left(r-1\right)D_{r-1}}{D_r} D_r = \frac{D_r}{r+1},\]
the conclusion immediately follows.

In order to prove \eqref{eq:higher-order} we proceed by induction over $k$.\\
\textit{Base step.} Take $k = 2$. We aim to prove that, for every $\Lambda \geq 16$ and $n \geq 1$,
\[\sum_{m = 4}^{n} \mathcal{K}_{m, 2} \leq \frac{C_0}{\Lambda^{\frac{1}{2}}} \Phi_n.\]
Thanks to \eqref{eq:kernel-reduction}, \eqref{eq:one-factor} and \eqref{eq:shifted-profile}, for every $m \geq 2$, one has
\begin{align*}
    \mathcal{K}_{m, 2} = \sum_{\substack{r,s\geq2\\r+s=m}} \frac{D_r D_s}{D_m} \frac{\Phi_{r-1}}{r+1} \mathcal{K}_{s, 1} \leq \frac{1}{\Lambda^{\frac{1}{4}}} \sum_{\substack{r,s\geq2\\r+s=m}} \frac{D_r D_s}{D_m} \frac{\Phi_{r-1}}{r+1} \Phi_s \leq \frac{1}{\Lambda^{\frac{1}{2}}} \sum_{\substack{r,s\geq2\\r+s=m}} \frac{D_r D_s}{D_m} \Phi_r \Phi_s,
\end{align*}
whence
\begin{align*}
    \sum_{m = 4}^{n} \mathcal{K}_{m, 2} \leq \frac{1}{\Lambda^{\frac{1}{2}}} \sum_{m = 4}^{n} \sum_{\substack{r,s\geq2\\r+s=m}} \frac{D_r D_s}{D_m} \Phi_r \Phi_s \leq \frac{1}{\Lambda^{\frac{1}{2}}} \sum_{\substack{r,s\geq2\\r+s\leq n}} \frac{D_r D_s}{D_{r+s}} \Phi_r \Phi_s,
\end{align*}
and Lemma \ref{lem:two-factor} concludes.\\
\textit{Inductive step.} Fix $k \geq 3$ and assume that, for every $\Lambda \geq 16$ and $n \geq 1$,
\begin{equation*}
    \sum_{m = 2\left(k-1\right)}^{n} \mathcal{K}_{m, k-1} \leq \frac{C_0^{k-2}}{\Lambda^{\frac{k-1}{4}}} \Phi_n.
\end{equation*}
In particular, due to the positivity of the factorial kernel, for every $s \geq 2\left(k-1\right)$, choosing $n = s$ we get
\begin{equation} \label{eq:ind_hy_lemma}
    \mathcal{K}_{s, k-1} \leq \frac{C_0^{k-2}}{\Lambda^{\frac{k-1}{4}}} \Phi_s.
\end{equation}
Then, for every $m \geq 2k$, by virtue of \eqref{eq:kernel-reduction}, \eqref{eq:ind_hy_lemma} and \eqref{eq:shifted-profile},
\begin{align*}
    \mathcal{K}_{m, k} & = \sum_{\substack{r\geq2,\ s\geq2\left(k-1\right)\\r+s=m}} \frac{D_r D_s}{D_m} \frac{\Phi_{r-1}}{r+1} \mathcal{K}_{s, k-1} \leq \frac{C_0^{k-2}}{\Lambda^{\frac{k-1}{4}}} \sum_{\substack{r\geq2,\ s\geq2\left(k-1\right)\\r+s=m}} \frac{D_r D_s}{D_m} \frac{\Phi_{r-1}}{r+1} \Phi_s \\
    & \leq \frac{C_0^{k-2}}{\Lambda^{\frac{k}{4}}} \sum_{\substack{r\geq2,\ s\geq2\left(k-1\right)\\r+s=m}} \frac{D_r D_s}{D_m} \Phi_r \Phi_s \leq \frac{C_0^{k-2}}{\Lambda^{\frac{k}{4}}} \sum_{\substack{r, s \geq 2\\r+s=m}} \frac{D_r D_s}{D_m} \Phi_r \Phi_s,
\end{align*}
and so, after summing over $m$, applying Lemma \ref{lem:two-factor} concludes the proof of \eqref{eq:higher-order}.

Concerning \eqref{eq:weighted-higher-order}, exchanging the order of summation, what has just been proved implies
\begin{align*}
    \sum_{m=4}^n\sum_{k=2}^{\left\lfloor \frac{m}{2} \right\rfloor} \left|c_k\right|\left(2c\right)^k\mathcal K_{m,k} &= \sum_{k = 2}^{\left\lfloor \frac{n}{2}\right\rfloor} \left|c_k\right| \left(2 c\right)^k \sum_{m = 2k}^{n} \mathcal{K}_{m, k} \leq \frac{3}{8C_0} \Phi_n \sum_{k = 2}^{\left\lfloor \frac{n}{2}\right\rfloor} \left(\frac{2 C_0 c}{\Lambda^{\frac{1}{4}}}\right)^k.
\end{align*}
Indeed, by \eqref{eq:properties_ck}, $\left|c_k\right| \leq \left|c_2\right| = \frac{3}{8}$ for every $k \geq 2$. Under the hypothesis that $\Lambda^{\frac{1}{4}} \geq 4C_0 c$, we can bound
\[\sum_{k = 2}^{\left\lfloor \frac{n}{2}\right\rfloor} \left(\frac{2 C_0 c}{\Lambda^{\frac{1}{4}}}\right)^k \leq \sum_{k = 2}^{\infty} \left(\frac{2C_0 c}{\Lambda^{\frac{1}{4}}}\right)^k = \frac{\left(\frac{2C_0 c}{\Lambda^{\frac{1}{4}}}\right)^2}{1 - \frac{2C_0 c}{\Lambda^{\frac{1}{4}}}} \leq 2 \left(\frac{2C_0 c}{\Lambda^{\frac{1}{4}}}\right)^2.\]
Therefore,
\[\sum_{m=4}^n\sum_{k=2}^{\left\lfloor \frac{m}{2} \right\rfloor} \left|c_k\right|\left(2c\right)^k\mathcal K_{m,k} \leq \frac{3C_0c^2}{\Lambda^{\frac{1}{2}}} \Phi_n,\]
as desired.
\end{proof}

The next three lemmas are used for the proof of Proposition \ref{pro:factorial-decay}.
\begin{lem}\label{lem:uniform-tail-majorant}
    Let $\gamma \in \R$ and let $M \geq \max\left\{1, \left|\gamma\right|\right\}$. There exists a nonnegative summable sequence $\left(L_m\right)_{m \geq 3}$ such that, for all real sequences $u = \left(u_j\right)_{j \geq 0}$ and $v = \left(v_j\right)_{j \geq 0}$ satisfying
    \[u_0 = v_0 = 1, \qquad \sup_{j \geq 1} \left|u_j\right| \leq M, \qquad \sup_{j \geq 1} \left|v_j\right| \leq M,\]
    one has, for any $m \geq 3$,
    \begin{align} 
        \left|\Delta_m\left(\gamma, u\right)\right| & \leq L_m,\label{eq:tail-majorant} \\
        \left|\Delta_m\left(\gamma, u\right) - \Delta_m\left(\gamma, v\right)\right| & \leq L_m \sup_{j \geq 0} \left|u_j - v_j\right|. \label{eq:tail-lipschitz}
    \end{align}
\end{lem}
\begin{proof}
    For $m \geq 3$, define $L_m$ by
    \begin{align*}
        L_m & = \frac{2M}{D_m} \sum_{k = 1}^{\left\lfloor \frac{m-1}{2} \right\rfloor} 4^k \left|c_k\right| \left|\gamma\right|^k D_{m-2k} + \frac{3 \left(2M\right)^2}{D_m} \sum_{\substack{n_0, n_1 \geq 1 \\ n_0 + n_1 = m-1}} n_1 D_{n_0} D_{n_1} \\
        & \quad + \frac{1}{D_m} \sum_{k = 2}^{\left\lfloor \frac{m}{2} \right\rfloor} \sum_{j = 1}^{k} 2^{2k-j} \left|c_k\right| \binom{k}{j} \left|\gamma\right|^{k-j} \left(2M\right)^{j+1} \sum_{\substack{n_0 \geq 0, \ n_1, \dots n_j \geq 1 \\ n_0 + n_1 + \dots + n_j +2k-j = m}} D_{n_0} \prod_{\ell = 1}^{j} n_\ell D_{n_\ell} \\
        & =: L_m^{\left(1\right)} + L_{m}^{\left(2\right)} + L_m^{\left(3\right)}.
    \end{align*}
    Observe that the expression defining $L_m$ is precisely what we get after taking the absolute value of $\Delta_m\left(\gamma, u\right)$, applying the triangle inequality and replacing each factor of the sequence $\left(u_j\right)_{j \geq 0}$ by $2 M$. Since, by hypothesis, $\left(u_j\right)_{j \geq 0}$ is uniformly bounded by $M$, conclusion \eqref{eq:tail-majorant} trivially holds. 

    To prove the Lipschitz estimate \eqref{eq:tail-lipschitz}, set
    \[\delta=\sup_{j\ge0}\left|u_j-v_j\right|.\]
    and estimate $\left|\Delta_m\left(\gamma,u\right)-\Delta_m\left(\gamma,v\right)\right|$ by considering separately the three terms defining $\Delta_m\left(\gamma, \cdot\right)$ (see \eqref{eq:delta_decomposition}). For the linear term, the definition of $\mathcal L_m\left(\gamma, \cdot\right)$ immediately yields
    \[\left|\mathcal L_m\left(\gamma,u\right)-\mathcal L_m\left(\gamma,v\right)\right|\leq \frac{\delta}{D_m} \sum_{k=1}^{\left\lfloor\frac{m-1}{2}\right\rfloor} 4^k\left|c_k\right|\left|\gamma\right|^kD_{m-2k} \leq L_m^{\left(1\right)} \delta,\]
    because $M \geq 1$. For the quadratic term, we use the identity
    \begin{equation} \label{eq:quadratic_difference}
        u_{n_0}u_{n_1}-v_{n_0}v_{n_1} = u_{n_0}\left(u_{n_1}-v_{n_1}\right) + v_{n_1}\left(u_{n_0}-v_{n_0}\right),
    \end{equation}
    which gives
    \[\left|u_{n_0}u_{n_1}-v_{n_0}v_{n_1}\right| \leq \left|u_{n_0}\right|\left|u_{n_1}-v_{n_1}\right| +\left|v_{n_1}\right|\left|u_{n_0}-v_{n_0}\right| \leq 2M\delta.\]
    Consequently, as $M \geq 1$,
    \begin{align*}
        \left|\mathcal Q_m\left(u\right)-\mathcal Q_m\left(v\right)\right| & \leq \frac{3}{D_m} \sum_{\substack{n_0, n_1 \geq 1 \\ n_0 + n_1 = m -1}} n_1 D_{n_0} D_{n_1} \left|u_{n_0} u_{n_1} - v_{n_0} v_{n_1}\right| \\
        & \leq \frac{3\left(2M\right)}{D_m}\delta \sum_{\substack{n_0,n_1\ge1\\n_0+n_1=m-1}} n_1D_{n_0}D_{n_1} \\
        & \leq \frac{3\left(2M\right)^2}{D_m}\delta \sum_{\substack{n_0,n_1\ge1\\n_0+n_1=m-1}} n_1D_{n_0}D_{n_1},
    \end{align*}
    and the expression of the right-hand side is exactly $L_{m}^{\left(2\right)}\delta$. Finally, consider the higher-order term $\mathcal H_m\left(\gamma, \cdot\right)$. For any $d\geq1$, the identity 
    \begin{equation} \label{eq:product_difference}
    \prod_{p = 1}^{d} a_p - \prod_{p = 1}^{d} b_p = \sum_{q = 1}^{d}\left(\prod_{p = 1}^{q-1} b_p \right)\left(a_q-b_q\right)\left(\prod_{p = q+1}^d a_p\right),
    \end{equation}
    and the triangle inequality yield
    \[\left|\prod_{p=1}^d a_p-\prod_{p=1}^d b_p\right|
    \le dM^{d-1}\max_{1\le p\le d}\left|a_p-b_p\right|,\]
    whenever $\left|a_p\right|,\left|b_p\right|\le M$. In particular, since $M\ge1$, one has $dM^{d-1}\le \left(2M\right)^d$, and hence 
    \[\left|\prod_{p=1}^d a_p-\prod_{p=1}^d b_p\right|
    \le \left(2M\right)^d \max_{1\le p\le d}\left|a_p-b_p\right|.\] 
    In the expression of $\mathcal{H}_m\left(\gamma, u\right) - \mathcal{H}_m\left(\gamma, v\right)$ we encounter
    \begin{equation} \label{eq:product_difference_n0}
        u_{n_0} \prod_{\ell = 1}^j u_{n_\ell} - v_{n_0} \prod_{\ell = 1}^j v_{n_\ell} = \left(u_{n_0} - v_{n_0}\right) \prod_{\ell = 1}^{j} u_{n_\ell} + v_{n_0}\left(\prod_{\ell = 1}^{j} u_{n_\ell} - \prod_{\ell = 1}^{j} v_{n_\ell}\right).
    \end{equation}
    Now, by the definition of $\delta$, the product inequality above, and the bounds $\left|u_j\right|,\left|v_j\right|\leq M$ for all $j\geq0$, we obtain
    \[\left|u_{n_0}\prod_{\ell=1}^{j}u_{n_\ell} -v_{n_0}\prod_{\ell=1}^{j}v_{n_\ell}\right| \leq \delta M^j+M\left(2M\right)^j\delta \leq \left(2M\right)^{j+1}\delta,\]
    where in the last inequality we used $M \geq 1$.
    Therefore,
    \begin{align*}
    \left|\mathcal H_m\left(\gamma,u\right)-\mathcal H_m\left(\gamma,v\right)\right| & \leq \frac{1}{D_m} \sum_{k=2}^{\left\lfloor \frac{m}{2}\right\rfloor}\sum_{j=1}^k 2^{2k-j}\left|c_k\right|\binom kj\left|\gamma\right|^{k-j} \\
    & \quad \times \sum_{\substack{n_0 \geq 0, \ n_1, \dots, n_j \geq 1 \\
    n_0 + n_1 + \dots + n_j +2k-j=m}} \left| u_{n_0} \prod_{\ell = 1}^j u_{n_\ell} - v_{n_0} \prod_{\ell = 1}^j v_{n_\ell} \right|D_{n_0}\prod_{\ell=1}^j n_\ell D_{n_\ell}\\
    & \leq \frac{\delta}{D_m} \sum_{k=2}^{\left\lfloor \frac{m}{2}\right\rfloor}\sum_{j=1}^k 2^{2k-j}\left|c_k\right|\binom kj\left|\gamma\right|^{k-j}\left(2M\right)^{j+1} \\
    & \qquad \qquad \qquad \times\sum_{\substack{n_0\ge0,\ n_1,\ldots,n_j\ge1\\ n_0+n_1+\cdots+n_j+2k-j=m}} D_{n_0}\prod_{\ell=1}^j n_\ell D_{n_\ell}.
\end{align*}
The right-hand side is precisely $L_m^{\left(3\right)}\delta$. Combining the three estimates and recalling the definition of $L_m$, we conclude the proof of \eqref{eq:tail-lipschitz}.

It remains to show that $\left(L_m\right)_{m \geq 3}$ is summable. By \eqref{eq:profile-peak-bound}, we know that $2 M \leq 4M \Phi_j$ for every $j \geq 1$. Thus, setting $\mathtt{c_I} = 4M$ and, for convenience, $\Phi_0 = 1$, we obtain, for every $m \geq 3$,
\[\begin{aligned} L_m^{\left(1\right)} & \leq \mathtt{c_I} \sum_{k = 1}^{\left\lfloor \frac{m-1}{2} \right\rfloor} 4^k \left|c_k\right| \left|\gamma\right|^k \frac{D_{m-2k}}{D_m} \Phi_{m-2k},\\
L_m^{\left(2\right)} & \leq \frac{3 \mathtt{c_I}^2}{D_m} \sum_{\substack{n_0, n_1 \geq 1 \\ n_0 + n_1 = m -1}} n_1 D_{n_0} D_{n_1} \Phi_{n_0} \Phi_{n_1}, \\
L_m^{\left(3\right)} & \leq \frac{1}{D_m} \sum_{k = 2}^{\left\lfloor \frac{m}{2} \right\rfloor} \sum_{j = 1}^{k} 2^{2k-j} \left|c_k\right| \binom{k}{j} \left|\gamma\right|^{k-j} \mathtt{c_I}^{j+1} \sum_{\substack{n_0 \geq 0, \ n_1, \dots n_j \geq 1 \\ n_0 + n_1 + \dots + n_j +2k-j = m}} D_{n_0} \Phi_{n_0} \prod_{\ell = 1}^{j} n_\ell D_{n_\ell} \Phi_{n_\ell}.
\end{aligned}\]
If $\Lambda$ is chosen sufficiently large in terms of $M$ (and hence of $\gamma$), then we can repeat the same argument and the same estimates of Steps 2--4 of the proof of Proposition \ref{prop:phi_n-bounded}, and conclude that there exists a constant $C > 0$ (depending on $M$, and so on $\gamma$) such that, for every $n \geq 3$,
\[\sum_{m = 3}^{n} \left(L_m^{\left(1\right)} + L_m^{\left(2\right)} + L_m^{\left(3\right)}\right) \leq C \Phi_n \leq C \Phi_{N_\Lambda}.\]
Since the right-hand side does not depend on $n$, the series $\sum_{m \geq 3} L_m$ converges, as desired.
\end{proof}

The second lemma allows us to estimate the weighted norms of tail sums. It is stated for a general weight $r$, since it will also be used also in Section \ref{sec:linear_operator}.

\begin{lem} \label{lem:weighted-tail}
    Let $N \geq 3$ be an integer and let $r > 0$ be such that $r N^2 \geq 2$. Then the sequences $\left(n D_n r^n\right)_{n \geq N}$ and $\left(\left(n+1\right)^2 D_n r^n\right)_{n \geq N}$ are nondecreasing. Moreover, for every real sequence $\left(u_m\right)_{m > N}$ satisfying 
    \[\sum_{m \geq N + 1} \left|u_m\right| r^m < \infty,\]
    one has
    \begin{align}
        \sum_{n \geq N} n D_n r^n \left|\sum_{m \geq n+1} \frac{u_m}{D_m} \right| & \leq N \sum_{m \geq N + 1} \left|u_m\right| r^m, \label{eq:weighted-tail-n}\\
        \sum_{n \geq N} \left(n+1\right)^2 D_n r^n \left|\sum_{m \geq n+1} \frac{u_m}{D_m} \right| & \leq \frac{3}{r} \sum_{m \geq N + 1} \left|u_m\right| r^m. \label{eq:weighted-tail-n2}
    \end{align}
    In particular, \eqref{eq:weighted-tail-n} holds with $r = r_N$.
\end{lem}
\begin{proof}
For $j\geq N$, by \eqref{eq:properties_Dn},
\[\frac{D_j}{rD_{j+1}}=\frac{1}{r j\left(j+2\right)}\leq\frac{1}{rN^2} \leq \frac12.\]
This gives the monotonicity of the two sequences, because, for $n \geq N$,
\[\frac{\left(n+1\right) D_{n+1} r^{n+1}}{n D_n r^n} \geq \frac{D_{n+1} r}{D_n} \geq 2, \qquad \frac{\left(n+2\right)^2 D_{n+1} r^{n+1}}{\left(n+1\right)^2 D_n r^n} \geq \frac{D_{n+1} r}{D_n} \geq 2.\]
Let now $m>n\geq N$. By the previous inequality,
\[\frac{D_n}{D_m}r^{n-m} = \frac{D_n}{rD_{n+1}} \prod_{j=n+1}^{m-1}\frac{D_j}{rD_{j+1}} \leq \frac{1}{r n\left(n+2\right)} \left(\frac12\right)^{m-n-1}.\]
Since $\frac{1}{r} \leq \frac{N^2}{2}$ and $n \geq N \geq 3$, we have
\[\frac{n}{rn\left(n+2\right)} \leq \frac{N^2}{2\left(n+2\right)} \leq \frac{N}{2}, \qquad \frac{\left(n+1\right)^2}{rn\left(n+2\right)} = \frac{1}{r}\left(1 + \frac{1}{n\left(n+2\right)}\right) \leq \frac{16}{15 r} \leq \frac{3}{2r}.\]
Therefore, summing the geometric series,
\[\sum_{n=N}^{m-1}n\frac{D_n}{D_m}r^{n-m} \leq \frac N2\sum_{k=0}^{\infty}\left(\frac12\right)^k =N, \qquad \sum_{n=N}^{m-1}\left(n+1\right)^2\frac{D_n}{D_m}r^{n-m} \leq \frac{3}{2r}\sum_{k=0}^{\infty}\left(\frac12\right)^k = \frac{3}{r}.\]
Using the triangle inequality and interchanging the nonnegative sums, we obtain
\[
\begin{aligned}
\sum_{n\geq N}nD_nr^n
\left|\sum_{m\geq n+1}\frac{u_m}{D_m}\right|
&\leq
\sum_{n\geq N}\sum_{m\geq n+1}
n\frac{D_n}{D_m}r^n\left|u_m\right| \\
&=
\sum_{m\geq N+1}\left|u_m\right|r^m
\sum_{n=N}^{m-1}
n\frac{D_n}{D_m}r^{n-m} \leq N \sum_{m\geq N+1}\left|u_m\right|r^m,
\end{aligned}
\]
which is \eqref{eq:weighted-tail-n}. Analogously,
\[
\begin{aligned}
\sum_{n\geq N}\left(n+1\right)^2D_nr^n
\left|\sum_{m\geq n+1}\frac{u_m}{D_m}\right|
&\leq
\sum_{n\geq N}\sum_{m\geq n+1}
\left(n+1\right)^2\frac{D_n}{D_m}r^n\left|u_m\right| \\
&=
\sum_{m\geq N+1}\left|u_m\right|r^m
\sum_{n=N}^{m-1}
\left(n+1\right)^2\frac{D_n}{D_m}r^{n-m} \\
&\leq \frac{3}{r} \sum_{m\geq N+1}\left|u_m\right|r^m,
\end{aligned}
\]
which is \eqref{eq:weighted-tail-n2}. This also shows the absolute convergence of the series involved. Finally, $r_N N^2 = 2$, so that the lemma applies with $r = r_N$.
\end{proof}

The last lemma controls the entries of index smaller than $N$ in the weighted norms.

\begin{lem} \label{lem:initial_segment}
    Let $N\geq 3$ be an integer and let $M > 0$. There exists an absolute constant $C > 0$ such that, for every real sequence $\left(u_j\right)_{j \geq 1}$ such that $\left|u_j\right| \leq M$ for $1 \leq j < N$, one has
    \[\sum_{j = 1}^{N-1} \left(j+1\right) D_j \left|u_j\right| r_N^j \leq CMr_N.\]
\end{lem}
\begin{proof}
    We have
    \begin{align*}
        \sum_{j = 1}^{N-1} \left(j+1\right) D_j \left|u_j\right| r_N^j & = 4 \left|u_1\right| r_N + \sum_{j = 2}^{N-1} \left(j+1\right) D_j \left|u_j\right| r_N^j \\
        & \leq 4M r_N + M r_N^2 \sum_{j = 2}^{N-1} \left(j+1\right) D_j r_N^{j-2} \\
        & \leq \left(4 + \sum_{j = 2}^{N-1} \left(j+1\right) D_j r_N^{j-2} \right) M r_N,
    \end{align*}
    where we have used $r_N \leq 1$. It remains to show that the sum appearing above is bounded uniformly in $N$. By \eqref{eq:properties_Dn}, $D_j \leq 2 \left(j!\right)^2$, while the arithmetic-geometric inequality gives
    \begin{align*}
        \left(j!\right)^{\frac{1}{j}} = \left(\prod_{k = 1}^j k\right)^{\frac{1}{j}} \leq \frac{1}{j} \sum_{k = 1}^{j} k = \frac{1}{j} \frac{j\left(j+1\right)}{2} = \frac{j+1}{2},
    \end{align*}
    and hence
    \[j! \leq \left(\frac{j+1}{2}\right)^j.\]
    Therefore, for $2 \leq j \leq N-1$, using the definition of $r_N$ and $j+1 \leq N$,
    \[D_j r_N^{j-2} \leq 2 \left(\frac{j+1}{2}\right)^{2j}\left(\frac{2}{N^2}\right)^{j-2} = \frac{\left(j+1\right)^4}{2^{j+1}} \left(\frac{j+1}{N}\right)^{2\left(j-2\right)} \leq \frac{\left(j+1\right)^4}{2^{j+1}}.\]
    Consequently,
    \begin{align*}
        \sum_{j = 2}^{N-1} \left(j+1\right)D_jr_N^{j-2} \leq \sum_{j = 2}^{N-1} \frac{\left(j+1\right)^5}{2^{j+1}} \leq \sum_{j \geq 2} \frac{\left(j+1\right)^5}{2^{j+1}} \leq C,
    \end{align*}
    for some $C > 0$, since the last series converges. Combining the above estimates, we conclude.
\end{proof}

\section{Stokes constant formula}\label{app:KG_Stokes}

In \cite[Section~11.2]{GomideGuardiaSearaZeng25}, the authors study the Stokes constant $C_{\mathrm{in}}$ associated with the Klein-Gordon inner equation that appears in their study of existence of breathers \cite[(3.9)]{GomideGuardiaSearaZeng25},
\begin{equation}\label{eq:klein_gordon_aux}
 \partial_z^2\Phi-\partial_\tau^2\Phi-\Phi
 =-\frac13\Phi^3-f(\Phi).   
\end{equation}
 In this equation, $\Phi(z,\tau)$ is odd and $2\pi$-periodic in $\tau$, and $f$ is odd and real analytic with $f(\Phi)=O(\Phi^5)$ for $\Phi$ small.

 Their Theorem 3.3 shows that, for large $|z|$, the equation admits two solutions $\Phi_1$ and $\Phi_2$ (one unstable and another stable) which are each analytic on $\operatorname{Re}(z)\leq 0$ and $\operatorname{Re}(z)\geq0$, respectively, and satisfy
 \begin{equation*}
     \Phi_k(z,\tau)=-\frac{2\sqrt{2}i}{z}\sin{(\tau)}+O(|z|^{-3}),\qquad k=1,2,
 \end{equation*}
and, moreover, 
 \begin{equation}\label{eq:KG_difference}
     \Phi_1(-it,\tau)-\Phi_2(-it,\tau)=e^{-\sqrt{8}t}\big(C_{\mathrm{in}}\sin{(3\tau)}+O(1/t)\big),\qquad (t\to+\infty),
 \end{equation}
with the error measured in the Wiener algebra norm in $\tau$. 

Following their notation, since the Stokes constant appears in the third mode, let's denote $h_k(z)$ the coefficient of $\sin{(3\tau)}$ in $\Phi_k(z,\tau)$ and $F_k(z)$ the corresponding coefficient  in $-\frac13\Phi_k^3-f(\Phi_k)$ (the right-hand side of \eqref{eq:klein_gordon_aux}). Since $(-\partial_\tau^2-1)\sin(3\tau)=8\sin(3\tau)$, \eqref{eq:klein_gordon_aux} gives
\begin{equation}\label{eq:KG_third_mode}
    h''_k(z)+8h_k(z)=F_k(z),
\end{equation}
which is equation $(2.12)$ in \cite{GomideGuardiaSearaZeng25}. The common asymptotic expansions at infinity, corresponding to the formal solutions, are denoted by
\begin{equation*}
    h_k(z)\sim \sum_{j\geq3}\frac{b_j}{z^j},\qquad F_k(z)\sim \sum_{j\geq3}\frac{\beta_j}{z^j}.
\end{equation*}
The authors then conjecture the following formula for the Stokes constant as a series, motivated as an algorithm to numerically compute it.

\begin{conj}[\cite{GomideGuardiaSearaZeng25}]
    The constant $C_{\mathrm{in}}$ introduced in \cite[Theorem~1.3(2)]{GomideGuardiaSearaZeng25} can be expressed as 
    \begin{equation*}
        C_{\mathrm{in}}=-\pi\sum_{j=3}^\infty\frac{i^{j-1}(\sqrt{8})^{j-2}}{(j-1)!}\beta_j.
    \end{equation*}
\end{conj}

We prove it by interpreting the Stokes constant in terms of the limit of the coefficients $b_j$:

\begin{pro}\label{prop:stokes_KG}
The Stokes constant $C_{\mathrm{in}}$ introduced in
\cite[Theorem~1.3(2)]{GomideGuardiaSearaZeng25} satisfies
\[
 C_{\mathrm{in}}=-\pi\sum_{j=3}^\infty
 \frac{i^{j-1}(\sqrt{8})^{j-2}}{(j-1)!}\,\beta_{j}
 =-\pi\lim_{n\to\infty}\frac{(-1)^n(\sqrt{8})^{2n+1}}{(2n)!}\,b_{2n+1}.
\]
\end{pro}

\begin{proof}

Since $f$ is odd, it holds that $\Phi_2(z,\tau)=-\Phi_1(-z,\tau)$, hence the series only contains odd powers. Since $b_1=0$, equation \eqref{eq:KG_third_mode} gives the recurrence for $j\geq3$ and odd
\begin{equation*}
    \beta_j=8b_j+(j-1)(j-2)b_{j-2},
\end{equation*}
which summing in $j$ gives
\begin{equation*}
    \sum_{j=3}^{2n+1}\frac{i^{j-1}(\sqrt{8})^{j-2}}{(j-1)!}\beta_j=\frac{(-1)^n(\sqrt{8})^{2n+1}}{(2n)!}b_{2n+1}.
\end{equation*}
Now, as in Proposition \ref{prop:w+-}, we identify the limit of the right-hand side with the coefficient of the exponentially small difference. 
Equation \eqref{eq:KG_difference}, and using that $h_1-h_2$ is even, gives
\begin{equation}\label{eq:diff_Const}
    h_1(\pm it)-h_2(\pm it)=e^{-\sqrt{8}t}\big(C_{\mathrm{in}}+O(1/t)\big), \qquad (t\to+\infty).
\end{equation}
Recalling that $h_2$ is analytic on $\operatorname{Re}(z)\geq0$ for large $|z|$ (and respectively $h_1$ on $\operatorname{Re}(z)\leq0$), we use Cauchy's integral formula on an appropriate contour to recover $h_2$ from the difference $h_1-h_2$. In fact, take $r>0$ sufficiently large, and consider the half-annuli
$$D_1=\{r<|z|<R,\quad \operatorname{Re}(z)<0\},\quad D_2=\{r<|z|<R,\quad \operatorname{Re}(z)>0\}.$$
Then, for $r<x<R$, 
\begin{equation*}
    \begin{aligned}
        h_2(x)&=\frac{1}{2\pi i}\int_{\partial D_2}\frac{h_2(z)}{z-x}dz=\frac{1}{2\pi i}\Big(\int_{\partial D_2}\frac{h_2(z)}{z-x}dz+\int_{\partial D_1}\frac{h_1(z)}{z-x}dz\Big),
    \end{aligned}
\end{equation*}
so that letting $R\to\infty$ and denoting $h$ the function $h(z)=h_1(z)$ for $\operatorname{Re}(z)<0$ and $h(z)=h_2(z)$ for $\operatorname{Re}(z)>0$, we have
\begin{equation*}
    \begin{aligned}
        h_2(x)&=\frac{1}{2\pi i}\int_{|z|=r}\frac{h(z)}{x-z}dz-\frac{1}{2\pi}\int_{|t|\geq r}\frac{h_1(it)-h_2(it)}{x-it}dt.
    \end{aligned}
\end{equation*}
Then, as in  Cauchy's formula for the $n$-th derivative, we expand the kernels and identify the coefficients to obtain that
\begin{equation*}
    \begin{aligned}
        b_{2n+1}&=-\frac{(-1)^n}{\pi}\int_r^\infty t^{2n}\big(h_1(-it)-h_2(-it)\big)dt+O(r^{2n+1}).
    \end{aligned}
\end{equation*}
Finally, substituting \eqref{eq:diff_Const},
\begin{equation*}
    \begin{aligned}
        b_{2n+1}&=-\frac{(-1)^n C_{\mathrm{in}}}{\pi}\int_r^\infty t^{2n}e^{-\sqrt{8}t}dt+O\Big(\frac{(2n-1)!}{8^n}\Big)+O(r^{2n+1})\\
        &=-\frac{(-1)^n C_{\mathrm{in}}}{\pi}\frac{(2n)!}{(\sqrt{8})^{2n+1}}+O\Big(\frac{(2n-1)!}{8^n}\Big)+O(r^{2n+1}),
    \end{aligned}
\end{equation*}
hence
\begin{equation*}
    \begin{aligned}
        \frac{(-1)^n(\sqrt{8})^{2n+1}}{(2n)!}b_{2n+1}&=-\frac{C_{\mathrm{in}}}{\pi}+O\Big(\frac{1}{n}\Big)\to -\frac{C_{\mathrm{in}}}{\pi}\quad \text{ as }n\to\infty.
    \end{aligned}
\end{equation*}
We notice that the key point above is that, since $h_2$ is analytic on $\operatorname{Re}(z)>0$ (for large $|z|$), the contribution from the circular parts of the domain can contribute at most exponentially, which vanishes compared with the factorial growth caused by the Stokes constant.
\end{proof}

\bibliographystyle{plainurl}
\bibliography{references}

\end{document}